\documentclass[11pt, reqno]{amsart}
\usepackage[margin=2.75cm]{geometry}

\usepackage{import}
\usepackage{common_package,random_graph}

\renewcommand{\CM}{\mathsf{UG}}

\newcommand{\sumfunctional}{sum functional }
\newcommand{\diffform}{difference form }
\newcommand{\difffunctional}{difference functional }

\newcommand{\discreteJ}{\pmb{\mathcal{R}}}

\newcommand{\admiss}{{\mathcal A}}

\DeclareMathAlphabet{\mathEulerBold}{U}{eus}{b}{n}
\renewcommand{\diffJ}{\mathEulerBold{J}}

\usetikzlibrary{arrows.meta}

\title[LDPs for stochastic block models]{Large deviation principles for neighborhood empirical measures of stochastic block models with Polish marks}
\thanks{IHC was supported by the National Science Foundation under grant DMS-2246838, KR and SY were supported by the Office of Naval Research under the Vannevar Bush Faculty Fellowship
N0014-21-1-2887,  KR  was supported by  DARPA Contract No.  HR001-25-3-0223 and the National Science Foundation under grant DMS-2553445, and  
SY was supported by the Anusandhan National Research Foundation (ANRF), Government of India, under Grant No.\,ANRF/ECRG/2024/005529/PMS}

\author{I-Hsun Chen, Kavita Ramanan, Sarath Yasodharan}
\date{}

\begin{document}

\maketitle

\begin{abstract} 
{
Given a sequence of stochastic block model graphs on $n$ vertices with independent connection probabilities   $\k_{ij}/n$ between vertices of type $i$ and $j$, $i, j = 1, \ldots, q,$ endowed with independent and identically distributed (i.i.d.)\,vertex and edge marks taking values in Polish spaces, we prove large deviation principles for the corresponding sequence of neighborhood empirical measures, viewed as random probability measures on marked unlabeled star graphs. Significantly, we show that the corresponding (non-convex) rate function takes a succinct, interpretable form as the sum of three relative entropies that quantify the deviation of the root degree from the original distribution, as well as deviations of the joint law of the marked star from certain auxiliary independent and conditionally independent versions. 
We underscore the subtleties in obtaining such a characterization by showing that another candidate form for the rate function, which is valid for finite mark spaces, 
is incorrect for Polish marks.   
We also prove corresponding large deviation principles for sequences of marked multi-type uniform graphs with given degree distributions that converge to a limit, including marked bipartite random regular graphs, and show that the rate function admits an analogous expression, 
except that deviations from the limit degree distribution are now prohibited. Such empirical measures arise as fundamental quantities in a variety of fields, including statistical physics, random matrices and interacting particle systems, where a tractable form of the large deviation rate function is crucial. As an illustrative example, we apply our results to establish a variational formula for the annealed pressure of a broad class of probabilistic graphical models with spins in Polish spaces and general Hamiltonians that go beyond pairwise interactions.}

    \vspace{10pt}

\end{abstract}

\tableofcontents

\section{Introduction}

\subsection{Motivation and description of main results}

Fix $\k \in (0,\infty),$ and (for $n  \in \N, n > \k$) 
 let $G_n = ([n], E_n)$ be an  (undirected) \Erdos\, random graph on $n$ vertices with 
 edge connection probabilities $\k/n$,  
equipped with independent and identically distributed (i.i.d.)\,vertex marks $X^n = (X^n_v, v \in [n])$, taking values in some Polish space $\X$, and edge marks $Y^n = ((Y^n_{(u,v)},Y^{n}_{(v,u)}),  \{u,v\}\in E_n)$ independent of $X^n$, where $\{(Y^n_{(u,v)},Y^n_{(v,u)})\}_{1\leq u<v\leq n}$ are i.i.d., taking values in a Polish space $\Y=\tilde{\Y}\times \tilde{\Y}$.  
Consider the 
 neighborhood empirical measure of this marked random graph, given by  \[ 
L_n =   L_n(G_n,\cpr{X^n,Y^n})\coloneqq \frac{1}{n}\sum_{v\in G_n}\delta_{\cl_v\cpr{G_n,\cpr{X^n,Y^n}}}, \]
where $\cl_v(G_n)$ denotes the (random) star graph consisting of the vertex $v$ and its neighbors in $G_n$, and 
$\cl_v(G_n, (X^n, Y^n))$ denotes the corresponding marked star graph.    
Note that 
$L_n$ is a random element taking values in 
${\mathcal P}(\T{1})$, the space of probability measures on  the space 
 $\T{1}$ of unlabeled stars with $\X$-valued vertex marks and $\Y$-valued
 edge marks. 
   
This empirical measure, 
and more generally finite neighborhood and  component empirical measures of marked random graphs,  arise in  many fields, including statistical physics, interacting particle systems and random matrices. 

The main result of this paper is a large deviation principle (LDP) for the sequence $\{L_n\}_{n \in \N}$ that, roughly speaking, shows   that 
\[ \mathbb{P} (L_n  \in A) \approx e^{-n \inf_{ \mu \in A} \hatcheckJ^{\ER} (\mu)} \]
for  all sufficiently nice subsets $A \subset {\mathcal P}(\T{1})$, with the rate function 
 $\hatcheckJ^\ER$ taking an explicit and interpretable form  as the sum of three non-negative quantities that measure deviations from the true law: 
\begin{equation}
    \label{intro:hatcheckJ}  
\hatcheckJ^\ER (\mu) =  
\ell_\k(\k_{\mu})+
  \frac{1}{2} \left[ H(\mu\|\MuP)+H(\mu\|\MuCP) \right].  
\end{equation}
Here $\kappa$  and $\kappa_\mu$ are the mean degrees of the star under the original distribution and $\mu$, respectively, $\ell_\kappa (\cdot)$ is a functional that captures the likelihood of deviations from $\kappa$, 
$\MuP$ and $\MuCP$ are certain modified measures  (depending on the original marked star distribution) that can be viewed as independent and conditionally independent versions of $\mu$, and $H$ is the relative entropy functional 
(see Section \ref{subsec:LDP-ER} for  precise definitions). 
In fact, we establish such LDPs for a more general class of random graph sequences, including stochastic block models ($\SB$) and multi-type uniform random graphs with a given empirical degree distribution ($\CM$), equipped with i.i.d.\!  Polish marks, and show that  the associated rate function has the same general structure (see Theorem \ref{thm:SB-conti-LDP} and Theorem  \ref{thm:CM-conti-LDP}, respectively).

The LDPs  established here have numerous applications.
First, just as  the explicit form of the rate function for these LDPs with  marks in  finite spaces have been used to identify the most likely way in which networked quantities achieve atypical values  
(see \cite[Section 5.2]{RamYas23} or 
\cite{CheLeeRamYas26}), 
the tractable form of the rate function for Polish marks and heterogeneous network models enables the study of further Gibbs conditioning principles and rare event inference for networks with non-categorical data, including the contextual sparse stochastic block model (CSBM) studied in \cite{DesSenMonMos18,LuSen23}. Second, as shown in Section \ref{subsec:annealed-pressure}, 
the LDP leads to a variational formula for the annealed pressure of continuous-spin models on random regular graphs. This complements characterizations of the annealed pressure for models with pairwise interacting finite  spins on such graphs, where the annealed pressure can be more easily calculated using combinatorial arguments (e.g., see \cite{DemMonSlySun14,Can19}). 
Third, the neighborhood empirical measure is the central object in the study of hydrodynamic limits for interacting particle systems on sparse random graphs \cite{Ram23,LacRamWu23a,LacRamWu25,GanRam24}. In particular, such LDPs are key  ingredients in the proof of  LDPs for interacting particle systems on sparse random graphs \cite{BalOliPerRei26,RamYas26}, and the associated rate function arises in the study of the long-time behavior of these interacting particle systems \cite{HuRam26a,HuRam26}.  
Furthermore,  by encoding the i.i.d. entries of sparse (heavy-tailed) random matrices as edge marks, such LDPs can also be used to study the large deviation rate function of the empirical spectral distribution of  (heavy-tailed) random matrices \cite{BorLel10,BorLelSal11, BorGuiMal24}.
In view of  these applications,  it is clearly important to allow marks to belong to general Polish spaces, including non-Euclidean spaces such as spaces of continuous or c\`{a}dl\`{a}g functions, equipped with the topology of uniform convergence on compact sets, and also have a tractable form of the rate function.

\subsection{Prior work on LDPs when mark spaces are finite} \label{subsec:intro-prior-work-finite-mark}

There are several works that have established the LDP for $\{L_n\}_{n \in \N}$ when mark spaces are finite, resulting in three main different forms of the rate function. For the remainder of Section \ref{subsec:intro-prior-work-finite-mark}, we always assume   mark spaces are  finite, without explicit mention. 
First, in the work \cite{BalPerRei26} (see also \cite[Theorem 7.10]{RamYas23} for the correct expression for the rate function),  combinatorial counting arguments similar to those  in the works of Bordenave and Caputo  \cite{BorCap15} and Delgosha and Anantharam \cite{DelAna19}, 
are used to establish an LDP for $\CM$ random graphs with degree distributions of  uniformly bounded support, and  i.i.d.\ vertex and edge marks of a single type. The expression for the corresponding  rate function  consists of  many distinct terms, including entropies and other combinatorial quantities. 
 
In  \cite{RamYas23},  it was shown that this rate function admits two equivalent, more easily  interpretable forms. The first form, which we denote by $\hatcheckJ^{\CM}$, is expressed as the average of two relative entropies, as in  the second expression in \eqref{intro:hatcheckJ}. The alternative second form, on the other hand, is expressed as a {\em difference} of two relative entropies. For marked random $\k$-regular graphs, this takes the explicit form     
\begin{equation}\label{intro:olddiff}
    \diffJ^{\mathsf{alt},\CM}(\mu)\coloneqq H(\mu\|\rflaw)-\frac{\k}{2}H(\mu^{1,o}\|\eta^{1,o})   
\end{equation}
for sufficiently regular $\mu$ supported on $\kappa$-stars, where  $\eta$ represents the law of a $\kappa$-star with i.i.d.\  vertex and edge marks sampled from the original mark distributions, and  $\mu^{1,o}$ and $\eta^{1,o}$ represent the respective joint marginals of $\mu$ and $\eta$ on the root and one randomly chosen leaf. Note that the first relative entropy $H(\mu\|\rflaw)$ on the right-hand side of \eqref{intro:olddiff} is the rate function from Sanov's theorem that would have resulted had the neighborhoods of different vertices been non-overlapping (and consequently, the corresponding marks been independent of each other). The second  term, which contains the relative entropy of respective edge marginals,  compensates for this overcounting to reflect the actual dependence between marks on adjacent vertices, with the factor $\k/2$ equal to  the ratio of the number of edges to the number of vertices in a $\kappa$-regular graph. 
The result in \cite{RamYas23} in fact holds more generally for component empirical measures.  
The work in \cite{CheRam26b} further extends this result to the multi-type setting, and  also establishes a component empirical measure LDP for $\SB$ models  with finite types and i.i.d.\ vertex and edge marks,  in particular showing that  the rate function for the neighborhood empirical measure 
takes the sum form   $\hatcheckJ^{\SB}$, similar to \eqref{intro:hatcheckJ}, as well as the  difference form, denoted $\diffJ^{\mathsf{alt},\SB}$, similar to \eqref{intro:olddiff}. 
For the neighborhood empirical measure of the $\SB$ model random graph with i.i.d. vertex marks and no edge marks, an LDP was also established in  \cite{DokMor10,Dok14} (together with  \cite{DokMor13}). 

\subsection{Challenges when mark spaces are Polish} 
\label{subs:introPolish} 

To extend the LDP results for finite mark spaces mentioned in Section \ref{subsec:intro-prior-work-finite-mark} to the setting of general Polish mark spaces, it is natural to try to  use a standard large deviations discretization argument by suitably  approximating $\{L_n\}_{n \in \N}$  by  sequences of empirical measures with marks taking values in finite mark spaces. However, this  yields an LDP with a rate function that is expressed as a certain {\em double limit} of a family of  rate functions associated with the approximating empirical measure sequences (see Theorem \ref{thm:double_limit_LDP} and also \cite{BalOliPerRei26}).  Unfortunately,  this form of the rate function provides little to no insight into how large deviations occur.  As mentioned above, finding a tractable and interpretable form of the rate function for Polish marks is crucial for many applications.

A natural question therefore is whether the rate function for Polish-space marks takes an intuitive form, analogous to that for finite mark spaces.  This turns out to be an exceedingly subtle question.  
Among the various equivalent expressions for the rate function for finite mark spaces, the combinatorial form does not admit a natural extension to Polish marks due to the existence of entropy terms.  
However,   both    the sum forms 
$\hatcheckJ^{\CM},$ $\hatcheckJ^{\SB},$ 
and difference forms  $\diffJ^{\mathsf{alt},\CM}$ $\diffJ^{\mathsf{alt},\SB}$  
admit such a generalization, and each generalization yields  a 
  candidate rate function in the Polish mark space setting. 
In each case, 
one may try to use 
the double limit characterization to argue that the form 
of the rate function is preserved under the double limit, thus lifting the discrete mark space result to the Polish  mark space setting. 
However, this approach fails dramatically for the difference form $\diffJ^{\mathsf{alt},\SB}$.   Although each of  the constituent relative entropy terms  commutes well with discretizations,  both terms can blow up, leading to an ill-defined  limit, even when the actual rate function is finite. 
In other words, we show (see Lemma \ref{lemma:blow-up-olddiff}) that  $\diffJ^{\mathsf{alt},\SB}$ is not the correct rate function when the vertex mark space is Polish. The reason for this is that  there is redundant overcounting in both relative entropy terms in the expression for  $\diffJ^{\mathsf{alt},\SB}$.

The candidate rate functions $\hatcheckJ^{\SB}$ and $\hatcheckJ^{\CM}$, being a sum of non-negative terms, do not have this problem of blow-up on sending the discretization mesh size to zero. However, the conditional structure hidden in the auxiliary measure $\MuCP$ appearing in their definitions creates several technical barriers. 
Specifically the operation $\mu \to \MuCP$  does not 
commute with the discretization operator. This leads to difficulties not only when taking limits, but also when establishing lower semicontinuity, and using data processing inequalities to obtain  bounds (e.g., as  in the corresponding proof via discretization of  Sanov's theorem on Polish spaces \cite{BalOliPerRei23}).  
This precludes a straightforward implementation of ``lifting the rate function via the double limit'' approach outlined above.  

To address these issues, we introduce a novel   ``controlled" difference form $\diffJ^{\SB}$,  which again involves a difference of relative entropies and that we show to be equal to $\hatcheckJ^{\SB}$ (see Section \ref{subsec:diff-form} and Theorem \ref{thm:diff=hatcheck}). 
Like the original difference form $\diffJ^{\mathsf{alt},\SB}$, this modified difference form $\diffJ^{\SB}$ also avoids the conditional structure in $\hatcheckJ^{\SB}$ but (in contrast to $\diffJ^{\mathsf{alt},\SB}$) has less  overcounting so that on taking the double limit, 
the constituent relative entropy terms remain finite (and hence  $\diffJ^{\SB}$ itself remains well-defined) whenever the actual rate function is finite. We use the  new difference form $\diffJ^{\SB}$ as the anchor of the proof.
We first show that $\diffJ^{\SB}$ is lower semicontinuous (Theorem \ref{thm:lsc}) and then use this 
along with additional estimates to prove that 
$\diffJ^{\SB}$ is equal to the double-limit form (see Proposition \ref{prop:dlimJ<diffJ} and Proposition \ref{prop:dlimJ>diffJ-given-lsc}), and hence, is the rate function of the LDP. A more detailed outline of the proof is provided in Section \ref{subsec:key-result-and-outline} and Figure \ref{fig:outline}. In the special case when the marks come from Euclidean spaces or compact Polish spaces, a simpler {\em single limit} form of the rate function can be obtained, which can be shown to coincide with $\diffJ^{\SB}$ without a priori showing that  $\diffJ^{\SB}$ is lower semicontinuous; this approach is carried out in Section \ref{sec:R_and_compact}.

\subsection{Additional results in the absence of vertex marks}

We now comment on  
another common large deviations approach to extend results from finite spaces to more general spaces, namely the Dawson-G\"{a}rtner projective limit approach (see \cite[Theorem 3.3]{DawGar87} or \cite[Theorem 4.6.1]{DemZei10}). Here, one discretizes the mark space by considering all finite measurable partitions of the mark spaces, and quantizing the (Polish) marks according to these partitions. This naturally gives rise to a projective system of finite-dimensional probability simplices, with projection maps induced by refinement of the partitions. 
However, the implementation of this approach in the current setting has inherent  technical difficulties that need resolution. 
For one, the projective space is larger than $\P(\T1)$, and 
so one typically has to use knowledge of the domain of finiteness of the rate function to argue that 
one can restrict the LDP to the  desired space $\P(\T1)$. 
But, as already outlined above,   this is a  non-trivial and delicate issue. 
Second,  
the approach only yields an  LDP with respect to the projective topology, and additional arguments would be required to deduce the LDP in  the desired topology of weak convergence.

In the special case when there are no vertex marks, and the edge mark space is  $\R^d,$ a projective limit approach to establishing this LDP was adopted in \cite{BorGuiMal24}, where it was  conjectured 
 that for $\SB$ graphs, 
$\{L_n\}_{n \in \N}$ satisfies an LDP with rate function 
$\diffJ^{\mathsf{alt},\SB}$.  
In Proposition \ref{prop:bgm-conjecture}, we show that in the absence of vertex marks, for both the $\CM$ and $\SB$ models,  our rate function $\hatcheckJ^{\SB}$ coincides with $\diffJ^{\mathsf{alt},\SB}$ for general Polish mark spaces, thus resolving a conjecture  in 
\cite{BorGuiMal24} (for the case $h=1$ therein). 
However, as already mentioned above, it should be emphasized that $\diffJ^{\mathsf{alt},\SB}$ is not the correct rate function in the presence of Polish vertex marks.

In summary, the following are our main contributions: 
\begin{itemize}
    \item 
    An LDP for $\SB$ random graphs with type-dependent i.i.d.\,Polish space marks  with  rate function $\hatcheckJ^{\SB}$ (Theorem \ref{thm:SB-conti-LDP}). 
    \item 
    An LDP for multi-type $\CM$ models with type-dependent i.i.d.\,Polish space marks with rate function $\hatcheckJ^{\CM}$ (Theorem \ref{thm:CM-conti-LDP}). 
    \item An application of the latter LDP to provide a variational characterization of the annealed pressure for continuous spin systems  (Corollary \ref{cor:VP}). 
    \item The proof that  $\hatcheckJ^{\CM} = \diffJ^{\CM}$ and 
     $\hatcheckJ^{\SB} = \diffJ^{\SB}$
    (Theorem \ref{thm:diff=hatcheck}).  
    \item The proof that $\hatcheckJ^{\SB}  \neq \diffJ^{\SB,\mathsf{alt}}$ (Lemma \ref{lemma:blow-up-olddiff}) unless there are no vertex marks (Proposition \ref{prop:bgm-conjecture}); 
    and the proof that  $\hatcheckJ^{\CM}  = \diffJ^{\CM,\mathsf{alt}}$
    under our assumption of a uniformly bounded  degree distribution (Proposition \ref{prop:bdd-degree-old-diff-correct}).  
\end{itemize}

\subsection{Large deviations of other  quantities on  sparse random graphs}

We close by mentioning  several works that have studied large deviations of other objects (besides empirical measures) related to sparse random graphs (in the sense of   having  constant-order average degree). This includes 
\cite{AndKonLanPat23,JorZwa26,MicSteZwa26} for unmarked sparse inhomogeneous graphs, \cite{GanHieNam24b,Chavanden26} 
for unmarked \Erdos{} random graphs, 
and \cite{BhaBudDupWu22,HooLipMos22} for unmarked $\CM$ random graphs (or the closely related configuration model).

In the more relevant marked setting, an LDP for the sequence of  empirical measures of offspring and  
descendant subtrees of vertices of finite-type Galton-Watson trees with mean offspring $1$, conditioned on having $n$ vertices,  was obtained in \cite{DemMorShe05}. 
In our setting, this relates to the setting when the graphs $G_n$ are trees (rather than random graphs),  $\kappa = 1$, there are no edge marks, and the vertex mark space is finite. But even in this special setting, their LDP considers a fundamentally different quantity; unlike the neighborhood empirical measure,  their empirical measure is directional, retaining the genealogical structure of the tree,   and their rate function is convex.

We omit discussion of the many works on 
large deviations for dense random graphs and sparse random graphs with diverging average degree, since the literature is too vast and the techniques not relevant to the current work. 

\subsection{Outline of the paper}

The paper is organized as follows. In Section \ref{sec:common-notation}, we introduce common notation and terminology used throughout the article.  
In Section \ref{sec:LDP-for-SBM} 
we define the marked $\SB$ model and 
present the LDP results 
for the associated neighborhood empirical measure. In Section  
\ref{sec:unif-graph-results} 
we introduce the uniform multi-type random graph model, the associated LDP and  discuss an application 
of the LDP to the characterization of annealed pressure for  spin systems. 
In Section 
\ref{subsec:diff-form} we introduce the new  difference form of the rate function, in Section \ref{subsec:key-steps} we give an outline of our proof, 
stating the challenges, relation to prior work,  the main intermediate results, and the proof of how all our LDPs  follow from the intermediate results, and then 
in Section 
\ref{subsec:relation-to-prior-works-and-conjectures} we discuss the implications of our results for a  conjecture in 
\cite{BorGuiMal24}.  Sections \ref{sec:pf-of-equiv}-\ref{sec:R_and_compact}
contain proofs of all the intermediate results mentioned in Section \ref{sec:outline-and-discussion}. 
The Appendices contain proofs of various technical results.

\section{Common Notation and Preliminaries}\label{sec:common-notation}

Here we introduce common terminology used throughout  the article. A glossary of important notation is also  provided in Appendix \ref{sec:glossary}.

Let $\mathbb{N}_0 := \mathbb{N} \cup \{0\}.$ 
For each $n\in \N$, let $[n]\coloneqq \pr{1,2,\ldots,n}$. For real numbers $a$ and $b$, let $a \wedge b := \min\{a, b\}$ and $a\vee b:=  \max \{a, b\}.$
We use the convention that a sum (respectively, product) over the  empty set is equal to  $0$ (respectively, $1$). 
For a metric space $\calS$ and any set $A \subset \calS$, let $|A|$ denote its cardinality, and let $\indf_A$ denote the  indicator function of $A$ on $\calS$,  which takes the value $1$ on $A$ and $0$ on the complement.  

\subsection{Measures}
\label{sec:gen-notation}

Given a Polish space $(\calS,d)$, let $\B(\calS)$ denote its Borel $\sigma$-field, and let $\P(\calS)$ denote the space of probability measures on $(\calS,\B(\calS))$ equipped with the L\'{e}vy-Prohorov metric.  Also, let $(\NZ)^{\calS}$ denote the set of finite  measures on $\calS$. 
If $\mu,\nu\in \P(\calS)$, the relative entropy functional is given by 
\begin{align}
\label{def:relent}
H(\mu \| \nu) = \begin{dcases}
\int_\calS \log \cpr{\frac{d\mu}{d\nu}} \, d\mu & \text{if } \mu \ll \nu,\\
\infty & \text{otherwise},
\end{dcases}
\end{align}
where $\mu \ll \nu$ indicates  that $\mu$ is absolutely  continuous with respect to $\nu.$

A function $I:{\mathcal S} \mapsto [0,\infty]$ is said to be a rate function if 
$\{x \in {\mathcal S}: I(x) < \infty\} \neq \emptyset$ and $I$ is lower semicontinuous (lsc). 
\footnote{We shall use ``lsc'' as an abbreviation for both ``lower semicontinuity'' and ``lower semicontinuous''.}

\begin{definition}[Large Deviation Principle]
\label{defn:ldp} 
A sequence of $\Space$-valued random variables $\{Z_n\}$ defined on $(\Omega, \calF, \Prob)$ is said to satisfy a large deviation principle (LDP) with (speed $n$ and) rate function $I : \Space \to [0,\infty]$ if  the following properties are satisfied:  
\begin{enumerate}
    \item For any open set  ${\mathcal O}\subset \Space,$
    \begin{align*}
        \liminf_{n \to \infty} \frac{1}{n}\log \Prob(Z_n \in {\mathcal O}) \geq -\inf_{x \in O} I(x);
    \end{align*}
    \item For any closed set $F \subset \Space,$
    \begin{align*}
        \limsup_{n \to \infty} \frac{1}{n}\log \Prob(Z_n \in F) \leq -\inf_{x \in F} I(x).
    \end{align*}
\end{enumerate}
If, in addition, 
the rate  function $I$  has compact level sets, then $I$ is referred to as a ``good rate function''. 
\end{definition}

\begin{remark}
    \label{rem:ratefn}
All rate functions in this paper have compact level sets, although we don't state it explicitly in the sequel.
\end{remark}

\subsection{Spaces of marked graphs and stars}
\label{sec:prelim-treeone}

Fix Polish spaces $\X$ and $\Y=\tilde{\Y}\times \tilde{\Y}.$  Let $\calG[\X; \Y]$ denote the space of marked (undirected,  labeled) graphs $G = ((V,E),(x,y))$ with $\X$-valued vertex marks and $\Y$-valued (directed) edge marks. In particular, for each $\{u,v\}\in E$, the (directed) edge mark from $u$ to $v$, denoted by $(y_{(u,v)},y_{(v,u)})\in \Y$, must be compatible with the (directed) edge mark from $v$ to $u$, denoted by $(y_{(v,u)},y_{(u,v)})\in \Y$. 
Also,  let $ \Tstarone[\X;\Y]$  denote the space of  unlabeled stars (i.e., rooted trees of depth $1$), with the center vertex designated as the root, that are equipped with  $\X$-valued vertex marks and $\Y$-valued 
(directed) edge marks. 
The neighboring vertices of the root are called leaves.
For $\tau \in \T{1},$ let 
$N_o(\tau)$ denote the set of leaves and $\text{deg}_\tau(o)$ denote the degree of the root. We equip $\Tstarone[\X;\Y]$ with the  local topology, where 
 two marked stars are $\delta$-close if the two (unmarked) stars are isomorphic and each of the corresponding (edge and vertex) marks are $\delta$-close 
(see \cite[Section 2, p.\ 1460]{AldLyo07} or \cite[Appendix A]{LacRamWu23} for a precise definition of the local topology for more general rooted unlabeled  graphs). 
The resulting space $\Tstarone[\X;\Y]$ is a Polish space.  
Let $\P(\Tstarone[\X;\Y])$ denote the space of probability measures on $\Tstarone[\X;\Y]$ endowed with the usual topology of weak convergence. 

\begin{remark}
\label{remark:labelstar}
Given  a $\Tstarone[\X;\Y]$-valued random element $\TB$, or equivalently given a random unlabeled marked star $\TB$, we will often find it convenient to alternatively view $\TB$  as a star  that (in addition to its vertex and edge marks) has random labels assigned to the 
leaves that, conditional on the degree of the root being $k$, are distributed uniformly over all permutations of $[k]$, 
independent of all other randomness. 
\end{remark}

Let $\Tprod{1}$ denote the set of all marked ``labeled" stars. To be more specific, define $\Tprod{1}\coloneqq \bigsqcup_{k\in \NZ}\cpr{\X\times\cpr{\X\times \Y}^k}$. 
We use $t$ to denote elements in $\Tprod{1}$. We use $\pmb{t}$ to denote random elements in $\Tprod{1}$. Define the quotient map 
\begin{equation}\label{eqn:quomap}
    \quomap:\Tprod{1}\rightarrow \T{1}
\end{equation}
by mapping $t=(x_o, (x_1,y_{(1,o)},y_{(o,1)}),\ldots,(x_k,y_{(k,o)},y_{(o,k)}))\in \Tprod{1}$ to a marked (unlabeled) star $\tau\in \T{1}$ with root mark $x_o$, root degree $k$ and leaf marks $(x_v,(y_{(v,o)},y_{(o,v)}))_{v=1}^k.$ 

\begin{definition}[labeling]\label{def:labeling}
    Given any $\mu\in \P(\T{1})$, define $\mulb\in \P(\Tprod{1})$ as the law of the $\Tprod{1}$-valued random element $\lb{\TB}$, where $\lb{\TB}$ is constructed by applying random labeling (according to Remark \ref{remark:labelstar}) on the random $\T{1}$ element $\TB$ with $\Law(\TB)=\mu.$
\end{definition}

\subsection{Graphs with types.}  Fix $q\in \N$ and let $[q]$ be a finite set of types. A graph with types   in $[q]$, denoted by $(G,\iota)$, is a graph where each vertex $v\in G$ is equipped with a type $\iota_v\in [q]$.    
Let $\calG^\dagger$ denote the set of graphs with types, and let $\calG_n^\dagger$ denote the subset of graphs on $n$ vertices with types.  For conciseness, we will often also refer to graphs with types as typed graphs. 

An example of a graph with types is a bipartite graph, in which  the vertex set is partitioned into two sets, one of which is assigned the type $1$ and the other the type $2$, and edges only connect vertices of different types.  
Every labeled graph with types on $n$ vertices $(G,\iota)$ can be uniquely decomposed into labeled subgraphs $\{G^{ij}=(V^i\cup V^j, E^{ij})\}_{i,j\in [q]}$, where for $i, j \in [q],$
\[ V^i :=\{v\in G:\iota_v=i\}, \]
and 
\[ E^{ij} :=\{e=\{u,v\}\in E(G): (u,v)\in V^i\times V^j \text{ or }(v,u)\in V^i\times V^j\},
\]
where $E(G)$ denotes the set of edges of $(G, \iota)$.

Graphs with types may be regarded as marked graphs with vertex mark space $\X=[q]$ and an edge mark space with a single element ${\Y}=\{*\}$.  However,  in the sequel, we distinguish types from vertex marks in that types can influence the graph structure, while marks will be independent of the graph structure.

\subsection{Graphs with type-compatible marks}
\label{sec:type-graph}

We now define a collection of graphs 
with types that additionally also have   
vertex and edge marks that  are assigned according to the vertex types. 
As before, fix $q\in \N$ and let $[q]$ be the set of types. To define the space of marks, let $\{\X^i\}_{i\in [q]}$ and $\{\tilde{\Y}^{ij}\}_{i,j\in [q]}$ be collections of Polish spaces. 
Then let $\Y^{ij}\coloneqq \tilde{\Y}^{ij}\times \tilde{\Y}^{ji}$ be equipped with the product topology, and let $\X=\bigsqcup_{i\in [q]}\X^i$ and $\Y=\bigsqcup_{i,j\in[q]}\Y^{ij}$ denote the vertex and edge mark spaces, respectively. Note that $\X$ and $\Y$ are  Polish spaces, and can be equipped, for example,  with complete metrics $d_{\X^i}$ and $d_{\Y^{ij}}$ on $\X^i$ and $\Y^{ij}$, respectively, and 
corresponding complete metrics $d_\X$ and $d_\Y$ on $\X$ and $\Y$, respectively, as follows:
\begin{align}\label{eqn:dX}
    d_\X(x,x')\coloneqq \begin{dcases}
        d_{\X^i}(x,x')&\text{if }x,x'\in \X^i;\\
        \infty &\text{otherwise,}
    \end{dcases}
\end{align}
and
\begin{align}\label{eqn:dY}
    d_\Y(y,y')\coloneqq \begin{dcases}
        d_{\Y^{ij}}(y,y')&\text{if }y,y'\in \Y^{ij};\\
        \infty &\text{otherwise.}
    \end{dcases}
\end{align}
Then the space of graphs with types in $[q]$ and type-compatible vertex and edge marks in 
$\X$ and $\Y$ is given by 
\begin{equation*}
    \calG^\dagger[\X;\Y]\coloneqq \left\{((V,E),(x,y)): 
    ((V,E), \iota) \in \calG^\dagger 
    \mbox{ and } 
x_v \in {\mathcal X}^{\iota_v}, 
y_{(u,v)} \in {\tilde{\Y}}^{\iota_u \iota_v},\forall u, v \in V, \{u,v\} \in E  \right\}.
\end{equation*}

Since the mark spaces for different types are disjoint, types are encoded in the marks, and so  $\calG^\dagger[\X;\Y]$ can also be identified with a subset of marked graphs in the following manner.

\begin{definition}[Graphs with type-compatible marks] 
\label{def:type-comp-marks}
Given $q \in \N$,  $\X:=\bigsqcup_{i\in [q]}\X^i$,  and $\Y \coloneqq \bigsqcup_{i,j\in[q]} \Y^{ij}$, the collection of  graphs with types in $[q]$ and type-compatible edge and vertex marks is given by 
\begin{equation*}
    \calG^\dagger[\X;\Y]\coloneqq \left\{((V,E),(x,y))\in\calG[\X;\Y]: \forall \{u,v\}\in E, \quad \iota(y_{(u,v)})=(\iota(x_u),\iota(x_v))\right\}, 
\end{equation*}
where the type-recovering maps acting on the mark spaces 
$\X$ and $\Y$, denoted again (with some abuse of notation) 
by $\iota$, are defined as follows:
\begin{enumerate}
    \item[(a)] For each $i\in [q]$ and $x\in \X^i$, define $\iota(x)\coloneqq i;$
    \item[(b)] For each $i,j\in [q]$ and $y\in \tilde \Y^{ij}$, define $\iota(y)\coloneqq(i,j)$.
\end{enumerate}
\end{definition}

Denote the subset of marked stars with type-compatible marks by $\Tt{1}$.

\begin{definition}[Underlying typed stars]\label{def:unmarked-stars}
For each marked star with type-compatible marks  $\tau = ((V,E),o,(x,y)) \in \Tt{1}$, denote its corresponding typed star by $\unmarked \tau = ((V,E),o, \iota) \in \Ttstarone$, where 
$\iota_v = \iota (x_v)$ for each $v \in V$ (the type-compatible assumption would then imply that $\iota(y_{(v,o)})=(\iota_v,\iota_o)$ for each $v\in V\setminus\{o\}$).  
Also, for each $\mu \in \P(\Tt{1})$, let $\unmarked\mu\in \P(\Ttstarone)$ denote the pushforward of $\mu$ under the mapping $\tau\mapsto  \unmarked \tau$.
\end{definition}

Finally, we define certain subgraphs associated with a marked graph. Let  $G=((V,E), (x, y))\in \calG[\X;\Y]$. For a vertex $v \in G$, let $\cl_v(G)$ denote the marked star rooted at $v$, with  the leaves being the neighbors of $v$, viewed as an element of $\T{1}$. 
We refer to  $\cl_v(G)$ 
as the marked star  
of $G$ rooted at  $v$. Note that the definition of $\cl_v(G)$ naturally extends to all other graphs described above, including $\calG$, $\calG^\dagger$ and $\calG^\dagger[\X;\Y]$, since all these graphs can also be viewed as marked graphs.

\section{LDPs for Stochastic Block Models}\label{sec:LDP-for-SBM} In this section, we present our result on  LDPs for  stochastic block models with i.i.d.\,vertex and edge marks. Throughout, let $q \in [n]$ represent a fixed 
 number of types.   
 
\subsection{The stochastic block model} 
\label{subsec:sbm-unmarked}
For each  $n\in \N$, which  represents  the number of vertices in the graph,  let  $\vec{n}=(n^1,n^2,\ldots,n^q)\in \N^q$ with $\sum_{i \in [q]} n^i = n$  be the corresponding type count vector that encodes the number of vertices of each type. 
Also, fix type parameters $(\gamma, \beta)$, with 
$\gamma=(\gamma^i)_{i\in [q]}\subset (0,1]$ and 
$\beta=(\beta^{ij})_{i,j\in [q]}\subset [0,\infty)$, such that  \begin{equation} \label{beta:gamma}
 \beta^{ij}=\beta^{ji}
\qquad \mbox{ and } \qquad 
\lim_{n \rightarrow \infty} \frac{n^i}{n} = \gamma^i>0, \qquad \qquad \forall i,j\in [q].  \end{equation}
Note that since $\sum_{i\in [q]} n^i = n$ for every $n \in \N$,  the latter  implies 
\[ \sum_{i\in [q]}\gamma^i=1. \]
The stochastic block model (SBM) $\SB[\{\vec{n}\},\beta]$ 
is a sequence of random graphs $\{G_n\}_{n\in \N}$, where $G_n$ is sampled as follows: 
\begin{enumerate}
    \item[(i)]  Pick a type vector $\pr{\iota_v}_{v=1}^n$ uniformly at random from the set 
     \[ \pr{\pr{\iota_v}_{v=1}^n \in [q]^n:|\{v\in [n]:\iota_v=i\}| = n^i \text{ for all }i\in [q]\}} \]
    of all type vectors  compatible with the type count vector $\vec{n}$, and 
    assign 
    the type 
 $\iota_v$ to vertex $v$, for $v \in [n].$ 
    \item[(ii)] For each pair of vertices $u, v \in [n]$, $u\neq v$, independently create an edge $\{u,v\}$ with probability $\min\{\beta^{\iota_u\iota_v}/n, 1\}$.   
\end{enumerate}
    We also  denote the sequence $\SB[\vec{n},\beta]$ 
    by $\SB[\gamma,\beta]$, with 
    $\gamma$ as in \eqref{beta:gamma}, when there is no ambiguity.

\subsection{Marked stochastic block models and their neighborhood empirical measures} 
\label{sec:marked-sbm}

\subsubsection{Stochastic block models with edge and vertex marks}
\label{sec:sbm-marking}
Given type parameters $(\gamma, \beta)$, let  $\{G_n\}$ be the sequence of graphs $\SB[\gamma, \beta]$  described in Section \ref{subsec:sbm-unmarked}. 
Suppose for $i, j  \in [q]$, $\X^i,$ 
$\tilde{\Y}^{ij}$,  and 
$\Y^{ij} = \tilde{\Y}^{ij} \times \tilde{\Y}^{ji}$ are  
Polish mark spaces and 
$\nu=(\nu^i)_{i\in [q]}$, $\nu^i \in \P(\X^i)$, are (type-dependent) vertex mark distributions   
 and $\xi=(\xi^{ij})_{i,j\in [q]},$ 
$\xi^{ij}\in \P(\Y^{ij})$, 
are (type-dependent) edge mark distributions that are symmetric 
in the sense that  $\xi^{ij}\cpr{B\times B'}=\xi^{ji}\cpr{B'\times B}$ for all $B\in \B(\tilde\Y^{ij})$ and $B'\in \B(\tilde\Y^{ji})$.  
  For each $n \in \N,$ we now add independent, $(\nu, \xi)$-distributed, type-compatible vertex and edge marks  
  to the random graph $G_n.$ 
Specifically, for each graph with types $G_n=(G_n,\iota)$, conditional on the types,  each vertex $u$ of $G_n$ is independently assigned a mark with law $\nu^{\iota_u}$, and for each undirected edge $\{u,v\}$ of $G_n$ with $u<v$, the directed edge $(u,v)$ is assigned a random mark $(y_{(u,v)},y_{(v,u)})$ sampled independently from $\xi^{\iota_u\iota_v}$ and the directed edge $(v,u)$ is assigned the corresponding mark $(y_{(v,u)},y_{(u,v)})$.  We emphasize that vertex and edge marks are mutually independent given their types.  When the mark distribution vectors $(\nu,\xi)$ are clear, we will refer to this procedure as ``adding independent, type-compatible marks.'' 
This produces a random marked graph on $n$ vertices with type-compatible marks $(G_n,(X^n,Y^n))\in \calG^\dagger[\X;\Y]$, in the sense of Definition \ref{def:type-comp-marks}.   For the $\SB[\gamma, \beta]$ random graph sequence $\{G_n\}$ of Section \ref{subsec:sbm-unmarked},  we denote the corresponding sequence of marked random graphs $\{(G_n,(X^n,Y^n))\}_{n\in \N}$ by $\SB[\gamma,\beta;\nu,\xi].$

\begin{remark}
    Note that after the graph is generated and its vertices and edges are marked, we no longer keep track of the vertex types since, due to the fact that the sets $\X^i$, $i\in [q]$, are disjoint, the types can be inferred from the vertex marks, as elaborated in Section \ref{sec:type-graph}. 
\end{remark} 

\subsubsection{The neighborhood empirical measure}

Given any (marked random) graph on $n$ vertices $(G_n,\cpr{X^n,Y^n})\in \calG_n[\X;\Y]$, we define the corresponding neighborhood empirical measure by
\begin{equation}\label{eqn:NEM}
    L_n(G_n,\cpr{X^n,Y^n})\coloneqq \frac{1}{n}\sum_{v\in G_n}\delta_{\cl_v\cpr{G_n,\cpr{X^n,Y^n}}}, \quad n\in \N,
\end{equation}
where recall that $\cl_v\cpr{G_n,\cpr{X^n,Y^n}}$ is the marked star of $\cpr{G_n,\cpr{X^n,Y^n}}$ with root $v$, viewed as an element of $\T{1}$ (see Section \ref{sec:prelim-treeone} for terminology). We denote the sequence of neighborhood empirical measures of the $\SB[\gamma, \beta; \nu, \xi]$ random graph family by $\{L_n^\SB\}.$ Note that $L_n^\SB$ is a $\P(\Tt{1}) \subset \P(\T{1})$-valued random variable.

\begin{remark}[\Erdos\, graph sequence]
\label{rem:ERgraphs_marked}  When $q = 1$ (and hence, $\gamma = \gamma^1 = 1)$ and $\beta^{11} = \kappa \in (0,\infty)$,  $\SB[\gamma,\beta]$ corresponds to the sequence of (sparse) \Erdos\,  graphs on $n$ vertices with connection probability $\kappa/n$ (or, more precisely, $\min(\kappa, n)/n$), which we denote by $\ER[n, \k/n]$  
or simply $\ER.$ In this case, we let $\nu = \nu^1$ and $\xi = \xi^{11},$ and we obtain the marked graph $(G_n, (X^n, Y^n))$ by using the procedure in Section \ref{sec:marked-sbm}. The corresponding neighborhood empirical measure in \eqref{eqn:NEM} is denoted by $L_n^\ER.$
\end{remark}

\subsection{Size-biased edge marginals and admissible measures}\label{subsec:size-biased-and-admissible}
  To state our LDP results, we need to first introduce some auxiliary probability measures on the space $\T{1} $ of marked stars.
 For $\mu\in \P(\T{1})$,  the expected root degree under $\mu$ is denoted by
\begin{equation}
    \label{eqn:kmu}
    \expdeg{\mu}\coloneqq\bbE_{\mu}\sqpr{\dego}.
\end{equation}
We will denote $\k_\mu$ simply by $\k$ when the underlying measure $\mu$ is clear.   When $0<\expdeg{\mu}<\infty$, we define its size-biased distribution $\SBMu$ by
\begin{equation}\label{eqn:SBMu}
    \frac{d\SBMu}{d\mu}(\tau)\coloneqq \frac{\deg_{\tau}(o)}{\expdeg{\mu}}=\frac{\deg_{\tau}(o)}{\bbE_{\mu}\sqpr{\dego}},\quad \tau\in \T{1}.
\end{equation}
Note that $\SBMu$ is a probability measure on $\T{1}$ and there is at least one leaf under $\SBMu$, that is, $\SBMu\cpr{\dego\geq 1}=1$. 

Next, we define an important marginal law associated with $\mu$. 
\begin{definition}[Size-biased marginals] \label{def:SBMu}
Given $\mu\in \P(\T{1})$ with $0 < \expdeg{\mu} <\infty$, let $\TB=\cpr{\TB,\cpr{\bfX,\bfY}}$ be a random $\T{1}$ element distributed according to the size-biased law $\SBMu$. By Remark  \ref{remark:labelstar}, we can view  $\TB$ as a random star with leaves assigned random labels that, conditioned on $\dego = k \geq 1$, are distributed according to a uniform permutation of $\{1,2, \ldots, k\}$, and with random vertex marks $\bfX = (\bfX_0,\bfX_1, \ldots, \bfX_{k})$ and edge marks $\{(\bfY_{(o,i)}, \bfY_{(i,o)}), i = 1, \ldots, k\}$. Let $\SBMuM\in \P(\X\times \Y\times \X)$ denote the joint law of $(\bfX_1,(\bfY_{(1,o)},\bfY_{(o,1)}),\bfX_o)$.  We refer to  $\SBMuM$ as the size-biased edge marginal of $\mu$. Also, let $\SBMuMOne\in \P(\X\times \tilde\Y)$ denote the joint law of $(\bfX_1,\bfY_{(1,o)})$, let $\SBMuMZero\in \P(\X\times \tilde\Y)$ denote the joint law of $(\bfX_o,\bfY_{(o,1)})$,  let $\SBMu_o\in \P(\X)$ denote the law of $\bfX_o$, and let $\edgecond_\mu\in \P(\Y)$ denote the joint law of $(\bfY_{(1,o)},\bfY_{(o,1)})$. Finally, given $(X_o, Y_{(o,1)}) \in \X^i \times \tilde{\Y}^{ij}$ for some $i,j \in [q]$, let $\SBMuMOneGivenZero(\cdot \mid (X_o, Y_{(o,1)}))$ denote the regular conditional distribution of $(\bfX_1, \bfY_{(1,o)})$ given $(\bfX_o, \bfY_{(o,1)}) = (X_o, Y_{(o,1)}).$
\end{definition}

\begin{remark}[Exchangeability of marks]\label{rmk:exchangeability}
    Let $\TB=\cpr{\TB,\cpr{\bfX,\bfY}}$ be a random $\T{1}$ element with random labels assigned as in Definition \ref{def:SBMu}. 
    Owing to the uniform labeling of the leaves, note that conditioned on $\NO = k \geq 1,$ the random vectors $\{(\bfX_v, \bfY_{(v,o)},\bfY_{(o,v)},\bfX_o)\}_{v \in [k]}$ are exchangeable.
\end{remark}

The following lemma is a direct consequence of Definition \ref{def:SBMu} and Remark \ref{rmk:exchangeability}.

\begin{lemma}\label{lemma:SBmarginal-to-integral}
    For $\mu\in \P(\Tstarone[\X;\Y])$ such that $\k_\mu\in (0,\infty)$, and measurable  function $f:\X\times \Y\times \X\rightarrow \R$ with    $\Exp_{\SBMuM}[f]$  well defined, we have
    \begin{align}\label{eqn:SBmarginal-to-integral}
        \bbE_{\SBMuM}\sqpr{f(\bfX_1,\bfY_{(1,o)},\bfY_{(o,1)},\bfX_o)} &=\frac{1}{\k_\mu}\bbE_{\mu}\sqpr{\sum_{v\in N_o(\TB)}f(\bfX_v,\bfY_{(v,o)},\bfY_{(o,v)},\bfX_o)}
            \end{align}
\end{lemma}

\begin{definition}[Admissibility and the space $\Pu{\T{1}}$]\label{def:admissible}
    We say $\mu\in \P(\T{1})$ is admissible if either $\k_\mu=0$, or $\k_\mu\in (0,\infty)$ and $\SBMuM\in \P(\X\times \Y\times \X)$ is symmetric, that is, for every $ B_o,B_1\in \B(\X)$ and $D_o\times D_1\in \B(\Y)$,
    \begin{equation}
        \SBMuM(B_1\times D_1\times D_o\times B_o)= \SBMuM(B_o\times D_o\times D_1\times B_1).\nonumber    \end{equation}
    We let $\Pu{\T{1}}$ denote the subspace of admissible measures in $\P(\T{1}).$
\end{definition}

\subsection{LDP for marked \Erdos\,  graphs}
\label{subsec:LDP-ER}

Our first main result is the LDP for the sequence $\{L_n^\ER\},$ 
given in Theorem \ref{thm:iid-er} below. This is a special case of the LDP for the neighborhood empirical measure of the more general stochastic block model (see Theorem \ref{thm:SB-conti-LDP}).  However, we state it separately because of the importance of the $\ER$ graph and also because it requires less preliminary notation, thus   providing greater clarity into the essential form of the rate function, which is a new result even in the absence of types.  Throughout the current  section, we do not have vertex types; that is, $q = 1$.
\subsubsection{Limiting distributions}
\label{sec:er-truelaw}
We first state the limiting behavior of the sequence  $\{L_n^\ER\}.$ 

\begin{definition}[Reference laws]
\label{def:reflaw}
Given vertex/edge mark distributions $(\nu,\xi)$ and $\mdeg\in \P(\Tstarone)$ with $\k_{\mdeg}<\infty$, let $\rflaw[\mdeg;\nu,\xi]$ be the law of a $\T{1}$-valued random element  defined as follows: first, sample the degree of the root according to $\mdeg;$ then assign i.i.d.\,vertex marks and edge marks with law $\nu$ and  $\xi$, respectively, both independent of each other and independent of the root degree. If $\k_\mdeg=0$, then the interpretation is $\eta[\mdeg;\nu,\xi]=\nu$. More generally, we call any $\rflaw \in \P(\T{1})$ a ``reference law" 
if there exists an $\mdeg\in \P(\Tstarone)$ with $\k_{\mdeg}<\infty$, and marked distributions $(\nu,\xi)$
 such that $\rflaw=\rflaw[\mdeg;\nu,\xi]$. Note that a reference law $\rflaw$ could have zero expected root degree, that is, $\k_{\rflaw}=0$. 
\end{definition} 

\begin{definition}[Limiting marked star distribution for the marked $\ER$ model]
\label{def:true_er}
    Given $\k > 0$, let $\rflaw^{\ER}=\rflaw^{\ER(\k)}\coloneqq \rflaw[\Poi(\k); \nu, \xi]$, where $\Poi(\k)$ is the Poisson distribution with mean $\k$, identified as a measure in $\P(\Tstarone)$.
\end{definition}

\begin{remark}\label{remark:Poi-convention}
    We use the convention that $\Poi(0)\in \P(\NZ)$ is the point mass at $0$.
\end{remark}

It is well known that as $n \to \infty$,  $L^\ER_n$ converges weakly to $\rflaw^\ER$; see, e.g. 
\cite[Theorem 3.2]{LacRamWu23}.

\subsubsection{Auxiliary measures}
To define the rate function, we need to introduce some auxiliary probability measures on $\T{1}.$

\begin{definition}[Auxiliary Measures] 
\label{def:auxmeas}
Let $\rflaw \in \Pu{\T{1}}$ be a reference law with $\k_{\rflaw}>0$, where $\k_\eta$ is given by \eqref{eqn:kmu}.  
Also, let $\mu \in \Pu{\T{1}}$ be such that $0 < \k_\mu < \infty$  
and $\mu \ll \rflaw$.  
Then the  two auxiliary  measures $\MuP=\MuP[\rflaw]$ and $\MuCP=\MuCP[\rflaw]\in \P(\T{1})$, with respect to the reference law $\rflaw$,  are defined by 
    \begin{align}
        \dfrac{d\MuP}{d\rflaw}(\tau)&\coloneqq \prod_{v\in N_o(\tau)}\dfrac{d\SBMuMZero}{d\SBetaMZero{}}(X_v,Y_{(v,o)})\label{eqn:MuP}\\
        \dfrac{d\MuCP}{d\rflaw}(\tau)&\coloneqq \prod_{v\in N_o(\tau)}\dfrac{d\SBMuMOneGivenZero}{d\SBetaMOneGivenZero{}}(X_v,Y_{(v,o)}|X_o,Y_{(o,v)}),\quad  \tau=(\tau, (X,Y)) \in \T{1},\label{eqn:MuCP}
    \end{align}
where $\bar{\mu}^o$ and $\bar{\mu}^{1|o}$ are  the size-biased (conditional) marginals from Definition \ref{def:SBMu}. 
\end{definition}

For the $\ER$ model considered in this section,  we only use these 
auxiliary measures with 
 the reference law being of the form $\rflaw = \rflaw[\Poi(\beta);\nu, \xi]$ (see Definition 
 \ref{def:true_er}) for some $\beta > 0$.  
 But the more general formulation better reveals the unified  form that we obtain for rate functions of LDPs of different graph models, including the $\SB$ and uniform random graphs stated in subsequent sections. 

\begin{remark}
    By \cite[Lemma 6.6]{RamYas23}, for any reference law $\rflaw$ with $\k_{\rflaw}>0$,
    it follows that the auxiliary measures $\MuP[\rflaw]$ and $\MuCP[\rflaw]$
    are indeed probability measures. 
    \label{rmk:check-hat-pm}
\end{remark}

\subsubsection{Auxiliary functions}\label{subsec:auxfunc}
Recall the space $\Pu{\T{1}}$ of admissible probability measures from Definition \ref{def:admissible}.  The rate function of our LDP is expressed in terms of the following functional.   

\begin{definition}
\label{def:common-hatcheckJ-ER}
Given any reference law $\rflaw \in \Pu{\T{1}}$,
we first define $\commonhatcheckJ(\cdot;\rflaw):\P(\T{1})\rightarrow [0,\infty]$, called the sum functional, by
    \begin{align}
        \commonhatcheckJ(\mu;\rflaw) := \begin{dcases}
            H(\mu_o \| \nu) & \text{if } \k_\mu = 0, \\
            \frac{1}{2}H(\mu\|\MuP[\rflaw])+\frac{1}{2}H(\mu\|\MuCP[\rflaw])&\text{if } \mu\in \Pu{\T{1}}, \mu\ll\rflaw, \text{ and } \k_\mu\in (0,\infty),\\
            \infty & \text{otherwise.}
        \end{dcases}
        \label{eqn:common-hatcheckJ-notypes}
    \end{align}
\end{definition}
    
Note that when $\k_{\rflaw}=0,$ the functional $\commonhatcheckJ(\mu;\rflaw)$ remains well defined even though $\MuP[\rflaw]$ and $\MuCP[\rflaw]$ are not defined. Indeed, in that case,  $\commonhatcheckJ(\mu;\rflaw)$ takes the value $H(\mu_o\|\nu)$ for any $\mu$ with $\k_\mu = 0$,  which in particular includes the case $\mu\ll\rflaw$, and $\commonhatcheckJ(\mu;\rflaw)$ is infinite otherwise.

Also, with the convention $0 \log 0 = 0$, for $\are > 0$ define $\ell_\are : [0,\infty) \to [0,\infty)$ by
\begin{align}
    \ell_\are(\beta) := \frac{\are}{2}\left(\frac{\beta}{\are} \log\left(\frac{\beta}{\are}\right)  - \frac{\beta}{\are} + 1 \right), \quad \b \geq  0. \label{eqn:def-ell}
\end{align}
We also  define $\ell_r:[0,\infty)\to[0,\infty)$ when $r=0$, by setting $\ell_0(0)=0$ and $\ell_0(x)=\infty$ if $x>0$.

\subsubsection{Statement of the LDP for marked $\ER$ graphs}
We now state our first main result.

\begin{theorem}[LDP for marked $\ER$ graphs]
\label{thm:iid-er}
    The sequence $\{L_n^\ER\}$  satisfies the LDP in $\P(\T{1})$ with rate function $\hatcheckJ^\ER,$ 
    where 
    $\hatcheckJ^\ER : \P(\T{1}) \to [0,\infty]$ is given by 
\begin{align}
    \hatcheckJ^\ER(\mu) = \begin{dcases}
 \ell_\k(\k_{\mu})+
 \commonhatcheckJ(\mu; \rflaw[\Poi(\k_{\mu}); \nu, \xi])   & \text{ if } \k_{\mu}<\infty;\\
\infty & \text{ otherwise},
\end{dcases}
\label{eqn:i-er}
\end{align}
with $\commonhatcheckJ$ and $\ell_\kappa$ 
given by \eqref{eqn:common-hatcheckJ-notypes} and \eqref{eqn:def-ell}, respectively.
\end{theorem}

As elaborated in Remark \ref{remark:SB-reduction-to-ER}, 
Theorem \ref{thm:iid-er} is an immediate corollary of the LDP  for marked stochastic block models stated in Theorem \ref{thm:SB-conti-LDP}.

\begin{remark}
\label{rmk:i-form}
Note that the rate function $\hatcheckJ^\ER$ has an explicit, tractable and interpretable form. The two relative entropy terms encapsulated in the \sumfunctional $\commonhatcheckJ$ capture the deviations of the joint law of the leaf (vertex and edge) marks of $\mu$ from its auxiliary independent (i.e., $\MuP$) and conditional independent (i.e., $\MuCP$) versions. Additionally, the term $\ell_\k (\cdot)$ captures the cost of deviation of the average degree of the root from the true mean $\kappa.$ Furthermore, note  that $\hatcheckJ^\ER(\mu) = 0$ if and only if $\mu = \rflaw[\Poi(\k); \nu, \xi].$
\end{remark}

\begin{remark}\label{remark:degree-deviation-term}
    The average-degree-deviation term $\ell_\k(\k_\mu)$ is precisely the relative entropy of the Poisson law with mean $\k_\mu/2$ with respect to the Poisson law with mean $\k/2,$ which can be interpreted roughly as the large deviation cost for the average number of edges (due to the definition of $\ER$). A more pertinent relation that is closely tied with the sum functional is
    \begin{equation*}
    \hatcheckJ^{\ER}(\mu)=\frac{1}{2} \left[H(\unmarked\mu\|\Poi(\k))+ H(\unmarked\mu\|\Poi(\k_\mu))\right]+\commonhatcheckJ(\mu;\rflaw[\unmarked\mu;\nu,\xi]), 
\end{equation*}
although we do not prove this relation since we do not use it.  
\end{remark}

\subsection{LDP for marked stochastic block models}\label{subsec:LDP-SB}
We now consider the marked stochastic block model setup described in Section \ref{sec:marked-sbm},  and denote the corresponding neighborhood empirical measure sequence defined in  \eqref{eqn:NEM} by $\{L_n^\SB\}.$  We first introduce some additional preliminary notion that is needed in the presence of types.  

\subsubsection{Limiting marked star distribution} 
Recall from Section \ref{sec:type-graph} that $\Ttstarone$ denotes the set of typed stars, and for type-compatible marked star $\tau \in \Tt{1}$  (resp. $\mu \in \P(\Tt{1})$), $\unmarked\tau \in\Ttstarone$ (resp. $\unmarked\mu\in \P(\Ttstarone)$) denotes its corresponding typed star.
We now introduce the limiting distribution of the neighborhood empirical measure $\unmarked{L_n^{\SB}}$ of the unmarked $\SB[\gamma, \beta]$ model.

\begin{definition}[Limiting typed star distribution for $\SB$]\label{def:SB-unmarked-Poi}
    Given  type parameters $(\gamma,\beta)$ (as in Section \ref{subsec:sbm-unmarked}), we define the limiting typed star distribution for $\SB[\gamma,\beta]$, denoted by $\unmtruelawSB$, to be the law of the random element $\unmarked\TB$ in $\Ttstarone$ constructed as follows: First, sample the root type $\bfiota_o$ according to $\gamma$. Then for each $j\in [q]$, attach to the root a $\Poi(\beta^{\bfiota_oj} \gamma^j)$ 
number of leaves of type $j$.  In particular, if $\beta^{\bfiota_o j}\gamma^j=0$, then no leaf of type $j$ would be attached to the root, according to the convention in Remark \ref{remark:Poi-convention}. 
\end{definition}

The fact that $\beta^{ij}=\beta^{ji}$ ensures that $\unmtruelawFE\in \P(\Ttstarone)$ belongs to the following space of 
admissible typed star distributions 
(which expands the notion of admissibility introduced in Definition \ref{def:admissible} for marked stars without types).  

\begin{definition}[The space $\Pu{\Ttstarone}$ of admissible typed star distributions] A typed star distribution $\dlaw \in \P(\Ttstarone)$ is said to be admissible if either $\k_\mu=0$, or $\k_\mu\in (0,\infty)$ and \[\bar{\dlaw}^{1,o}(i,j) = \bar{\dlaw}^{1,o}(j,i) \text{ for all } i, j \in [q],\] where $\bar{\dlaw}^{1,o}$ is the size-biased marginal of $\dlaw$ defined in Definition \ref{def:SBMu}. Let $\Pu{\Ttstarone}$ denote the set of all admissible typed star distributions.    
\end{definition}

 We now associate to any admissible typed star distribution, a  $\P(\Tt{1})$ element with independent, type-compatible vertex and edge marks.
\begin{definition}[Reference laws  with types]
\label{def:typed-reflaw}
    Given a typed star distribution $\dlaw\in \Pu{\Ttstarone}$ and  mark distributions $(\nu, \xi)$, define
    $\rflaw[\dlaw;\nu,\xi]\in \P(\Tt{1})$ to be the law of the random $\Tt{1}$-element $\TB$ constructed as follows: first sample the typed star $\unmarked\TB\in \Ttstarone$ according to $\dlaw$, next assign independent type-compatible  vertex and edge marks 
    according to $(\nu,\xi)$ (as described in Section \ref{sec:sbm-marking}) and denote the resulting $\Tt{1}$-valued random element by $\TB$.
    We call $\rflaw\in \P(\Ttstarone[\X;\Y])$ a ``reference law'' (for the $(\nu,\xi)$-marked graph model) if there exists an $\mdeg\in \Pu{\Ttstarone}$ with $\k_{\mdeg}<\infty$ such that $\rflaw=\rflaw[\mdeg;\nu,\xi]$. 
\end{definition}

Note that when $q=1$, the definition of a reference law above coincides with Definition \ref{def:reflaw}.

Recall the class  of admissible marked star distributions and the space $\Pu{\T{1}}$ specified in Definition \ref{def:admissible}. Let $\Pu{\Tt{1}}\coloneqq \Pu{\T{1}}\cap \P(\Ttstarone[\X;\Y])$ denote the set of admissible measures with type-compatible marks. 
\begin{lemma}\label{lemma:reflaw-admissible}
    Fix $q\in \N$, mark distributions $(\nu,\xi)$, and an admissible typed star distribution $\mdeg\in \Pu{\Ttstarone}$. Then $\rflaw\coloneqq\rflaw[\mdeg;\nu,\xi]$ lies in  $\Pu{\Tt{1}}$. \end{lemma}
\begin{proof}
    The admissibility of $\rflaw$ follows from the fact that $\overline{\mdeg}^{1,o}$ is symmetric, $(\xi^{ij})_{i,j\in [q]}$ are symmetric and the following easily verified identity:
    \begin{align*}
        \SBetaM{}=\sum_{i,j\in [q]}\overline{\mdeg}^{1,o}(i,j)\cdot \cpr{\nu^i\otimes \xi^{ij}\otimes \nu^j}.
    \end{align*}
\end{proof}

\begin{remark}
Although the only admissible typed star distribution of relevance in this section is $\unmtruelawSB$, in Definition \ref{def:typed-reflaw} we specified the  (independent, type-compatible) marked version of any admissible typed star distribution $\dlaw\in \Pu{\Ttstarone}$ because this will allow us to unify the LDP results for both $\SB$ and 
multi-type uniform random graphs (introduced in Section \ref{sec:unif-graph-results}) 
under a common  framework.  
\end{remark}

We now identify the limiting distribution of $L_n^{\SB}$.  

\begin{definition}[Limiting marked star distribution for the $\SB$ model]\label{def:SB-true-1-law}
    Given  type parameters $(\gamma,\beta)$  (as in Section \ref{subsec:sbm-unmarked}) and  mark distributions $(\nu,\xi)$,  
    define $\rflaw^\SB \in \P(\Tt{1}) \subset \P(\T{1})$     as follows: 
    \[ \rflaw^\SB :=  \rflaw[\unmtruelawFE;\nu,\xi], \]
    where $\unmtruelawFE \in \Pu{\Ttstarone}$ is the typed star distribution specified in Definition \ref{def:SB-unmarked-Poi} and $\rflaw[\cdot;\nu,\xi]$ is 
    as specified in Definition \ref{def:typed-reflaw}. 
\end{definition}

It can be shown that $\rflaw^\SB$ is indeed the limit of $L_n^{\SB}$ (see Remark \ref{remark:typical-limit-of-SB}). It is also easy to see that when $q=1$, $\rflaw^\SB$ reduces to $\rflaw^{\ER}$ of the  $\ER$ model in Definition \ref{def:true_er}.

\subsubsection{Auxiliary measures and the \sumfunctional with types}

To describe the rate function, we need to introduce some additional notation that takes into account the presence of multiple types.   Given a typed star  $(\tau,o,\iota)\in \Ttstarone$, for  $i,j\in [q]$, consider the typed edge count functional: \begin{equation}\label{eqn:unmarked_E1}
    \unmarked E_1(i,j)((\tau,o,\iota))\coloneqq \left|\pr{v\in N_o(\tau):\iota_o=j,\iota_v=i}\right|.
\end{equation}
Also, for $\mu \in \P(\Tt{1}),$ recall that $\unmarked\mu \in \P(\Ttstarone)$ denotes its typed star distribution.
\begin{definition}[Type parameters for marked star distributions]\label{def:type-parameter-for-mu}
    Given $\mu\in \Pu{\Tt{1}}$, define the type parameters $\gamma_\mu=\cpr{\gamma_\mu^i}_{i\in [q]}$ and $\beta_\mu=\cpr{\beta_\mu^{ij}}_{i,j\in [q]}$ for $\mu$ by
    \begin{align*}
        \gamma_\mu^i&\coloneqq \unmarked\mu_o(i), \\
        \beta_\mu^{ij}&\coloneqq \begin{dcases}
            \cpr{\gamma_\mu^i\gamma_\mu^j}^{-1}\bbE_{\mu}\sqpr{\unmarked E_1(i,j)(\unmarked\TB)}& \text{if }\gamma_\mu^i\gamma_\mu^j>0, \\
            0& \text{otherwise.}
        \end{dcases}
    \end{align*}
    Note that $\gamma_\mu$ and $\beta_\mu$ depends on $\mu$ only through $\unmarked\mu$.
\end{definition}

We now define the typed version of the auxiliary measures and the \sumfunctional  by extending their definitions as in Definition \ref{def:auxmeas} and Section \ref{subsec:auxfunc}.

\begin{definition}[Auxiliary Measures with types] 
\label{def:typed-auxmeas}
Let $\mu \in \Pu{\Tt{1}}$ with $0 < \k_\mu < \infty,$ where $\k_\mu$ is given by \eqref{eqn:kmu}.  Let $\rflaw \in \P(\Tt{1})$ be a reference law (with types) as in Definition \ref{def:typed-reflaw} with $\k_{\rflaw}>0$.
If $\mu \ll \rflaw$, we 
define two auxiliary measures $\MuP=\MuP[\rflaw],\MuCP=\MuCP[\rflaw]\in \P(\T{1})$ (with respect to the reference law $\rflaw$) by
    \begin{align}
        \dfrac{d\MuP}{d\rflaw}(\tau)&\coloneqq \prod_{v\in N_o(\tau)}\dfrac{d\SBMuMZero}{d\SBetaMZero{}}(X_v,Y_{(v,o)})\label{eqn:typed-MuP}\\
        \dfrac{d\MuCP}{d\rflaw}(\tau)&\coloneqq \prod_{v\in N_o(\tau)}\dfrac{d\SBMuMOneGivenZero}{d\SBetaMOneGivenZero{}}(X_v,Y_{(v,o)}|X_o,Y_{(o,v)}),\quad  \tau = (\tau, (X, Y)) \in \T{1},\label{eqn:typed-MuCP}
    \end{align}
where $\bar{\mu}^o$ and $\bar{\mu}^{1|o}$ are the size-biased (conditional) marginals from Definition \ref{def:SBMu}. In particular, the assumption that $\mu\ll\rflaw\in \P(\Ttstarone[\X;\Y])$  implies that $\mu\in \P(\Ttstarone[\X;\Y])$ and $\MuP,\MuCP\in \P(\Ttstarone[\X;\Y])$.
\end{definition}

\begin{definition}\label{def:common-hatcheckJ}
Given a reference law $\rflaw\in \P(\Ttstarone[\X;\Y])$ as in Definition \ref{def:typed-reflaw},
define the \sumfunctional  $\commonhatcheckJ(\cdot; \rflaw):\P(\Tstarone[\X;\Y])\rightarrow [0,\infty]$ as follows:
\begin{align}
        \commonhatcheckJ(\mu;\rflaw) := \begin{dcases}
            H(\mu_o \| \eta_o) & \text{if } \k_\mu = 0, \\
            \frac{1}{2}H(\mu\|\MuP)+\frac{1}{2}H(\mu\|\MuCP)&\text{if }\mu\in \Pu{\Ttstarone[\X;\Y]}, \mu\ll\rflaw\text{ and }  \k_\mu\in (0,\infty),\\
            \infty & \text{otherwise,}
        \end{dcases}
        \label{eqn:common-hatcheckJ}
    \end{align}
where $\MuP = \MuP[\rflaw]$ and $\MuCP = \MuCP[\rflaw]$ are the auxiliary measures defined in \eqref{eqn:typed-MuP}-\eqref{eqn:typed-MuCP}and $\kappa_\mu$ is the mean degree of the root under $\mu$ defined in \eqref{eqn:kmu}.
\end{definition}
Note that this extends the \sumfunctional $\commonhatcheckJ$ defined in Definition \ref{def:common-hatcheckJ-ER} to the typed case. 
The following lemma shows that the sum functional can be interpreted as a fundamental {\em divergence functional} on the space of probability measures on typed marked stars with respect to a suitable reference law (with types).

\begin{lemma}[Zero of the sum functional]\label{lemma:zero-of-cond-functional}
    Fix a reference law $\rflaw\in \P(\Ttstarone[\X;\Y])$. For any $\mu\in \P(\Tstarone[\X;\Y])$ such that $\k_{\mu}>0$, we have $\commonhatcheckJ(\mu;\rflaw)=0$ if and only if $\mu=\rflaw$.
\end{lemma}

\begin{proof}    {\em Case 1.} Suppose that $\k_{\rflaw}=0$. The statement is true since $\mu\neq \rflaw$ and $\commonhatcheckJ(\mu;\rflaw)=\infty$. 
    
    \noindent
    {\em Case 2.} Suppose that $\k_{\rflaw}\in (0,\infty)$. Then $\commonhatcheckJ(\rflaw;\rflaw)=0$ since $\widecheck{\rflaw}=\widehat{\rflaw}=\rflaw$ follows from the definitions in \eqref{eqn:typed-MuP} and \eqref{eqn:typed-MuCP}. Next, for any $\mu$ such that $\commonhatcheckJ(\mu;\rflaw)=0$,  the definition of $\commonhatcheckJ$ in \eqref{eqn:common-hatcheckJ} implies that
    \begin{align*}
        \mu\in \Pu{\Ttstarone[\X;\Y]},\mu\ll\rflaw \text{ and } H(\mu\|\MuP)=H(\mu\|\MuCP)=0, 
    \end{align*}
    which further implies that
    \begin{align}
\mu=\MuP=\MuCP.\label{eqn:mu=MuP=MuCP}
    \end{align}
    Observe from the definition of $\MuCP$ in \eqref{eqn:typed-MuCP} that the joint law of $(\bfX_o, \{\bfY_{(o,v)}\}_{v\in N_o(\TB)})$ is identical under $\Law(\TB)=\MuCP$ and $\Law(\TB)=\rflaw$.  Thus $\overline{\MuCP}^{o}=\SBetaMZero{}$. Together with \eqref{eqn:mu=MuP=MuCP}, it follows that $\SBMuMZero=\SBetaMZero{}$ and hence $\MuP=\rflaw$ by \eqref{eqn:typed-MuP}. Applying \eqref{eqn:mu=MuP=MuCP} again, we have $\mu=\MuP=\rflaw$.
\end{proof}

Also,  recall the ``degree-deviation'' functional $\ell_{\are}$ defined in \eqref{eqn:def-ell}, and consider its  multitype  analog defined as follows:  
Fix $\gamma=(\gamma^i)_{i\in [q]}$ and $\beta=(\beta^{ij})_{i,j\in [q]}$ as in \eqref{beta:gamma}. For $x = (x^{ij})_{i, j \in [q]}\subset [0,\infty)$, define 
\begin{align}
\label{def:devtype}
    \lj_{\gamma,\beta} (x) := \begin{dcases}
    \sum_{i,j\in [q]}\gamma^i\gamma^j  \ell_{\beta^{ij}}\cpr{x^{ij}} & \text{if } x^{ij}=x^{ji} \text{ for all } i,j\in [q];\\
    \infty &\text{otherwise.}
        \end{dcases}
\end{align}
In particular, $\lj_{\gamma,\beta}(x)<\infty$ if and only if $x^{ij}=x^{ji}$ for all $i,j\in [q]$ and $x^{ij}=0$ whenever $\beta^{ij}=0$. Note that $\lj_{\gamma,\beta} (x)$ is the weighted sum of relative entropies of a Poisson law with mean $x^{ij}/2$ with respect to a Poisson law with mean $\beta^{ij}/2,$ with weights   $\gamma^i \gamma^j$ that capture the prevalence of pairs of vertices with those types. It measures the deviation of the type parameters  $(x^{ij})_{i,j\in [q]}$ from the true type parameter $(\beta^{ij})_{i,j \in [q]}.$

\subsubsection{Statement of the LDP for marked stochastic block models}
\label{subsec:LDP-SBM-statement}

\begin{theorem}[LDP for marked stochastic block models] \label{thm:SB-conti-LDP}
The sequence $\{L_n^{\SB}\}$satisfies the LDP in $\P(\T{1})$ with rate function $\hatcheckJ^{\SB}: \P(\T{1}) \to [0, \infty]$ defined by 
\begin{align}\label{eqn:SB-hatcheckJ}
    \hatcheckJ^{\SB}(\mu) :=\begin{dcases}
        \lj_{\gamma,\beta}  (\beta_\mu)+\commonhatcheckJ(\mu;\rflaw[\Poi(\gamma, \beta_\mu); \nu, \xi]) & \text{if }\gamma_\mu=\gamma\text{ and }\k_\mu<\infty;\\
        \infty &\text{otherwise,}
    \end{dcases} 
\end{align} 
where $\gamma_\mu$ and $\beta_\mu$ are the type parameters corresponding to $\mu$ as specified in Definition \ref{def:type-parameter-for-mu}, 
$\Poi(\gamma, \beta_\mu)$ and 
$\rflaw[\Poi(\gamma, \beta_\mu);\nu,\xi]$ 
are typed star and marked star distributions as specified in Definitions \ref{def:SB-unmarked-Poi} and \ref{def:SB-true-1-law}, respectively, but with 
$\beta$ replaced by $\beta_\mu$, 
$\commonhatcheckJ$ is the \sumfunctional  defined in \eqref{eqn:common-hatcheckJ}, and 
$\lj_{\gamma,\beta}$ is the multitype degree-deviation functional defined in \eqref{def:devtype}. 
\end{theorem}

\begin{remark}[$\rflaw^{\SB}$ is the typical limit of $L_n^{\SB}$]\label{remark:typical-limit-of-SB}
By Theorem \ref{thm:SB-conti-LDP} and Lemma \ref{lemma:zero-of-cond-functional}, it follows that
\begin{align*}
    \hatcheckJ^{\SB}(\mu)=0 &\Leftrightarrow  \gamma_\mu=\gamma,\k_\mu<\infty \text{ and }\lj_{\gamma,\beta}  (\beta_\mu)= \commonhatcheckJ(\mu;\rflaw[\Poi(\gamma,\beta_\mu);\nu,\xi])=0 \\
    &\Leftrightarrow \gamma_\mu=\gamma, \beta_\mu=\beta\text{ and }\mu=\rflaw[\Poi(\gamma,\beta_\mu);\nu,\xi]\\
    &\Leftrightarrow
    \mu=\rflaw^{\SB}.
\end{align*}
Together with \cite[Theorem II.3.3]{Ell06} and
the fact that $\hatcheckJ^{\SB}$ is a good rate function, it follows that
\begin{align*}
    L_n^{\SB}\rightarrow\rflaw ^{\SB} \text{ weakly in }\P(\Tstarone[\X;\Y]) \text{ , as }n\rightarrow \infty.
\end{align*}
\end{remark}

\begin{remark}[The unmarked stochastic block model]
    Applying Theorem \ref{thm:SB-conti-LDP} to the unmarked case (i.e., $q\in \N,$ $\X^i = \{i\}$ and $\Y^{ij} = \{(i,j)\}$),  $\hatcheckJ^{\SB}$ 
    characterizes the rate function  of the LDP for the neighborhood empirical measure of the usual (unmarked) stochastic block model random graph described in Section \ref{subsec:sbm-unmarked}.
\end{remark}

\begin{remark}[The $\ER$ result as a special case]\label{remark:SB-reduction-to-ER}  In the case of a single type  (i.e., $q=1$), the vertex type parameter becomes $\gamma^1 = \gamma = 1,$ and the edge count functional in \eqref{eqn:unmarked_E1} is simply $|N_o(\tau)|$, the degree of the root in $\tau$, and so the type parameter $\beta_\mu$ in Definition \ref{def:type-parameter-for-mu} becomes $\k_\mu$, the expected  
degree of the root under $\mu$, whence $\lj_{\gamma,\beta} (\beta_\mu) = \ell_{\k}(\k_\mu),$ and the  law $\rflaw[\Poi(\gamma, \beta_\mu); \nu, \xi]$ used in \eqref{eqn:SB-hatcheckJ} reduces to the law $\rflaw[\Poi(\k_\mu); \nu, \xi]$ specified in Definition \ref{def:true_er}. Hence, in this case the SB rate function $\hatcheckJ^{\SB}$ from \eqref{eqn:SB-hatcheckJ} reduces to the ER rate function 
$\hatcheckJ^{\ER}$
given in  \eqref{eqn:i-er}. 
\end{remark}

\begin{remark}
    According to the definition of the stochastic block model $\SB[\gamma,\beta]=\SB[\{\vec{n}\},\beta]$ in Section \ref{subsec:sbm-unmarked}, the sequence of vertex-type parameters $\gamma_{L_n^{\SB}}=(n^i/n)_{i\in [q]}$ is deterministic and converges to $\gamma=(\gamma^i)_{i\in [q]}$. 
     Hence, the rate function at $\mu$ must be infinite unless $\gamma_\mu = \gamma.$ However, the sequence of edge-type parameters $\beta_{L_n^{\SB}}$ is random, and could exhibit large   deviations from its mean $\beta.$  This explains why the rate function \eqref{eqn:SB-hatcheckJ} contains the quantity $\beta_\mu$, but only $\gamma$ (rather than $\gamma_\mu$).
\end{remark}

\section{LDPs for Uniform Multi-type Random Graphs}
\label{sec:unif-graph-results}

\subsection{Uniform random graphs with a given typed degree  distribution}\label{subsec:ug-unmarked}

As before, let $q \in [n]$ denote the number of types, and recall that $\Ttstarone$ denotes the space of typed stars. Also, fix $\dmax \in \mathbb{N}$, and let $\Ttdmax \subset \Ttstarone$ denote the set of typed stars whose root degree is at most $\dmax.$  Also, let  the sequence $\cpr{a_n}_{n\in \N}\subset \NZ^{\Ttdmax}$  of star counts, and the distribution 
    $\mdeg\in \P(\Ttdmax)$ on typed 
    stars  satisfy  the following properties:    
    \begin{enumerate}

        \item[(1)] For each $n\in \N$, 
    \begin{enumerate}
            \item[(1a)] $\sum_{\tau\in \Ttdmax}a_n(\tau)=n$,  that is, the number of typed stars (with repetition) enumerated in $a_n$ is $n;$          
            \item[(1b)] the edge count functional $\unmarked E_1$ defined in \eqref{eqn:unmarked_E1} is such that  
             $\sum_{\tau\in \Ttdmax}a_n(\tau)\unmarked E_1(i,i)(\tau)$ is even for all $i\in [q]$, and for $j\neq i\in [q]$,
        \begin{equation*}
            \sum_{\tau\in \Ttdmax}a_n(\tau)\unmarked E_1(i,j)(\tau)=\sum_{\tau\in \Ttdmax}a_n(\tau)\unmarked E_1(j,i)(\tau); 
        \end{equation*}
        
        \end{enumerate} 
        \item[(2)] The sequence of empirical typed star distributions defined by
        \begin{equation*}
            \mdeg_n\coloneqq \frac{1}{n}\sum_{\tau\in \Ttdmax}a_n(\tau)\delta_{\tau},\quad n\in \N,
        \end{equation*}
        satisfies $ \alpha_n \rightarrow \alpha$ in $\P(\Ttdmax)$ as $n\rightarrow \infty.$
        \item[(3)] The expected root degree of $\mdeg$ is positive, that is, $\k\coloneqq\k_{\mdeg}>0$.
    \end{enumerate}
    
    Let $\GCM$ denote the set of graphs (with types) on $n$ vertices whose star count 
    is $\alpha_n$: 
    \begin{equation*}
        \GCM\coloneqq \pr{G_n\in \calG^\dagger_n:\frac{1}{n}\sum_{v\in G_n}\delta_{\cl_v(G_n)}=\mdeg_n}.
    \end{equation*}
    Then $\CM[\mdeg_n]$ denotes the random graph sequence $\pr{G_n}_{n\in \N}$, obtained by sampling $G_n$ uniformly from $\GCM$ for each $n\in \N$. We also denote $\CM[\mdeg_n]$ by $\CM[\mdeg]$ when there is no ambiguity.

\begin{remark}\label{remark:BP_CM}
    When $q=1$, by identifying any $\Ttstarone$ element with the degree of its root, $\CM[\mdeg]$ reduces to the usual uniform random graph model with a given degree distribution (e.g., as in \cite[Section 7.5]{Hof17}). When $q=2$, if $\bbE_{\mdeg}[\unmarked E_1(i,i)(\TB)]=0$ for all $n\in \N$ and $i\in [2]$, then $\CM[\mdeg]$ is a bipartite uniform random graph model.
\end{remark}

\begin{remark}\label{remark:CM_admiss}

        Note that the maximum degree of $G_n\in \GCM$ is at most $\dmax$.         Condition (1b) is a symmetry condition that ensures that the total number of directed edges with type $(i,j)$ is the same as the total number of directed edges with type $(j,i)$, for all $i,j\in [q]$. This guarantees that $\GCM$ is nonempty. Moreover, we have
        \begin{equation}\label{eqn:mdeg_admiss}
            \bbE_{\mdeg}[\unmarked E_1(i,j)(\TB)]=\bbE_{\mdeg}[\unmarked E_1(j,i)(\TB)], \quad \forall i, j \in [q], i \neq j. 
        \end{equation}
\end{remark}

\subsection{Marked  uniform multi-type random graphs and their neighborhood empirical measures} 
Given a sequence $\{G_n\}$ from the $\CM[\mdeg]$ model,  we add independent, type-dependent vertex and edge marks according to $(\nu, \xi),$ as described in Section \ref{sec:sbm-marking}. For these marked  graphs $(G_n, (X^n, Y^n)),$ we consider the neighborhood empirical measure defined in \eqref{eqn:NEM}. Let $L_n^\CM$ denote the neighborhood empirical measure of the corresponding marked graph on $n$ vertices in the $\CM[\mdeg]$ sequence.

\subsection{LDP for uniform multi-type graphs}
Our main result in this section is the LDP for the sequence $\{L_n^\CM\}.$

\subsubsection{Limiting distributions}

\begin{definition}[Limiting marked star distribution for the $\CM$ model]  
\label{defn:truelaw-CM}
For the $\CM[\mdeg;\nu,\xi]$ graph sequence, let $\rflaw^\CM: = \rflaw[\alpha; \nu, \xi]$  be as specified in Definition \ref{def:typed-reflaw}.
\end{definition}

\subsubsection{LDP for $\{L_n^\CM\}$} 
We are now ready to state the main result of this section.

\begin{theorem}[LDP for the $\CM$  model] \label{thm:CM-conti-LDP}
The sequence $\{L_n^\CM\}$ satisfies an LDP in $\P(\T{1})$ with rate function $\hatcheckJ^{\CM}$, 
where 
\begin{align}\label{eqn:CM-hatcheckJ}
        \hatcheckJ^{\CM}(\mu)\coloneqq
            \begin{dcases}
                \commonhatcheckJ(\mu;\rflaw[\mdeg;\nu,\xi]) &\text{if } \unmarked\mu=\mdeg;\\
                \infty& \text{otherwise.}
            \end{dcases}            
\end{align} 
Here,
$\commonhatcheckJ$ is the \sumfunctional defined in \eqref{eqn:common-hatcheckJ} and $\rflaw[\alpha; \nu, \xi]$ is as  in Definition \ref{def:typed-reflaw}.
\end{theorem}

\begin{remark}[$\rflaw^{\CM}$ is the typical limit of $\{L_n^{\CM}\}$]
    Theorem \ref{thm:CM-conti-LDP} and Lemma \ref{lemma:zero-of-cond-functional} together imply that 
    \begin{align*}
    \hatcheckJ^{\CM}(\mu)=0 &\Leftrightarrow  \unmarked\mu=\mdeg \text{ and } \commonhatcheckJ(\mu;\rflaw[\mdeg;\nu,\xi])=0 \\
    &\Leftrightarrow
    \mu=\rflaw^{\CM}.
\end{align*}
Therefore, $L_n^\CM \to \rflaw^\CM$
weakly in $\P(\T{1})$, as $n \to \infty.$
\end{remark}

Note that the reference law used in the definition of $\hatcheckJ^{\CM}$ above is exactly the limiting marked star distribution $\rflaw^{\CM}$ introduced in Definition \ref{defn:truelaw-CM}. In particular, the rate function must be supported on measures $\mu$ on marked stars that satisfy $\unmarked\mu=\mdeg$. This is because the typed star empirical measure $\unmarked{L_n^{\CM}}$ is deterministic (and equal to the measure $\mdeg_n$ defined in Section \ref{subsec:ug-unmarked}).

\begin{remark}
    \label{rem:SBUG}
It is interesting to note that although the two marked random graph models $\SB$ and $\CM$ are very different, the rate functions 
$\hatcheckJ^\SB$ in \eqref{eqn:SB-hatcheckJ} and $\hatcheckJ^\CM$ in \eqref{eqn:CM-hatcheckJ} 
of their neighborhood empirical measures have a common unified form, 
expressed in terms of  a degree-deviation penalty and the \sumfunctional $\commonhatcheckJ$, 
which is a fundamental divergence functional (due to Lemma \ref{lemma:zero-of-cond-functional}) with similar interpretation as discussed in Remark \ref{rmk:i-form}. 
\end{remark}

\subsection{A variational formula for the annealed pressure on random regular graphs}\label{subsec:annealed-pressure}

We now provide an application of the LDP established in Theorem \ref{thm:CM-conti-LDP}. Fix an integer $\k\geq 2$, and let $\Tstarone^\k[\X] \subset \Tstarone[\X]$ denote the space $\k$-stars marked with $\X$-valued vertex marks.
Let $G_n$ be a (random) finite $\k$-regular undirected graph on $n$ vertices, and let  $\psi:\Tstarone^\k[\X]\rightarrow [0,\infty)$ be a continuous function. 
A factor model $\mu_{G_n}$ on $G_n$ with $\X$-valued spins, reference measure $\nu$, and specification
$\psi$ is a probability measure on the space of configurations $\X^n$, defined through its Radon-Nikodym derivative with respect to $\nu^{\otimes n}$, as follows:
    \begin{equation}\label{eqn:general_factor_model}
        \frac{d\mu_{G_n}}{d\nu^{\otimes n}}(x^n)\coloneqq \frac{1}{Z_{G_n}(\psi,\nu)}\prod_{v\in G_n}\psi\cpr{\cl_v(G_n,x^n)},\quad \forall x^n\in \X^n,
    \end{equation}
    where  $Z_{G_n}(\psi,\nu)$ is the normalizing constant, also known as the partition function, given by 
    \begin{equation}
        Z_{G_n}(\psi,\nu)\coloneqq \bbE_{\nu^{\otimes n}}\sqpr{\prod_{v\in G_n}\psi\cpr{\cl_v(G_n,\pmb{X}^n)}}. \nonumber
    \end{equation}

\begin{example}[Ising and Potts models]
    Let $q\in \N$ and $\beta\in \R$. We obtain the $q$-state Potts model when we set $\X=[q]$, $\nu=\mathsf{Unif}([q])$ and $$\psi(\tau)=\exp\pr{\beta \sum_{v\in N_o(\tau)}\indf_{\pr{X_v=X_o}}},\quad \tau=(\tau,X)\in \Tstarone^\k[[q]].$$
    When $q=2$, it is also called the Ising model. Moreover, when the reference measures is non-uniform,  $\nu\neq \mathsf{Unif}([q])$, we can obtain the $q$-spin Potts model with nontrivial external field.
\end{example}

\begin{example}[Classical Heisenberg model]\label{example:Heisenberg}
    Let $d\geq 1$ and $\beta\in \R$. 
    We obtain 
    the d-dimensional Heisenberg model when we set 
    $\X= \calS^d\coloneqq \{x\in \R^{d+1}: \|x\|_2=1\}$, $\nu=\mathsf{Unif}(\calS^d)$ and $$\psi(\tau)=\exp\pr{\beta\sum_{v\in N_o(\tau)} \inprod{X_o,X_v}},\quad \tau=(\tau,X)\in \Tstarone^\k[\calS^d]. $$
     When $d=1$, it is also called the classical XY model or rotor model, see \cite{LupRic17}.
\end{example}

\begin{example}[Next-nearest-neighbor Ising model]
    Let $J_1,J_2\in \R$. We obtain the next-nearest-neighbor Ising model (see \cite{RayMic12}) when we set $\X=\{-1,1\}$, $\nu(\{x\})\coloneqq e^{Bx}/(e^B+e^{-B})$ for $x\in \X$ and
    \begin{equation*}
        \psi(\tau)=\exp\pr{J_1\sum_{v\in N_o(\tau)}X_oX_v+J_2\sum_{\stackrel{u,v\in N_o(\tau)}{u\neq v}}X_uX_v},\quad \tau=(\tau,X)\in \Tstarone^\k[\X].
    \end{equation*}
\end{example}

Note that in all the previous examples, there exist constants $c, C>0$ such that 
\begin{equation}\label{eqn:spec-away-from-0}
    c\leq \psi(\tau)\leq C,\quad \forall \tau=(\tau,x)\in \Tstarone^\k[\X].
\end{equation}

\begin{definition}[Annealed pressure]\label{def:quenched-annealed-pressure}
    Fix an integer $\k\geq 2$. Given a sequence of random $\k$-regular graphs $G_n$ on $n$ vertices, reference measure $\nu\in \P(\X)$, and specification 
    $\psi:\Tstarone^\k[\X] \to [0,\infty)$, define the annealed pressure of the corresponding factor model to be the following limit it if exists: 
    \begin{equation}\label{eqn:annealed-pressure}
        \annp(\psi,\nu)\coloneqq \lim_{n\rightarrow \infty}\frac{1}{n}\log\bbE\sqpr{ Z_{G_n}(\psi,\nu)},
    \end{equation}
    where the expectation is taken with respect to the randomness of the graph sequence $G_n$.
\end{definition}

The annealed pressure has two important properties. First, by Jensen's inequality, it provides a natural upper bound on the quenched pressure,
\begin{equation*}
    \quep(\psi,\nu)\coloneqq \lim_{n\rightarrow \infty}\frac{1}{n}\bbE\sqpr{ \log Z_{G_n}(\psi,\nu)},
\end{equation*}
which, for many models, coincides with the asymptotic free energy per spin, see, for example, \cite[Proposition 1.2]{DemMonSlySun14}. Second, the annealed pressure is closely related to the Bethe free energy, which is the replica-symmetric prediction for the quenched pressure for spin systems on sparse random graphs. In the case of finite spins, this connection was established in \cite{Mor11} for random biregular factor graphs and in \cite{DemMonSlySun14} for models with pairwise interactions on random regular graphs.  In both cases, this was achieved using variational formulas for the annealed pressure derived via direct combinatorial arguments. The LDP in Theorem \ref{thm:CM-conti-LDP} yields the following variational formula for annealed pressures for spin systems on random regular graphs, allowing for general Polish spin spaces and local interactions that need not be pairwise.
 
\begin{corollary}[Variational Formula for the Annealed Pressure] \label{cor:VP}
    Fix an integer $\k\geq 2$ and $\nu \in \P (\X)$, and let $G_n$ be a sequence of random $\k$-regular graphs.  Suppose that there exist constants $c, C>0$ such that the specification $\psi$ satisfies 
    \eqref{eqn:spec-away-from-0}, 
     then
\begin{equation}\label{eqn:FM_GCM}
    \annp(\psi,\nu)=\sup_{\mu\in \P(\Tstarone^\k[\X])}\pr{\bbE_\mu\sqpr{\log \psi(\TB)}-\commonhatcheckJ(\mu;\rflaw^\k)},
    \end{equation}
    where $\rflaw^\k\coloneqq \rflaw[\delta_{\k};\nu]$ is the law of a marked star with constant degree $\k$, i.i.d. vertex marks with common law $\nu$ and no edge marks, and $\commonhatcheckJ$ is the functional defined in \eqref{eqn:common-hatcheckJ}.
\end{corollary}

\begin{proof}[Proof of Corollary \ref{cor:VP}]
    Note that \eqref{eqn:spec-away-from-0} implies that $|\log \psi(\tau)|\leq |\log c|\vee |\log C|$ for all $\tau\in \Tstarone^\k[\X]$. Together with the fact that $\psi$ is continuous, it follows that the function $f:\P(\Tstarone^\k[\X])\rightarrow \R$, defined by
$f(\mu)=\bbE_\mu\sqpr{\log \psi(\TB)}$,
    is continuous and bounded. Therefore, \eqref{eqn:FM_GCM} follows from Theorem \ref{thm:CM-conti-LDP} and an application of Varadhan's lemma \cite[Theorem 4.3.1]{DemZei10}. 
\end{proof}

\begin{remark}
    By leveraging the multi-type $\CM$ structure in Theorem \ref{thm:CM-conti-LDP}, we could also obtain variational formulas for the annealed pressure for spin systems on biregular factor graphs, including diluted $p$-spin models. 
   We just  briefly elaborate on how they can be obtained. Fix an integer $p\geq 2$ and $\k\geq 2$, consider two types ($q=2$) with vertices of type $1$ called constraint nodes and vertices of type $2$ called variable nodes. The underlying random graphs $G_n$ are chosen to be $(p,\k)$-biregular graphs on $(\frac{\k}{p}n,n)$ vertices (for $n$ such that $\frac{\k}{p}n\in \N$), that are chosen uniformly from the set  of  all simple bipartite $(p,\k)$-regular graphs. Fix $d\geq 2$. Let $\X=(\X^1,\X^2)=(\R,\R^d)$ and denote  elements of $\X$ by $(J,\sigma)$, which could be interpreted as the strength of interactions $J\in \R$ encoded on constraint nodes, and $\R^d$-valued spins $\sigma=(\sigma(1),\ldots,\sigma(d))\in \R^d$ on variable nodes. For $\beta>0$, define the specification $\psi:\Ttstarone[\X]\rightarrow [0,\infty)$ as follows: for $\tau=(\tau,(J,\sigma))\in \Ttstarone[\X]$,
    \begin{equation*}
        \psi(\tau) :=\begin{dcases}
            1 & \text{if }\iota_o=2,\iota_v = 1, \forall v\in N_o(\tau);\\
            \exp\pr{\beta J_o\sum_{j=1}^d\prod_{v\in N_o(\tau)}\sigma_v(j)}&\text{if }\iota_o=1,\iota_v= 2, \forall v\in N_o(\tau);\\
            0 &\text{otherwise}.
        \end{dcases}
    \end{equation*}
    Given sufficiently nice reference measures $\nu^1\in \P(\R)$ for the disorder and $\nu^2\in \P(\R^d)$ for the spins, and the factor model $\mu_{G_n}$ on the $(p,\k)$-biregular graph $G_n$ with the above specification $\psi$, a variational formula for its annealed pressure follows from Theorem \ref{thm:CM-conti-LDP}, Varadhan's lemma \cite[Theorem 4.3.1]{DemZei10} and  additional tail estimates. Similar models were studied in, for example, \cite{Fra_etal01} for $3$-spin models  with a ferromagnetic deterministic interaction parameter $\nu^1=\delta_1$ and Ising spins $\nu^2=\mathsf{Unif}(\{1,-1\})$,  in \cite[Section 4]{MonSem06} for the case of a Rademacher disorder $\nu^1=\mathsf{Unif}(\{1,-1\})$ and Ising spins,  in \cite[Example 2.3]{CojPer19a} when the disorder is Gaussian  $\nu^1=N(0,1)$ and spins are Ising, and in \cite{BisCheSen25} for continuous spins $\nu^2\in \P([-R,R])$.
\end{remark}

\begin{remark}
    A variational formula for the annealed pressure for models with pairwise interactions and compact Polish spins on generalized random graphs was established in \cite{DomKueSch17}. For the ferromagnetic Ising model on $\CM$ with either deterministic or i.i.d. degrees,
    variational formulas for the annealed pressure were obtained in
    \cite{CanGiaGibvan22}.
\end{remark}

\section{Discussion of Proofs, Novelty, and Prior Works}\label{sec:outline-and-discussion}

\subsection{A difference form of the rate function}
\label{subsec:diff-form}
In this section, we introduce a difference form of the rate function that serves as the anchor of our proof methodology.

\subsubsection{A reference law}\label{sec:discussion-prelim}
We begin with some notation. 
Given $\mu \in \P(\T{1}),$ recall from Section \ref{sec:type-graph} that $\unmarked\mu$ denotes its typed star marginal  distribution and $\k_\mu$ denotes the mean root degree  under $\mu$. Also, recall the meaning of independent type-compatible marks from Section \ref{sec:sbm-marking}.  

\begin{definition}[A specific reference law]\label{def:mu-reflaw}
    Given $\mu\in \Pu{\Tt{1}}$ and mark distribution $(\nu,\xi)$, let $\Muind\coloneqq \rflaw[\unmarked\mu;\nu,\xi]$ be the  
    associated distribution  specified  in Definition \ref{def:typed-reflaw}, that is, $\Muind$  has the same typed star distribution  as $\mu$ but independent type-compatible marks distributed according to $(\nu,\xi)$.  
\end{definition}

Note  that  $\Muind$ depends on $\mu$ only through its typed star marginal  $\unmarked\mu$.  

\subsubsection{A difference form of the rate function}\label{sec:discussion-diff-form}

\begin{definition}[Root-degree marginals] \label{def:Mustar-aux-laws}
    Given $\mu\in \Pu{\Tt{1}}$ such that $\k_\mu\in (0,\infty)$, let $\Murtdeg$ denote the joint law of the root mark and typed star $(\bfX_o,\unmarked\TB)$ under $\mu$. Moreover, for each $i,j\in [q]$, let $\SBMu_o^{ij}$ denote the law of the root mark $\bfX_o$ under the (size-biased) conditional law $\SBMuM(\cdot|(\bfiota_1,\bfiota_o)=(i,j)).$
\end{definition}

\begin{definition}\label{def:Mustar}
    Given $\mu\in \Pu{\Tt{1}}$ and an edge mark distribution $\xi=(\xi^{ij})_{i,j\in [q]}$, as specified in Section \ref{sec:sbm-marking},  define $\Mustar\coloneqq \Mustar[\xi]\in \P(\Tt{1})$ to be the law of the $\Tt{1}$-random element $\TB$ constructed as follows: we first sample the root mark and typed star $(\bfX_o,\unmarked\TB)$ with law $\Murtdeg$. If $\text{deg}_{\unmarked\TB}(o) =0,$ we stop. Otherwise, we  assign independent type-compatible vertex and edge marks $(\bfX_v,(\bfY_{(v,o)},\bfY_{(o,v)}))$ distributed according to  the (size-biased) conditional law $\SBMu_o^{\bfiota_o\bfiota_v}\otimes \xi^{\bfiota_v\bfiota_o}$ to each $v\in N_o(\unmarked\TB)$. This can also be expressed via the following formula:  
    \begin{equation}\label{eqn:Mustar}
        \Mustar[\xi]\coloneqq \int_{\X\times \Ttstarone}\cpr{\delta_{x_o}\otimes\bigotimes_{v\in N_o(\unmarked\tau)}\cpr{\SBMu_o^{\iota_o\iota_v}}\otimes \xi^{\iota_v\iota_o}}\circ (\quomap^{-1})\Murtdeg(dx_o,d\unmarked\tau),
    \end{equation}
    where $\quomap:\Tprod{1}\rightarrow \T{1}$ is the  quotient map 
    on the set of marked labeled stars $\Tprod{1}$, as  defined in Section \ref{sec:prelim-treeone}.
\end{definition}

\begin{remark}
    Given $\mu\in \Pu{\Tt{1}}$, $\Muind=\Muind[\nu,\xi]$ and $\Mustar=\Mustar[\xi]$ are both admissible laws on marked stars, and have the same typed star distribution as $\mu$, that is, $\unmarked{\Muind}=\unmarked{\Mustar}=\unmarked\mu$. 
    Their difference lies in the 
    law of the vertex  marks and the 
    dependence of these marks on the underlying typed star.  
    For instance, suppose $q=1$ and $\k_\mu\in (0,\infty)$.  
   Then  under $\Muind$, the root  mark $\bfX_o$ is independent of both the root degree and the (mutually independent) leaf marks  $\{\bfX_v\}_{v\in N_o(\TB)}$, each vertex mark has   law $\nu$, and the edge marks  $\{(\bfY_{(v,o)},\bfY_{(o,v)})\}_{v\in N_o(\TB)}$ are independent  with law $\xi$. Under $\Mustar,$ the edge marks have the same joint law as under $\Muind$ (i.e., with marginal $\xi$), the leaf marks $\{\bfX_v\}_{v\in N_o(\TB)}$ are again independent, though now  with common law $\SBMu_o$ rather than $\nu$, and the  root mark and root degree $(\bfX_o,\dego)$ are (possibly)  correlated, having joint law $\mu_{o,\deg_{\tilde{\tau}}(o)}$.    When $q > 1$,  under $\Mustar$, the root mark $\bfX_o$ is now (possibly) correlated with the underlying  typed star $\unmarked{\TB}$, with the two having joint law $\Murtdeg$. 
This correlation is a crucial feature that distinguishes  $\Mustar$ from all reference laws including $\Muind$. 

    \end{remark}

We now introduce a certain functional that will arise in the difference form of the rate function.

\begin{definition}[Difference functional] \label{def:common-diffJ}
    Fix the mark distributions $(\nu,\xi)$ as in Section \ref{sec:sbm-marking}. Define the {\em \difffunctional} $\commondiffJ(\cdot;\nu,\xi):\P(\T{1})\rightarrow [0,\infty]$ by
    \begin{align}
        \commondiffJ(\mu;\nu,\xi)\coloneqq \begin{dcases}
            H(\mu_o\|\Muind_o)&\text{if }\k_\mu=0;\\
            H(\Murtdeg\|\Muindrtdeg)+H(\mu\|\Mustar)-\frac{\k_\mu}{2}H(\SBMuM\|\SBMustarM)&\text{if } \mu\in \Pu{\Tt{1}}, \k_\mu\in (0,\infty), \\
            &\, \text{ and }H(\SBMuM\|\SBMustarM)<\infty;\\
            \infty & \text{otherwise,}
        \end{dcases}
        \label{eqn:common-diffJ}
    \end{align}
    where $\Muind=\rflaw[\unmarked\mu;\nu,\xi]$  and 
    $\Mustar=\Mustar[\xi]$ are given by Definition \ref{def:mu-reflaw} and  Definition \ref{def:Mustar}, respectively. The superscript $``\mathsf{diff}"$ 
    refers to the ``difference" in relative entropies arising in the expression. 
\end{definition}

\begin{remark} Note that when $q =1$, $H(\mu_o\|\Muind_o)$  simply reduces to  $H(\mu_o\| \nu).$  Also, observe that the constraint $H(\SBMuM\|\SBMustarM)<\infty$ in \eqref{eqn:common-diffJ} ensures that $\commondiffJ$  is well posed by eliminating the possibility of an undefined $\infty  - \infty$ expression arising on the right-hand side.  
\end{remark}

There are two major differences between the definition of the \difffunctional $\commondiffJ(\cdot;\nu,\xi)$, defined here, and the \sumfunctional $\commonhatcheckJ(\cdot;\rflaw)$ defined in Section \ref{subsec:auxfunc}. First, the \difffunctional $\commondiffJ(\cdot;\nu,\xi)$  
selects the reference law
to be $\Muind=\rflaw[\unmarked\mu;\nu,\xi]$, whereas the \sumfunctional $\commonhatcheckJ(\cdot;\rflaw)$ is defined for any given reference law $\rflaw$. Second, there is no explicit absolute continuity restriction $\mu\ll\Muind$ in the definition of $\commondiffJ(\mu;\nu,\xi)$; instead, as shown in Lemma \ref{lemma:abs-conti-rate-function}, this absolute continuity can be deduced as a consequence of the finiteness of $\commondiffJ(\mu;\nu,\xi)$. This will be crucial for the approximation argument used in the proof of the LDP. 

We define the {\em \diffform rate functions} $\diffJ^{\SB},\diffJ^{\CM}:\P(\T{1})\rightarrow[0,\infty]$ for the $\SB[\gamma,\beta;\nu,\xi]$ random graph model and $\CM[\mdeg;\nu,\xi]$ random graph model, respectively, by
\begin{align}\label{eqn:SB-diffJ}
        \diffJ^{\SB}(\mu)\coloneqq
            \begin{dcases}
                \lj_{\gamma,\beta}(\beta_\mu)+H(\unmarked\mu\|\Poi(\gamma,\beta_\mu))+\commondiffJ(\mu;\nu,\xi) &\text{if } \gamma_\mu=\gamma,\\
                \infty& \text{otherwise,}
            \end{dcases}            
\end{align} 
and
\begin{align}\label{eqn:CM-diffJ}
        \diffJ^{\CM}(\mu)\coloneqq
            \begin{dcases}
                \commondiffJ(\mu;\nu,\xi) &\text{if } \unmarked\mu=\mdeg,\\
                \infty& \text{otherwise.}
            \end{dcases}            
\end{align}

\subsection{Key steps and ideas behind the proof}\label{subsec:key-steps}

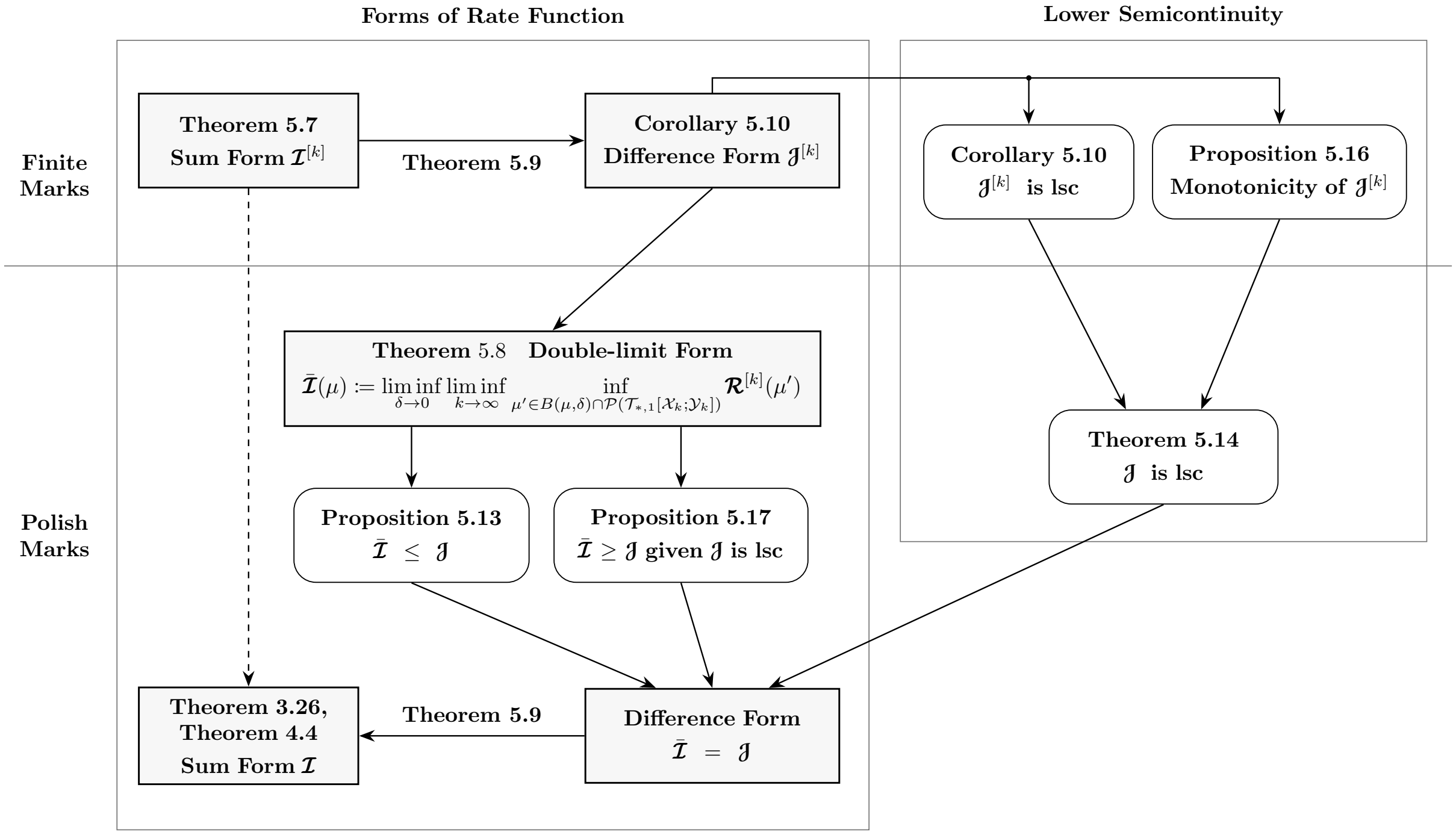
\begin{figure}[htbp]
    \centering
\resizebox{\linewidth}{!}{

\begin{tikzpicture}[
    x=1cm, y=1cm,
    theorem/.style={
        rectangle, draw=black, line width=.8pt, fill=black!3,
        text width=3.15cm, minimum height=1.5cm,
        inner sep=5pt, align=center, font=\small
    },
    lemma/.style={
        rectangle, draw=black, line width=.5pt, 
        text width=3.4cm, minimum height=1.5cm,
        inner sep=5pt, align=center, font=\small,
        rounded corners=10pt
    },
    connector/.style={line width=.65pt},
    arrow/.style={connector, -{Stealth[length=2.5mm]}},
    arrow label/.style={
        font=\small\bfseries,
        fill=white, inner sep=3pt, align=center
    },
    group frame/.style={draw=black!55, line width=.45pt},
    group title/.style={font=\small\bfseries},
    row title/.style={
        font=\small\bfseries, anchor=east, align=center
    }
]

\draw[group frame] (0,0) rectangle (12,12.6);
\draw[group frame] (12.5,4.6) rectangle (20.9,12.6);

\node[group title] at (6,13) {Forms of Rate Function};
\node[group title] at (16.7,13) {Lower Semicontinuity};

\draw[group frame] (-1.8,9) -- (21.3,9);

\node[row title] at (-.3,10.45) {Finite\\Marks};
\node[row title] at (-.3,4.7) {Polish\\Marks};


\node[theorem] (A) at (2.1,11) {
    \textbf{Theorem \ref{thm:discrete-NEM}}\\[3pt]
    {\textbf{Sum Form} $\hatcheckJ^{[k]}$}
};

\node[theorem, text width=3.7cm] (B) at (9.5,11) {
    \textbf{Corollary \ref{cor:lsc-discrete-marks}}\\[3pt]
    {\textbf{Difference Form} $\diffJ^{[k]}$}
};

\node[theorem, text width=8.2cm] (C) at (6.95,7.2) {
    \textbf{Theorem} \ref{thm:double_limit_LDP}\quad   \textbf{Double-limit Form}
    \[
        \dlimJ(\mu)\coloneqq
        \liminf_{\delta\rightarrow 0}
        \liminf_{k\rightarrow \infty}
        \inf_{\mu'\in B(\mu,\delta)\cap \P(\Tk{1})}
        \discreteJ^{[k]}(\mu')
    \]
};

\node[lemma] (C1) at (4.7,4.7) {
    \textbf{Proposition \ref{prop:dlimJ<diffJ}}\\[3pt]
    {$\dlimJ\leq \diffJ$}
};

\node[lemma, text width=3.7cm] (C2) at (9,4.7) {
    \textbf{Proposition \ref{prop:dlimJ>diffJ-given-lsc}}\\[3pt]
    {$\dlimJ\geq \diffJ$ \textbf{given} $\diffJ$ \textbf{is lsc}}
};

\node[theorem] (F) at (2.1,1.5) {
    \textbf{Theorem \ref{thm:SB-conti-LDP},
    Theorem \ref{thm:CM-conti-LDP}}\\[3pt]
    {\textbf{Sum Form $\hatcheckJ$}}
};

\node[theorem, text width=3.7cm] (E) at (9.5,1.5) {
    \textbf{Difference Form}\\[3pt]
    {$\dlimJ=\diffJ$}
};

\node[lemma, text width=3cm] (B1) at (14.55,10.5) {
    \textbf{Corollary \ref{cor:lsc-discrete-marks}}\\[3pt]
    {$\diffJ^{[k]}$ \textbf{ is lsc}}
};

\node[lemma, text width=3.7cm] (B2) at (18.55,10.5) {
    \textbf{Proposition \ref{prop:monotone}}\\[3pt]
    {\textbf{Monotonicity of} $\diffJ^{[k]}$}
};

\node[lemma, text width=3.3cm] (D) at (16.7,5.95) {
    \textbf{Theorem \ref{thm:lsc}}\\[3pt]
    {$\diffJ$ \textbf{ is lsc}}
};


\draw[arrow] (A.east) --
    node[midway, below=3pt, arrow label]
        {Theorem \ref{thm:diff=hatcheck}}
    (B.west);

\draw[arrow, dashed] (A.south) -- (F.north);

\draw[arrow] (B.south) -- (C.north);

\coordinate (branch height) at (0,12);

\draw[connector]
    (B.north)
    -- (B.north |- branch height)
    -- (B2.north |- branch height);

\draw[arrow]
    (B1.north |- branch height) -- (B1.north);

\draw[arrow]
    (B2.north |- branch height) -- (B2.north);

\fill (B1.north |- branch height) circle[radius=1.2pt];

\draw[arrow] (C.south -| C1.north) -- (C1.north);
\draw[arrow] (C.south -| C2.north) -- (C2.north);

\draw[arrow] (B1.south) -- ([xshift=-6mm]D.north);
\draw[arrow] (B2.south) -- ([xshift=6mm]D.north);

\draw[arrow] (C1.south) -- ([xshift=-9mm]E.north);
\draw[arrow] (C2.south) -- (E.north);
\draw[arrow] (D.south) -- ([xshift=9mm]E.north);

\draw[arrow] (E.west) --
    node[midway, above=3pt, arrow label]
        {Theorem \ref{thm:diff=hatcheck}}
    (F.east);

\end{tikzpicture}
}

\caption{Proof outline}
\label{fig:outline}
\end{figure}

Since the proof of the main theorem is quite involved, in Section \ref{subsec:key-result-and-outline} we first provide a detailed essentially  self-contained outline, discussing key challenges and summarizing the main intermediate results in the proof. 
A pictorial summary is also provided 
in Figure \ref{fig:outline}. 
In Section \ref{subsec:pf-of-LDP-given-key-results}, we 
show how  the main LDPs follow from these intermediate results.

\subsubsection{Key results and outline of the proof}
\label{subsec:key-result-and-outline}

\hspace{0.2in} \\

We start by recalling  known 
results that show that  the stated LDPs are true when the mark spaces are  finite. 

\begin{theorem}[LDP when mark spaces are finite  {\cite[Theorem 3.2]{RamYas23},\cite{CheRam26b}}]\label{thm:discrete-NEM}

    Suppose that the mark spaces $\X =(\X^i)_{i\in [q]}$ and $\Y= (\Y^{ij})_{i,j\in [q]}$ are finite. Then $\{L_n^\SB\}$ and $\{L_n^\CM\}$ satisfy the LDP in $\P(\T{1})$ with rate functions $\hatcheckJ^{\SB}$ and $\hatcheckJ^{\CM}$, defined in \eqref{eqn:SB-hatcheckJ} and \eqref{eqn:CM-hatcheckJ}, respectively.
\end{theorem}

The key is then to show that the analogous expression for the rate function also holds when marks live in a  Polish space.  We prove this via the following steps.  We will often refer to just $\hatcheckJ$ when describing properties that are true for  both models. \\ 

\noindent 
{\em Step 1.} Obtain an abstract LDP  through a discrete approximation argument with rate function of a double limit form. \\

Using a standard approach, we  can  approximate Polish space marks by their discretized versions to 
obtain an abstract LDP for the sequence of empirical measures. In what follows, the parameter $k$ indicates the discretization mesh size, with larger values of $k$ corresponding to finer discretizations; see  Section \ref{subsec:def-of-discretization} for a  precise definition of the  discretization. For any $\mu\in \P(\T{1})$ and $\delta>0$, let $B(\mu,\delta)$ denote the open ball in $(\P(\T{1}),d_{BL})$ centered at $\mu$ with radius $\delta,$ where $d_{BL}$ denotes the bounded Lipschitz metric which generates the weak topology on $\P(\T{1})$.

\begin{theorem}[Abstract LDP with rate function in a double-limit form] \label{thm:double_limit_LDP}
Given Polish mark spaces $\X=(\X^i)_{i\in [q]},\Y=(\Y^{ij})_{i,j\in [q]}$ and mark distributions $(\nu,\xi)$, the associated sequence $\{L^\SB_n\}$  satisfies the LDP in $\P(\T{1})$ with rate function $\dlimJ^{\SB}$ defined by
\begin{align}\label{eqn:SB-dlimJ}
        \dlimJ^{\SB}(\mu)\coloneqq\liminf_{\delta\rightarrow 0}\liminf_{k\rightarrow \infty}\inf_{\mu'\in B(\mu,\delta)\cap \P(\Tk{1})}\discreteJ^{\SB,[k]}(\mu'),
\end{align}
and the sequence $\{L^\CM_n\}$ satisfies the LDP in $\P(\T{1})$ with rate function $\dlimJ^{\CM}$ given by 
\begin{align}\label{eqn:CM-dlimJ}
    \dlimJ^{\CM}(\mu)\coloneqq\liminf_{\delta\rightarrow 0}\liminf_{k\rightarrow \infty}\inf_{\mu'\in B(\mu,\delta)\cap \P(\Tk{1})}\discreteJ^{\CM,[k]}(\mu'), 
\end{align}
where, 
for each $k,$ $\discreteJ^{\SB,[k]},\discreteJ^{\CM,[k]}:\P(\Tk{1})\rightarrow [0,\infty]$ are rate functions for the LDPs of corresponding  sequences of neighborhood empirical measures of $\SB$ or $\CM$ graphs with discretized mark distributions $(\nu[k], \xi[k])$ with supports in  finite mark spaces  $\X_k$ and $\Y_k$   
given by 
\begin{align}\label{eqn:def-SB-rf-k-sum}
    \discreteJ^{\SB,[k]}(\mu')=\hatcheckJ^{\SB,[k]}(\mu')\coloneqq \begin{dcases}
        \lj_{\gamma,\beta}(\beta_{\mu'})+\commonhatcheckJ\cpr{\mu';\rflaw[\Poi(\gamma,\beta_{\mu'});\nu[k],\xi[k]]}& \text{if }\gamma_{\mu'}=\gamma;\\
        \infty&\text{otherwise,}
    \end{dcases}
\end{align}
and
\begin{align}\label{eqn:def-CM-rf-k-sum}
    \discreteJ^{\CM,[k]}(\mu')=\hatcheckJ^{\CM,[k]}(\mu')\coloneqq \begin{dcases}
        \commonhatcheckJ\cpr{\mu';\rflaw[\mdeg,\nu[k],\xi[k]]}& \text{if }\unmarked{\mu'}=\mdeg;\\
        \infty&\text{otherwise.}
    \end{dcases}
\end{align}
\end{theorem}

A similar statement for the case $q=1$ can be found in \cite[Theorem 1.2]{BalOliPerRei26}. 
We allow for $q \geq 2$ and use a different proof, which  is given in Section \ref{subsec:def-of-double-limit-form}.  While Theorem \ref{thm:double_limit_LDP}   provides the existence of an LDP, 
the associated rate function is  expressed in terms of a ``double limit", 
and is thus somewhat intractable, and not easily interpretable.

In light of Theorem \ref{thm:discrete-NEM}, 
to prove Theorem  \ref{thm:SB-conti-LDP} or Theorem \ref{thm:CM-conti-LDP}, one may naturally 
try to directly show that the double limit of $\discreteJ^{[k]}=\hatcheckJ^{[k]}$ is equal to $\hatcheckJ.$ However, several difficulties arise, which we discuss below. For a given $\mu \in \P(\T{1})$, first consider the simpler  case when the infimum of $\discreteJ^{[k]}$ over $B(\mu, \delta)\cap \P(\Tk{1})$, which appears in the double limits \eqref{eqn:SB-dlimJ}-\eqref{eqn:CM-dlimJ}, is achieved at 
$\mu' = \mu[k]$. Then the above approximation approach could be easily implemented if 
one could show that 
$\hatcheckJ^{[k]}(\mu[k]) \to \hatcheckJ(\mu)$, 
which in turn, by \eqref{eqn:SB-hatcheckJ} and \eqref{eqn:CM-hatcheckJ},  
would require showing that 
$\commonhatcheckJ (\mu[k];\rflaw[k]) \to \commonhatcheckJ (\mu;\rflaw)$, with $\commonhatcheckJ$ as defined in \eqref{eqn:common-hatcheckJ-notypes}. \\

\noindent  
{\em Challenge A. } 
 An obstruction to this approach is 
the existence of a conditional 
distribution in the 
definition of  
 $\commonhatcheckJ$.  
 While the auxiliary measure $\MuP$ that arises in the definition of $\commonhatcheckJ$ behaves nicely with discretizations (since it is essentially a decoupled version of the measure $\mu$),  
its counterpart $\MuCP$ does not (since it involves conditional distributions). For one,  the map $\mu\mapsto \MuCP$ does not commute with the discretization map in general, that is, $\MuCP[k]\neq \widehat{\mu[k]}$. 
But, more importantly, the conditional structure also precludes the application of a data processing inequality to the second relative entropy term in the definition of $\commonhatcheckJ$  to help prove the convergence 
$\commonhatcheckJ (\mu[k];\rflaw[k]) \to \commonhatcheckJ (\mu;\rflaw)$.\\

When the infimum of $\discreteJ^{[k]}$ over $B(\mu, \delta)\cap \P(\Tk{1})$, is achieved at another point $ \mu' \neq \mu[k]$, additional subtleties arise. This motivates the search for an alternative expression for $\hatcheckJ$ that avoids terms involving conditional distributions.  \\

\noindent 
{\em Step 2.} 
Show that   $\commonhatcheckJ$ is equal to the  \difffunctional  $\commondiffJ$ introduced  in Definition \ref{def:common-diffJ}.

    \begin{theorem}[Equality of sum and difference form functionals] \label{thm:diff=hatcheck}
        Fix Polish mark spaces $\X=(\X^i)_{i\in [q]},\Y=(\Y^{ij})_{i,j\in [q]}$ and mark distribution $(\nu,\xi)$. For any 
        $\mu\in \Pu{\Tt{1}}$, we have 
    \begin{equation}\label{eqn:common-diff=hatcheck}
        \commonhatcheckJ(\mu;\rflaw[\unmarked\mu;\nu,\xi])=\commondiffJ(\mu;\nu,\xi), 
    \end{equation}
    where $\commonhatcheckJ$ and $\commondiffJ$ are as in Definition 
    \ref{def:common-hatcheckJ} 
    and Definition \ref{def:common-diffJ}, respectively. 
    Moreover, the functions  
   $\hatcheckJ^{\SB}$, $\hatcheckJ^{\CM}$, $\diffJ^{\SB}$ and $\diffJ^{\CM}$, 
    defined in \eqref{eqn:SB-hatcheckJ}, \eqref{eqn:CM-hatcheckJ},\eqref{eqn:SB-diffJ} and \eqref{eqn:CM-diffJ}, respectively,  satisfy  
    \begin{align}\label{eqn:diff=hatcheck}
        \hatcheckJ^{\CM}=\diffJ^{\CM}\quad \text{and}\quad \hatcheckJ^{\SB}=\diffJ^{\SB}.  
    \end{align}
\end{theorem}

 Theorem \ref{thm:diff=hatcheck} 
is proved 
in Section \ref{sec:pf-of-equiv-diff=hatcheck}. 
Together with  Theorem \ref{thm:discrete-NEM},  it immediately yields the following:

\begin{corollary}
    \label{cor:lsc-discrete-marks}
    Fix finite mark spaces $(\X,\Y)$ and a mark distribution $(\nu,\xi)$. The LDP for $\{L_n^{\SB}\}$ (resp. $\{L_n^{\CM}\}$) holds with rate function $\diffJ^{\SB}$ (resp. $\diffJ^{\CM}$). In particular,  $\diffJ^{\SB}$ and $\diffJ^{\SB}$ are both lsc in $\P(\T{1})$.
\end{corollary}

As in the case of $\hatcheckJ$, we will omit superscripts and just write 
$\diffJ$ when describing properties that are true for  both models.
The rate functions $\diffJ$ are  described in terms of 
the common difference functional $\commondiffJ$ defined in \eqref{def:common-diffJ}, which does not involve any conditional distributions and works well with discretization (as shown in Lemma 
\ref{lemma:all-commute}). Moreover, we have the following alternative representation of $\discreteJ^{\SB,[k]}$ and $\discreteJ^{\CM,[k]}$ in \eqref{eqn:def-SB-rf-k-sum}-\eqref{eqn:def-CM-rf-k-sum}: 
\begin{align}\label{eqn:def-SB-rf-k}
    \discreteJ^{\SB,[k]}(\mu')=\diffJ^{\SB,[k]}(\mu')\coloneqq \begin{dcases}
        \lj_{\gamma,\beta}(\beta_{\mu'})+H(\unmarked{\mu'}\|\Poi(\gamma,\beta_{\mu'}))+\commondiffJ\cpr{\mu';\nu[k],\xi[k]}& \text{if }\gamma_{\mu'}=\gamma;\\
        \infty&\text{otherwise,}
    \end{dcases}
\end{align}
and
\begin{align}\label{eqn:def-CM-rf-k}
    \discreteJ^{\CM,[k]}(\mu')=\diffJ^{\CM,[k]}(\mu')\coloneqq \begin{dcases}
        \commondiffJ\cpr{\mu';\nu[k],\xi[k]}& \text{if }\unmarked{\mu'}=\mdeg;\\
        \infty&\text{otherwise.}
    \end{dcases}
\end{align}
While this overcomes Challenge A,  it gives rise to another delicate issue, Challenge B described below, 
when  trying to evaluate the double limits in Theorem \ref{thm:double_limit_LDP} with $\discreteJ^{[k]} = \diffJ^{[k]}$. \\

\noindent 
{\em Challenge B. }
For a given $\mu \in \P(\T{1})$, again consider the simpler case when  the infimum of $\discreteJ^{[k]} = \diffJ^{[k]}$ over 
$B(\mu, \delta)\cap\P(\Tk{1})$, which appears in the double limits \eqref{eqn:CM-dlimJ}-\eqref{eqn:SB-dlimJ}, is achieved at  
$\mu' = \mu[k].$
Even in this simpler setting, since 
$\diffJ^{[k]}(\mu[k])$  is expressed in terms of the functional 
$\commondiffJ(\mu[k];\nu[k],\xi[k])$ involving a {\em difference} of relative entropies, 
one has to be careful about the negative size-biased relative entropy term $H(\overline{\mu[k]}^{1,o}\|\overline{(\mu[k])^*}^{1,o})$ in the definition \eqref{eqn:common-diffJ} of 
$\commondiffJ(\mu[k];\nu[k],\xi[k])$.
Specifically one needs a uniform (in $k$) 
upper bound on this term to prevent  the double limit from being undefined due to an $\infty-\infty$ issue.\\

\noindent 
{\em Step 3.} Prevention of blow-up in the difference form approximation. \\

The blow-up issue described in Challenge B is resolved by the following estimate, proved in 
Section \ref{subsec:a-uniform-estimate-of-the-SB-relative-entropy}, which provides uniform control 
on the relative entropy $H(\SBMuM\|\SBMustarM)$ of the size-biased marginal measures in terms of $\commondiffJ(\mu;\nu,\xi)$. 
 
\begin{proposition}
\label{prop:SB-relative-estimate-commondiffJ}
    Fix Polish mark spaces $\X=(\X^i)_{i\in [q]},\Y=(\Y^{ij})_{i,j\in [q]}$ and mark distribution $(\nu,\xi)$. For any $\mu\in \P(\T{1})$ such that $\k_\mu\in (0,\infty)$, we have
    \begin{equation}
        \commondiffJ(\mu;\nu,\xi)\geq \frac{\k_\mu}{2}H(\SBMuM\|\SBMustarM)+H(\Murtdeg\|\Muindrtdeg),\label{eqn:SB-relative-estimate-commondiffJ}
    \end{equation}
    where $\Mustar=\Mustar[\xi]$ is given by Definition \ref{def:Mustar} and $\Muind=\rflaw[\unmarked\mu;\nu,\xi]$ is  given by  Definition \ref{def:mu-reflaw}.
\end{proposition}

The above estimate is uniform in the sense that the coefficient $\k_\mu/2$  depends only on the expected degree of $\mu$, and is independent of the mark distribution $(\nu,\xi)$ chosen. In particular, this gives the desired uniform (in $k$) upper bound for $H(\overline{\mu[k]}^{1,o}\|\overline{(\mu[k])^*}^{1,o})$.

\begin{remark}
It should be emphasized that the definition of $\Mustar$ in \eqref{eqn:Mustar} was carefully chosen precisely to make such a uniform estimate possible. In  Section \ref{subsec:relation-to-prior-works-and-conjectures}, we illustrate how this could fail for other candidate expressions for the rate function involving differences of relative entropies, even though they are finite when the mark spaces are finite. 
\end{remark}

\noindent      {\em Step 4. }
     Show that the double limit form is dominated by the corresponding difference form. \\

Since the difference form $\diffJ^{[k]}$ does not involve conditional distributions, the data processing inequality becomes applicable for each relative entropy term in $\diffJ^{[k]}$. The uniform estimate in Proposition \ref{prop:SB-relative-estimate-commondiffJ} further ensures that each relative entropy term is well-behaved. When combined with the discretization and continuity properties of the difference functional, we obtain the following general upper bound for the double limit form, proved in Section \ref{subsec:pf-of-general-upper-bound}. 

    \begin{proposition}[Upper bound] \label{prop:dlimJ<diffJ}
    Given $\dlimJ^{\SB}$ and $\diffJ^{\SB}$ as defined in \eqref{eqn:SB-dlimJ} and \eqref{eqn:SB-diffJ}, respectively, we have
    \begin{equation}\label{eqn:SB-dlimJ<diffJ}
        \dlimJ^{\SB}(\mu)\leq\diffJ^{\SB}(\mu),\quad \forall \mu\in \P(\T{1}).
    \end{equation}
    Likewise, given $\dlimJ^{\CM}$ and $\diffJ^{\CM}$ as defined in \eqref{eqn:CM-dlimJ} and \eqref{eqn:CM-diffJ}, respectively, we have
    \begin{equation}\label{eqn:CM-dlimJ<diffJ}
        \dlimJ^{\CM}(\mu)\leq\diffJ^{\CM}(\mu),\quad \forall \mu\in \P(\T{1}).
    \end{equation}
\end{proposition}

The proof of the corresponding lower bound turns out to be   more subtle; it entails first establishing  the following lower semicontinuity properties. \\

\noindent 
 {\em Step 5. } Show that the double limit form is minorized by the corresponding difference form. \\

For general Polish spaces, this is achieved in two steps.  \\

\noindent 
{\em Step 5A.} Show that $\diffJ^{\SB}$ and $\diffJ^{\CM}$ are lsc. \\

 The following result is established in Section \ref{sec:lsc}.
\begin{theorem}\label{thm:lsc}
    Fix Polish mark spaces $(\X,\Y)$ and a mark distribution $(\nu,\xi)$. Then the functions $\diffJ^{\SB}$ and $\diffJ^{\CM}$  are lsc in $\P(\T{1})$. 
\end{theorem}

By Theorem \ref{thm:diff=hatcheck}, proving lsc of $\diffJ$ is equivalent to proving lsc of $\hatcheckJ$. 
When the mark spaces are finite, the lsc of $\hatcheckJ$ is immediate from Corollary \ref{cor:lsc-discrete-marks}; 
this can also be shown directly from the joint lsc of relative entropy and continuity of the maps $\mu \mapsto \MuP$ and $\mu \mapsto \MuCP$ (since conditional expectation is continuous in the weak topology when the state space is finite). 
The difficulty in showing lsc of  $\hatcheckJ$  in the Polish space setting arises from  conditioning issues similar to those alluded to in Challenge A. Specifically, the map $\mu\mapsto\MuCP$ is no longer guaranteed to be continuous for general Polish space marks, and thus the lsc of $\hatcheckJ$ cannot be deduced immediately from the expression.
In fact, the following lemma (whose proof is relegated to 
Appendix \ref{sec:counterexample-lsc-h=1}) 
shows that for a fixed reference law $\eta$, the map  $\mu\mapsto H(\mu\|\MuCP[\eta])$, which arises as  the second  term  in the expression for the sum functional $\commonhatcheckJ$ related to $\hatcheckJ$, need not be continuous or even  lsc.

\begin{lemma}\label{lemma:not-lsc}
    There exists a reference law $\rflaw$ such that the map $\P(\T{1}) \ni \mu \mapsto H(\mu \| \MuCP[\rflaw])$ is not lsc.
\end{lemma}

One may therefore try to directly prove that $\diffJ$ and the related functional $\commondiffJ$ are lsc. However, since they are 
expressed as a {\em difference} of relative entropies, their lsc cannot be deduced from that of the lsc of its  constituent relative entropy terms. 
Instead, adapting a lesser known approach to showing lsc of relative entropy used in \cite{Pos75}, we express $\diffJ$ as the supremum of the corresponding discretized versions $\diffJ^{[\A]}$ over certain continuity set partitions $\A$ that ensure  continuity of the induced discretization operators (see Section \ref{sec:lsc-proof-general} for full details). This then allows us to approximate convergent sequences of marked star distributions on general Polish mark spaces by  convergent sequences of marked star distributions on finite mark spaces. The proof is then completed by exploiting the known lsc property of $\diffJ^{[\A]}$ on finite mark spaces, and properly justifying the interchange of (discretization and sequence) limits by invoking the following crucial monotonicity property of $\commondiffJ$(with respect to refinement of the discretization) 
 on {\em finite}  mark spaces.

\begin{proposition}[Monotonicity of the \difffunctional for finite mark spaces]\label{prop:monotone}
Fix finite mark spaces $(\X,\Y)$ and mark distribution $(\nu,\xi)$. For any finite mark spaces $(\X',\Y')$, let  $f_v:\X\rightarrow \X'$ and  $f_e:\Y\rightarrow \Y'$ be two maps that are type-preserving, that is, such that  $\iota(x)=\iota(f_v(x))$ and $\iota(y)=\iota(f_e(y))$. For any $\mu\in \P(\Ttstarone[\X;\Y])$,   define the induced measure $\mu[f]\in \P(\Ttstarone[\X';\Y'])$, by mapping the vertex and edge marks through $f_v$ and $f_e$, respectively. If 
\[ \bbE_{\mu}\sqpr{\dego\log \cpr{\dego}}<\infty,  
\]
then the difference functional $\commondiffJ$ defined in \eqref{def:common-diffJ} satisfies  
\begin{align}
    \commondiffJ(\mu;\nu,\xi)\geq \commondiffJ(\mu[f];\nu[f],\xi[f]).\label{eqn:monotone-discrete}
\end{align}
\end{proposition}

 The proof of this proposition,  
  which is essentially a consequence of  Corollary \ref{cor:lsc-discrete-marks}
and the contraction principle,  
 is given in Section \ref{subsec:pf-of-monotone}.  \\

\noindent 
    {\em Step 5B.}  Use the lsc   of $\diffJ$ 
    to  show that $\dlimJ$ is minorized by $\diffJ$. 

\begin{proposition}[Lower bound] \label{prop:dlimJ>diffJ-given-lsc}
    Suppose that $\diffJ^{\SB}$ (resp. $\diffJ^{\CM}$) is lsc in $\P(\T{1})$. Then $\dlimJ^{\SB}(\mu)\geq  \diffJ^{\SB}(\mu)$ (resp. $\dlimJ^{\CM}(\mu)\geq \diffJ^{\CM}(\mu)$).
\end{proposition}

    This result is proved in  Section \ref{sec:LDP-assuming-lsc}. 
   The proof strategy is as follows. 
   Whenever $\dlimJ$ is finite, roughly speaking, 
   Theorem \ref{thm:discrete-NEM}
   suggests that for every $\mu \in 
   \P(\T{1})$, 
   there exists  
    an approximating sequence $\{\mu^{(m)}\}_{m \in \N}$ on stars with discrete marks in some finite spaces 
   $(\X_{k(m)}, \Y_{k(m)})$ such that $\mu^{(m)} \rightarrow \mu$ and 
$\dlimJ(\mu)\approx \lim_{m\rightarrow \infty}\discreteJ^{[k(m)]}(\mu^{(m)})$.  To bridge the discrete and continuous rate functions, we establish a mass-spreading result (see Proposition \ref{prop:mass-spreading}) that identifies for every $m,$ a measure  $\omega^{(m)}$ on marked stars taking values in the Polish spaces $(\X, \Y)$ such that $\omega^{(m)} \rightarrow \mu$ and $\diffJ^{[k(m)]}(\mu^{(m)})=\diffJ(\omega^{(m)})$. 
We then invoke lsc of $\diffJ$ on Polish mark spaces to obtain the desired lower bound.

\begin{remark}
It should be emphasized that for general Polish spaces, one cannot choose a common partition for the  discretization that both achieves the exponential closeness required to deduce the abstract double limit form in Theorem \ref{thm:double_limit_LDP}, as well as the continuity properties required to establish lsc (see Section \ref{sec:not_nice_Polish_space} for specific counterexample). 
However,  this can be achieved for 
certain sufficiently regular Polish spaces,  including Euclidean spaces.  
As a consequence, 
the proof of the lower bound for such spaces does not require  {\em a priori} lsc of the rate function, allowing us to skip Step 5A completely. It also  no longer requires the involved mass-spreading results of Section \ref{sec:mass-spreading}, thus leading to a simpler proof of the lower bound than in Step 5, as  described in Step 5' below. 
 \end{remark}

\noindent 
    {\em Step 5'. }   A simpler proof of the lower bound 
    when the mark space is Euclidean. \\

    In Section \ref{sec:R_and_compact}, we provide a simpler proof of the lower bound $\dlimJ \geq \diffJ$ for certain Polish spaces including $\R^d$ and compact Polish spaces without needing to {\em a priori} show the lsc of $\diffJ$.  Here, we leverage the existence of a ``nice'' partition sequence such that the induced discretization operators from Theorem \ref{thm:double_limit_LDP} have the requisite continuity properties. This can be combined with the monotonicity property of the \difffunctional $\commondiffJ$ from Proposition \ref{prop:monotone} to show that the double-limit form can be reduced to a single limit form as follows:
\begin{equation*}
    \dlimJ(\mu)=\lim_{k\rightarrow \infty}\diffJ^{[k]}(\mu[k]). 
\end{equation*}
Using this single limit form and the continuity from a nice partition sequence, the lower bound can be proved without invoking the lsc of $\diffJ$ on infinite mark spaces. In fact, the lsc of $\diffJ$, and thus the lsc of $\hatcheckJ$, for such Polish spaces could then be obtained as a consequence of $\dlimJ=\diffJ$ and the fact that $\dlimJ$ is a rate function.

\subsubsection{Proof of the main LDP results given 
the key auxiliary results of Section \ref{subsec:key-result-and-outline}}

\label{subsec:pf-of-LDP-given-key-results}

We now show how 
Theorem \ref{thm:iid-er}, Theorem \ref{thm:SB-conti-LDP} and Theorem \ref{thm:CM-conti-LDP} follow from  the key results outlined in Section \ref{subsec:key-result-and-outline}. 
Let $\{L_n^{\SB}\}$ (resp. $\{L_n^{\CM}\}$) be the neighborhood empirical measures corresponding to
the marked random graph sequence 
$\SB[\gamma,\beta;\nu,\xi]$ (resp. $\CM[\mdeg;\nu,\xi]$).  Note that Theorem \ref{thm:double_limit_LDP} implies that $\{L_n^{\SB}\}$ (resp. $\{L_n^{\CM}\}$) satisfies the LDP with rate function $\dlimJ^{\SB}$ (resp. $\dlimJ^{\CM}$). Next, using Proposition \ref{prop:dlimJ<diffJ}, Proposition \ref{prop:dlimJ>diffJ-given-lsc} and Theorem \ref{thm:lsc} together in the first equality, and  Theorem \ref{thm:diff=hatcheck} in the second equality, it follows that
\begin{align*}
    \dlimJ^{\SB}=\diffJ^{\SB}=\hatcheckJ^{\SB}, 
\end{align*}
and likewise, $\dlimJ^{\CM}=\diffJ^{\CM}=\hatcheckJ^{\CM}$. 
This proves Theorem \ref{thm:SB-conti-LDP} and Theorem \ref{thm:CM-conti-LDP}. Finally, Theorem \ref{thm:iid-er} follows from Theorem \ref{thm:SB-conti-LDP} and Remark \ref{remark:SB-reduction-to-ER}.
\qed

\subsection{On a conjecture concerning an alternative candidate rate function}\label{subsec:relation-to-prior-works-and-conjectures}

We now introduce a third functional 
that, as mentioned in the introduction, has appeared as a candidate rate function in prior work.

\begin{definition}[An alternative  candidate rate function]\label{def:olddiffJ}
 Fix a mark distribution $(\nu,\xi)$ on  the Polish mark spaces $\X=(\X^i)_{i\in [q]}$ and $\Y=(\Y^{ij})_{i,j\in [q]}$.  Define the {\em alternative \diffform} 
 $\diffJ^{\mathsf{alt},\SB}$  for the $\SB[\gamma,\beta;\nu,\xi]$ model 
  by
    \begin{align}\label{eqn:SB-old-diffJ}     \diffJ^{\mathsf{alt},\SB}(\mu)\coloneqq\begin{dcases}
            \lj_{\gamma,\beta}(0)+H(\mu_o\|\eta_o)&\text{if }\k_\mu=0;\\
            \lj_{\gamma,\beta}(\beta_\mu)+H(\mu\|\rflaw)-\frac{\k_\mu}{2}H(\SBMuM\|\SBetaM{}) & \text{if }\mu\in \admiss^{\SB} (\gamma,\eta);  
            \\
            \infty &\text{otherwise,}
        \end{dcases}
    \end{align}
    where $\gamma_\mu$ and $\beta_\mu$ are given by Definition \ref{def:type-parameter-for-mu},  $\rflaw\coloneqq \rflaw[\Poi(\gamma,\beta_\mu);\nu,\xi]$, and
\begin{equation}
    \label{eqn:admiss-setSB} 
    \admiss^{\SB} (\gamma,\eta) := \{ \mu \in \Pu{\Tt{1}}:  \gamma_\mu=\gamma,\mu\ll\rflaw,\k_\mu>0, H(\SBMuM\|\SBetaM{}) < \infty \}. 
\end{equation}
    Also,  define the {\em alternative \diffform} $\diffJ^{\mathsf{alt},\CM}$ for the $\CM[\mdeg;\nu,\xi]$ model by 
     \begin{align}\label{eqn:CM-old-diffJ}
\diffJ^{\mathsf{alt},\CM}(\mu)\coloneqq\begin{dcases}
            H(\mu\|\rflaw)-\frac{\k}{2}H(\SBMuM\|\SBetaM{}) & \text{if }\mu\in \admiss^{\CM} (\alpha, \eta); \\
            \infty &\text{otherwise,}
        \end{dcases}
    \end{align}
    where $\rflaw\coloneqq \rflaw[\mdeg;\nu,\xi],$ and 
    \begin{equation}
    \label{eqn:admiss-setUG}
   \admiss^{\CM}(\alpha, \eta):=\{ \mu \in  \Pu{\Tt{1}}: \unmarked\mu=\mdeg,\mu\ll\rflaw, 
   H(\SBMuM\|\SBetaM{}) < \infty 
   \}. 
    \end{equation}
\end{definition}

\begin{remark}\label{remark:olddiff-well-defined-discrete}
Note that the finiteness condition 
on $H(\SBMuM\|\SBetaM{})$ in the definitions of 
$\admiss^{\SB}$ and $\admiss^{\CM}$ ensures that the  functionals 
$\diffJ^{\mathsf{alt},\SB}$ and $\diffJ^{\mathsf{alt},\CM}$ 
are well defined. 
   However, this condition can be omitted  when the mark spaces are finite, since in that case the absolute continuity assumption $\mu\ll\eta$ and the fact that $\SBMuM,\SBetaM{}\in \P(\X\times \Y\times \X)$ are supported on a finite state space automatically imply that $H(\SBMuM\|\SBetaM{})<\infty$. 
\end{remark}

When the mark spaces are finite and $q=1$, the result in \cite[Proposition 6.7]{RamYas23} directly implies that $\diffJ^{\mathsf{alt},\ER}$ coincides with $\hatcheckJ^{\ER}$, and $\diffJ^{\mathsf{alt},\CM}$ coincides with $\hatcheckJ^{\CM}$. When the mark spaces are finite and $q>1$, since $H(\SBMuM\|\SBetaM{})$ is again finite as discussed in Remark \ref{remark:olddiff-well-defined-discrete}, a similar computation as in  \cite[Proposition 6.7]{RamYas23} shows that $\hatcheckJ^{\SB}=\diffJ^{\mathsf{alt},\SB}$ and $\hatcheckJ^{\CM}=\diffJ^{\mathsf{alt},\CM}$.
Thus, when the mark spaces are finite,  
the rate function for the LDPs of the associated neighborhood empirical measures can also be written in the alternative difference form. 
However, we show that this equivalence no longer holds in the general case of Polish mark spaces, even when there are no edge marks present.

\begin{lemma}[Alternative \diffform is inadequate  for infinite vertex mark spaces] 
\label{lemma:blow-up-olddiff} 
Let $\X=\N$ be equipped with the discrete topology. There exist $\nu\in \P(\X)$ and $\mu \in \P(\mathcal{T}_{*,1}[\X])$ such that 
$\hatcheckJ^\ER(\mu) < \infty,$ but  
$\diffJ^{\mathsf{alt},\ER}(\mu) = \infty.$  In particular, 
both   $H(\mu \| \rflaw) = \infty$ and $H(\SBMuM \| \SBetaM{}) = \infty,$ where $\rflaw=\rflaw[\Poi(\k_\mu);\nu]$. 
\end{lemma}

The lemma, whose proof is deferred to  Appendix \ref{sec:pf-of-blow-up-olddiff}, underlines the subtleties that arise in properly identifying the  form of the rate function, including in particular its precise domain of finiteness, in the case of infinite mark spaces. The alternative \diffform $\diffJ^{\mathsf{alt}}$ suffers from redundant overcounting in both relative entropy terms, as described in Section \ref{subsec:intro-prior-work-finite-mark}. 
The correct difference form $\diffJ$ that we introduce in this work has a more controlled overcounting that prevents blow-up. Nonetheless, as a corollary of our results, we are able to show that in two special cases,  the alternative difference form is the correct rate function for the neighborhood empirical measure. The first case is in the absence of vertex marks and is proved in  Section \ref{subsec:pf-of-olddiff-no-vertex-bdd-degree}.

\begin{proposition}[Alternative difference form is correct in the absence of vertex marks]\label{prop:bgm-conjecture} Fix \\
\noindent  $q\in \N$, $\X^i=\{i\}$, $i \in [q]$, Polish edge mark spaces $\Y=(\Y^{ij})_{i,j\in [q]}$ and mark distributions  $(\nu,\xi)$. Then $\{L_n^{\SB}\}$ satisfies the LDP in $\P(\T{1})$ with rate function $\diffJ^{\mathsf{alt},\SB}:\P(\T{1})\rightarrow [0,\infty]$, defined in Definition \ref{def:olddiffJ}. Likewise, $\{L_n^{\CM}\}$ satisfies the LDP in $\P(\T{1})$ with rate function $\diffJ^{\mathsf{alt},\CM}:\P(\T{1})\rightarrow [0,\infty]$ defined in Definition \ref{eqn:CM-old-diffJ}. 
\end{proposition}

The second case, also proved in Section \ref{subsec:pf-of-olddiff-no-vertex-bdd-degree}, 
is when  the root degree 
is $\mu$-almost surely bounded. 

\begin{proposition}[Alternative difference form is correct for bounded degree distribution]\label{prop:bdd-degree-old-diff-correct}
    Fix $q\in \N$, Polish mark spaces $\X=(\X^i)_{i\in [q]}$ and $\Y=(\Y^{ij})_{i,j\in [q]}$, and mark distributions $(\nu,\xi)$. For $\mu\in \P(\Tt{1})$ such that $\mu(
    \dego\leq \dmax)=1$ for some $\dmax<\infty$, we have
    \begin{equation}
        \hatcheckJ^{\SB}(\mu)=\diffJ^{\mathsf{alt},\SB}(\mu)\quad \text{and}\quad \hatcheckJ^{\CM}(\mu)=\diffJ^{\mathsf{alt},\CM}(\mu).\label{eqn:sum=olddiff-bounded-degree}
    \end{equation}
    In particular, since the $\CM$ model defined in Section \ref{subsec:ug-unmarked} is assumed to have bounded maximum degree, $\{L_n^{\CM}\}$ satisfies the LDP in $\P(\T{1})$ with rate function $\diffJ^{\mathsf{alt},\CM}:\P(\T{1})\rightarrow [0,\infty]$, defined in Definition \ref{eqn:CM-old-diffJ}.
\end{proposition}

Proposition \ref{prop:bgm-conjecture} 
resolves the conjecture from \cite[page 17]{BorGuiMal24} on  $\SB$ models  for the case $h=1$,      
and Proposition \ref{prop:bdd-degree-old-diff-correct} 
provides a different proof of the $h=1$ result for $\CM$ graphs stated in \cite[Theorem 2.1 and Lemma 2.3]{BorGuiMal24}. 
Although the precise conjectured forms in \cite{BorGuiMal24} slightly differ  from \eqref{eqn:SB-old-diffJ} and \eqref{eqn:CM-old-diffJ} in the choice of the reference law (compare  $\rflaw[\unmarked\mu;\nu,\xi]$ in \cite{BorGuiMal24} versus $\rflaw[\Poi(\gamma,\beta_\mu);\nu,\xi]$ here), leading to an additional relative entropy term in \cite[page 17]{BorGuiMal24}, the equivalence of the two forms follows from the proofs of the propositions.  
In fact, our proofs allow for Polish edge marks,  although, as shown in Section \ref{sec:R_and_compact},  a simpler proof exists for the $\R^d$-valued edge mark case considered in \cite{BorGuiMal24}. The proof in \cite{BorGuiMal24} differs from ours in that it exploits the Euclidean structure of $\R^d$, and  thus seems not immediately  generalizable to the Polish setting.

\section{Equivalence of Two Candidate Rate Functions}\label{sec:pf-of-equiv}

After establishing some preliminaries in Sections \ref{subsec:prop-of-auxiliary-measures},   we prove the equality of sum and difference form functionals and rate functions (Theorem 
\ref{thm:diff=hatcheck})  in Section \ref{sec:pf-of-equiv-diff=hatcheck}. 
Then,  in Section \ref{subsec:a-uniform-estimate-of-the-SB-relative-entropy}, we 
prove  the uniform estimate from   Proposition 
\ref{prop:SB-relative-estimate-commondiffJ}. 
In Section \ref{subsec:pf-of-monotone}, we prove  the monotonicity property stated in 
Proposition \ref{prop:monotone}.  Finally, in Section \ref{subsec:pf-of-olddiff-no-vertex-bdd-degree}, we prove the correctness of alternative difference form stated in Propositions \ref{prop:bgm-conjecture} and \ref{prop:bdd-degree-old-diff-correct}.

\subsection{Properties of the auxiliary measures}\label{subsec:prop-of-auxiliary-measures}

Throughout this section we fix 
$\mu\in \Pu{\Tt{1}}$,  and the mark distribution $(\nu,\xi)$, and let $\Muind=\rflaw[\unmarked\mu;\nu,\xi]$  be given by  Definition \ref{def:mu-reflaw}. 
We now  
establish several key properties of the measure  $\Mustar\coloneqq \Mustar[\xi]$ 
    specified in \eqref{eqn:Mustar} of Definition \ref{def:Mustar}.

\begin{lemma}[Marginal properties of $\Mustar$]\label{lemma:Mustar-prop}
    The following two properties hold: 
    \begin{enumerate}
        \item \label{itm:Mustar-rtdeg} $\Mustarrtdeg=\Murtdeg$; 
        \item \label{itm:Mustar-SBmarginal} If $\k_\mu\in (0,\infty)$, then $\SBMustarM=\sum_{i,j\in [q]}\SBunmMuM(i,j)\cdot \cpr{\SBMu_o^{ji}\otimes \xi^{ij} \otimes \SBMu_o^{ij}}$;
    \end{enumerate}
\end{lemma}
\begin{proof} 
    Property \eqref{itm:Mustar-rtdeg} is an immediate consequence of  the definition of $\Mustar$ in \eqref{eqn:Mustar}.

    For property \eqref{itm:Mustar-SBmarginal}, fix  any measurable function $f:\X\times \Y\times \X\rightarrow \R$, and below, using Lemma \ref{lemma:SBmarginal-to-integral} 
    in the first and fourth equalities ,  disintegration in the second  equality, property \eqref{itm:Mustar-rtdeg} and also the definition \eqref{eqn:Mustar} of $\Mustar$  in the third equality, also using  the fact that the random variable inside the expectation does not depend on the leaf marks in the fourth equality  
    and finally, disintegration along with the definition of $\SBMu_o^{ij}$ in Definition \ref{def:Mustar-aux-laws} in the last equality,
    it follows that
    \begin{align}
        &\bbE_{\SBMustarM}\sqpr{f(\bfX_1,\bfY_{(1,o)},\bfY_{(o,1)},\bfX_o)}\nonumber
        \\&=\frac{1}{\k_\mu}\bbE_{\Mustar}\sqpr{\sum_{v\in N_o(\TB)}f(\bfX_v,\bfY_{(v,o)},\bfY_{(o,v)},\bfX_o)}\nonumber\\
        &=\frac{1}{\k_\mu}\bbE_{\Mustarrtdeg}\sqpr{\sum_{v\in N_o(\unmarked\TB)}\bbE_{\Mustar}\sqpr{f(\bfX_v,\bfY_{(v,o)},\bfY_{(o,v)},\bfX_o)|\bfX_o,\unmarked \TB}}\nonumber\\
        &=\frac{1}{\k_\mu}\bbE_{\Murtdeg}\sqpr{\sum_{v\in N_o(\unmarked\TB)}
        \int f\cpr{x_v,y_{(v,o)},y_{(o,v)},\bfX_o}d\SBMu_o^{\bfiota_o\bfiota_v}(x_v)d\xi^{\bfiota_v\bfiota_o}(y_{(v,o)},y_{(o,v)})}\nonumber\\
        &=\bbE_{\SBMuM}\sqpr{\int f\cpr{x_1,y_{(1,o)},y_{(o,1)},\bfX_o}d\SBMu_o^{\bfiota_o\bfiota_1}(x_1)d\xi^{\bfiota_1\bfiota_o}(y_{(1,o)},y_{(o,1)})}\nonumber\\
        &=\bbE_{\SBunmMuM}\sqpr{\int f\cpr{x_1,y_{(1,o)},y_{(o,1)},x_o}d\SBMu_o^{\bfiota_o\bfiota_1}(x_1)d\xi^{\bfiota_1\bfiota_o}(y_{(1,o)},y_{(o,1)})d\SBMu_o^{\bfiota_1\bfiota_o}(x_o)}.\nonumber
    \end{align}
    Since $f$ is an arbitrary measurable function, this proves property \eqref{itm:Mustar-SBmarginal}. 
\end{proof}

Next, we present some properties of the reference law $\rflaw$ that are an immediate consequence of its definition in Definition \ref{def:typed-reflaw}. In particular, these properties hold for the specific reference law $\Muind$ given by Definition \ref{def:mu-reflaw}.

\begin{lemma}\label{lemma:properties-of-eta}
    Fix $\mdeg\in \P(\Ttstarone)$ with $\k_\mdeg\in (0,\infty)$ and a mark distribution $(\nu,\xi)$. Set $\TB$ to be a random $\T{1}$-element with $\Law(\TB)=\rflaw=\rflaw[\mdeg;\nu,\xi]$ given by Definition \ref{def:typed-reflaw}. Then
    \begin{enumerate}
        \item \label{itm:Muind-cond-indep}$\pr{\cpr{\bfX_v,\bfY_{(v,o)},\bfY_{(o,v)}}:v\in N_o(\unmarked\TB)}$ are conditionally independent given $(\bfX_o,\unmarked\TB)$; 
        \item \label{itm:Muind-cond-law}For each $v\in N_o(\unmarked\TB)$, $\Law\cpr{\cpr{\bfX_v,\bfY_{(v,o)},\bfY_{(o,v)}}|\bfX_o,\unmarked\TB}=\nu^{\bfiota_v}\otimes \xi^{\bfiota_v\bfiota_o}$;
        \item \label{itm:Muind-SB}$\SBetaM{}=\sum_{i,j\in [q]}\overline{\mdeg}^{1,o}(i,j)\cpr{\nu^i\otimes \xi^{ij}\otimes \nu^j}.$ In particular, $\SBeta{o}^{ij}=\nu^j$ for $i,j\in [q]$.
    \end{enumerate}
\end{lemma}

We next establish several absolute continuity results, which will make repeated use of the following elementary lemma.

\begin{lemma}[{\cite[Lemma 6.2(iii)]{Vaa98}}]\label{lemma:null-RN-derivative}
    Let $\calS$ be a Polish space and fix $P,Q,R\in \P(\calS)$ such that  $P\ll R$ and $Q\ll R$. Then $P\ll Q$ if and only if
    \begin{equation}
        P\cpr{\pr{x\in \calS: \frac{dQ}{dR}(x)=0}}=0.\label{eqn:null-RN-derivative}
    \end{equation}
    In this case, we have
    \begin{equation}
        \frac{dP}{dQ}= \frac{dP}{dR} \cpr{\frac{dQ}{dR}}^{-1},\quad Q\mbox{-a.s.}.\label{eqn:form-of-RN-derivative}
    \end{equation}
\end{lemma}

\begin{lemma}[Absolute continuity properties of $\Mustar$]\label{lemma:Mustar-abs-properties}
The following two properties are satisfied: 
\begin{enumerate}
    \item \label{itm:Mustar-abs-Muind} If $\Murtdeg\ll \Muindrtdeg$, then $\Mustar\ll\Muind$; 
    \item \label{itm:Mu-Mustar-derivative}
    If $\mu\ll\Muind$, then $\mu\ll\Mustar,$ and, if  furthermore $\k_\mu\in (0,\infty)$, then for $\Mustar$-a.e. $\tau$,
    \begin{equation}
        \dfrac{d\mu}{d\Mustar}(\tau)=\dfrac{d\mu}{d\Muind}(\tau)\cpr{\dfrac{d\Murtdeg}{d\Muindrtdeg}(X_o,\unmarked\tau)\prod_{v\in N_o(\tau)}\dfrac{d\SBMu_o^{\iota_o\iota_v}}{d\nu^{\iota_v}}(X_v)}^{-1}.\nonumber
    \end{equation}
    \item \label{itm:Mu-Mustar-marginal-cond-marignal-derivatives} 
    If $\k_\mu\in (0,\infty)$ and $\mu\ll\Muind$, then, for $(X_1,Y_{(1,o)},Y_{(o,1)},X_o)\in \X^i\times \Y^{ij}\times \X^j$,
    we have
    \begin{equation}
        \dfrac{d\SBMustarMZero}{d\SBMuindMZero}\cpr{X_o,Y_{(o,1)}}=\dfrac{d\SBMu_o^{ij}}{d\nu^j}(X_o)\quad \text{and}\quad \dfrac{d\SBMustarMOneGivenZero}{d\SBMuindMOneGivenZero}\cpr{X_1,Y_{(1,o)}|Y_{(o,1)},X_o}=\dfrac{d\SBMu_o^{ji}}{d\nu^i}(X_1).\nonumber
    \end{equation}
\end{enumerate}
\end{lemma}

The proof is lengthy but essentially follows from the definitions of $\Mustar$ and $\Muind$, their properties in Lemma \ref{lemma:Mustar-prop} and Lemma \ref{lemma:properties-of-eta}, respectively, the basic Lemma \ref{lemma:null-RN-derivative} and  elementary  manipulations.   We relegate the proof to Appendix \ref{subsec:pf-of-Mustar-abs-properties}. We now establish additional  properties.

\begin{lemma}\label{lemma:abs-conti-rate-function}
     If      $\commondiffJ(\mu;\nu,\xi)<\infty$, then $\mu\ll \Muind$.  
\end{lemma} 

\begin{proof} Suppose $\commondiffJ(\mu;\nu,\xi)<\infty$, and also $\k_\mu=0$. Then  the definition of     $\commondiffJ$ implies that 
    \begin{align*}
      H(\mu_o\|\Muindrt) =   \commondiffJ(\mu;\nu,\xi) < \infty, 
    \end{align*}
    and hence, that $\mu_o \ll \eta_o^\mu$. 
     Since $\mu$ (and hence $\Muind$) are supported on $\{\tau\in \T{1}:\deg_\tau(o)=0\}$, $(\mu_o,\Muindrt)$ can be identified with $(\mu,\Muind)$ by viewing $\tau\in \T{1}$ with $\deg_\tau(o)=0$ as an element in $\X$. Therefore, it follows that   $\mu=\mu_o\ll\Muindrt=\Muind$.

    Next, suppose that $\commondiffJ(\mu;\nu,\xi)<\infty$ and $\k_\mu\neq 0$.  Then, by the definition of $\commondiffJ$, we have $\mu\in \Pu{\Tt{1}}$, $\k_\mu\in (0,\infty)$, and all three relative entropy terms in \eqref{eqn:common-diffJ} are finite. Consequently,  $\Murtdeg\ll\Muindrtdeg$, $\SBMuM\ll\SBMustarM$ and $\mu\ll\Mustar$. Together with Lemma \ref{lemma:Mustar-abs-properties}\eqref{itm:Mustar-abs-Muind} , it follows that 
    $\mu\ll\Mustar\ll\Muind$.  This completes the proof of the lemma. 
\end{proof} 

\begin{lemma} 
    \label{lemma:abscont-checkhat}
    Fix  a reference law $\rflaw$ $\in \P(\Tt{1})$ with $\k_{\rflaw}>0$. If $\k_\mu\in (0,\infty)$ and  $\mu \ll\rflaw,$
    then $\mu \ll \MuP[\rflaw]$ and $\mu \ll \MuCP[\rflaw],$ where $\MuP[\rflaw]$ and $\MuCP[\rflaw]$ are  defined in \eqref{eqn:MuP} and \eqref{eqn:MuCP}, respectively. 
    \end{lemma}
\begin{proof}

In light of Lemma \ref{lemma:null-RN-derivative}, \eqref{eqn:MuP} and \eqref{eqn:MuCP}, showing $\mu\ll\MuP[\rflaw]$ and $\mu\ll\MuCP[\rflaw]$ is equivalent to showing that
\begin{equation}\label{eqn:null-derivative-Mu-MuP}
    \mu\cpr{\pr{\tau=(\tau,X,Y)\in \T{1}: \prod_{v\in N_o(\tau)}\dfrac{d\SBMuMZero}{d\SBetaMZero{}}(X_v,Y_{(v,o)})=0}}=0
\end{equation}
and
\begin{equation}\label{eqn:null-derivative-Mu-MuCP}
    \mu\cpr{\pr{\tau=(\tau,X,Y)\in \T{1}: \prod_{v\in N_o(\tau)}\dfrac{d\SBMuMOneGivenZero}{d\SBetaMOneGivenZero{}}(X_v,Y_{(v,o)}|X_o,Y_{(o,v)})=0}}=0.
\end{equation}
Note that in both events, $\deg_o(\tau)\geq 1$, otherwise null products would be $1$ by convention. Therefore, using the 
bound $1\leq \deg_o(\tau)$ and  Definition \ref{eqn:SBMu} of $\SBMu$   in the first line, the admissibility of $\mu$ and $\rflaw$ in the second line,  the fact that $\SBMu \ll\SBeta{}$ in the third line, and chain rule of Radon-Nikodym derivative for $d\SBMu/d\SBeta{}$  in the last line,  we obtain 
\begin{align*}
    \mu\cpr{\pr{\tau: \prod_{v\in N_o(\tau)}\dfrac{d\SBMuMZero}{d\SBetaMZero{}}(X_v,Y_{(v,o)})=0}}&\leq \k_\mu\cdot \SBMu\cpr{\pr{\tau: \prod_{v\in N_o(\tau)}\dfrac{d\SBMuMZero}{d\SBetaMZero{}}(X_v,Y_{(v,o)})=0}}\\
    &= \k_\mu\cdot \SBMu\cpr{\pr{\tau: \prod_{v\in N_o(\tau)}\dfrac{d\SBMuMOne}{d\SBetaMOne{}}(X_v,Y_{(v,o)})=0}}\\
    & = \k_\mu\cdot 
    \mathbb{E}_{\SBeta{}} \left[ \frac{ d \SBMu}{d \SBeta{}} (\tau, (X,Y))
    \prod_{v\in N_o(\tau)}
    \indf_{\{\frac{ d \SBMuMOne}{d \SBetaMOne{}} (X_v, Y_{(v,o)}) = 0 \}}\right] \\
    &=0,
\end{align*}
which proves \eqref{eqn:null-derivative-Mu-MuP}. Likewise,  an exactly analogous argument can be  used to show  that 
\begin{align*}
    &\mu\cpr{\pr{\tau: \prod_{v\in N_o(\tau)}\dfrac{d\SBMuMOneGivenZero}{d\SBetaMOneGivenZero{}}(X_v,Y_{(v,o)}|X_o,Y_{(o,v)})=0}}\\
    &\qquad\leq \k_\mu\cdot \SBMu\cpr{\pr{\tau: \prod_{v\in N_o(\tau)}\dfrac{d\SBMuMOneGivenZero}{d\SBetaMOneGivenZero{}}(X_v,Y_{(v,o)}|X_o,Y_{(o,v)})=0}}=0,
\end{align*}
which proves \eqref{eqn:null-derivative-Mu-MuCP}.

\end{proof}

\begin{lemma}\label{lemma:hatcheck-ref-vs-true}
  If $\k_{\mu}\in (0,\infty)$,  $\gamma_\mu=\gamma$, the vertex type parameter defined in \eqref{beta:gamma}, and   $\mu\ll\Muind=\rflaw[\unmarked\mu;\nu,\xi]$, then we have
    \begin{align*}
        H(\mu\|\MuP[\rflaw[\Poi(\gamma,\beta_{\mu});\nu,\xi]])&=H(\mu\|\MuP[\Muind])+H(\unmarked\mu\|\Poi(\gamma,\beta_\mu))\\
        H(\mu\|\MuCP[\rflaw[\Poi(\gamma,\beta_{\mu});\nu,\xi]])&=H(\mu\|\MuCP[\Muind])+H(\unmarked\mu\|\Poi(\gamma,\beta_\mu)).
    \end{align*}
    In particular, this implies that
    \begin{align}
        \commonhatcheckJ(\mu;\rflaw[\Poi(\gamma,\beta_\mu);\nu,\xi])=H(\unmarked\mu\|\Poi(\gamma,\beta_\mu))+\commonhatcheckJ(\mu;\Muind),\label{eqn:common-SB-poisson-decomp}
    \end{align}
    where $\commonhatcheckJ$ is the \sumfunctional defined in \eqref{eqn:common-hatcheckJ}.
\end{lemma}

The proof of this lemma is straightforward and hence, relegated to Appendix \ref{subsec:pf-hatcheck-ref-vs-true}.

\begin{remark}
    The two relative entropy identities in Lemma \ref{lemma:hatcheck-ref-vs-true} should be viewed as a specific version of the ``chain-rule'' for  relative entropy. Recalling that $\Muind = \rflaw[\unmarked\mu;\nu,\xi]$, they essentially show that one has to pay a cost of $H(\unmarked\mu\|\Poi(\gamma,\beta_\mu))$ to switch the typed star marginal of the reference law $\rflaw$ in $\MuP[\rflaw]$ and $\MuCP[\rflaw]$ from $\Poi(\gamma,\beta_\mu)$ to $\unmarked\mu$. The same is true of the sum functional, as captured by  \eqref{eqn:common-SB-poisson-decomp}.
\end{remark}

Finally, we introduce a useful intermediate auxiliary measure whose existence and properties are given in the lemma below. 

\begin{lemma}\label{lemma:existence-of-optiMu}
    Fix a mark distribution $(\nu,\xi)$. For any $\mu\in \Pu{\Tt{1}}$ 
    such that $\k_\mu\in (0,\infty)$ and $\mu\ll \Mustar\coloneqq \Mustar[\xi]$, there exists  $\optiMu\in \P(\T{1})$ such that $\mu\ll\optiMu$ and
    \begin{align}
        \dfrac{d\mu}{d\Mustar}(\tau)=\dfrac{d\mu}{d\optiMu}(\tau)\prod_{v\in N_o(\tau)}\dfrac{d\SBMuM}{d\SBMustarM}(X_v,Y_{(v,o)},Y_{(o,v)},X_o),\quad \text{for }\Mustar\mbox{-a.e.} \quad \tau.\label{eqn:pf-Mu-optiMu-derivative}
    \end{align}
\end{lemma}

We relegate the proof of this lemma to Appendix \ref{subsec:pf-existence-of-optiMu}.

\subsection{Proof of Theorem \ref{thm:diff=hatcheck}}\label{sec:pf-of-equiv-diff=hatcheck}
    Note that \eqref{eqn:diff=hatcheck} follows from \eqref{eqn:common-diff=hatcheck} and Lemma \ref{lemma:hatcheck-ref-vs-true}. We now show \eqref{eqn:common-diff=hatcheck}. Since the finiteness of $\commonhatcheckJ(\mu;\Muind)$ and $\commondiffJ(\mu;\nu,\xi)$, as well as their corresponding relative entropy terms, are at the core of showing \eqref{eqn:common-diff=hatcheck}, our strategy is to first combine the relative entropies into one large expectation (whenever possible), then manipulate the random variables inside this expectation, and only split them into multiple expectations when the finiteness of each term is guaranteed. 

    Before we start, note that by Definition \ref{def:common-hatcheckJ} and  Definition \ref{def:common-diffJ}, if $\k_\mu=0$, then  
    \begin{equation*}
        \commonhatcheckJ(\mu;\Muind)=H(\mu_o\|\Muindrt)=\commondiffJ(\mu;\nu,\xi).
    \end{equation*}
    and if $\k_\mu=\infty$, then 
    \begin{equation*}
        \commonhatcheckJ(\mu;\Muind)=\infty=\commondiffJ(\mu;\nu,\xi).
    \end{equation*}

    Next, suppose  $\k_\mu\in (0,\infty)$.
We first expand the relative entropy terms in $\commonhatcheckJ$ under the assumption that
    \begin{equation}
\label{eqn:tempass}
    \mu\ll\Muind 
    \quad \mbox{ and } \quad \mu\in \Pu{\Tt{1}}.
    \end{equation}
    In this case, Lemma \ref{lemma:abscont-checkhat} implies that $\mu\ll\MuCP[\Muind]$ and $\mu\ll\MuP[\Muind]$. Moreover, \eqref{eqn:tempass} and Lemma \ref{lemma:Mustar-abs-properties}\eqref{itm:Mu-Mustar-marginal-cond-marignal-derivatives} imply that $\mu\ll\Mustar$, which by \eqref{eqn:SBMu} then implies that $\SBMu\ll\overline{(\Mustar)}$, and hence, that 
    \begin{equation}
        \SBMuM\ll\SBMustarM.\label{eqn:pf-SBMuM-abs-SBMustarM}
    \end{equation}
    Therefore, using     the chain rule for Radon-Nikodym derivatives and \eqref{eqn:typed-MuCP} in the second line, Lemma \ref{lemma:Mustar-abs-properties}\eqref{itm:Mu-Mustar-derivative} in the third line, Lemma \ref{lemma:Mustar-abs-properties}\eqref{itm:Mu-Mustar-marginal-cond-marignal-derivatives} in the fourth line
    and \eqref{eqn:pf-SBMuM-abs-SBMustarM} in the last line, it follows that
    \begin{align}
        &\log \frac{d\mu}{d\MuCP[\Muind]}(\tau)\nonumber\\
        &=\log \frac{d\mu}{d\Muind}(\tau)-\sum_{v\in N_o(\tau)}\log \dfrac{d\SBMuMOneGivenZero}{d\SBMuindMOneGivenZero}(X_v,Y_{(v,o)}|Y_{(o,v)},X_o)\nonumber\\
        &=\log \dfrac{d\mu}{d\Mustar}(\tau)+\log \dfrac{d\Murtdeg}{d\Muindrtdeg}(X_o,\unmarked\tau)-\sum_{v\in N_o(\tau)}\cpr{\log \dfrac{d\SBMuMOneGivenZero}{d\SBMuindMOneGivenZero}(X_v,Y_{(v,o)}|Y_{(o,v)},X_o)-\log\dfrac{d\SBMu_o^{\iota_o\iota_v}}{d\nu^{\iota_v}}(X_v)}\nonumber\\
        &=\log \dfrac{d\mu}{d\Mustar}(\tau)+\log \dfrac{d\Murtdeg}{d\Muindrtdeg}(X_o,\unmarked\tau)\nonumber\\
        &\qquad -\sum_{v\in N_o(\tau)}\cpr{\log \dfrac{d\SBMuMOneGivenZero}{d\SBMuindMOneGivenZero}(X_v,Y_{(v,o)}|Y_{(o,v)},X_o)-\log\dfrac{d\SBMustarMOneGivenZero}{d\SBMuindMOneGivenZero}(X_v,Y_{(v,o)}|Y_{(o,v)},X_o)}\nonumber\\
        &=\log \dfrac{d\mu}{d\Mustar}(\tau)+\log \dfrac{d\Murtdeg}{d\Muindrtdeg}(X_o,\unmarked\tau)-\sum_{v\in N_o(\tau)}\log \dfrac{d\SBMuMOneGivenZero}{d\SBMustarMOneGivenZero}(X_v,Y_{(v,o)}|Y_{(o,v)},X_o),\nonumber
    \end{align}
    which implies that
    \begin{equation}
        H(\mu\|\MuCP[\Muind])=\bbE_{\mu}\sqpr{\log \dfrac{d\mu}{d\Mustar}(\TB)+\log \dfrac{d\Murtdeg}{d\Muindrtdeg}(\bfX_o,\unmarked\TB)-\sum_{v\in N_o(\TB)}\log \dfrac{d\SBMuMOneGivenZero}{d\SBMustarMOneGivenZero}(\bfX_v,\bfY_{(v,o)}|\bfY_{(o,v)},\bfX_o)}.\label{eqn:decomposition-mu-MuCP}
    \end{equation}

    Likewise, using the fact that $\mu\ll\MuP[\Muind]$,  the chain rule for  Radon-Nikodym derivatives 
    and \eqref{eqn:typed-MuP} 
    in the second line, Lemma \ref{lemma:Mustar-abs-properties}\eqref{itm:Mu-Mustar-derivative} in the third line, Lemma \ref{lemma:Mustar-abs-properties}\eqref{itm:Mu-Mustar-marginal-cond-marignal-derivatives} 
    in the fourth line,
    and \eqref{eqn:pf-SBMuM-abs-SBMustarM} and the chain rule for Radon-Nikodym derivatives in the last line, 
    it follows that
    \begin{align}
        &\frac{d\mu}{d\MuP[\Muind]}(\tau)\nonumber\\
        &=\log \frac{d\mu}{d\Muind}(\tau)-\sum_{v\in N_o(\tau)}\log \dfrac{d\SBMuMZero}{d\SBMuindMZero}(X_v,Y_{(v,o)})\nonumber\\
        &=\log \dfrac{d\mu}{d\Mustar}(\tau)+\log \dfrac{d\Murtdeg}{d\Muindrtdeg}(X_o,\unmarked\tau)-\sum_{v\in N_o(\tau)}\cpr{\log \dfrac{d\SBMuMZero}{d\SBMuindMZero}(X_v,Y_{(v,o)})-\log\dfrac{d\SBMu_o^{\iota_o\iota_v}}{d\nu^{\iota_v}}(X_v)}\nonumber\\
        &=\log \dfrac{d\mu}{d\Mustar}(\tau)+\log \dfrac{d\Murtdeg}{d\Muindrtdeg}(X_o,\unmarked\tau)-\sum_{v\in N_o(\tau)}\cpr{\log \dfrac{d\SBMuMZero}{d\SBMuindMZero}(X_v,Y_{(v,o)})-\log\dfrac{d\SBMustarMZero}{d\SBMuindMZero}(X_v,Y_{(v,o)})}\nonumber\\
        &=\log \dfrac{d\mu}{d\Mustar}(\tau)+\log \dfrac{d\Murtdeg}{d\Muindrtdeg}(X_o,\unmarked\tau)-\sum_{v\in N_o(\tau)}\log \dfrac{d\SBMuMZero}{d\SBMustarMZero}(X_v,Y_{(v,o)})\nonumber.
    \end{align}
    Together with the assumption that $\mu\in \Pu{\Tt{1}}$, we obtain
    \begin{equation}
        H(\mu\|\MuP[\Muind])=\bbE_{\mu}\sqpr{\log \dfrac{d\mu}{d\Mustar}(\TB)+\log \dfrac{d\Murtdeg}{d\Muindrtdeg}(\bfX_o,\unmarked\TB)-\sum_{v\in N_o(\TB)}\log \dfrac{d\SBMuMZero}{d\SBMustarMZero}(\bfX_o,\bfY_{(o,v)})}.\label{eqn:decomposition-mu-MuP}
    \end{equation}

    Combining \eqref{eqn:common-hatcheckJ}, \eqref{eqn:decomposition-mu-MuCP} and \eqref{eqn:decomposition-mu-MuP}, the chain rule for Radon-Nikodym derivatives then implies that whenever \eqref{eqn:tempass} holds we have
    \begin{align}
       &\commonhatcheckJ(\mu; \Muind)\nonumber\\  &=  \frac{1}{2}H(\mu\|\MuCP[\Muind])+\frac{1}{2}H(\mu\|\MuP[\Muind])\nonumber\\
        &=\bbE_{\mu}\sqpr{\log \dfrac{d\mu}{d\Mustar}(\TB)+\log \dfrac{d\Murtdeg}{d\Muindrtdeg}(\bfX_o,\unmarked\TB)-\frac{1}{2}\sum_{v\in N_o(\TB)}\cpr{\log \dfrac{d\SBMuM}{d\SBMustarM}(\bfX_v,\bfY_{(v,o)},\bfY_{(o,v)},\bfX_o)}}.\label{eqn:decomposition-hatcheck}
    \end{align}

    We now show that if $\commondiffJ(\mu;\nu,\xi)<\infty$  and $\k_\mu\in (0,\infty)$, then \eqref{eqn:common-diff=hatcheck} holds. Indeed, by the expression \eqref{eqn:common-diffJ} for $\commondiffJ(\mu; \nu, \xi)$, it follows that  $\mu\in \Pu{\Tt{1}}$ and
    \begin{equation*}
        H(\Murtdeg\|\Muindrtdeg)<\infty,\quad H(\mu\|\Mustar)<\infty\quad \text{and}\quad H(\SBMuM\|\SBMustarM)<\infty,
    \end{equation*}
    which in turn implies that each of the three 
    terms inside the expectation in \eqref{eqn:decomposition-hatcheck} is integrable. 
    Moreover, Lemma \ref{lemma:abs-conti-rate-function} implies $\mu\ll\Muind$. Thus \eqref{eqn:tempass} holds and so \eqref{eqn:decomposition-hatcheck} 
    is valid. Expanding the right-hand side of \eqref{eqn:decomposition-hatcheck} using linearity of expectations,  
    we see it is equal to  
    $\commondiffJ(\mu;\nu,\xi)$, thus yielding \eqref{eqn:common-diff=hatcheck}.

    Now, suppose that $\commonhatcheckJ(\mu;\Muind)<\infty$ and $\k_\mu\in (0,\infty)$. Then \eqref{eqn:tempass} holds by the definition of $\commonhatcheckJ(\mu; \Muind)$ in \eqref{eqn:common-hatcheckJ}.  Hence, \eqref{eqn:decomposition-hatcheck} is again valid. Moreover, Lemma \ref{lemma:Mustar-abs-properties}\eqref{itm:Mu-Mustar-derivative} implies that $\mu\ll\Mustar$. Therefore, \eqref{eqn:decomposition-hatcheck} and \eqref{eqn:pf-Mu-optiMu-derivative} of Lemma \ref{lemma:existence-of-optiMu} imply that 
    \begin{align}
        &\commonhatcheckJ(\mu;\Muind)\nonumber\\
        &=\frac{1}{2}H(\mu\|\MuCP[\Muind])+\frac{1}{2}H(\mu\|\MuP[\Muind])\nonumber\\
        &=\bbE_{\mu}\sqpr{\log \dfrac{d\mu}{d\optiMu}(\TB)+\log \dfrac{d\Murtdeg}{d\Muindrtdeg}(\bfX_o,\unmarked\TB)+\frac{1}{2}\sum_{v\in N_o(\TB)}\cpr{\log \dfrac{d\SBMuM}{d\SBMustarM}(\bfX_v,\bfY_{(v,o)},\bfY_{(o,v)},\bfX_o)}}\nonumber.
    \end{align}
    Moreover,  the integral (with respect to $\mu$) of each term inside  the expectation of the above display  can be represented as a relative entropy functional (invoking Lemma \ref{lemma:SBmarginal-to-integral} for the third term), which is well defined and takes values in $[0,\infty]$. Therefore, by linearity of expectations  (see \cite[Proposition 5.26]{Kna05}),  the above display reduces to
    \begin{align}
        \commonhatcheckJ(\mu;\Muind)=H(\mu\|\optiMu)+H(\Murtdeg\|\Muindrtdeg)+\frac{\k_\mu}{2}H(\SBMuM\|\SBMustarM).\label{eqn:uniform-estimate-commondiffJ}
    \end{align}
   Since   $\commonhatcheckJ(\mu;\Muind) < \infty$,  this implies  $H(\SBMuM\|\SBMustarM) < \infty$, and hence, the last term inside the expectation in \eqref{eqn:decomposition-hatcheck} is $\mu$-integrable. 
   Thus, we can expand the right-hand side of \eqref{eqn:decomposition-hatcheck} by linearity of expectations, and  recall the expression \eqref{eqn:common-diffJ} for $\commondiffJ(\mu;\nu,\xi)$, to conclude that 
    \begin{align*}
        \commonhatcheckJ(\mu;\Muind)&=H(\mu\|\Mustar)+H(\Murtdeg\|\Muindrtdeg)-\frac{\k_\mu}{2}H(\SBMuM\|\SBMustarM)\nonumber\\
        &=\commondiffJ(\mu;\nu,\xi).
    \end{align*}

This completes the proof. \qed

\subsection{A uniform estimate of the size-biased relative entropy}\label{subsec:a-uniform-estimate-of-the-SB-relative-entropy}
In this section, we prove Proposition \ref{prop:SB-relative-estimate-commondiffJ}, which is an important by-product of the proof of Theorem \ref{thm:diff=hatcheck} in Section \ref{sec:pf-of-equiv-diff=hatcheck}.

\begin{proof}[Proof of Proposition \ref{prop:SB-relative-estimate-commondiffJ}]
    We may assume without loss of generality that $\commondiffJ(\mu;\nu,\xi)<\infty$, which by \eqref{eqn:common-diffJ} implies that $\mu\in \Pu{\Tt{1}}$ and
    \begin{equation}
        H(\Murtdeg\|\Muindrtdeg)<\infty,\quad H(\SBMuM\|\SBMustarM)<\infty\quad\text{and}\quad H(\mu\|\Mustar)<\infty,\label{eqn:pf-uniform-estimate-finite-relative-entropies}
    \end{equation}
    which then implies $\SBMuM\ll\SBMustarM$ and $\mu \ll \mu^*.$

    Using first the finiteness of relative entropies in \eqref{eqn:pf-uniform-estimate-finite-relative-entropies} and Lemma \ref{lemma:SBmarginal-to-integral}, next \eqref{eqn:pf-Mu-optiMu-derivative} of Lemma \ref{lemma:existence-of-optiMu} along with the relation  $\mu\ll\Mustar$,    it follows that
    \begin{align*}
        H(\mu\|\Mustar)-\k_\mu H(\SBMuM\|\SBMustarM)&=\bbE_\mu\sqpr{\log\dfrac{d\mu}{d\Mustar}(\TB)-\sum_{v\in N_o(\TB)}\log\frac{d\SBMuM}{d\SBMustarM}(\bfX_v,\bfY_{(v,o)},\bfY_{(o,v)},\bfX_o) }\\
        &=\bbE_\mu\sqpr{\log \dfrac{d\mu}{d\optiMu}(\TB)}\\
        &=H(\mu\|\optiMu), 
    \end{align*}
    which is clearly nonnegative. 
    Together with the definition of $\commondiffJ(\mu;\nu,\xi)$ in \eqref{eqn:common-diffJ}, we conclude that \eqref{eqn:SB-relative-estimate-commondiffJ} holds. 
\end{proof}

\subsection{Proof of Proposition \ref{prop:monotone}}\label{subsec:pf-of-monotone}
If $\k_\mu = \infty,$ then  by \eqref{eqn:common-diffJ},  $\commondiffJ(\mu;\nu,\xi) = \infty$, and so the inequality \eqref{eqn:monotone-discrete} holds trivially. 
Next, consider the case when $\k_\mu=0$. In this case, by the expression for $\commondiffJ$ in Definition 
\ref{def:common-diffJ}, the data-processing inequality for relative entropy and the definition of induced measures, it follows that 
   \begin{equation*}
       \commondiffJ(\mu;\nu,\xi)=H(\mu_o\|\Muindrt)\geq H(\mu_o[f]\|\Muindrt[f])=H(\mu[f]_o\|\rflaw[\unmarked\mu;\nu[f],\xi[f]]_o)=\commondiffJ(\mu[f];\nu[f],\xi[f]),
   \end{equation*}
   which gives \eqref{eqn:monotone-discrete}. 
   
   It only remains to consider the case $\k_\mu\in (0,\infty)$. 
   In this case, we may assume that $\mu\in \Pu{\Tt{1}}$, since otherwise \eqref{eqn:monotone-discrete} holds trivially. We start by establishing a corresponding monotonicity property for the difference form rate function $\diffJ^{\SB}$. Fix any type parameters $\gamma$ and $\beta$. Consider the neighborhood empirical measures $\{L_n^{\SB}\}$ of the $\SB[\gamma,\beta;\nu,\xi]$ random graph model, and the corresponding measures $\{L_n^{\SB}[f]\}$ induced by $f$. Since the map $f$ is type-preserving, $\{L_n^{\SB}[f]\}$ are actually the neighborhood empirical measures of the $\SB[\gamma,\beta;\nu[f],\xi[f]]$ random graph model. Since both models have marks in finite spaces, by Corollary \ref{cor:lsc-discrete-marks}, $\{L_n^{\SB}\}$ and $\{L_n^{\SB}[f]\}$ both satisfy the LDP with rate functions given in the difference form, denoted by $\diffJ^{\SB}$ and $\diffJ^{\SB,[f]}$, respectively.  Since the map $\P(\T{1})\ni\theta\mapsto \theta[f]$ is continuous, the contraction principle (see \cite[Theorem 4.2.1]{DemZei10}) implies that for any $\theta'\in \P(\Tstarone[\X';\Y'])$,
   \begin{align*}
       \diffJ^{\SB,[f]}(\theta')=\inf\pr{\diffJ^{\SB}(\theta):\theta \in \P(\T{1})\text{ and }\theta[f]=\theta'},
   \end{align*}
   which then implies that $\diffJ^{\SB}(\theta)\geq \diffJ^{\SB,[f]}(\theta[f])$, for any $\theta\in \P(\T{1})$.
   In particular, we have
   \begin{equation}
       \diffJ^{\SB}(\mu)\geq \diffJ^{\SB,[f]}(\mu[f]).\label{eqn:monotone-ER-rate-function}
   \end{equation}

  For the rest of the proof, we fix $\gamma=\gamma_\mu$ and $\beta=\beta_\mu$. Then $\lj_{\gamma,\beta}(\beta_\mu)=0$. We claim (and justify below)  the assumption that $\bbE_{\mu}[\dego\log(\dego)]<\infty$ implies that the degree-deviation term $H\cpr{\unmarked\mu\|\Poi\cpr{\gamma,\beta}}$ is finite. Indeed,
the chain rule for relative entropy and the definition of $\Poi(\gamma,\beta)$ imply that
   \begin{align*}
       H\cpr{\unmarked\mu\|\Poi\cpr{\gamma,\beta}}&=\sum_{i\in [q]}\gamma^i H\cpr{\unmarked\mu(\cdot|\iota_o=i)\| \Poi\cpr{\gamma,\beta}(\cdot|\iota_o=i)} \\
       &=  \sum_{i\in [q]}\gamma^i\sum_{j\in [q]} H\cpr{d^{\unmarked\mu}_{j|i}\big\| \Poi\cpr{\gamma^j \beta^{ij}}}, 
       \end{align*} 
where  $d^{\unmarked\mu}_{j|i}$  denotes the distribution of the number of leaves with type $j$ under the conditional law $\unmarked\mu(\cdot|\iota_o=i)$. 
Next,  using the standard estimate  $H(\mdeg\|\Poi(\k))\leq \k-\k\log\k+\bbE_{\mdeg}[\dego\log\dego]$ for any $\mdeg\in \P(\N)$ with mean $\k$, 
and upper bounding $d^{\unmarked\mu}_{j|i}$ with  the degree distribution under $\unmarked\mu(\cdot|\iota_o=i)$, we see that there exists a function $C_1:  [0,\infty)^q \times [0,\infty)^{q\times q} \to \R$ such that 
   \begin{align*}
   \sum_{i,j\in [q]}\gamma^iH\cpr{d^{\unmarked\mu}_{j|i}\big\| \Poi\cpr{\gamma^j \beta^{ij}}} 
       &\leq \sum_{i,j\in [q]}\gamma^i \cpr{\gamma^j\beta^{ij}-\gamma^j\beta^{ij}\log\cpr{\gamma^j\beta^{ij}}+\bbE_{d^{\unmarked\mu}_{j|i}}[\dego\log\dego]}\\
       &\leq C_1(\gamma,\beta)+q\bbE_{\unmarked\mu}[\dego\log \dego]. 
   \end{align*}
When combined, the last two displays show that $H\cpr{\unmarked\mu\|\Poi\cpr{\gamma,\beta}}$ is finite.

Next, using first the finiteness of each term in the expression \eqref{eqn:SB-diffJ} for  $\diffJ^{\SB}(\mu)$, then \eqref{eqn:monotone-ER-rate-function} and lastly, the fact that $\unmarked{\mu[f]}=\unmarked{\mu}$ and the definition of $\diffJ^{\SB,[f]}$ with the fact that $\unmarked{\mu[f]}=\unmarked\mu$, it follows that
   \begin{align*}
       \commondiffJ(\mu;\nu,\xi)&=\diffJ^{\SB}(\mu)-H(\unmarked\mu\|\Poi(\gamma,\beta))\\
       &\geq \diffJ^{\SB,[f]}(\mu[f])-H(\unmarked\mu\|\Poi(\gamma,\beta))\\
       &=\commondiffJ(\mu[f];\nu[f],\xi[f]), 
   \end{align*}
    which is the desired result. 
\qed

\subsection{Proofs of the alternative difference form with no vertex mark or bounded degree}\label{subsec:pf-of-olddiff-no-vertex-bdd-degree}

In this section, we take our main results, 
Theorem  \ref{thm:SB-conti-LDP} and  Theorem \ref{thm:CM-conti-LDP}), as given,  and show 
that the alternative difference form gives the correct description when either there are no vertex marks, or the degree distribution has bounded support. Note that there are no cyclic argument since Propositions \ref{prop:bgm-conjecture} and \ref{prop:bdd-degree-old-diff-correct} are not used in the proof of our main results. We start with the case of  no vertex marks. 

\begin{proof}[Proof of Proposition \ref{prop:bgm-conjecture}]
 Theorem  \ref{thm:SB-conti-LDP} (resp. Theorem \ref{thm:CM-conti-LDP}),   $\{L^{\SB}_n\}$ (resp. $\{L^{\CM}_n\}$) satisfies an LDP with rate function $\hatcheckJ^{\SB}$ (resp. $\hatcheckJ^{\CM}$). 
Therefore, in  view of the identity $\hatcheckJ^{\SB}=\diffJ^{\SB}$ (resp. $\hatcheckJ^{\CM}=\diffJ^{\CM}$) proved in Theorem \ref{thm:diff=hatcheck}, it suffices to show that 
$\diffJ^{\mathsf{alt},\SB}  = \diffJ^{\SB}$ (resp. $\diffJ^{\mathsf{alt},\CM}  = \diffJ^{\CM}$). 
Now,  by Definition \ref{def:Mustar}, since there are no vertex marks, it follows that 
\begin{equation}
    \Mustar[\xi]=\rflaw[\unmarked\mu;\xi]=\Muind\quad \text{and}\quad \SBMustarM=\SBMuindM.\label{eqn:no-vertex}
\end{equation}  

We now show $\diffJ^{\mathsf{alt},\SB}(\mu)=\diffJ^{\SB}(\mu)$. We may assume that $\gamma_\mu=\gamma$, otherwise both quantities are infinite. Let $\rflaw=\rflaw[\Poi(\gamma,\beta_\mu);\xi]$. If $\k_\mu=0$, then
\begin{equation*}
    \diffJ^{\mathsf{alt},\SB}(\mu)=\lj_{\gamma,\beta}(0)+H(\mu_o\|\eta_o)=\lj_{\gamma,\beta}(0)+H(\mu_o\|\Muindrt)=\diffJ^{\SB}(\mu).
\end{equation*}
If $\k_\mu>0$, using the chain rule of relative entropy in the first line, the fact that $\rflaw(\cdot|\unmarked\tau)=\Muind(\cdot|\unmarked\tau)$ for any $\unmarked\tau\in \Tt{1}$ in the second line, and \eqref{eqn:no-vertex} in the last line, it follows that
\begin{align*}
    H(\mu\|\rflaw)&=H(\unmarked\mu\|\Poi(\gamma,\beta_\mu))+\Exp_{\unmarked{\mu}} \sqpr{H(\mu(\cdot \mid \unmarked\TB) \| \rflaw(\cdot \mid \unmarked\TB)}\\
    &=H(\unmarked\mu\|\Poi(\gamma,\beta_\mu))+H(\mu\|\Muind)\\
    &=H(\unmarked\mu\|\Poi(\gamma,\beta_\mu))+H(\mu\|\Mustar).
\end{align*}
Moreover, Lemma \ref{lemma:Mustar-prop}\eqref{itm:Mustar-SBmarginal} and \eqref{eqn:no-vertex} imply that $\SBMustarM=\SBetaM{}$. 
Substituting this and the above display into the definition of $\diffJ^{\mathsf{alt},\SB}$ in \eqref{eqn:SB-old-diffJ}, and comparing the resulting form with the definition of $\diffJ^{\SB}$ in \eqref{eqn:SB-diffJ}, we obtain  $\diffJ^{\mathsf{alt},\SB}(\mu)=\diffJ^{\SB}(\mu)$.

Next, we show $\diffJ^{\mathsf{alt},\CM}(\mu) = \diffJ^{\CM}(\mu)$. We may assume that $\unmarked\mu=\mdeg$, otherwise both quantities are infinite. Let $\rflaw=\rflaw[\mdeg;\nu,\xi]$, then $\rflaw=\Muind.$ Together with \eqref{eqn:no-vertex}, we have $\Mustar=\rflaw$ and $\SBMustarM=\SBetaM{}$. Substituting this into the definition of $\diffJ^{\mathsf{alt},\CM}$ in \eqref{eqn:CM-old-diffJ}, and comparing the resulting form with the definition of $\diffJ^{\CM}$ in \eqref{eqn:CM-diffJ}, we now obtain  $\diffJ^{\mathsf{alt},\CM}(\mu)=\diffJ^{\CM}(\mu)$.
\end{proof}

We now consider the case of a uniformly bounded degree distribution.

\begin{proof}[Proof of Proposition \ref{prop:bdd-degree-old-diff-correct}]
    We may assume without loss of generality that $\mu\in \Pu{\Tt{1}}$ and $\k_\mu<\infty$. Note that when $\k_\mu=0$, \eqref{eqn:sum=olddiff-bounded-degree} follows immediately from the definition of $\hatcheckJ^{\SB}$, $\diffJ^{\mathsf{alt},\SB}$, $\hatcheckJ^{\CM}$ and $\diffJ^{\mathsf{alt},\CM}$ in \eqref{eqn:SB-diffJ}, \eqref{eqn:SB-old-diffJ}, \eqref{eqn:CM-hatcheckJ} and \eqref{eqn:CM-old-diffJ}, respectively. Hence, we may further assume that $\k_\mu\in (0,\infty)$. 
    Fix any reference law $\rflaw=\rflaw[\mdeg;\nu,\xi]$ with $\k_\eta > 0.$  We first show that
    \begin{equation}
       \mu\ll\rflaw  \text{ and }H(\SBMuM\|\SBetaM{})<\infty\quad \Rightarrow \quad \commonhatcheckJ(\mu;\rflaw)=H(\mu\|\rflaw)-\frac{\k_\mu}{2}H(\SBMuM\|\SBetaM{}).\label{eqn:old-diff-decomposition-to-hatcheck}
    \end{equation}
    Indeed, the finiteness of $H(\SBMuM\|\SBetaM{})$ and data processing inequality imply that $H(\SBMuMZero\|\SBetaMZero{})<\infty$, which, combined with the admissibility of $\mu$ and Lemma \ref{lemma:SBmarginal-to-integral}, yield
    \begin{equation}
        \bbE_{\mu}\sqpr{\sum_{v\in N_o(\TB)}\log \frac{d\SBMuMZero}{d\SBetaMZero{}}\cpr{\bfX_v,\bfY_{(v,o)}}}=\bbE_{\mu}\sqpr{\sum_{v\in N_o(\TB)}\log \frac{d\SBMuMZero}{d\SBetaMZero{}}\cpr{\bfX_o,\bfY_{(o,v)}}}=H(\SBMuMZero\|\SBetaMZero{})<\infty.\nonumber
    \end{equation}
    Using the fact that $\mu\ll\MuP$ (by Lemma \ref{lemma:abscont-checkhat}) and the chain rule for Radon-Nikodym derivatives, next the definition of $\MuP$ in \eqref{eqn:MuP}, and then the above display and linearity of expectations \cite[Proposition 5.26]{Kna05}, it follows that
    \begin{align}
        H(\mu\|\MuP)&=\bbE_{\mu}\sqpr{\log\frac{d\mu}{d\rflaw}(\TB)-\log \frac{d\MuP}{d\rflaw}(\TB)}\nonumber\\
        &=\bbE_{\mu}\sqpr{\log\frac{d\mu}{d\rflaw}(\TB)-\sum_{v\in N_o(\TB)}\log \frac{d\SBMuMZero}{d\SBetaMZero{}}\cpr{\bfX_v,\bfY_{(v,o)}}}\nonumber\\
        &=H(\mu\|\rflaw)-\k_\mu H(\SBMuMZero\|\SBetaMZero{})\nonumber\\
        &=\bbE_{\mu}\sqpr{\log\frac{d\mu}{d\rflaw}(\TB)-\sum_{v\in N_o(\TB)}\log \frac{d\SBMuMZero}{d\SBetaMZero{}}\cpr{\bfX_o,\bfY_{(o,v)}}}.\nonumber
    \end{align}
    Similarly, since $\mu\ll\MuCP$ by Lemma \ref{lemma:abscont-checkhat}, the chain rule for Radon-Nikodym derivatives and the definition of $\MuCP$ in \eqref{eqn:MuCP} imply 
    \begin{align}
        H(\mu\|\MuCP)&=\bbE_{\mu}\sqpr{\log\frac{d\mu}{d\rflaw}(\TB)-\log \frac{d\MuCP}{d\rflaw}(\TB)}\nonumber\\
        &=\bbE_{\mu}\sqpr{\log\frac{d\mu}{d\rflaw}(\TB)-\sum_{v\in N_o(\TB)}\log \frac{d\SBMuMOneGivenZero}{d\SBetaMOneGivenZero{}}\cpr{\bfX_v,\bfY_{(v,o)}|\bfX_o,\bfY_{(o,v)}}}.\nonumber
    \end{align}
    Therefore, using first the definition of $\commonhatcheckJ$, then the above two displays, then again  the chain rule for Radon-Nikodym derivatives along with the fact that $\SBMuM\ll\SBetaM{}$, and  linearity of expectations (\cite[Proposition 5.26]{Kna05}),
    we obtain 
    \begin{align}
        \commonhatcheckJ(\mu;\rflaw)&=\frac{1}{2}H(\mu\|\MuP)+\frac{1}{2}H(\mu\|\MuCP)\nonumber\\
        &=\frac{1}{2}\bbE_{\mu}\sqpr{2\log\frac{d\mu}{d\rflaw}(\TB)-\sum_{v\in N_o(\TB)}\log \cpr{\frac{d\SBMuMZero}{d\SBetaMZero{}}\cpr{\bfX_o,\bfY_{(o,v)}}\frac{d\SBMuMOneGivenZero}{d\SBetaMOneGivenZero{}}\cpr{\bfX_v,\bfY_{(v,o)}|\bfX_o,\bfY_{(o,v)}}}}\nonumber\\
        &=\frac{1}{2}\bbE_{\mu}\sqpr{2\log\frac{d\mu}{d\rflaw}(\TB)-\sum_{v\in N_o(\TB)}\log \frac{d\SBMuM}{d\SBetaM{}}\cpr{\bfX_v,\bfY_{(v,o)},\bfY_{(o,v)},\bfX_o}}\nonumber\\
        &=H(\mu\|\rflaw)-\frac{\k_\mu}{2}H(\SBMuM\|\SBetaM{}).\nonumber
    \end{align}
    Hence, we have established the implication in \eqref{eqn:old-diff-decomposition-to-hatcheck}. 

    By setting $\rflaw=\rflaw[\Poi(\gamma,\beta_\mu);\nu,\xi]$ for $\SB$ (and $\rflaw=\rflaw[\mdeg;\nu,\xi]$ for $\CM$, resp.), noting that in both cases $\k_\eta > 0$, and recalling from 
    \eqref{eqn:SB-old-diffJ} that  when $\k_\mu > 0$, 
     $\diffJ^{\mathsf{alt},\SB}(\mu)<\infty$ implies $\mu \ll \eta$ and 
$H(\bar{\mu}^{1,o} \| \eta^{1,o}) < \infty$, 
     an application of 
    \eqref{eqn:old-diff-decomposition-to-hatcheck} and the definitions 
    \eqref{eqn:SB-hatcheckJ} and \eqref{eqn:CM-hatcheckJ} of $\hatcheckJ^{\SB}$ and $\hatcheckJ^{\CM}$
    immediately yield  
    \begin{align}
        \diffJ^{\mathsf{alt},\SB}(\mu)<\infty \quad &\Rightarrow \quad \hatcheckJ^{\SB}(\mu)=\diffJ^{\mathsf{alt},\SB}(\mu);\nonumber\\
        \diffJ^{\mathsf{alt},\CM}(\mu)<\infty \quad &\Rightarrow \quad \hatcheckJ^{\CM}(\mu)=\diffJ^{\mathsf{alt},\CM}(\mu).\nonumber
    \end{align}
    
    Next, we claim that 
    \begin{equation}
        \commonhatcheckJ(\mu;\rflaw)<\infty \text{ and } \mu(\dego\leq \dmax)=1\quad \Rightarrow \quad \mu\ll\rflaw \text{ and }H(\SBMuM\|\SBetaM{})<\infty,\label{eqn:sum-finite-bdd-degree-SB-finite}
    \end{equation}
    which, together with \eqref{eqn:old-diff-decomposition-to-hatcheck} and the definition of $\hatcheckJ^{\SB}$ and $\hatcheckJ^{\CM}$ imply that
        \begin{align}
        \hatcheckJ^{\SB}(\mu)<\infty \quad &\Rightarrow \quad \hatcheckJ^{\SB}(\mu)=\diffJ^{\mathsf{alt},\SB}(\mu);\nonumber\\
        \hatcheckJ^{\CM}(\mu)<\infty \quad &\Rightarrow \quad \hatcheckJ^{\CM}(\mu)=\diffJ^{\mathsf{alt},\CM}(\mu),\nonumber
    \end{align}
    which would then show that \eqref{eqn:sum=olddiff-bounded-degree} holds. 
    Thus, 
    it only remains to prove \eqref{eqn:sum-finite-bdd-degree-SB-finite}. The assumed finiteness $\commonhatcheckJ(\mu;\rflaw)<\infty$ and  \eqref{eqn:common-hatcheckJ} 
    directly imply $\mu\ll\rflaw$.
    Using first the chain rule for relative entropy, next the data processing inequality  along with the fact that $\overline{(\MuCP)}^o=\SBetaMZero{}$, which is a direct consequence of the definition of $\MuCP$ in \eqref{eqn:MuCP}, then the definition of size-biasing in Definition \ref{def:SBMu} and the fact that $\frac{d\SBMu}{d\overline{(\MuCP)}}(\tau)=\frac{d\mu}{d\MuCP}(\tau)$ if $\deg_o(\tau)\geq 1$,  
    and lastly the assumption that $\mu(\dego\leq\dmax)=1$,  we obtain
    \begin{align*}
        H(\mu\|\rflaw)&=H(\mu\|\MuP)+\k_\mu H(\SBMuMZero\|\SBetaMZero{})\\
        &\leq H(\mu\|\MuP)+\k_\mu H\cpr{\SBMu\big\|\overline{(\MuCP)}}\\
        &=H(\mu\|\MuP)+\bbE_{\mu}\sqpr{\dego \log \cpr{\frac{d\mu}{d\MuCP}(\TB)}}\\
        &=H(\mu\|\MuP)+\dmax H(\mu\|\MuCP). 
    \end{align*}
By \eqref{eqn:common-hatcheckJ}, the assumption that $\commonhatcheckJ (\mu; \eta) < \infty$  implies the right-hand side is finite, which in turn implies   $H(\mu \| \rflaw) < \infty.$ Together with the data processing inequality, the definition of size-biasing in Definition \ref{def:SBMu}, the fact that $\frac{d\SBMu}{d\SBeta{}}(\tau)=\frac{d\mu}{d\rflaw}(\tau)$ if $\deg_o(\tau)\geq 1$ and the assumption that $\mu(\dego\leq \dmax)=1$, it follows that
\begin{align*}
    H(\SBMuM\|\SBetaM{})\leq H(\SBMu\|\SBeta{})\leq \frac{\dmax}{\k_\mu}H(\mu\|\rflaw)<\infty.
\end{align*}
This shows that  
\eqref{eqn:sum-finite-bdd-degree-SB-finite} nolds, and thus completes the proof of the proposition.  
\end{proof}

\section{Approximation Results and an Upper Bound}\label{sec:approx_result_and_upper_bound}

In Section \ref{sec:LDP_via_discretization} we  use an approximation argument to obtain the (non-explicit) form of the rate function as a  
double limit of corresponding rate functions on discrete mark spaces. 
In 
Section \ref{subsec:a-general-upper-bound-of-double-limit-form} we  establish auxiliary results and then in Section 
\ref{subsec:pf-of-general-upper-bound}
show that this double limit is upper bounded by the difference form of the rate function.

\subsection{The double limit form of the rate function}\label{sec:LDP_via_discretization}

\subsubsection{ Discretization of the space of marked trees with types}
\label{subsec:def-of-discretization}

We begin by defining certain discretizations of the Polish spaces $\X$ and $\Y$  that satisfy appropriate conditions, similar to those used in \cite[Section 2.4]{BalOliPerRei26}. For simplicity, first consider the case $q=1$, namely, when there is only one type of mark. Given $\nu\in \P(\X)$, we construct a sequence of finite tagged partitions of the Polish space $\X$ as follows. For each $k\in \N$, pick a compact set $\Xcpt{k}$ in $\X$ such that $\nu((\Xcpt{k})^c)\leq\exp\pr{-k^2}$. This is possible since $\X$ is a Polish space. Without loss of generality, we can (and will) assume that $\Xcpt{k}\subseteq \Xcpt{k+1}$ for all $k\in \N$. Then for each $k\in \N$, since $\Xcpt{k}$ is compact, there exists $\ell_k\in \N$ and a finite partition $\{\A^k_1,\ldots \A^k_{\ell_k}\}$ of $\Xcpt{k}$ with each set having diameter no greater than $1/2k$, that is, such that
\begin{equation}
    \max_{1\leq r\leq \ell_k}\pr{\sup\{d_\X(x,x'):x,x'\in \A_r^k\}}\leq \frac{1}{2k}.
    \label{eqn:disc-vertex}
\end{equation}
Pick arbitrary representative elements $x^k_0 \in (\Xcpt{k})^c$ and $x^k_r\in \A^k_r$ for each $1\leq r\leq \ell_k.$ We refer to the resulting partition $\{(\Xcpt{k})^c,\A_1^k,\ldots,\A_{\ell_k}^k\}$ of $\X$ combined with its representative elements $\Xk\coloneqq \{x^k_0,x^k_1,\ldots,x^k_{\ell_k}\}$ as a finite tagged partition of the Polish space $\X$, and denote it by
\begin{equation*}
    \{(x_0^k,(\Xcpt{k})^c),(x_1^k, \A_1^k), (x_2^k, \A_2^k), \ldots, (x_{\ell_k}^k, \A_{\ell_k}^k)\}.
\end{equation*} 
Analogously, given $\Y=\tilde\Y\times\tilde\Y$ and $\xi\in \P(\Y)$, we choose a compact set $\tilde{\Ycpt{k}}$
in $\tilde\Y$ and construct a sequence of finite tagged partitions of the Polish space $\tilde\Y$,
\begin{equation*}
        \{(y_0^k,(\tilde{\Ycpt{k}})^c),(y_1^k, \B_1^k), (y_2^k, \B_2^k), \ldots, (y_{\ell'_k}^k, \B^k_{\ell'_k})\}_{k\geq 1},
\end{equation*}
 such that for all $k\in \N$, $y_0^k \in (\tilde{\Ycpt{k}})^c,$ $y_r^k \in \B_r^k$ for all $r=1,2,\ldots, \ell'_{k},$
\begin{align}
\xi\cpr{(\tilde{\Ycpt{k}}\times\tilde{\Ycpt{k}})^c} & \leq \exp\pr{-k^2}, \nonumber \\
    \max_{1\leq r,l\leq \ell'_k}\pr{\sup\pr{d_{\tilde\Y\times\tilde\Y}((y_1,y_1'),(y_2,y_2')): (y_1,y_1')\in \B^k_r, (y_2,y_2')\in \B^k_l}} & \leq \frac{1}{2k}, \label{eqn:disc-edge}
\end{align}  
and $\tilde{\Ycpt{k}}\subseteq \tilde{\calL}_{k+1}$ for all $k\in \N.$ Denote $\Yk\coloneqq \{(y_r^k,y_l^k)\}_{r,l=0}^{\ell'_k}$ and $\Ycpt{k}\coloneqq \tilde{\Ycpt{k}}\times \tilde{\Ycpt{k}}$.

For notational simplicity, we can (and will) assume that the partition sequences are nested partitions, and representative elements are chosen such that both $\{\Xk\}_{k\in \N}$ and $\{\Yk\}_{k\in \N}$ form projective systems through their canonical discretization maps, which we denote by  $\varpi^k_\X:\X \rightarrow \Xk$ and $\varpi^k_\Y:\Y\rightarrow \Yk$, respectively. 
Correspondingly, let $\varpi_k:\calG[\X;\Y]\rightarrow \calG[\Xk;\Yk]$ denote the canonical discretization map at the level of marked graphs. That is, for each $(G,X,Y)\in \calG[\X;\Y]$, 
\begin{equation*}
    \varpi_k((G,X,Y))\coloneqq\cpr{G,\varpi_\X^k(X),\varpi_\Y^k(Y)}.
\end{equation*} 
For any $G\in \calG[\X;\Y]$, we shall simply denote $\varpi_k(G)$ by $G[k]$. Likewise, let $\projkg: \T{1} \to \Tk{1}$
denote the canonical discretization map at the level of marked rooted stars,  and denote $\projkg(\tau)$ by $\tau[k]$ for each $\tau\in \T{1}$.
We also describe induced discretization operators at the level of probability measures. For $\nu\in \P(\X)$ and $\xi\in \P(\Y)$, let $\nu[k]\coloneqq \nu\circ (\varpi^k_{\X})^{-1}\in \P(\Xk)$ and $\xi[k]\coloneqq \xi\circ (\varpi^k_{\Y})^{-1}\in \P(\Yk)$. Likewise, for any $\mu\in \P(\T{1})$, let
\begin{equation}\label{eqn:Muk}
    \mu[k]\coloneqq \mu\circ\projkg^{-1}\in \P(\Tk{1}).
\end{equation}

This construction can be naturally extended to the case of multiple types, $q>1$. First choose compact sets $\Xcpt{k}^i\subseteq \X^i$, for each $i\in [q]$ such that
    \begin{equation}\label{eqn:nu_tight}
        \nu^i(\X^i\cap (\Xcpt{k})^c)\leq\exp\pr{-k^2},\quad \forall i\in [q],
    \end{equation}
where $\Xcpt{k}\coloneqq \bigsqcup_{i\in [q]}\Xcpt{k}^i.$ Next, to partition the edge mark space, let $\xi^{ij}_0$ and $\xi^{ij}_1$ be the marginal distributions of $\xi^{ij}$ on $\tilde\Y^{ij}$ and $\tilde\Y^{ji}$, respectively,  
pick a compact set 
$\widetilde{\Ycpt{k}^{ij}}$ in  $\tilde\Y^{ij}$ 
such that 
\begin{equation*}
    \xi^{ij}_0\cpr{\tilde\Y^{ij}\setminus \widetilde{\Ycpt{k}^{ij}}}\leq\frac{1}{2}\exp\pr{-k^2},
\end{equation*}
and define $\Ycpt{k}^{ij}\coloneqq \widetilde{\Ycpt{k}^{ij}}\times \widetilde{\Ycpt{k}^{ji}}$. Then define $\Ycpt{k}\coloneqq \bigsqcup_{i,j\in [q]}\Ycpt{k}^{ij}$. Then observe that for each $i,j\in [q]$, by the symmetry condition $\xi^{ij}(dy,dy')=\xi^{ji}(dy',dy)$ on the edge mark distributions, we have
    \begin{align}\label{eqn:xi_tight}
    \xi^{ij}\cpr{\Y^{ij}\cap(\Ycpt{k})^c}&\leq\xi^{ij}_0\cpr{\tilde\Y^{ij}\setminus \widetilde{\Ycpt{k}^{ij}}}+\xi^{ij}_1\cpr{\tilde\Y^{ji}\setminus \tilde{\Ycpt{k}^{ji}}}\nonumber\\
    &\leq \xi^{ij}_0\cpr{\tilde\Y^{ij}\setminus \widetilde{\Ycpt{k}^{ij}}}+\xi^{ji}_0\cpr{\tilde\Y^{ji}\setminus \tilde{\Ycpt{k}^{ji}}}\nonumber\\
    &\leq \exp\pr{-k^2}.
    \end{align}
    The procedure of further partitioning each of the compact sets in the vertex or edge mark spaces of different types remains the same as in the case $q=1$ since the mark spaces $\X$ and $\Y$
    are constructed to be the disjoint union of the Polish spaces $(\X^i)_{i\in [q]}$ and $(\tilde\Y^{ij}\times \tilde\Y^{ji})_{i,j\in [q]}$, respectively.  In particular, the distance between two elements belonging to different Polish spaces is defined to be infinite. Therefore, every set in each of the partitions contains elements from only one Polish space. This guarantees that the type of each vertex remains the same after applying the canonical discretization maps.

\subsubsection{Proof of the double-limit form}
\label{subsec:def-of-double-limit-form}

We now prove Theorem \ref{thm:double_limit_LDP}. Our approach is based on the following standard large deviations lemma. 

\begin{lemma}[{\cite[Exercise 4.2.29 (a)]{DemZei10}}]\label{lemma:double_limit_rate_function-DZ}
    Let $\calS$ be a Polish space, and $d$ be a complete metric that induces the topology of  $\calS$. Let $\{X_n\}_{n\in \N}$ be a sequence of $\calS$-valued random variables. Suppose that there exists a family of $\calS$-valued random variables $\{X^k_n\}_{k,n\in \N}$ such that
    \begin{enumerate}
        \item $\forall k\in \N$, the sequence $\{X^k_n\}_{n\in \N }$ satisfies the LDP in $\calS$ with rate function $I^{k}:\calS\rightarrow [0,\infty]$;
        \item $\forall \delta>0$, 
        \begin{equation}\label{eqn:exp-good-approx}
        \limsup_{k\rightarrow \infty}\limsup_{n\rightarrow \infty}\frac{1}{n}\log \bbP\cpr{d(X_n,X^k_n)>\delta}=-\infty.
    \end{equation}
    \end{enumerate} 
    Then $\{X_n\}_{n\in \N}$ satisfies the LDP in $\calS$ with rate function $\bar{I}:\calS\rightarrow[0,\infty]$, defined by
    \begin{equation}\label{eqn:double-limit-DZ}
        \bar{I}(x)\coloneqq \liminf_{\delta\rightarrow 0}\liminf_{k\rightarrow\infty}\inf_{x'\in B(x,\delta)}I^k(x'),
    \end{equation}
    where $B(x,\delta)=\{x'\in \calS: d(x,x')<\delta\}$.
\end{lemma}

To apply the lemma in our case, we now establish exponential closeness of the discrete approximations to the original empirical measure. 
Recall the definition of $L_n$ and $L_n[k]$ from \eqref{eqn:NEM} and \eqref{eqn:Muk}, respectively.

\begin{lemma}[Exponential closeness of discrete approximation]\label{lemma:exp-close-discrete-approx-DZ}
    For both the $\CM[\mdeg;\nu,\xi]$  and\par \noindent $\SB[\gamma,\beta;\nu,\xi]$ models, for any $\delta > 0$ we have 
    \begin{align}
        \limsup_{k\rightarrow \infty}\limsup_{n\rightarrow \infty} \frac{1}{n}\log \Prob\cpr{d_{BL}(L_n,L_n[k])>\delta}=-\infty,\label{eqn:exp-close-discrete-approx}
    \end{align}
    where $d_{BL}$ is the bounded lipschitz distance on $\P(\T{1})$.
\end{lemma}

The proof of Lemma \ref{lemma:exp-close-discrete-approx-DZ}, which accounts for the fact that the marks are independent only when given the types, is relegated to Appendix \ref{appendix:approx_LDP}.
We can now prove the double-limit form. 

\begin{proof}[Proof of Theorem   \ref{thm:double_limit_LDP}] 
Fix a sequence of marked random graphs from the $\CM[\mdeg;\nu,\xi]$ model (resp. the $\SB[\gamma,\beta;\nu,\xi]$ model). For each $k\in \N$, the sequence of discretized marked graphs $\{G_n[k]\}$ coincides with the $\CM[\mdeg;\nu[k],\xi[k]]$ model (resp. the $\SB[\gamma,\beta;\nu[k],\xi[k]]$ model), since the discretization only involves the marks. Therefore, Theorem \ref{thm:discrete-NEM} implies that $\{L_n^\CM[k]\}$ (resp. $\{L_n^\SB[k]\}$) satisfies the LDP in $\P(\Tstarone[\Xk;\Yk])$ with respective sum form rate functions $\discreteJ^{\CM,[k]}$ and $\discreteJ^{\SB,[k]}$ given in \eqref{eqn:def-CM-rf-k-sum} and \eqref{eqn:def-SB-rf-k-sum}, respectively.

However, to apply Lemma \ref{lemma:double_limit_rate_function-DZ},  we must embed $\{L_n^\CM[k]\}$ and $\{L_n^\SB[k]\}$ back into $\P(\T{1})$ and show the corresponding LDP in $\P(\T{1})$. Below, we elaborate how this embedding can be done for the $\SB$ case. The $\CM$ case follows by an analogous argument.

Note that the inclusion map $\mathsf{id}:\P(\Tk{1})\rightarrow \P(\T{1})$ defined by $\mathsf{id}(\mu)=\mu$ is continuous,  
and recall (from Remark \ref{rem:ratefn})  that our rate functions have compact level sets. Thus,  the contraction principle  \cite[Theorem 4.2.1]{DemZei10} shows that $\{L_n^\SB[k]\}$ 
satisfies the LDP in $\P(\T{1})$ with rate function 
$\bar{\discreteJ}^{\SB,[k]}:\P(\T{1})\rightarrow [0,\infty]$ 
precisely given by extending the definition of $\discreteJ^{\SB,[k]}$ 
as follows:
\begin{align}
    \bar{\discreteJ}^{\SB,[k]}(\mu)\coloneqq \begin{dcases}
        \discreteJ^{\SB,[k]}(\mu)& \text{if }\mu\in \P(\Tstarone[\Xk;\Yk]);\\
        \infty&\text{otherwise.}\nonumber
    \end{dcases}
\end{align}

By Lemma \ref{lemma:double_limit_rate_function-DZ}, Lemma \ref{lemma:exp-close-discrete-approx-DZ}, and the fact that 

\begin{align*}
    \inf_{\mu'\in B(\mu,\delta)}\bar{\discreteJ}^{\SB,[k]}(\mu')=\inf_{\mu'\in B(\mu,\delta)\cap \P(\Tk{1})}\discreteJ^{\SB,[k]}(\mu'),
\end{align*}
this yields the LDP for $\{L_n^{\SB}\}$ 
with rate function of double-limit form as given in Theorem \ref{thm:double_limit_LDP}.

\end{proof}

\subsubsection{Additional properties of the discretization operator} 
We first identify 
four operations that commute with the discretization operation, which will be used in the sequel.

\begin{lemma}[Properties that commute with discretization]\label{lemma:all-commute}
    Fix the mark distribution $(\nu,\xi)$ and $k\in \N$. Given $\mu \in \P(\Tt{1})$ with $\k_\mu\in (0,\infty)$, let $\mu[k],\SBMu,\SBMuM$ and $\Mustar[\xi]$ be defined as in \eqref{eqn:Muk}, \eqref{eqn:SBMu}, Definition \ref{def:SBMu} and Definition \ref{def:Mustar}. Then the following properties hold:
    \begin{enumerate}
        \item (unlabeled marginalization) \label{itm:discrete-Murtdeg} $\Murtdeg[k]=\mu[k]_{o,\unmarked\tau}$
        \item (size-biasing) \label{itm:discrete-SBMu}$\SBMu[k] = \overline{\mu[k]}.$
        \item (labelled marginalization) \label{itm:discrete-SBMuM}$\SBMuM[k] = \overline{\mu[k]}^{1,o}$
        \item ($*$-operation) \label{itm:discrete-Mustar}
        $(\mu^*[\xi])[k] = (\mu[k])^*[\xi[k]].$
    \end{enumerate}
\end{lemma}
\begin{proof}
Let $f$ be any bounded measurable function on $\X\times \Ttstarone$. Then by \eqref{eqn:Muk},
\begin{equation}
\bbE_{\Murtdeg[k]}\sqpr{f(\bfX_o,\unmarked\TB)}=\bbE_{\Murtdeg}\sqpr{f(\bfX_o[k],\unmarked\TB)}=\bbE_{\mu}\sqpr{f(\bfX_o[k],\unmarked\TB)}=\bbE_{\mu[k]}\sqpr{f(\bfX_o,\unmarked\TB)},\nonumber
\end{equation}
which implies \eqref{itm:discrete-Murtdeg}.

Next, let $f$ be any bounded measurable function on $\T{1}.$ By \eqref{eqn:SBMu}, the definition of discretization, and the fact that $\text{deg}_o(\tau) = \text{deg}_o(\tau[k])$ for all $\tau \in \T{1},$ we obtain 
\begin{align}
    \Exp_{\SBMu[k]} \sqpr{f(\TB)} = \Exp_{\SBMu}\sqpr{f(\TB[k])} =  \frac{1}{\k} \Exp_{\mu}\sqpr{\deg_{\TB}(o) f(\TB[k])}=\frac{1}{\k} \Exp_{\mu}\sqpr{\deg_{\TB[k]}(o) f(\TB[k])}. \label{eqn:proof-prop-1}
\end{align}
Similarly, we have
\begin{align*}
\Exp_{\overline{\mu[k]}}\sqpr{f(\TB)} = \frac{1}{\k} \Exp_{\mu[k]} \sqpr{\dego f(\TB) } = \frac{1}{\k} \Exp_\mu\sqpr{\text{deg}_{\TB[k]}(o)f(\TB[k])}.
\end{align*}
Together with \eqref{eqn:proof-prop-1}, we conclude that \eqref{itm:discrete-SBMu} holds. 

Next, let $g$ be any bounded measurable function on $\X \times \Y \times \X$. Then, using Lemma \ref{lemma:SBmarginal-to-integral} in the second and last line, it follows that
\begin{align}
    \Exp_{\SBMuM[k]} \sqpr{ g\cpr{\bfX_1, \bfY_{(1,o)},\bfY_{(o,1)}, \bfX_o}} & = \Exp_{\SBMuM} \sqpr{ g\cpr{\bfX_1[k], \bfY_{(1,o)}[k],\bfY_{(o,1)}[k], \bfX_o[k]}} \nonumber\\
    &= \frac{1}{\k_\mu}\bbE_\mu\sqpr{\sum_{v\in N_o(\TB)}g\cpr{\bfX_v[k], \bfY_{(v,o)}[k],\bfY_{(o,v)}[k], \bfX_o[k]}}\nonumber\\
    &= \frac{1}{\k_\mu}\bbE_\mu\sqpr{\sum_{v\in N_o(\TB[k])}g\cpr{\bfX_v[k], \bfY_{(v,o)}[k],\bfY_{(o,v)}[k], \bfX_o[k]}}\nonumber\\
    &= \frac{1}{\k_\mu}\bbE_{\mu[k]}\sqpr{\sum_{v\in N_o(\TB)}g\cpr{\bfX_v, \bfY_{(v,o)},\bfY_{(o,v)}, \bfX_o}}\nonumber\\
    &=\Exp_{\overline{\mu[k]}^{1,o}} \sqpr{ g\cpr{\bfX_1, \bfY_{(1,o)},\bfY_{(o,1)}, \bfX_o}},\nonumber
\end{align}
which implies \eqref{itm:discrete-SBMuM}.

We now turn to  property  \eqref{itm:discrete-Mustar}. Note that the discretization map is type-preserving in that  $\widetilde{\tau[k]} = \tilde{\tau}$, and together with \eqref{itm:discrete-SBMu} we obtain $(\SBMu_o)^{ij}[k]= (\overline{\mu[k]}_o)^{ij} = (\SBMu[k]_o)^{ij}$ for each $i,j\in [q]$. As a result, for each $(X_o,\unmarked\tau)\in \X\times \Ttstarone$, 
\begin{equation*}
    \cpr{\delta_{X_o}\otimes\bigotimes_{v\in N_o(\unmarked\tau)}\SBMu_o^{\iota_o\iota_v}\otimes \xi^{\iota_o\iota_v}}[k]=\delta_{X_o[k]}\otimes \bigotimes_{v\in N_o(\unmarked{\tau[k]})}(\SBMu[k]_o)^{\iota_o\iota_v}\otimes \xi[k]^{\iota_o\iota_v}.
\end{equation*}
Together with \eqref{itm:discrete-Murtdeg} and the definition of $\Mustar$ in Definition \ref{def:Mustar}, we conclude \eqref{itm:discrete-Mustar}.
\end{proof}

\begin{remark}\label{remark:all-commute-also-for-continuity-set-partition}
    As evidenced by the proof above, all four properties in Lemma \ref{lemma:all-commute} hold for discretizations with respect to arbitrary  measurable partitions, not only the ones specified in Section \ref{subsec:def-of-discretization}. In particular, the properties hold for the continuity set partitions defined in Section \ref{sec:continuity_set_partitions}, and we shall use this fact in the proofs in Section \ref{sec:lsc}.
\end{remark}

We now show convergence of discretized versions of the law to the law itself. Recall the notation of size-biased marginals from Definition \ref{def:SBMu}.

\begin{lemma}[Convergence of discretized laws]\label{lemma:approx-arg-as-conv}
    Given $\mu\in \Pu{\T{1}}$ and mark distribution $(\nu,\xi)$, let $\Muind=\rflaw[\unmarked\mu;\nu,\xi]$ be as in Definition \ref{def:mu-reflaw} and Definition \ref{def:typed-reflaw}. Also, suppose that $\k_\mu\in (0,\infty)$, and the associated vertex and edge mark marginals of $\mu$  satisfy $\mu_o\ll \Muindrt$ and $\edgecond_\mu\ll\edgecond_{\Muind}.$ 
    Consider the canonical probability space \[ (\T{1}, \B(\T{1}), \mu) \]and let  $\TB$ denote the canonical random variable: $\TB(\tau)=\tau$. Then the sequence $\{\TB{[k]}\}_{k \in \N}$ converges in probability (with respect to $\mu$) to  $\TB.$

\end{lemma}

\begin{remark}\label{remark:abs-conti-to-Muind}
    When $q=1$, the absolute continuity assumption above reduces to $\mu_o\ll\nu$ and $\edgecond_\mu\ll\xi$. When $q>1$, the assumption requires the absolute continuity with respect to corresponding mixtures of the mark distributions, with the mixture determined by $\unmarked\mu$. In particular, 
    \begin{align*}
        \mu_o\ll\Muindrt \quad &\Leftrightarrow \quad \mu_o^i\ll\nu^i, \forall i\in [q] \text{ s.t. }\gamma_\mu^i>0,\\
        \edgecond_\mu\ll\edgecond_{\Muind} \quad &\Leftrightarrow \quad \edgecond_\mu^{ij}\ll\xi^{ij},\forall i,j\in[q] \text{ s.t. }\beta_\mu^{ij}>0,
    \end{align*}
    where $\gamma_\mu=(\gamma_\mu^i)_{i\in [q]}$ and $\beta_\mu=(\beta_{\mu}^{ij})_{i,j\in [q]}$ are defined in Definition \ref{def:type-parameter-for-mu}.
\end{remark}

\begin{proof}[Proof of Lemma \ref{lemma:approx-arg-as-conv}]
    Let $\varepsilon > 0.$ For $k$ large enough such that $(2k)^{-1} <\varepsilon$, using the properties of discretizations in \eqref{eqn:disc-vertex} and \eqref{eqn:disc-edge}, and the discretization procedure for $q>1$ described in Section \ref{subsec:def-of-discretization} (also, see \eqref{eqn:nu_tight}-\eqref{eqn:xi_tight}), we have
    \begin{align}
        \mu( d_{\T{1}}(\TB{[k]}, \TB ) > \varepsilon) \leq \mu (\T{1}\setminus \Tcpt{k}{1}), \label{eqn:proof-conv-1}
    \end{align}
    where $d_{\T{1}}$ is any metric that generates the local topology on $\T{1}.$ Recall that $\Xcpt{k}\subset \Xcpt{k+1}$ and $\Ycpt{k}\subset \Ycpt{k+1}$ for all $k\in \N.$ Set $\Xcpt{\infty} :=\cup_{k\in \N}\Xcpt{k}$ and $\Ycpt{\infty} :=\cup_{k\in \N}\Ycpt{k}$. Noting that $\Tcpt{k}{1}\subset \Tcpt{k+1}{1} \subset  \Tcpt{\infty}{1}$ for all $k$ in the first line below, next using Lemma \ref{lemma:SBmarginal-to-integral} and the definition of $\edgecond_\mu$ in Definition \ref{def:SBMu} in the third line, and then the admissibility of $\mu$ in the last line, we have
    \begin{align}\label{eqn:cpt-tail-to-zero}
        \lim_{k\rightarrow \infty}\mu(\T{1}\setminus\Tcpt{k}{1})&=\mu(\T{1}\setminus \Tcpt{\infty}{1})\nonumber\\
        &\leq \mu(X_o\notin \Xcpt{\infty})+\bbE_{\mu}\sqpr{\sum_{v\in N_o(\TB)} \indf_{\pr{\bfX_v\notin \Xcpt{\infty}}}+\indf_{\pr{(\bfY_{(v,o)},\bfY_{(o,v)})\notin \Ycpt{\infty}}}}\nonumber\\
        &\leq \mu_o(\X\setminus \Xcpt{\infty})+\k_\mu \SBMuM(X_1\notin \Xcpt{\infty})+\k_\mu \edgecond_\mu(\Y\setminus \Ycpt{\infty})\nonumber\\
        &= \mu_o(\X\setminus \Xcpt{\infty})+\k_\mu \SBMu_o(\X\setminus \Xcpt{\infty})+\k_\mu \edgecond_\mu(\Y\setminus \Ycpt{\infty}).
    \end{align}
    Since $\Muindrt$ and $\edgecond_{\Muind}$ are supported on $\Xcpt{\infty}$ and $\Ycpt{\infty}$,
    respectively, the assumption $\mu_o\ll\Muindrt$ implies that $\mu_o(\X\setminus \Xcpt{\infty})=0.$ Together with the fact  $\SBMu_o\ll\mu_o,$ this  implies $\SBMu_o(\X\setminus \Xcpt{\infty})=0$. Similarly, $\edgecond_\mu\ll\edgecond_{\Muind}$ implies that $\edgecond_\mu(\Y\setminus \Ycpt{\infty})=0$. Together with \eqref{eqn:proof-conv-1} and \eqref{eqn:cpt-tail-to-zero}, this proves the result. 
\end{proof}

\subsection{Auxiliary results}\label{subsec:a-general-upper-bound-of-double-limit-form}

\subsubsection{Convergence properties}\label{subsec:properties-of-the-discretizations}

Let
\begin{align}
    \mathscr{K}_\ell := \{\mu \in \P(\T{1}) : \Exp_{\mu}[\dego \log \cpr{\dego}] \leq \ell\}, \quad \ell >0. \label{eqn:calK}
\end{align}
Recall the definition of $(\gamma_\mu,\beta_\mu)$ in Definition \ref{def:type-parameter-for-mu}.

\begin{proposition}[Further convergence properties] \label{prop:convergence-of-different-marginals}
    Let $\{\Mum\}_{m\in \N}\subset  \P(\Tt{1})$ and $\mu\in \P(\T{1})$ be such that $\Mum\rightarrow \mu$ as $m \to \infty$ and $\{\Mum\}_{m \in \N} \subset \mathscr{K}_\ell$ for some $\ell > 0.$ Then the following statements hold:
    \begin{enumerate}
    \item \label{itm:alpha-closedness} If 
    there exists $\mdeg \in \Pu{\Ttstarone}$ such that 
    $\unmMum=\mdeg$ for all $m\in \N$, then $\unmarked\mu=\mdeg;$
        \item \label{itm:Kl-closed} $\mu\in \mathscr{K}_\ell$. In other words, $\mathscr{K}_\ell$ is closed in $\P(\T{1})$;
        \item \label{itm:SB-convergence} $\k^{(m)}\coloneqq \k_{\Mum}\rightarrow \k_\mu\eqqcolon \k$ as $m\rightarrow \infty$. Moreover, if $\k>0$ and $\k^{(m)}>0$, $m\in \N$, then $\SBMum\rightarrow \SBMu$ and $\SBMumM \to \SBMuM$ as $m \to \infty;$
        \item \label{itm:beta-mu-closedness} Assume that $\gamma_{\Mum}=\gamma,$ $m\in \N$, for some vertex type parameter $\gamma$, then $\gamma_\mu=\gamma$ and $\beta_{\Mum}\rightarrow \beta_\mu$ as $m\rightarrow \infty$.
    \end{enumerate}
\end{proposition}
\begin{proof}
  If $\unmMum=\mdeg$,  $m\in \N$, then $\Mum \rightarrow \mu$ implies $\unmarked\mu=\lim_{m\rightarrow \infty}\unmMum=\mdeg,$ which proves \eqref{itm:alpha-closedness}.
 
For the remaining properties, note that 
    by the Skorohod representation theorem, there exists a probability space $(\Omega, \calF, \Prob)$ and a sequence of random $\T{1}$-elements $\{\TBm\}$ such that $\Law(\TBm) = \Mum$ and $\TBm \to \TB$ a.s., where $\Law(\TB)=\mu$.
    Together with Fatou's lemma and \eqref{eqn:calK}, we have 
    \begin{align*}
        \bbE_\mu\sqpr{\dego\log\cpr{\dego}}\leq \liminf_{m\rightarrow \infty}\bbE\sqpr{\degom \log \cpr{\degom}}\leq \ell,
    \end{align*}
    which proves  property \eqref{itm:Kl-closed}. 
    For property \eqref{itm:SB-convergence}, note that
    \begin{align}
        \sup_{m\in \N} \Exp \sqpr{ \degom \log \cpr{\degom}} \leq \ell < \infty,\label{eqn:degom-UI}
    \end{align}
    implies that the sequence of random variables $\{\degom\}$ is uniformly integrable. Together with the almost sure convergence $\TBm\rightarrow \TB$, we conclude that 
    \begin{align}
       \k^{(m)}=\Exp\sqpr{\degom} \to \Exp\sqpr{\dego}=\k,\quad \text{as }m\rightarrow \infty. \label{eqn:degom-conv}
    \end{align}
    In particular, the fact that $\k^{(m)}<\infty$ and $\k<\infty$ is a consequence of \eqref{eqn:degom-UI}. Now we further assume that $\k^{(m)}>0$ and $\k>0$, which ensures that $\SBMu$ and $\SBMum$ are well-defined. Let $f$ be any bounded continuous function on $\T{1},$ then by the definition of size-biasing, we have
    \begin{align*}
        \Exp_{\SBMum}\sqpr{f} & = \frac{1}{\k^{(m)}}\Exp\sqpr{ \degom f(\TBm)}.
    \end{align*}
   Since $f$ is continuous and $\TBm \to \TB$ a.s., it follows that  $\degom f(\TBm) \to \dego f(\TB)$ a.s.. The boundedness of $f$ and \eqref{eqn:degom-UI} imply the uniform integrability of $\{\degom f(\TBm)\}$. Letting $m \to \infty$ in the last display,  Vitali's convergence theorem and \eqref{eqn:degom-conv} show that  
    \begin{align*}
        \Exp_{\SBMum}\sqpr{f} = \frac{1}{\k^{(m)}} \Exp \sqpr{\degom f(\TBm)} \to \frac{1}{\k} \Exp \sqpr{\dego f(\TB)} = \Exp_{\SBMu}\sqpr{f},
    \end{align*}
   which then implies that $\SBMum \to \SBMu$ in $\P(\T{1}).$ The convergence $\SBMumM \to \SBMuM$ follows immediately since  $\SBMumM$ is a marginal of $\SBMum.$

    Next, we turn to property  \eqref{itm:beta-mu-closedness}, and assume that $\gamma_{\Mum}=\gamma$, $m \in \N.$   Note that $\Mum\rightarrow \mu$ implies that $(\unmMum)_o\rightarrow \unmarked{\mu}_o$ in $\P([q])$. Therefore, for each $i\in [q]$, $\gamma_\mu^i=\unmarked \mu_o(i)=\lim_{m\rightarrow \infty}(\unmMum)_o(i)=\gamma^i$. Next, for $i,j\in [q]$ such that $\gamma^i\gamma^j>0$, using $\unmarked E_1(i,j)(\unmarked{\TBm}) \leq \degom$, the fact that $\{\degom\}$ is uniformly integrable and the almost sure convergence $\unmarked E_1(i,j)(\unmarked{\TBm})\rightarrow \unmarked E_1(i,j)(\unmarked{\TB})$ (since $\TBm\rightarrow \TB$ a.s.) together imply that
    \begin{equation*}
        \lim_{m\rightarrow \infty}\bbE\sqpr{\unmarked E_1(i,j)(\unmarked{\TBm})}= \bbE\sqpr{\unmarked E_1(i,j)(\unmarked{\TB})}.
    \end{equation*}
    Together with the definition of $\beta_\mu$ in Definition \ref{def:type-parameter-for-mu}, the assumption that $\gamma_{\Mum}=\gamma$ and the fact that $\gamma_\mu=\gamma$, it follows that $\beta_{\Mum}\rightarrow\beta_\mu.$

\end{proof}

\subsubsection{Estimates on the typed star distribution}
\label{subs:typedstar}

Recall the definition of type parameters $\gamma_\mu$ and $\beta_\mu$ in Definition \ref{def:type-parameter-for-mu} and $\unmtruelawFE$ in Definition \ref{def:SB-unmarked-Poi}.
\begin{lemma}\label{lemma:sup-deglogdeg<sup-unm-rel-ent}
    Given the type parameters $(\gamma,\beta)$ as in \eqref{beta:gamma}, there exists a constant $C(\gamma,\beta)<\infty$ such that for any $\mdeg\in \P(\Ttstarone)$ with $\gamma_\mdeg=\gamma$, we have
    \begin{equation}\label{eqn:sup-deglogdeg<sup-unm-rel-ent}
        \bbE_{\alpha}\sqpr{\dego\log(\dego)}\leq C(\gamma,\beta)+H(\mdeg\|\Poi(\gamma,\beta)).
    \end{equation}
\end{lemma}
\begin{proof}
    Without loss of generality, we may (and will) assume that $H(\mdeg\|\Poi(\gamma,\beta))<\infty$. Denote the marginal joint law of the root type and root degree under $\mdeg$ by $\mdeg_{o,\deg}$. We use $\mdeg_{o,\deg}$ here rather than $\tilde{\alpha}$ to emphasize that we are only keeping the number of leaves but not their types. Then, using the data processing inequality in the first line, and the chain rule of relative entropy with $\gamma_\mdeg=\gamma$ and the definition of $\Poi(\gamma,\beta)$ in the second line, it follows that
    \begin{align}\label{eqn:unmarked_poi_bound}
        H(\mdeg\|\Poi(\gamma,\beta))&\geq H(\mdeg_{o,\deg}\|\Poi(\gamma,\beta)_{o,\deg})\nonumber\\
        &=\sum_{i\in [q]}\gamma^i H\left(\mdeg_{o,\deg}(\cdot |\iota_o=i)\Big\|\Poi\left(\sum_{j\in [q]}\gamma^j\beta^{ij}\right)\right).
    \end{align}
    Note that for any $\theta\in \P(\NZ)$ and $\lambda>0$, by applying the Donsker-Varadhan variational formula (\cite[Lemma 6.2.13]{DemZei10}) to bounded functions $\NZ\ni x\mapsto  (\frac{1}{2}x\log x)\wedge L$ and passing $L\rightarrow\infty$ via monotone convergence theorem, we have
    \begin{align}
        \frac{1}{2}\bbE_{\theta}[\pmb{d}\log(\pmb{d})]\leq  H(\theta\|\Poi(\lambda))+c(\lambda),\quad \text{where } c(\lambda)\coloneqq \log\bbE_{\Poi(\lambda)}\sqpr{\exp\pr{\frac{1}{2}\pmb{d}\log(\pmb{d})}}<\infty.\label{eqn:d-logd-entropy-ineq}
    \end{align}
    Therefore, using \eqref{eqn:d-logd-entropy-ineq} in the second line, and \eqref{eqn:unmarked_poi_bound} in the last line, we obtain
    \begin{align*}
        \bbE_{\mdeg}[\dego\log(\dego)]&=\sum_{i\in [q]}\gamma^i \bbE_{\mdeg_{o,\deg}(\cdot |\iota_o=i)}[\dego\log(\dego)]\\
        &\leq \sum_{i\in [q]}\gamma^i H\left(\mdeg_{o,\deg}(\cdot |\iota_o=i)\Big\|\Poi\left(\sum_{j\in [q]}\gamma^j\beta^{ij}\right)\right)+ C(\gamma,\beta)\\
        &\leq H(\mdeg\|\Poi(\gamma,\beta))+ C(\gamma,\beta),
    \end{align*}
    where
    \begin{equation*}
        C(\gamma,\beta)\coloneqq \sum_{i\in [q]}\gamma^i\cdot  c\cpr{\sum_{j\in [q]}\gamma^j\beta^{ij}}<\infty.
    \end{equation*}
\end{proof}

\begin{lemma}\label{lemma:unmarked-rf-representation-for-SB}
    Fix  type parameters $(\gamma,\beta)$ as in \eqref{beta:gamma}. For any $\mdeg\in \Pu{\Ttstarone}$
    with $\gamma_\mdeg=\gamma$, we have
    \begin{equation}
        \lj_{\gamma,\beta}(\beta_\mdeg)+H(\mdeg\|\Poi(\gamma,\beta_\mdeg))=\frac{1}{2}H(\mdeg\|\Poi(\gamma,\beta))+\frac{1}{2}H(\mdeg\|\Poi(\gamma,\beta_\mdeg)),\label{eqn:unmarked-rf-representation-for-SB}
    \end{equation}
    where $\lj_{\gamma,\beta}$ is given by \eqref{def:devtype}.
    In particular, given any sequence $\{\mdeg^{(m)}\}_{m\in \N}$ such that $\gamma_{\mdeg^{(m)}}=\gamma$  for all $m\in \N$, and 
    \begin{equation}
        \sup_{m\in \N}\sqpr{\lj_{\gamma,\beta}(\beta_{\mdeg^{(m)}})+H(\mdeg^{(m)}\|\Poi(\gamma,\beta_{\mdeg^{(m)}}))}<\infty, \label{eqn:assump-unm-rf-SB-unif-ub}
    \end{equation}
    we have 
    \begin{align}
        \sup_{m\in \N}\bbE_{\mdeg^{(m)}}\sqpr{\dego\log\cpr{\dego}}<\infty.\label{eqn:dlogd-unif-estimate-SB}
    \end{align}
\end{lemma}
\begin{proof}
    Note that if $H(\mdeg\|\Poi(\gamma,\beta_{\mdeg}))=\infty$, then \eqref{eqn:unmarked-rf-representation-for-SB} holds since $\lj_{\gamma,\beta}(\beta_\mdeg)$ and $H(\mdeg\|\Poi(\gamma,\beta))$ are both nonnegative. On the other hand, if $\lj_{\gamma,\beta}(\beta_\mdeg)=\infty$, then there exist $i,j\in [q]$ such that $\beta^{ij}=0<\beta_\mdeg^{ij}$, thus $H(\mdeg\|\Poi(\gamma,\beta))=\infty$ and \eqref{eqn:unmarked-rf-representation-for-SB} also holds. 
    Now assume that $H(\mdeg\|\Poi(\gamma,\beta_{\mdeg}))<\infty$ and $\lj_{\gamma,\beta}(\beta_\mdeg)<\infty$.  Using the definition of $\Poi(\gamma,\beta)$ in Definition \ref{def:SB-unmarked-Poi}, for any $\tau\in \Ttstarone$, we have
    \begin{align*}
        \log\cpr{\dfrac{d\Poi(\gamma,\beta_{\mdeg})}{d\Poi(\gamma,\beta)}(\tau)}&=\log\cpr{\prod_{j\in [q]}\cpr{\dfrac{e^{-\beta_{\mdeg}^{\iota_o j}\gamma^j}(\beta_{\mdeg}^{\iota_o j}\gamma^j)^{\unmarked{E}_1(j,\iota_o)(\tau)}}{e^{-\beta^{\iota_o j}\gamma^j}(\beta^{\iota_o j}\gamma^j)^{\unmarked{E}_1(j,\iota_o)(\tau)}}}}\\
        &=\sum_{j\in [q]} \gamma^j(\beta^{\iota_o j}-\beta_{\mdeg}^{\iota_o j})+ \sum_{j\in [q]}\unmarked{E}_{1}(j,\iota_o)(\tau)(\log \beta_{\mdeg}^{\iota_o j}-\log \beta^{\iota_o j}),
    \end{align*}
    where the typed edge count functional $\unmarked{E}_1(j,i)(\cdot)$ is defined as in \eqref{eqn:unmarked_E1}.
    Therefore, by   the above display and  the definition of $\beta_\mdeg$ in Definition \ref{def:type-parameter-for-mu}, it follows that  
    \begin{align*}
        H(\mdeg\| \Poi(\gamma,\beta))&=H(\mdeg\|\Poi(\gamma,\beta_{\mdeg}))+\bbE_{\mdeg}\sqpr{\log\cpr{\dfrac{d\Poi(\gamma,\beta_{\mdeg})}{d\Poi(\gamma,\beta)}(\TB)}}\\
        &=H(\mdeg\|\Poi(\gamma,\beta_{\mdeg}))+\sum_{i,j\in [q]}\gamma^i\gamma^j(\beta^{ij}-\beta_\mdeg^{ij})+\gamma^i\gamma^j\beta_\mdeg^{ij}(\log \beta_\mdeg^{ij}-\log \beta^{ij})\\
        &=H(\mdeg\|\Poi(\gamma,\beta_{\mdeg}))+2\sum_{i,j\in [q]}\gamma^i\gamma^j \ell_{\beta^{ij}}(\beta_\mdeg^{ij})\\
        &=H(\mdeg\|\Poi(\gamma,\beta_{\mdeg}))+2\lj_{\gamma,\beta}(\beta_\mdeg).
    \end{align*}
    This establishes \eqref{eqn:unmarked-rf-representation-for-SB}.

    Next, assume \eqref{eqn:assump-unm-rf-SB-unif-ub}. Then \eqref{eqn:unmarked-rf-representation-for-SB} implies that
    \begin{equation*}
        \sup_{m\in \N} H(\mdeg^{(m)}\|\Poi(\gamma,\beta))<\infty.
    \end{equation*}
    When combined with Lemma \ref{lemma:sup-deglogdeg<sup-unm-rel-ent},  this implies \eqref{eqn:dlogd-unif-estimate-SB}.
\end{proof}

\subsection{Proof of the general upper bound}\label{subsec:pf-of-general-upper-bound}

\begin{lemma}\label{lemma:commondiffJ-upper-bound}
    Suppose that $\commondiffJ(\mu;\nu,\xi)<\infty$, then
    \begin{equation}\label{eqn:commondiffJ-finite-then-conv}
        \mu[k]\rightarrow \mu \quad \text{ in }\P(\Tstarone[\X;\Y]) \text{ as }k\rightarrow \infty.
    \end{equation}
    If, in addition, that $\bbE_{\mu}[\dego\log(\dego)]<\infty$, then
    \begin{equation}
        \label{eqn:Idiffbound} 
     \lim_{k \rightarrow \infty} \commondiffJ(\mu[k];\nu[k],\xi[k]) =   \commondiffJ(\mu; \nu, \xi). 
     \end{equation}
\end{lemma}

\begin{proof}
    {\em Case 1.} Suppose that $\k_\mu=0$. Then $\commondiffJ(\mu;\nu,\xi)=H(\mu_o\|\Muind_o)<\infty$ implies that $\mu_o\ll\Muind_o$ and thus $\mu[k]=\mu_o[k]\rightarrow \mu_o=\mu$.
    Together with the joint lsc of relative entropy, Lemma \ref{lemma:all-commute}\eqref{itm:discrete-Murtdeg} and the data processing inequality, it follows that
    \begin{equation*}
        H(\mu_o\|\Muindrt)\leq \liminf_{k\rightarrow\infty}H(\mu[k]_o\|\Muind[k]_o)\leq \limsup_{k\rightarrow\infty}H(\mu_o[k]\|\Muindrt[k])\leq H(\mu_o\|\Muindrt),
    \end{equation*}
    which implies that
    \begin{equation*}
        \commondiffJ(\mu;\nu,\xi)=H(\mu_o\|\Muindrt)=\lim_{k\rightarrow\infty}H(\mu[k]_o\|\Muind[k]_o)=\lim_{k\rightarrow\infty}\commondiffJ(\mu[k];\nu[k],\xi[k]).
    \end{equation*}

    \noindent {\em Case 2.} Suppose that $\k_\mu>0$, then by \eqref{eqn:common-diffJ}, $\commondiffJ(\mu;\nu,\xi)<\infty$ implies that that $\mu\in \Pu{\Tt{1}}$, $\k_\mu\in (0,\infty)$,  
    and 
    \begin{equation}\label{eqn:finite-diffJ}
        H(\Murtdeg\|\Muindrtdeg)<\infty, \quad H(\mu\|\Mustar)<\infty \quad \text{and} \quad H(\SBMuM\|\SBMustarM)<\infty,
    \end{equation}
    where $\Muind=\rflaw[\unmarked\mu;\nu,\xi]$, $\Mustar=\Mustar[\xi]$ and 
    $\SBMu$ are 
    as in Definition \ref{def:mu-reflaw},  Definition \ref{def:Mustar} and  Definition \ref{def:SBMu}, respectively.   
    Then  Lemma \ref{lemma:abs-conti-rate-function} implies that $\mu\ll\Muind$, and thus $\mu_o\ll\Muindrt$ and $\edgecond_\mu\ll\edgecond_{\Muind}$. In addition, note that $\Mustar_o=\mu_o$ by  Lemma \ref{lemma:Mustar-prop}\eqref{itm:Mustar-rtdeg}, and $\edgecond_{\Mustar}=\xi=\edgecond_{\Muind}$  by 
    Lemma \ref{lemma:Mustar-prop}\eqref{itm:Mustar-SBmarginal},  
     the definition of $\edgecond_\mu$ in Definition \ref{def:SBMu}  and the identity $\unmarked\mu=\unmarked{\Muind}$, which follows from 
     Definition \ref{def:mu-reflaw} of $\Muind.$ 
     Next, observe that Lemma \ref{lemma:approx-arg-as-conv} and Lemma \ref{lemma:all-commute}\eqref{itm:discrete-Mustar} imply that
$\mu[k]$ and $\Mustar[k]$ defined in \eqref{eqn:Muk} satisfy 
        \begin{equation}\label{eqn:Muk-to-Mu-Mustark-to-Mustar}
        \mu[k]\rightarrow \mu \quad \text{and}\quad (\mu[k])^*[\xi[k]]=(\Mustar[\xi])[k]\rightarrow \Mustar[\xi]=\Mustar \quad \text{in }\P(\T{1})\quad \text{as }k\rightarrow \infty.
    \end{equation}
    Note that $\k_{\mu[k]}=\k_\mu\in (0,\infty)$, thus by \eqref{eqn:common-diffJ}, $\commondiffJ(\mu[k];\nu[k],\xi[k])$ can be expressed in terms of three relative entropies. We now estimate the limit of each sequence of relative entropies separately. 
    First, using the joint lsc of relative entropy and $\mu[k]_{o,\unmarked\tau}\rightarrow \Murtdeg$, due to \eqref{eqn:Muk-to-Mu-Mustark-to-Mustar}, then Lemma \ref{lemma:all-commute}\eqref{itm:discrete-Murtdeg} and the data processing inequality, it follows that  
    \begin{equation}
        H(\Murtdeg\|\Muindrtdeg)\leq \liminf_{k\rightarrow \infty }H(\mu[k]_{o,\unmarked\tau}\|\Muind[k]_{o,\unmarked\tau})=\limsup_{k\rightarrow \infty }H(\Murtdeg[k]\|\Muindrtdeg[k])\leq H(\Murtdeg\|\Muindrtdeg),\nonumber
    \end{equation}
    which yields
    \begin{equation}\label{eqn:relative-entropy-murtdeg-ub}
        \lim_{k\rightarrow\infty}H(\mu[k]_{o,\unmarked\tau}\|\Muind[k]_{o,\unmarked\tau})=H(\Murtdeg\|\Muindrtdeg).
    \end{equation}
    Likewise, using the joint lsc of relative entropy and \eqref{eqn:Muk-to-Mu-Mustark-to-Mustar}, then Lemma \ref{lemma:all-commute}\eqref{itm:discrete-Mustar} and the data processing inequality, we can obtain
    \begin{equation}\label{eqn:relative-entropy-Mu-Mustar-discrete-converge}
        \lim_{k\rightarrow \infty }H(\mu[k]\|(\mu[k])^*[\xi[k]])= H(\mu\|\Mustar[\xi]).
    \end{equation}
    Next, by Lemma \ref{lemma:Mustar-prop}\eqref{itm:Mustar-rtdeg} and the assumption that $\bbE_{\mu}[\dego\log(\dego)]<\infty$, we have 
    \begin{align*}
        \sup_{k\in \N}\bbE_{(\mu[k])^*}\sqpr{\dego\log\cpr{\dego}}&=\sup_{k\in \N}\bbE_{\mu[k]}\sqpr{\dego\log\cpr{\dego}}\\
        &=\bbE_{\mu}[\dego\log(\dego)]<\infty.
        \end{align*} 
   Therefore, \eqref{eqn:Muk-to-Mu-Mustark-to-Mustar} and
    Proposition \ref{prop:convergence-of-different-marginals}\eqref{itm:SB-convergence} together imply that  $(\overline{\mu[k]})^{1,o}\rightarrow \SBMuM$ and $(\overline{\mu[k])^*}^{1,o}\rightarrow \SBMustarM$.  Together with the joint lsc of relative entropy, properties \eqref{itm:discrete-SBMuM} and \eqref{itm:discrete-Mustar} of Lemma \ref{lemma:all-commute} and the data processing inequality, it follows that
    \begin{align}
        H(\SBMuM\|\SBMustarM)\leq \liminf_{k\rightarrow \infty}H((\overline{\mu[k]})^{1,o}\|(\overline{\mu[k])^*}^{1,o})\leq \limsup_{k\rightarrow \infty}H(\SBMuM[k]\|\SBMustarM[k])\leq H(\SBMuM\|\SBMustarM),\nonumber
    \end{align}
    which implies that
    \begin{align}
        H(\SBMuM\|\SBMustarM)=\lim_{k\rightarrow \infty}H((\overline{\mu[k]})^{1,o}\|(\overline{\mu[k])^*}^{1,o}).\label{eqn:relative-entropy-SBMu-SBMustar-converge}
    \end{align}
     Combining 
    \eqref{eqn:relative-entropy-murtdeg-ub}-\eqref{eqn:relative-entropy-SBMu-SBMustar-converge} together with the expression of $\commondiffJ$ in \eqref{eqn:common-diffJ}, we conclude \eqref{eqn:Idiffbound}.
\end{proof}

\begin{proof}[Proof of Proposition \ref{prop:dlimJ<diffJ}]

First, we show \eqref{eqn:CM-dlimJ<diffJ}.
By \eqref{eqn:CM-dlimJ}, we 
need to show that for every $\mu\in {\mathcal P}({\Tt{1}})$, 
\begin{equation} 
\label{ubd:toshow}
\liminf_{\delta\rightarrow 0}\liminf_{k\rightarrow \infty}\inf_{\mu'\in B(\mu,\delta)\cap \P(\Tk{1})}\discreteJ^{\CM,[k]}(\mu')   \leq   \diffJ^{\CM}(\mu).  \end{equation}

    To establish 
    \eqref{ubd:toshow} we may assume without loss of generality that $\diffJ^{\CM}(\mu)<\infty$. 
    Then \eqref{eqn:CM-diffJ} implies that $\unmarked\mu=\mdeg$ and $\diffJ^{\CM}(\mu)=\commondiffJ (\mu;\nu,\xi) < \infty$.   
    Therefore, \eqref{eqn:commondiffJ-finite-then-conv} in Lemma \ref{lemma:commondiffJ-upper-bound} implies that, given any $\delta > 0,$ we have $\mu[k] \in B(\mu, \delta)$ for all large enough $k$.
    Together with the definition of $\discreteJ^{\CM,[k]}$ from \eqref{eqn:def-CM-rf-k}
    and fact that $\unmarked{\mu[k]}=\unmarked\mu =\alpha$, 
    it follows that, for large enough $k$,
    \begin{align}\label{eqn:CM-dlimJ-ub}
        \inf_{\mu'\in B(\mu,\delta)\cap \P(\Tk{1})}\discreteJ^{\CM,[k]}(\mu')&\leq \diffJ^{\CM,[k]}(\mu[k])\nonumber\\   &=\commondiffJ(\mu[k];\nu[k],\xi[k]).
    \end{align}
    Moreover, note that 
    \begin{equation*}
        \bbE_{\mu}[\dego \log(\dego)]=\bbE_{\mdeg}[\dego \log(\dego)]\leq \dmax(\mdeg)\log(\dmax(\mdeg))<\infty.
    \end{equation*}
    Thus, taking the limit infimums, first as $k \to \infty$, then as $\delta\rightarrow 0$ of both sides of \eqref{eqn:CM-dlimJ-ub}, and applying \eqref{eqn:Idiffbound} in Lemma \ref{lemma:commondiffJ-upper-bound}, we arrive at \eqref{ubd:toshow}.

    Next, we show \eqref{eqn:SB-dlimJ<diffJ}. By \eqref{eqn:SB-dlimJ}, we 
need to show that for every  $\mu\in {\mathcal P}({\Tt{1}})$, 
\begin{equation} 
\label{ubd:toshow2}
\liminf_{\delta\rightarrow 0}\liminf_{k\rightarrow \infty}\inf_{\mu'\in B(\mu,\delta)\cap \P(\Tk{1})}\discreteJ^{\SB,[k]}(\mu')   \leq   \diffJ^{\SB}(\mu).  \end{equation}
We may assume without loss of generality that $\diffJ^{\SB}(\mu)<\infty$, which by \eqref{eqn:SB-diffJ} implies that $\gamma_\mu=\gamma$,  
    \begin{equation}\label{eqn:finite-SB-diffJ}
        H(\unmarked\mu\|\Poi(\gamma,\beta_\mu))<\infty, \quad \lj_{\gamma,\beta}(\beta_\mu)<\infty,\quad \text{and}\quad \commondiffJ(\mu;\nu,\xi)<\infty.
    \end{equation}
    Together with Lemma \ref{lemma:sup-deglogdeg<sup-unm-rel-ent}, which implies that $\bbE_{\mu}[\dego\log(\dego)]<\infty$, then Lemma \ref{lemma:commondiffJ-upper-bound}, it follows that 
    \begin{equation}
        \mu[k]\rightarrow \mu \quad \text{ and }\quad \lim_{k\rightarrow \infty}\commondiffJ(\mu[k];\nu[k],\xi[k])= \commondiffJ(\mu;\nu,\xi).\label{eqn:proof-SB-dlimJ-ub-1}
    \end{equation}
    Therefore, for large enough $k$,
    \begin{equation*}
        \inf_{\mu'\in B(\mu,\delta)\cap \P(\Tk{1})}\discreteJ^{\SB,[k]}(\mu')\leq \discreteJ^{\SB,[k]}(\mu[k]).
    \end{equation*}
    Thus, taking the limit infimum in $k$ in the first line, applying the definition of $\discreteJ^{\SB,[k]}$ in \eqref{eqn:def-SB-rf-k}, the fact that $\unmarked{\mu[k]}=\unmarked\mu$, which implies that $\beta_{\mu[k]}=\beta_\mu$, then \eqref{eqn:proof-SB-dlimJ-ub-1} and the expression of $\diffJ^{\SB}$ in \eqref{eqn:SB-diffJ}, it follows that

    \begin{align*}
        \liminf_{k\rightarrow \infty}\inf_{\mu'\in B(\mu,\delta)\cap \P(\Tk{1})}\discreteJ^{\SB,[k]}(\mu')&\leq \limsup_{k\rightarrow \infty}\discreteJ^{\SB,[k]}(\mu[k])\\
        &= \diffJ^{\SB}(\mu).
    \end{align*}
    Finally, taking limit infimum as $\delta\rightarrow 0$ on both sides, we arrive at \eqref{ubd:toshow2}.
\end{proof}

\section{Proof of LDP assuming lower semicontinuity of rate function}\label{sec:LDP-assuming-lsc}

\subsection{A mass-spreading result}
\label{sec:mass-spreading}
 
Given any mark distribution  $(\nu, \xi)$ on the Polish mark spaces $\X$, $\Y$, and any measure  
$\mu\in \P_u(\Ttstarone[\X;\Y])$, 
recall their discretizations $\nu[k]$, $\xi[k]$, $\X_k$, $\Y_k$ and  $\mu[k]$, $k \in \N$,  defined in Section \ref{subsec:def-of-discretization}.  The following result shows that for any (suitably regular) distribution $\mu$  supported on marked stars with marks in the finite spaces $\Xk, \Yk$,  there exists a corresponding distribution $\omega $ on the space mark stars with marks in the Polish spaces $\X$, $\Y,$ such that the projection $\omega[k]$ coincides with $\mu$ and the functional 
$\commondiffJ (\mu; \nu[k],\xi[k]) $ with respect to the discretized mark distributions coincides with the 
 functional 
$\commondiffJ (\omega; \nu,\xi)$ with respect to the original Polish mark distributions.

\begin{proposition}[Mass-spread versions] \label{prop:mass-spreading}

    Fix a mark distribution $(\nu,\xi)$ and $k\in \N.$ Let  $\mu\in \P_u(\Ttstarone[\Xk;\Yk])$ be such that $\mu\ll\Muind[k]$, where $\Muind\coloneqq \rflaw[\unmarked\mu;\nu,\xi]$ is as  in Definition \ref{def:mu-reflaw}. Then there exists $\omega=\omega(\mu,k,\nu,\xi)\in \Pu{\Tt{1}}$ such that the following statements hold:
    \begin{enumerate}
        \item \label{itm:mass-discretized} $\omega[k]=\mu$, and hence, $\unmarked\omega=\unmarked\mu$; 
        \item \label{itm:mass-rtdeg}$H(\Omegartdeg\|\Muindrtdeg)=H(\Murtdeg\|\Muind[k]_{o,\unmarked\tau})$;
        \item \label{itm:mass-Mustar} if $\k_\mu\in (0,\infty)$, then $H(\omega\|\omega^*[\xi])=H(\mu\|\Mustar[\xi[k]])$;
        \item \label{itm:mass-MustarM} if $\k_\mu\in (0,\infty)$, then $H(\bar\omega^{1,o}\|(\overline{\omega^*[\xi]})^{1,o})=H(\SBMuM\|(\overline{\mu^*[\xi[k]]})^{1,o})$. 
    \end{enumerate}
    In particular, if $\commondiffJ(\mu;\nu[k],\xi[k])<\infty$, then
    \begin{equation}\label{eqn:mass-spread-rate-function}
        \commondiffJ(\mu;\nu[k],\xi[k])=\commondiffJ(\omega;\nu,\xi)
    \end{equation}
\end{proposition}

\begin{remark}
\label{rem:massspread}
We will refer to $\omega$ as the mass-spread version of $\mu$.
\end{remark}

\begin{proof}[Proof of Proposition \ref{prop:mass-spreading}]
    For simplicity, we will omit the brackets for $\omega^*[\xi]$ and $\Mustar[\xi[k]]$, and denote them by $\omega^*$ and $\Mustar$, respectively. For every $\sigma = (\sigma,x,y) \in \Tk{1}$, define the measurable set \begin{equation}
        \label{def:Ak} 
  A^k_{\sigma}\coloneqq \pr{\tau\in \T{1}:\tau[k]=\sigma}.
  \end{equation} 
    Then $\pr{A^k_{\sigma}:\sigma\in \Tk{1}}$ forms a partition on $\T{1}$. Define $\omega=\omega(\mu,k,\nu,\xi) \in \P(\T{1})$ by
    \begin{equation}
        \omega(B)\coloneqq \sum_{\sigma\in \Tk{1}}\mu(\sigma)\dfrac{\Muind\cpr{A^k_{\sigma}\cap B}}{\Muind\cpr{A^k_{\sigma}}},\quad \forall B\in \B(\T{1}).
        \label{eqn:proof-mass-spread-1}
    \end{equation}
    Note that this is well defined since $\Muind\cpr{A^k_{\sigma}}=\Muind[k](\sigma) > 0$ whenever $\mu(\sigma)>0$ due to the assumption that $\mu\ll\Muind[k]$.
    Then property \eqref{itm:mass-discretized} follows since 
    \begin{align}
        \omega[k](\sigma)=\omega(A^k_{\sigma})=\mu(\sigma),\quad \forall \sigma\in \Tk{1}.
        \label{eqn:spread-mass-prop1}
    \end{align}

    Next, we turn to the proof of property \eqref{itm:mass-rtdeg}. 
    We first show that 
    \begin{align}
        \omega \ll \Muind. \label{eqn:proof-mass-spread-prop2a}
    \end{align}
    To this end, note that the relation $\Muind(A^k_\sigma)=\Muind[k](\sigma)$ for all $\sigma\in \Tk{1},$ \eqref{eqn:proof-mass-spread-1}, the assumption that $\mu \ll \Muind[k]$, the fact that $\eta^\mu[k]=\Law(\TB[k])$ under $\Muind$, and \eqref{def:Ak} together imply that, for any $B\in \B(\T{1})$, 
    \begin{align}
        \omega(B)&=\sum_{\sigma\in \Tk{1}}\dfrac{d\mu}{d\Muind[k]}(\sigma)\Muind\cpr{A^k_{\sigma}\cap B}\nonumber\\
        &=\bbE_{\Muind}\sqpr{\sum_{\sigma\in \Tk{1}}\dfrac{d\mu}{d\Muind[k]}(\sigma)\indf_{\pr{\TB[k]=\sigma}}\indf_{\pr{\TB\in B}}}\nonumber\\
        &=\bbE_{\Muind}\sqpr{\indf_{\pr{\TB\in B}}\cdot\cpr{\sum_{\sigma\in \Tk{1}}\dfrac{d\mu}{d\Muind[k]}(\sigma)\indf_{\pr{\TB[k]=\sigma}}}}. \nonumber
    \end{align}
    This implies \eqref{eqn:proof-mass-spread-prop2a} and in fact 
    we have
    \begin{equation}
        \frac{d\omega}{d\Muind}(\tau)=\sum_{\sigma\in \Tk{1}}\dfrac{d\mu}{d\Muind[k]}(\sigma)\indf_{\pr{\tau[k]=\sigma}}=\frac{d\mu}{d\Muind[k]}(\tau[k]).
        \label{eqn:proof-mass-spread-2}
    \end{equation}

    Next, noting  that $\Omegartdeg$ and $\Muindrtdeg$ are marginals of $\omega$ and $\Muind$, respectively, the absolute continuity in \eqref{eqn:proof-mass-spread-prop2a} implies that $\Omegartdeg\ll \Muindrtdeg$. Then, using \cite[Lemma 7.5(b)]{Gra11}, \eqref{eqn:proof-mass-spread-2} and the fact that $\Law(\TB[k]|\bfX_o,\unmarked\TB)$ depends only on $(\bfX_o[k],\unmarked\TB)$
    under $\Muind$ (which is evident from the fact that $\Muind$ is a reference law as specified in Definition \ref{def:mu-reflaw}),
    it follows that
    \begin{align}
        \dfrac{d\Omegartdeg}{d\Muindrtdeg}(X_o,\unmarked\tau)&=\bbE_{\Muind}\sqpr{\dfrac{d\omega}{d\Muind}(\TB)\bigg|\bfX_o=X_o,\unmarked\TB=\unmarked\tau}\nonumber\\
        &=\bbE_{\Muind}\sqpr{\dfrac{d\mu}{d\Muind[k]}(\TB[k])\bigg|\bfX_o=X_o,\unmarked\TB=\unmarked\tau}\nonumber\\
        &=\bbE_{\Muind}\sqpr{\dfrac{d\mu}{d\Muind[k]}(\TB[k])\bigg|\bfX_o[k]=X_o[k],\unmarked\TB=\unmarked\tau}\nonumber\\
        &=\dfrac{d\Murtdeg}{d\Muind[k]_{o,\unmarked\tau}}(X_o[k],\unmarked\tau).\label{eqn:proof-mass-spreading-3}
    \end{align}
Using \eqref{eqn:proof-mass-spreading-3} and property \eqref{itm:mass-discretized}, we have
\begin{align*}
    H(\Omegartdeg\|\Muindrtdeg)=\bbE_{\omega}\sqpr{\log \dfrac{d\Omegartdeg}{d\Muindrtdeg}(\bfX_o,\unmarked\TB)}=\bbE_{\omega}\sqpr{\log \dfrac{d\Murtdeg}{d\Muind[k]_{o,\unmarked\tau}}(\bfX_o[k],\unmarked\TB)}=H(\Murtdeg\|\Muind[k]_{o,\unmarked\tau}).
\end{align*}
This proves property \eqref{itm:mass-rtdeg}. 

Before showing property \eqref{itm:mass-Mustar} and \eqref{itm:mass-MustarM}, we first show that
\begin{equation}
    \dfrac{d\SBOmegaM}{d\SBMuindM}(XY_{1,o})=\dfrac{d\SBMuM}{d\SBMuindM[k]}(XY_{1,o}[k]),\label{eqn:pf-SBOmegaM-SBMuindM-derivative}
\end{equation}
where $XY_{1,o}\in \X\times \Y\times \X$ is the abbreviation of $(X_1,Y_{(1,o)},Y_{(o,1)},X_o)$ and $XY_{1,o}[k]$ is its discretized version.
We will again use $(\tau,X,Y)$ for elements in $\T{1}$ and $(\sigma,x,y)$ for elements in $\Tstarone[\Xk;\Yk]$, and denote $(X_v,Y_{(v,o)},Y_{(o,v)},X_o)$ by $XY_{v,o}$, $(x_v,y_{(v,o)},y_{(o,v)},x_o)$ by $xy_{v,o}$.
Observe that \eqref{eqn:proof-mass-spread-prop2a} and Lemma \ref{lemma:Mustar-abs-properties}\eqref{itm:Mu-Mustar-derivative} imply that $\omega\ll\Omegastar$, which in turn implies that $\SBOmegaM\ll\SBOmegastarM$. Now, for any $B\in \B(\X\times \Y\times \X)$, using the size-biasing relation from Lemma \ref{eqn:SBmarginal-to-integral} for the first equality, \eqref{eqn:proof-mass-spread-2} and \eqref{def:Ak} for the second equality,  
    Tonelli's theorem in the last
    line, 
    it follows that
    \begin{align}
        \SBOmegaM(B)&=\frac{1}{\k}\bbE_{\omega}\sqpr{\sum_{v\in N_o(\TB)}\indf_{\pr{\bfX\bfY_{v,o}\in B}}}\nonumber\\
        &=\frac{1}{\k}\bbE_{\Muind}\sqpr{\sum_{(\sigma,x,y)\in \Tk{1}}\mu(\sigma)\cdot \cpr{\frac{1}{\Muind(A^k_\sigma)}\indf_{\pr{\TB[k]=(\sigma,x,y)}}\sum_{v\in N_o(\TB)}\indf_{\pr{\bfX\bfY_{v,o}\in B}}}}\nonumber\\
        &=\frac{1}{\k}\bbE_{\mu}\sqpr{ \sum_{v\in N_o(\pmb\sigma)}\bbE_{\Muind} \sqpr{\left.\indf_{\pr{\bfX\bfY_{v,o}\in B}}\right| \TB[k]=(\pmb{\sigma,x,y})}}.\nonumber
    \end{align}

    Using Lemma \ref{lemma:properties-of-eta}\eqref{itm:Muind-cond-indep} to replace the conditional event $\{\TB[k]=(\pmb{\sigma},\pmb{x},\pmb{y})\}$ with $\{\bfX\bfY_{v,o}[k]=\pmb{x}\pmb{y}_{v,o}\}$ and the definition of $\Muind$, then Lemma \ref{lemma:properties-of-eta}\eqref{itm:Muind-SB} in the last line, the conditional expectation inside the expectation can be rewritten as

    \begin{align*}
         \bbE_{\Muind} \sqpr{\left.\indf_{\pr{\bfX\bfY_{v,o}\in B}}\right| \bfX\bfY_{v,o}[k]=\pmb{x}\pmb{y}_{v,o}}&=\bbE_{\nu^{\bfiota_v}\otimes \xi^{\bfiota_v\bfiota_o}\otimes \nu^{\bfiota_o}} \sqpr{\left.\indf_{B}\right| \bfX\bfY_{1,o}[k]=\pmb{x}\pmb{y}_{v,o}}\\
         &=\dfrac{\bbE_{\nu^{\bfiota_v}\otimes \xi^{\bfiota_v\bfiota_o}\otimes \nu^{\bfiota_o}}\sqpr{\indf_{B\cap \varpi_k^{-1}\cpr{\pmb{x}\pmb{y}_{v,o}}}}}{\bbE_{\nu^{\bfiota_v}\otimes \xi^{\bfiota_v\bfiota_o}\otimes \nu^{\bfiota_o}}\sqpr{\indf_{ \varpi_k^{-1}\cpr{\pmb{x}\pmb{y}_{v,o}}}}}\nonumber\\
        &=\dfrac{\SBMuindM\cpr{B\cap \varpi_k^{-1}\cpr{\pmb{x}\pmb{y}_{v,o}}}}{\SBMuindM[k]\cpr{\pmb{x}\pmb{y}_{v,o}}}\nonumber.
    \end{align*}
    Substituting this back into the previous display and using Lemma \ref{lemma:SBmarginal-to-integral}, 
    we see that
    \begin{align}
        \SBOmegaM(B)&=\bbE_{\SBMuM}\sqpr{\dfrac{\SBMuindM\cpr{B\cap \varpi_k^{-1}\cpr{\pmb{x}\pmb{y}_{1,o}}}}{\SBMuindM[k]\cpr{\pmb{x}\pmb{y}_{1,o}}}}\nonumber\\
        &=\sum_{xy_{1,o}  \in {\mathcal X} \times {\mathcal Y} \times {\mathcal X}}\SBMuM(xy_{1,o})\dfrac{\SBMuindM\cpr{B\cap \varpi_k^{-1}\cpr{xy_{1,o}}}}{\SBMuindM[k]\cpr{xy_{1,o}}}\nonumber\\
        &=\bbE_{\SBMuindM}\sqpr{\dfrac{d\SBMuM}{d\SBMuindM[k]}\cpr{\bfX\bfY_{1,o}[k]}\indf_{\pr{\bfX\bfY_{1,o}\in B}}},\nonumber
    \end{align}
    which implies \eqref{eqn:pf-SBOmegaM-SBMuindM-derivative}.

    Recall the measure 
     $\SBMu_o^{ij}$  
    specified in 
    Definition \ref{def:Mustar-aux-laws}. Since  property \eqref{itm:mass-discretized} 
    implies 
    $\overline{(\unmarked{\omega})}^{1,o}=\SBunmMuM$, by applying Lemma \ref{lemma:properties-of-eta}\eqref{itm:Muind-SB} and \cite[Lemma 7.5(b)]{Gra11} in the first line, and \eqref{eqn:pf-SBOmegaM-SBMuindM-derivative} in the second line, it follows that for any $i,j\in [q]$,
\begin{align}
    \dfrac{d\SBOmega^{ij}_o}{d\nu^j}(X_o)&=\bbE_{\SBMuindM}\sqpr{\dfrac{d\SBOmegaM}{d\SBMuindM}\cpr{\bfX\bfY_{1,o}}\bigg |\bfX_o=X_o,\bfiota_1=i,\bfiota_o=j}\nonumber\\
    &=\bbE_{\SBMuindM}\sqpr{\dfrac{d\SBMuM}{d\SBMuindM[k]}(\bfX\bfY_{1,o}[k])\bigg |\bfX_o=X_o,\bfiota_1=i,\bfiota_o=j}\nonumber\\
    &=\bbE_{\SBMuindM}\sqpr{\dfrac{d\SBMuM}{d\SBMuindM[k]}(\bfX\bfY_{1,o}[k])\bigg |\bfX_o[k]=X_o[k],\bfiota_1=i,\bfiota_o=j}\nonumber\\
    &=\dfrac{d\SBMu^{ij}_o}{d\nu[k]^j}(X_o[k]), \label{eqn:pf-SBOmega-conditional-rtlaw}
\end{align}
where the last line again invokes Lemma \ref{lemma:properties-of-eta}\eqref{itm:Muind-SB} and \cite[Lemma 7.5(b)]{Gra11}.

We now consider property  \eqref{itm:mass-Mustar}. Using \eqref{eqn:proof-mass-spread-prop2a} and  applying Lemma \ref{lemma:Mustar-abs-properties}\eqref{itm:Mu-Mustar-derivative} to $\omega$ and the fact that $\rflaw[\unmarked\omega;\nu,\xi]=\rflaw[\unmarked\mu;\nu,\xi]=\Muind$ holds by property \eqref{itm:mass-discretized} in the first equality, 
\eqref{eqn:proof-mass-spread-2}, \eqref{eqn:proof-mass-spreading-3} and \eqref{eqn:pf-SBOmega-conditional-rtlaw} in the second equality,  and combining an application of Lemma \ref{lemma:Mustar-abs-properties}\eqref{itm:Mu-Mustar-derivative} to $\mu\in \Pu{\Ttstarone[\Xk;\Yk]}$with the fact that $\mu \ll \eta^\mu[k] = \eta[\unmarked{\mu}; \nu[k], \xi[k]]$ in the last equality, it follows that $\omega \ll \omega^*$ and for $\Omegastar$-a.e. $\tau$,  
\begin{align}
    \dfrac{d\omega}{d\Omegastar}(\tau)
    &=\dfrac{d\omega}{d\Muind}(\tau)\cdot \cpr{\dfrac{d\Omegartdeg}{d\Muindrtdeg}(X_o,\unmarked\tau)\prod_{v\in N_o(\unmarked\tau)}\dfrac{d\SBOmega_o^{\iota_o\iota_v}}{d\nu^{\iota_v}}(X_v)}^{-1}\nonumber\\
    &=\dfrac{d\mu}{d\Muind[k]}(\tau[k])\cdot\cpr{\dfrac{d\Murtdeg}{d\Muind[k]_{o,\unmarked\tau}}(X_o[k],\unmarked\tau)\prod_{v\in N_o(\unmarked\tau)}\dfrac{d\SBMu_o^{\iota_o\iota_v}}{d\nu[k]^{\iota_v}}(X_v[k])}^{-1}\nonumber\\
    &=\dfrac{d\mu}{d\Mustar}(\tau[k]).\nonumber
\end{align}
Together with \eqref{itm:mass-discretized}, we obtain
\begin{align*}
    H(\omega\|\Omegamstar)=\bbE_{\omega}\sqpr{\log \dfrac{d\omega}{d\Omegastar}(\TB)}=\bbE_{\omega}\sqpr{\log \dfrac{d\mu}{d\Mustar}(\TB[k])}=H(\mu\|\Mustar).
\end{align*}
This shows \eqref{itm:mass-Mustar}.

    Next, we show property \eqref{itm:mass-MustarM}. Note that $\mu\ll\Muind[k]$ and Lemma \ref{lemma:Mustar-abs-properties}\eqref{itm:Mu-Mustar-derivative} implies that $\mu\ll\Mustar$ and thus $\SBMuM\ll\SBMustarM$.
    Therefore,
    by
    applying Lemma \ref{lemma:properties-of-eta}\eqref{itm:Muind-SB} to $\SBMuindM[k]$, and Lemma \ref{lemma:Mustar-prop}\eqref{itm:Mustar-SBmarginal} to $\SBMustarM$ in the first line, property \eqref{itm:mass-discretized} and \eqref{eqn:pf-SBOmega-conditional-rtlaw} in the second line, it follows that
    \begin{align*}
        \dfrac{d\SBMuM}{d\SBMuindM[k]}\cpr{XY_{1,o}[k]}&=\dfrac{d\SBMu_o^{\iota_o\iota_1}}{d\nu[k]^{\iota_1}}(X_1[k])\dfrac{d\SBMu_o^{\iota_1\iota_o}}{d\nu[k]^{\iota_o}}(X_o[k])\dfrac{d\SBMuM}{d\SBMustarM}\cpr{XY_{1,o}[k]}\nonumber\\
        &=\dfrac{d\SBMu_o^{\iota_o\iota_1}}{d\nu[k]^{\iota_1}}(X_1[k])\dfrac{d\SBMu_o^{\iota_1\iota_o}}{d\nu[k]^{\iota_o}}(X_o[k])\dfrac{d\SBMuM}{d\SBMustarM}\cpr{XY_{1,o}[k]}\nonumber\\
        &=\dfrac{d\SBOmega_o^{\iota_o\iota_1}}{d\nu^{\iota_1}}(X_1)\dfrac{d\SBOmega_o^{\iota_1\iota_o}}{d\nu^{\iota_o}}(X_o)\dfrac{d\SBMuM}{d\SBMustarM}\cpr{XY_{1,o}[k]}\nonumber.
    \end{align*}

    Together with \eqref{eqn:pf-SBOmegaM-SBMuindM-derivative} and Lemma \ref{lemma:Mustar-prop}\eqref{itm:Mustar-SBmarginal}, for any $B\in \B(\X\times \Y\times \X)$, we obtain 
    
    \begin{align}
        \SBOmegaM(B)&=\bbE_{\SBMuindM}\sqpr{\dfrac{d\SBOmega_o^{\bfiota_o\bfiota_1}}{d\nu^{\bfiota_1}}(\bfX_1)\dfrac{d\SBOmega_o^{\bfiota_1\bfiota_o}}{d\nu^{\bfiota_o}}(\bfX_o)\dfrac{d\SBMuM}{d\SBMustarM}\cpr{\bfX\bfY_{1,o}[k]}\indf_{\pr{\bfX\bfY_{1,o}\in B}}}\nonumber\\
        &=\bbE_{\SBOmegastarM}\sqpr{\dfrac{d\SBMuM}{d\SBMustarM}\cpr{\bfX\bfY_{1,o}[k]}\indf_{\pr{\bfX\bfY_{1,o}\in B}}},\nonumber
    \end{align}
    which implies that
    \begin{align}
        \dfrac{d\SBOmegaM}{d\SBOmegastarM}(XY_{1,o})=\dfrac{d\SBMuM}{d\SBMustarM}(XY_{1,o}[k]).\nonumber
    \end{align}
    Together with \eqref{itm:mass-discretized}, we obtain
\begin{align*}
    H(\SBOmegaM\|\SBOmegastarM)
    =\bbE_{\SBOmegaM}\sqpr{\log \dfrac{d\SBMuM}{d\SBMustarM}(\bfX\bfY_{1,o}[k])}=H(\SBMuM\|\SBMustarM).
\end{align*}
This shows \eqref{itm:mass-MustarM}.

    Finally, given $\mu\in \P(\Tstarone[\Xk;\Yk])$ such that $\commondiffJ(\mu;\nu[k],\xi[k])<\infty$, if $\k_\mu=0$, then \eqref{itm:mass-discretized} and \eqref{itm:mass-rtdeg} imply that
    \begin{equation*}
        \commondiffJ(\mu;\nu[k],\xi[k])=H(\mu_o\|\rflaw[\unmarked\mu;\nu[k],\xi[k]])=H(\omega_o\|\rflaw[\unmarked\omega;\nu,\xi])=\commondiffJ(\omega;\nu,\xi),
    \end{equation*}
    which implies \eqref{eqn:mass-spread-rate-function}. If $\k_\mu>0$, then \eqref{itm:mass-rtdeg}-\eqref{itm:mass-MustarM} together implies \eqref{eqn:mass-spread-rate-function}.
\end{proof}

\begin{lemma}\label{lemma:tail-estimate-relative-entropy}
    Let $(\calS,\B(\calS))$ be  a Borel measurable space. For any $P,Q\in \P(\calS)$, $A\in \B(\calS)$ and $\lambda>0$, we have
    \begin{equation}\label{eqn:tail-estimate-relative-entropy}
        P(A)\leq \frac{1}{\lambda}H(P\|Q)+\frac{e^{\lambda}-1}{\lambda}Q(A).
    \end{equation}
\end{lemma}
\begin{proof}
    Using the Donsker-Varadhan variational formula \cite[Lemma 6.2.13]{DemZei10} 
    with the measurable function $f=\lambda\cdot\indf_{A}$, and using the inequality $\log(1+x)\leq x$, we have
    \begin{align}
        H(P\|Q)&\geq \lambda P(A)-\log \bbE_{Q}\sqpr{\exp\pr{\lambda \indf_A}}\nonumber\\
        &=\lambda P(A)-\log \cpr{1-Q(A)+e^\lambda Q(A)}\nonumber\\
        &\geq \lambda P(A)-(e^\lambda-1)Q(A),\nonumber
    \end{align}
    which implies \eqref{eqn:tail-estimate-relative-entropy}.
\end{proof}

\begin{proposition}\label{prop:distance-mass-spreading}
    Fix a mark distribution $(\nu,\xi)$ and a corresponding sequence of tagged partitions $\{\A_{k},\B_{k}\}_{k\in \N}$
    as described in Section \ref{subsec:def-of-discretization}.
    Let  $\mu\in \P(\T{1})$ with $\k_\mu\in (0,\infty)$
    be given,  and consider a sequence $\pr{\Mum;m\in \N}$ with the following properties:
    \begin{enumerate}
        \item\label{itm:massconv-Xkm}
        $\Mum \in \P(\Tkm{1})$ $\forall m\in \N$,
        for some $\{k(m)\}_{m \in \N} \subset \N$ with $\lim_{m \to \infty} k(m) = \infty$; 
        \item \label{itm:massconv-mu-conv} $\Mum \to \mu$ in $\P(\T{1})$ as $m \to \infty$;
        \item \label{itm:massconv-suprf} $\displaystyle \sup_{m\in \N} \commondiffJ(\Mum;\nu[k(m)],\xi[k(m)])<\infty$;
        \item \label{itm:massconv-sup-dlogd}$\displaystyle \sup_{m\in \N}\bbE_{\Mum}\sqpr{\dego\log(\dego)}<\infty.$
    \end{enumerate}
    If   $\Omegam\coloneqq \omega(\Mum,k(m),\nu,\xi)$ is the mass-spread version   of $\Mum$ from Proposition \ref{prop:mass-spreading}, then  as $m\rightarrow \infty$,
    \begin{equation}\label{eqn:distance-mass-spreading}
        \Omegam\rightarrow \mu \quad \text{ in }\P(\T{1})
    \end{equation}
    and
    \begin{equation}\label{eqn:SB-distance-mass-spreading}
        \SBOmegamM\rightarrow \SBMuM \quad \text{ in }\P(\X\times \Y\times \X).
    \end{equation}
\end{proposition}
\begin{proof}
    Note that the assumption that $\k_\mu\in (0,\infty)$, assumptions  \eqref{itm:massconv-mu-conv} and \eqref{itm:massconv-sup-dlogd} of 
    $\{\Mum\}$ 
    and Proposition \ref{prop:convergence-of-different-marginals}\eqref{itm:SB-convergence} together imply that $\k^{(m)}\coloneqq \k_{\Mum}\rightarrow \k_\mu\in (0,\infty)$.

    Fix $M\in \N$ such that $\k^{(m)}\in (0,\infty)$ for all $m\geq M$, and 
    for each $m\geq M$, let $\Mumind\coloneqq \rflaw[\unmOmegam;\nu,\xi].$ Note by  Proposition \ref{prop:mass-spreading}\eqref{itm:mass-discretized},      that we can also write $\Mumind =\rflaw[\unmMum;\nu,\xi]$. Then assumption \eqref{itm:massconv-suprf} and Lemma \ref{lemma:abs-conti-rate-function} together imply that $\Mum\ll\Muind[k(m)]$
    . Again, when the dependency on the edge distribution is clear, we shall denote $\Omegamstar[\xi]$ and $\Mumstar[\xi[k(m)]]$ simply by $\Omegamstar$ and $\Mumstar$, respectively. 
   Using parts \eqref{itm:mass-rtdeg} and \eqref{itm:mass-MustarM} of Proposition \ref{prop:mass-spreading},  and Proposition \ref{prop:SB-relative-estimate-commondiffJ} for each $\Mum$ with $m\geq M$, together with the assumption \eqref{itm:massconv-suprf} and the definition of $\commondiffJ$ in Definition \ref{def:common-diffJ}, 
   it follows that
    \begin{align}
        \sup_{m\in \N}H(\Omegamrtdeg\|\Mumindrtdeg)&=\sup_{m\in \N}H(\Mumrtdeg\|\Mumind[k(m)]_{o,\unmarked\tau})<\infty;\label{eqn:sup-Omegamrtdeg}\\
        \sup_{m\in \N}H(\SBOmegamM\|\SBOmegamstarM)&=\sup_{m\in \N}H(\SBMumM\|\SBMumstarM)<\infty.\label{eqn:sup-SBOmegam-SBOmegamstar}
    \end{align}

    Now, picking the bounded-Lipschitz distance $d_{BL}$ (which induces the weak topology) on $\P(\T{1})$, using  Proposition \ref{prop:mass-spreading}\eqref{itm:mass-discretized} in the second line, \eqref{eqn:disc-vertex}, \eqref{eqn:disc-edge} and the fact that $f$ is $1$-Lipschitz and bounded by $1$ in the third line, the union bound in the fourth line, and the definition of $\edgecond_\mu$ in Definition \ref{def:SBMu} in the last line, we obtain
    \begin{align}\label{eqn:spreaded-distance-to-tail-prob}
        &d_{BL}(\Omegam,\Mum)\nonumber\\
        &\leq \sup_{f\in BL(\T{1})}\bbE_{\Omegam}\sqpr{\left|f(\TB)-f(\TB[k(m)])\right|}\nonumber\\
        &\leq \frac{1}{2k(m)}+2 \Omegam\cpr{\T{1}\setminus \Tstarone[\Xcpt{k(m)};\Ycpt{k(m)}]}\nonumber\\
        &\leq \frac{1}{2k(m)}+2 \bbE_{\Omegam}\sqpr{\indf_{\pr{\bfX_o\notin \Xcpt{k(m)}}}+\sum_{v\in N_o(\TB)}\indf_{\pr{\bfX_v\notin \Xcpt{k(m)}}}+\sum_{v\in N_o(\TB)}\indf_{\pr{(\bfY_{(v,o)},\bfY_{(o,v)})\notin \Ycpt{k(m)}}}}\nonumber\\
       &\leq \frac{1}{2k(m)}+2 \Omegam_o(\X\setminus\Xcpt{k(m)})+2\k^{(m)} (\SBOmegam)_o(\X\setminus\Xcpt{k(m)})+2\k^{(m)}\edgecond_{\Omegam}(\Y\setminus\Ycpt{k(m)}).
    \end{align}

    Next, we show that the right-hand side of \eqref{eqn:spreaded-distance-to-tail-prob} converges to $0$ as $m\rightarrow \infty$. 
To this end, first observe that \eqref{eqn:sup-Omegamrtdeg} and the data processing inequality of relative entropy imply that
    \begin{equation}\label{eqn:sup-Omegamrt}
        \sup_{m\in \N}H(\Omegam_o\|\Mumindrt)<\infty.
    \end{equation}
    Together with Lemma \ref{lemma:tail-estimate-relative-entropy} (applied with  $P = \Omegam_o$, $Q = \Mumindrt$, $A = \X\setminus \Xcpt{k(m)}$ and $\lambda=k(m)$), the fact that $\Mumindrt=\sum_{i\in [q]}\gamma_{\Mum}^i \cdot \nu^i$
    is a mixture of $(\nu^i)_{i\in [q]},$ and \eqref{eqn:nu_tight}, it follows that
    \begin{align}\label{eqn:Omegamrt-tail-to-0}
        \Omegam_o(\X\setminus \Xcpt{k(m)})&\leq \frac{1}{k(m)}H(\Omegam_o\|\Mumindrt)+\frac{e^{k(m)}-1}{k(m)}\Mumindrt\cpr{\X\setminus \Xcpt{k(m)}} \nonumber\\
        &\leq \frac{1}{k(m)}H(\Omegam_o\|\Mumindrt)+\frac{e^{k(m)}-1}{k(m)}\cdot \exp\pr{-k(m)^2}\rightarrow 0 \quad \text{as }m\rightarrow \infty.
    \end{align}
    Together with \eqref{itm:massconv-sup-dlogd}, which implies the uniformly integrability of $\{\deg_o(\TB^{(m)})\}_{m\in \N}$, where $\Law(\TB^{(m)}) = \Omegam,$ we then obtain
    \begin{align}\label{eqn:SBOmegamrt-tail-to-0}
        (\SBOmegam)_o(\X\setminus \Xcpt{k(m)})&=\frac{1}{\k}\bbE_{\Omegam}\sqpr{\deg_o(\TB^{(m)})\indf_{\pr{\bfX_o\notin \Xcpt{k(m)}}}}\rightarrow 0\quad \text{as }m\rightarrow \infty.
    \end{align}

    Next, recalling that $\edgecond_{\Omegam}$ denotes the edge mark marginal of $\SBOmegamM$, thus Lemma \ref{lemma:Mustar-prop}\eqref{itm:Mustar-SBmarginal}, Proposition \ref{prop:mass-spreading}\eqref{itm:mass-discretized}, the fact that $\Mumind=\rflaw[\unmMum;\nu,\xi]$ and Lemma \ref{lemma:properties-of-eta}\eqref{itm:Muind-SB} together show that 
    \begin{equation*}
        \edgecond_{\Omegamstar}=\sum_{i,j \in [q]}\overline{(\unmarked{\omega^{(m)}})}^{1,o}(i,j)\cdot \xi^{ij}=\sum_{i,j \in [q]}\overline{(\unmarked{\mu^{(m)}})}^{1,o}(i,j)\cdot \xi^{ij}=\edgecond_{\Mumind}.
    \end{equation*} 
    Together with the data processing inequality and \eqref{eqn:sup-SBOmegam-SBOmegamstar}, this implies  that
    \begin{align}\label{eqn:sup-Omegamedgecond}
    \sup_{m\in \N}H(\edgecond_{\Omegam}\|\edgecond_{\Mumind})
        = \sup_{m\in \N}H(\edgecond_{\Omegam}\|\edgecond_{\Omegamstar}) \leq 
       \sup_{m\in \N}H(\SBOmegamM\|\SBOmegamstarM) <\infty.
    \end{align}
    When combined with Lemma \ref{lemma:tail-estimate-relative-entropy} (applied with  $P = \edgecond_{\Omegam}$, $Q = \edgecond_{\Mumind}$, $A = \Y\setminus \Ycpt{k(m)}$ and $\lambda=k(m)$), the fact that $\edgecond_{\Mumind}=(\k_\mu)^{-1}\sum_{i,j\in [q]}\gamma_{\Mum}^i\gamma_{\Mum}^j\beta_{\Mum}^{ij}\cdot \xi^{ij}$ 
    is a mixture of $(\xi^{ij})_{i,j\in [q]}$ and \eqref{eqn:xi_tight}, it follows that
    \begin{align}\label{eqn:edgecond-tail-to-0}
        \edgecond_{\Omegam}(\Y\setminus \Ycpt{k(m)})&\leq \frac{1}{k(m)}H(\edgecond_{\Omegam}\|\edgecond_{\Mumind})+\frac{e^{k(m)}-1}{k(m)}\edgecond_{\Mumind}\cpr{\Y\setminus \Ycpt{k(m)}} \nonumber\\
        &\leq \frac{1}{k(m)}H(\edgecond_{\Omegam}\|\edgecond_{\Mumind})+\frac{e^{k(m)}-1}{k(m)}\cdot \exp\pr{-k(m)^2}\rightarrow 0 \quad \text{as }m\rightarrow \infty.
    \end{align}
    Substituting  \eqref{eqn:Omegamrt-tail-to-0}, \eqref{eqn:SBOmegamrt-tail-to-0}, and \eqref{eqn:edgecond-tail-to-0} into \eqref{eqn:spreaded-distance-to-tail-prob}, we obtain 
    \begin{equation*}
        d_{BL}(\Omegam,\Mum)\rightarrow 0,\quad \text{as }m\rightarrow \infty.
    \end{equation*}
    Since $\Mum \to \mu$ by \eqref{itm:massconv-mu-conv},   we conclude that \eqref{eqn:distance-mass-spreading} holds. Moreover, Proposition \ref{prop:mass-spreading}\eqref{itm:mass-discretized} implies that $\unmarked{\Omegam}=\unmarked{\Mum}$, which then implies that the boundedness condition   \eqref{itm:massconv-sup-dlogd} also holds  when 
    $\{\Mum\}_{m\in \N}$ is replaced by $\{\Omegam\}_{m\geq M}$, and that $\k_{\Omegam}=\k^{(m)}\in (0,\infty)$ for $m\geq M$. Therefore, using \eqref{eqn:distance-mass-spreading} and \eqref{itm:massconv-sup-dlogd} with $\Omegam$ in place of $\Mum$, and invoking Proposition \ref{prop:convergence-of-different-marginals}\eqref{itm:SB-convergence} for the sequence $\Omegam$, we conclude \eqref{eqn:SB-distance-mass-spreading}.

\end{proof}

\subsection{A convergence property of $\Mustar$}
\begin{lemma}\label{lemma:continuity-of-Mustar}
    Given any sequence $\Mum\rightarrow \mu$ in $\P(\Tt{1})$ such that $\SBMumrt\rightarrow \SBMu_o$ in $\P(\X)$, and any sequence of edge mark distributions $\xim=((\xim)^{ij})_{i,j\in [q]}$ such that $(\xim)^{ij}\rightarrow \xi^{ij}$ in $\P(\Y)$ as $m\rightarrow \infty$, for all $i,j\in [q]$, we have
    \begin{equation}\label{eqn:Mustar-conti}
        \Mumstar[\xim]\rightarrow \Mustar[\xi].
    \end{equation}
\end{lemma}

\begin{proof}
    Note that by the assumption, we have $\Mumrtdeg\rightarrow \Murtdeg$. Since $\Ttstarone$ is discrete, thus for $\unmarked\mu$-a.e. $\unmarked\tau\in \Ttstarone$, $\Mum_{o|\unmarked\tau}(\cdot|\unmarked\tau)\rightarrow \mu_{o|\unmarked\tau}(\cdot|\unmarked\tau)$ in $\P(\X)$.
    As a consequence, for any bounded continuous function $f:\T{1}\rightarrow \R$, since $f\circ\quomap:\Tprod{1}\rightarrow \R$ is bounded and continuous, using the definition of $\Mumstar$ in the second line, disintegration in the third line and the convergence of $\xi^{(m)}$, $\Mum_{o|\unmarked\tau}$, $\unmarked\Mum$ and $\SBMum_o^{ij}$ in the fourth line, it follows that

\begin{align}
    &\lim_{m\rightarrow \infty}\bbE_{\Mumstar[\xim]}\sqpr{f}\nonumber\\
    &= \lim_{m\rightarrow \infty} \int \left( \int f(\quomap(t)) \prod_{v\in N_o(\unmarked{\tau})} d(\overline{\Mum})_o^{\iota_o\iota_v}(x_v) \, d(\xim)^{\iota_o\iota_v}(y_{(o,v)},y_{(v,o)}) \right) d\Mumrtdeg(x_o,\unmarked\tau) \nonumber\\
    &= \lim_{m\rightarrow \infty} \int \left( \int \left( \int f(\quomap(t)) \prod_{v\in N_o(\unmarked{\tau})} d(\overline{\Mum})_o^{\iota_o\iota_v}(x_v) \, d(\xim)^{\iota_o\iota_v}(y_{(o,v)},y_{(v,o)}) \right) d\Mum_{o|\unmarked\tau}(x_o) \right) d\unmarked{\Mum}(\unmarked\tau) \nonumber\\
    &= \int \left( \int \left( \int f(\quomap(t)) \prod_{v\in N_o(\unmarked{\tau})} d\SBMu_o^{\iota_o\iota_v}(x_v) \, d\xi^{\iota_o\iota_v}(y_{(o,v)},y_{(v,o)}) \right) d\mu_{o|\unmarked\tau}(x_o) \right) d\unmarked{\mu}(\unmarked\tau) \nonumber\\
    &= \Mustar[\xi](B).\nonumber
\end{align}
     This proves \eqref{eqn:Mustar-conti}.
\end{proof}

\subsection{Proof of the lower bound $\dlimJ\geq \diffJ$} \label{sec:proof_of_LDP_given_lsc}
We now prove Proposition \ref{prop:dlimJ>diffJ-given-lsc}. Recall the double-limit form $\dlimJ$ and the difference form $\diffJ$ (for both UG and SB) from \eqref{eqn:CM-dlimJ}, \eqref{eqn:SB-dlimJ}, \eqref{eqn:CM-diffJ} and \eqref{eqn:SB-diffJ}. Throughout this section, for simplicity, we will use $\dlimJ$ and $\diffJ$ to denote the corresponding terms for both $\CM$ and $\SB$ when there is no ambiguity. 
\begin{proof}[Proof of Proposition \ref{prop:dlimJ>diffJ-given-lsc}]
    Assume without loss of generality that $\dlimJ(\mu)<\infty$. Let $\varepsilon>0$. 
    Then by the definitions of $\dlimJ$ in \eqref{eqn:CM-dlimJ} and \eqref{eqn:SB-dlimJ}, there exists a sequence $\pr{\mu^{(m)};m\in \N}$ such that $\mu^{(m)} \in \Pu{\Ttkm{1}}$ for some $k(m)\rightarrow \infty$, $\mu^{(m)} \to \mu$ in $\P(\T{1})$ as $m \to \infty,$ and
    \begin{align}\label{eqn:CM-ub-approx-seq}
        \sup_{m\in \N}\discreteJ^{\CM,[k(m)]} (\mu^{(m)})\leq \dlimJ^{\CM}(\mu) + \varepsilon,
    \end{align}
    \begin{align}\label{eqn:SB-ub-approx-seq}
        \sup_{m\in \N}\discreteJ^{\SB,[k(m)]} (\mu^{(m)})\leq \dlimJ^{\SB}(\mu) + \varepsilon. 
    \end{align}
    where the explicit forms of $\discreteJ^{\CM,[k(m)]}$ and $\discreteJ^{\SB,[k(m)]}$ in terms of $\commondiffJ$ and other quantities are given in \eqref{eqn:def-CM-rf-k} and \eqref{eqn:def-SB-rf-k}, respectively. 
    Moreover, in  the $\CM$ case, it  follows from  \eqref{eqn:def-CM-rf-k} that  $\unmarked{\Mum}=\mdeg$, $\forall m\in \N$, 
\begin{equation}\label{eqn:common_rf_finite}
        \sup_{m\in \N}\commondiffJ(\mu^{(m)};\nu[k(m)],\xi[k(m)])<\infty. 
    \end{equation}
    and, since  $\dmax < \infty$, trivially 
\begin{equation}\label{eqn:deglogdeg_finite}
        \sup_{m\in \N} \bbE_{\mu^{(m)}}\sqpr{\dego\log(\dego)}<\infty.
    \end{equation} 
    The last two displays also hold 
     in the $\SB$ case, since 
     \eqref{eqn:def-SB-rf-k} immediately implies \eqref{eqn:common_rf_finite}, 
     as well as 
    $\gamma_{\Mum}=\gamma$, $\forall m\in \N$  and 
    \[   \sup_{m\in \N}\sqpr{\lj_{\gamma,\beta}(\beta_{\Mum})+H(\Mum\|\Poi(\gamma,\beta_{\Mum}))}<\infty, \]
which, by Lemma \ref{lemma:unmarked-rf-representation-for-SB}, implies   that 
\eqref{eqn:deglogdeg_finite} holds. 
Then by Proposition \ref{prop:convergence-of-different-marginals}\eqref{itm:alpha-closedness}, it follows that     
$\unmarked{\mu}=\mdeg$ in the $\CM$ case, and $\gamma_\mu=\lim_{m\rightarrow\infty}\gamma_{\Mum}=\gamma$ in the $\SB$ case.
    
    \noindent
    {\em Case 1: Assume that $\k_\mu\in (0,\infty)$, which always hold for the $\CM$ case.}

    First, since $\Mum\rightarrow \mu$ and \eqref{eqn:deglogdeg_finite} holds,  by Proposition \ref{prop:convergence-of-different-marginals}\eqref{itm:SB-convergence}, it follows that $\k^{(m)}\coloneqq \k_{\Mum}\rightarrow \k_\mu$ and $\SBMumM\rightarrow \SBMuM.$ Together with the fact that $\Mum\in \Pu{\Ttkm{1}}$, we obtain $\mu\in \Pu{\Tt{1}}$. Next, we argue that 
    \begin{equation}
        \label{eqn:toshow1}
    H(\SBMuM\|\SBMustarM)<\infty\quad \text{and}\quad H(\Murtdeg\|\Muindrtdeg)<\infty. 
    \end{equation}
    Since $\mu\in \Pu{\Tt{1}}$, together with \eqref{eqn:common-diffJ},  this would   imply that
    \begin{equation}
        \commondiffJ(\mu;\nu,\xi)=H(\Murtdeg\|\Muindrtdeg)+H(\mu\|\Mustar)-\frac{\k_\mu}{2}H(\SBMuM\|\SBMustarM).\label{eqn:pf-of-dlim>diff-form-rf}
    \end{equation}
    Towards showing \eqref{eqn:toshow1}, first note that $\SBMumM\rightarrow \SBMuM$  implies $\SBMum_o \rightarrow \SBMu_o$.
    Lemma \ref{lemma:continuity-of-Mustar} then implies that 
    \begin{equation}\label{eqn:Mumstar-conv-Mustar}
        \Mumstar\coloneqq \Mumstar[\xi[k(m)]]\rightarrow \Mustar[\xi]\eqqcolon \Mustar, 
    \end{equation}
    as $m \to \infty.$
    Fix  $M\in \N$ such that $\k^{(m)}\in (0,\infty)$ for $m\geq M$ and in the remaining part of {\em Case 1}, we shall only deal with $m\geq M$. 
   
   We  have $\unmarked{(\mu^{(m)})^*} =\unmarked{\mu^{(m)}}$ and so 
    \eqref{eqn:deglogdeg_finite} holds with  $\Mumstar$ in place of $\Mum$.  
   Thus, we 
   can 
    apply Proposition \ref{prop:convergence-of-different-marginals}\eqref{itm:SB-convergence} again, this time 
    to the convergent sequence 
    $\Mumstar \to \Mustar$,
    to conclude that 
    \[ \SBMumstarM\rightarrow \SBMustarM. \]
    Also, note that 
   $\unmarked{\Mumind} = \unmarked{\Mum}$ 
   and $\unmMum\rightarrow \unmarked\mu$, since $\Mumind\coloneqq \rflaw[\unmarked{\Mum};\nu,\xi]$, and $\Mum \rightarrow \mu$. This implies   
   \eqref{eqn:deglogdeg_finite} holds with $\Mumind$ in place of $\Mum$, and also  
   \[ \Mumindrtdeg[k(m)]\rightarrow \Muindrtdeg. \]
    The last two displays, together with the joint lsc of relative entropy, imply the desired bounds:
    \begin{align}
        H(\SBMuM\|\SBMustarM)\leq \liminf_{m\rightarrow \infty} H(\SBMumM\|\SBMumstarM)<\infty, \nonumber
    \end{align}
   and 
 \begin{align}
        H(\Murtdeg\|\Muindrtdeg)\leq \liminf_{m\rightarrow \infty}H(\Mumrtdeg\|\Mumindrtdeg[k(m)])<\infty,\nonumber
    \end{align} 
    where the finiteness in both displays follows from  \eqref{eqn:SB-relative-estimate-commondiffJ} of Proposition \ref{prop:SB-relative-estimate-commondiffJ}  and \eqref{eqn:common_rf_finite}.

    Next, using the assumption that $\Mum\rightarrow \mu$, 
        \eqref{eqn:Mumstar-conv-Mustar}, and  the joint lsc of relative entropy in the first line, the definition \eqref{eqn:common-diffJ} of $\commondiffJ$ and \eqref{eqn:common_rf_finite}
      in the second line, and Proposition \ref{prop:SB-relative-estimate-commondiffJ} and \eqref{eqn:common_rf_finite} in the last line, it follows that
    \begin{align}\label{eqn:Mu-Mustar-finite-given-dlimJ}
        H(\mu\|\Mustar)&\leq \liminf_{m\rightarrow \infty} H(\Mum\|\Mumstar)\nonumber\\
        &\leq \limsup_{m\rightarrow \infty} \cpr{\commondiffJ(\Mum;\nu[k(m)],\xi[k(m)])+\frac{\k^{(m)}}{2}H(\SBMumM\|\SBMumstarM)}\nonumber\\
        &\leq 2\limsup_{m\rightarrow \infty }\commondiffJ(\Mum;\nu[k(m)],\xi[k(m)])<\infty.
    \end{align}
    Given the definition 
     of $\commondiffJ$ in \eqref{eqn:common-diffJ}, relations 
    \eqref{eqn:toshow1} and \eqref{eqn:Mu-Mustar-finite-given-dlimJ} together with the fact that $\mu \in \Pu{\Tt{1}}$ imply 
     that
    \begin{equation}
        \commondiffJ(\mu;\nu,\xi)<\infty.\label{eqn:pf-commondiff-limit-finite}
    \end{equation}
    
    Next, note that 
      \eqref{eqn:common_rf_finite} and 
       Lemma \ref{lemma:abs-conti-rate-function} imply $\Mum\ll\Mumind$. 
    Then applying Proposition \ref{prop:mass-spreading} to each $\Mum$ with mark distribution $(\nu,\xi)$, denoting $\Omegam \coloneqq \omega(\Mum,k(m),\nu,\xi) \in \P_u(\Tt{1})$, and using \eqref{eqn:common_rf_finite} to invoke \eqref{eqn:mass-spread-rate-function} in Proposition \ref{prop:mass-spreading},
    it follows that for all $m$,  
    \begin{align}
        \commondiffJ(\Mum;\nu[k(m)],\xi[k(m)])=\commondiffJ(\Omegam;\nu,\xi). 
        \label{eqn:pf-commondiff-to-mass-spread}
    \end{align} 
     Moreover, given  $\Mum\rightarrow \mu$,  \eqref{eqn:common_rf_finite}, \eqref{eqn:deglogdeg_finite} and the assumption that $\k_\mu\in (0,\infty)$, we can apply Proposition \ref{prop:distance-mass-spreading} 
     to conclude that $\Omegam\rightarrow \mu$ in $\P(\T{1})$. Then, invoking the lsc assumption for $\diffJ^{\CM}$ in the first line below, the fact that $\unmarked{\Omegam}=\unmarked{\Mum}=\mdeg$ in the second line, \eqref{eqn:pf-commondiff-to-mass-spread} in the third line, the definition of $\discreteJ^{\CM,[k(m)]}$ from \eqref{eqn:def-CM-rf-k} and $\unmMum=\mdeg$ in the fourth line, 
     and \eqref{eqn:CM-ub-approx-seq} in the last line, it follows that
    \begin{align}
        \diffJ^{\CM}(\mu)&\leq \liminf_{m\rightarrow \infty}\diffJ^{\CM}(\Omegam)\nonumber\\
        &=\liminf_{m\rightarrow \infty}\commondiffJ(\Omegam;\nu,\xi)\nonumber\\
        &=\liminf_{m\rightarrow \infty}\commondiffJ(\Mum;\nu[k(m)],\xi[k(m)])\nonumber\\
        &=\liminf_{m\rightarrow \infty}\discreteJ^{\CM,[k(m)]}(\Mum)\nonumber\\
        &\leq \dlimJ^{\CM}(\mu)+\varepsilon\nonumber.
    \end{align}
    Since $\varepsilon>0$ is arbitrary, this proves $\dlimJ^{\CM}(\mu)\geq \diffJ^{\CM}(\mu).$ Moreover, noting that in the $\CM$ case we have  $\k_\mu=\k_{\mdeg}\in (0,\infty)$, we conclude $\dlimJ^{\CM}\geq \diffJ^{\CM}.$
    
    Likewise, using the lsc assumption for $\diffJ^{\SB}$ in the first line, the definition of $\diffJ^{\SB}$ from \eqref{eqn:SB-diffJ} in the second line, the fact that $\unmarked{\Omegam}=\unmarked{\Mum}$ (due to
    Proposition \ref{prop:mass-spreading}\eqref{itm:mass-discretized}), which also implies $\beta_{\Omegam}=\beta_{\Mum}$,  and \eqref{eqn:pf-commondiff-to-mass-spread} in the third line, the definition of 
    $\discreteJ^{\SB,[k(m)]}$ from \eqref{eqn:def-SB-rf-k} in the fourth line and \eqref{eqn:SB-ub-approx-seq} in the last line, it follows that
    \begin{align}
        \diffJ^{\SB}(\mu)&\leq \liminf_{m\rightarrow \infty}\diffJ^{\SB}(\Omegam)\nonumber\\
        &=\liminf_{m\rightarrow \infty}\sqpr{\lj_{\gamma,\beta}(\beta_{\Omegam})+H(\unmarked{\Omegam}\|\Poi(\gamma,\beta_{\Omegam}))+\commondiffJ(\Omegam;\nu,\xi)}\nonumber\\
        &=\liminf_{m\rightarrow \infty}\sqpr{\lj_{\gamma,\beta}(\beta_{\Mum})+H(\unmarked{\Mum}\|\Poi(\gamma,\beta_{\Mum}))+\commondiffJ(\Mum;\nu[k(m)],\xi[k(m)])}\nonumber\\
        &=\liminf_{m\rightarrow \infty}\discreteJ^{\SB,[k(m)]}(\Mum)\nonumber\\
        &\leq \dlimJ^{\SB}(\mu)+\varepsilon\nonumber
    \end{align}
    Since $\varepsilon>0$ is arbitrary, we again conclude that $\dlimJ^{\SB}(\mu)\geq \diffJ^{\SB}(\mu)$ when $\k_\mu\in (0,\infty)$.
    
\noindent
{\em Case 2: Assume that $\k_\mu=0$, which only occurs in the $\SB$ case.}

        In this case, since $\Mum\rightarrow \mu$ and \eqref{eqn:deglogdeg_finite} holds,  properties \eqref{itm:SB-convergence} and \eqref{itm:beta-mu-closedness} of Proposition \ref{prop:convergence-of-different-marginals} imply that $\k_{\Mum}\rightarrow \k_\mu=0$ and $\beta_{\Mum}\rightarrow \beta_\mu$. Together with the continuity of  $\lj_{\gamma,\beta}(\cdot)$, the convergence $\Poi(\gamma,\beta_{\Mum})\rightarrow \Poi(\gamma,\beta_\mu)$ and the joint lsc of relative entropy, it follows that
    \begin{align}
        \liminf_{m\rightarrow \infty }\sqpr{\lj_{\gamma,\beta}(\beta_{\Mum})+H(\unmMum\|\Poi(\gamma,\beta_{\Mum}))}\geq \lj_{\gamma,\beta}(\beta_\mu)+H(\unmarked\mu\|\Poi(\gamma,\beta_\mu)).\label{eqn:pf-liminf-for-unmarked-SB}
    \end{align}
    Next, we claim that
    \begin{equation}
        H(\Mum_o\|\Mumindrt)\leq \commondiffJ(\Mum;\nu[k(m)],\xi[k(m)]),\quad \forall m\in \N.\label{eqn:pf-boundary-case-commondiff-uub}
    \end{equation}
    Indeed, when $\k_{\Mum}=0$, then $\commondiffJ(\Mum;\nu[k(m)],\xi[k(m)])=H(\Mum_o\|\Mumindrt)$ by the by the definition in \eqref{def:common-diffJ}. On the other hand,  when $\k_{\Mum}\in (0,\infty)$, then \eqref{eqn:SB-relative-estimate-commondiffJ} of Proposition \ref{prop:SB-relative-estimate-commondiffJ} applied to $\Mum$ together with the data processing inequality for relative entropy imply that 
    \begin{equation*}
        \commondiffJ(\Mum;\nu[k(m)],\xi[k(m)])\geq H(\Mumrtdeg\|\Mumindrtdeg)\geq H(\Mum_o\|\Mumindrt).
    \end{equation*}
    Therefore, using the  fact that 
    \eqref{eqn:common-diffJ} and $\kappa_\mu = 0$ imply  
    $\commondiffJ(\mu) = H(\mu_o\|\eta^\mu_o)$, along with the relation $\gamma_\mu=\gamma $ 
    and the definition of $\diffJ^{\SB}$ from \eqref{eqn:SB-diffJ}
    in the first line below, then using \eqref{eqn:pf-liminf-for-unmarked-SB}, the limits $\Mum_o\rightarrow \mu_o$ and $\Mumindrt\rightarrow \Muindrt$,  and the joint lsc of relative entropy in the second line, then \eqref{eqn:pf-boundary-case-commondiff-uub} in the third line, the definition of $\discreteJ^{\SB,[k(m)]}$ from \eqref{eqn:def-SB-rf-k} in the fourth line and \eqref{eqn:SB-ub-approx-seq} in the last line, it follows that
    \begin{align}
        \diffJ^{\SB}(\mu)&=\lj_{\gamma,\beta}(0)+H(\unmarked\mu\|\Poi(\gamma,\beta_\mu))+H(\mu_o\|\Muindrt)\nonumber\\
        &\leq \liminf_{m\rightarrow \infty }\sqpr{\lj_{\gamma,\beta}(\beta_{\Mum})+H(\unmMum\|\Poi(\gamma,\beta_{\Mum}))}+\liminf_{m\rightarrow \infty}H(\Mum_o\|\Mumindrt)\nonumber\\
        &\leq \liminf_{m\rightarrow \infty }\sqpr{\lj_{\gamma,\beta}(\beta_{\Mum})+H(\unmMum\|\Poi(\gamma,\beta_{\Mum}))}+\liminf_{m\rightarrow \infty}\commondiffJ(\Mum;\nu[k(m)],\xi[k(m)])\nonumber\\
        &\leq \limsup_{m\rightarrow \infty} \discreteJ^{\SB,[k(m)]}(\Mum)\nonumber\\
        &\leq \dlimJ^{\SB}(\mu)+\varepsilon\nonumber.
    \end{align}
    Noting that $\varepsilon>0$ is arbitrary, we conclude that $\dlimJ^{\SB}(\mu)\geq \diffJ^{\SB}(\mu)$ also in the case  $\k_\mu=0$.  This  completes the proof of the lower bound $\dlimJ^{\SB}\geq \diffJ^{\SB}$.
\end{proof}

\section{Lower Semicontinuity of the Difference Form}\label{sec:lsc}

In this section, we establish the lsc of the difference forms $\diffJ^{\CM}$ and $\diffJ^{\SB}$ for general mark spaces and mark distributions, thereby confirming that they are valid rate functions.

\subsection{A different discretization}
\label{sec:lsc-proof-general}
In this section, we introduce a class of partitions called {\em continuity set partitions.} We first recall some definitions from general topology.

\subsubsection{A supremum representation of relative entropy}\label{sec:lsc-sup-rep-of-rel-ent}

\begin{definition}
    Given a topological space $\calS$, let $\B(\calS)$ denote the Borel $\sigma$-field, and given any collection $\A$ of subsets of $\calS$, let $\sigma(\A)$ denote the $\sigma$-field generated by $\A,$ that is, the smallest $\sigma$-field containing $\A.$ We say that $\A$ generates the $\sigma$-field $\sigma(\A)$.
\end{definition}

\begin{definition}[Generating field]
    Given a measurable space $(\calS,\B(\calS))$, 
     a collection of sets $\F\subseteq \B(\calS)$ is a field if $\calS\in \F$ and $\F$ is closed under finite intersections and complementation. We say that $\F$ 
    is a generating field of the $\sigma$-field $\B(\calS)$
    if $\F$ is a field such that $\B(\calS)$ is generated by $\F$, that is $\B(\calS)=\sigma(\F).$
\end{definition}

\begin{definition}[Measurable partition]
    Given a measurable space $(\calS,\B(\calS))$, a collection of sets $\calE\subseteq \B(\calS)$ is said to be a (measurable) partition of $\calS$ if 
    \begin{enumerate}
        \item for every $E,E'\in \calE$, either $E=E'$ or $E\cap E'=\emptyset$;
        \item the union $\bigcup_{E\in \calE}E=\calS$.
    \end{enumerate}
    We say that a (measurable) partition $\calE$ of $\calS$ is a finite (measurable) partition if the cardinality of $\calE$, denoted by $|\calE|$, is finite.
\end{definition}
\begin{remark}
    Without loss of generality, we can (and will) assume that each set in the partition is nonempty.
\end{remark}

Recall the convention that $0 \log 0 = 0$.
\begin{lemma}[{\cite[Lemma 5.2.2]{Gra11}}]\label{lemma:gray}
    Given a measurable space $(\calS,\B(\calS))$ and a generating field $\F$ of $\B(\calS)$,
    the relative entropy functional satisfies
    \begin{align*}
        H(\mu\|\nu)=\sup_{\calE\subseteq \F}\cpr{\sum_{E\in \calE}\mu(E)\log \frac{\mu(E)}{\nu(E)}}, \text{ for every }\mu,\nu\in \P(\calS),
    \end{align*}
    where the supremum is taken over all finite measurable partitions $\calE$ of $\calS$ such that $\calE\subseteq\F$.
\end{lemma}

\subsubsection{Continuity set partitions}\label{sec:continuity_set_partitions}
In this section we construct a sequence of partitions of $\T{1}$ that consist only of ``continuity sets" defined below. We begin by partitioning the mark spaces. For a subset $A$ of a topological space $\calS$, let $\partial A: = \overline{A} \setminus A^o$ denote its boundary, where $\overline{A}$ (resp. $A^o$) is the closure (resp. interior) of $A.$ 

\begin{definition}[Continuity sets]\label{def:continuity_sets}
    For any Polish space $\calS$ and any probability measure $\theta\in \P(\calS)$, let $C_\calS(\theta)\subseteq \B(\calS)$ be the collection of all $\theta$-continuity sets, that is,
    \begin{equation*}
        C_\calS(\theta):=\pr{E \in \B(\calS) : \theta(\partial E)=0}.
    \end{equation*}
\end{definition}
\begin{lemma}[Continuity sets form a generating field]\label{lemma:continuity-sets-gf}
    For any Polish space $\calS$ and $\theta\in \P(\calS)$, $C_\calS(\theta)$ is a field. Moreover, $\C_\calS(\theta)$ generates the Borel $\sigma$-field
    on $\calS$, that is, $\sigma(C_\calS(\theta))=\B(\calS)$.
\end{lemma}
This is implicitly given in the proof of \cite[Theorem 1]{Pos75}. For completeness, we provide a proof in Appendix \ref{subsec:continuity-sets-gf}.

\begin{definition}[Finite continuity set partitions for the mark spaces]\label{def:conti_partition_for_mark} 
Fix $\Mulim \in \Pu{\T{1}}$ with mean root degree $\k_{\Mulim}\in(0,\infty)$, and let its root marginal be as usual denoted by $\mu_o.$ 
 For $\ell_\X\in \N$ and 
$\ell_\Y\in \N$, 
let $\A_\X=\{A_\X^r\}_{r\in [\ell_\X]}\subseteq \B(\X)$ 
and $\A_\Y=\{A_\Y^r\}_{r\in [\ell_\Y]}\subseteq \B(\Y)$ 
be finite measurable partitions of the vertex mark space $\X$ and 
edge mark space $\Y$, respectively. 
 Then $\A_\X$ is said to be a finite measurable (vertex) continuity set partition with respect to $\Mulim$ if $\A_\X\subseteq C_\X(\Mulim_o)\setminus \emptyset$. Similarly, $\A_\Y$ is said to be a finite measurable (edge) continuity set partition with respect to $\Mulim$ if $\A_\Y\subseteq C_\Y(\edgecond_{\Mulim})\setminus \emptyset$, where $\edgecond_{\Mulim}$ is given by Definition \ref{def:SBMu}. Denote the collection of all finite measurable (vertex and edge) continuity set partitions
with respect to $\Mulim$ by
    \begin{align}\label{eqn:def-mark-partitions}
        \pi_C(\Mulim) \coloneqq \{\A=(\A_\X,\A_\Y):\A_\X \subseteq C_\X(\Mulim_o)\setminus \emptyset,\A_\Y\subseteq C_\Y(\edgecond_{\Mulim})\setminus \emptyset \text{ and }|\A_\X|,|\A_\Y|<\infty\}.
    \end{align}
\end{definition}
Next, we introduce a subset of $\pi_C(\Mulim)$ that is compatible with the types. Recall the type-compatible decomposition of the mark spaces $\X=\bigsqcup_{i\in [q]}\X^i$ and $\Y=\bigsqcup_{i,j\in [q]}\Y^{ij}$ introduced in Section \ref{sec:type-graph}.

\begin{definition}[Type-compatible continuity set partitions for the mark spaces]\label{def:type-compatible-conti-set-partition-for-marks}
We say that a partition $\A=(\A_\X,\A_\Y)$ of the mark spaces $\X$ and $\Y$ is type-compatible if for each $A\in \A_\X$, there exists a unique $i\in [q]$ such that $A\subseteq \X^i$, and for each $D\in \A_\Y$, there exists a unique pair $(i,j)\in [q]^2$ such that $D\subseteq \Y^{ij}.$ Given $\Mulim\in \Pu{\Tt{1}}$ with mean root degree $\k_\mu\in (0,\infty)$, denote the collection of all finite type-compatible measurable continuity set partitions with respect to $\Mulim$ by
\begin{equation}\label{eqn:type-compatible-mark-partitions}
\pi_C^\dagger(\Mulim)\coloneqq \pr{\A=(\A_\X,\A_\Y)\in \pi_C(\Mulim): \A \text{ is type-compatible}}.
\end{equation}
    
\end{definition}
\begin{remark}[Constructing type-compatible continuity-set partitions] \label{remark:type-compatible-partitions}
    For each $\A=(\A_\X,\A_\Y)$ in $ \pi_C(\Mulim)$, we can always construct a finer partition $\A'=(\A'_\X,\A'_\Y)\in \pi_C^\dagger(\Mulim)$ by defining 
    \begin{align*}
        \A'_\X&\coloneqq \pr{A\cap \X^i: A\in \A_\X, i\in [q]}\nonumber,\\
        \A'_\Y&\coloneqq \pr{A\cap \Y^{ij}:A\in \A_\Y, i,j\in [q]}.\nonumber
    \end{align*}
    Clearly, this results in finite type-compatible measurable partitions on the mark spaces. Moreover, by  definition of the mark spaces 
     $\X=\bigsqcup_{i\in [q]}\X^i$ and $\Y=\bigsqcup_{i,j\in [q]}\Y^{ij}$, as specified 
    in Section \ref{sec:type-graph},  we have $\partial \X^i=\emptyset$ and $\partial \Y^{ij}=\emptyset$
    for each $i,j\in [q]$, which then imply that $\A'_\X\subseteq C_\X(\mu_o)$ and $\A'_\Y\subseteq C_\Y(\edgecond_\mu)$. Hence, $\A'\in \pi_C^\dagger(\Mulim)$.
\end{remark}

We now introduce tagged versions of these partitions. For any (finite measurable) partition $\A_\X$ of the vertex mark space $\X$, associate to it a (finite measurable) tagged partition $(\pmb{x},\A_\X)$ by picking a representative element $x_r\in A_\X^r$ for each $A_\X^r\in \A_\X$ with $\pmb{x}=(x_1,\ldots,x_{\ell_\X})$. Similarly, associate to any (finite measurable) partition $\A_\Y$ for the edge mark space $\Y$ a (finite measurable) tagged partition $(\pmb{y},\A_\Y)$. Let $\varpi_\X=\varpi_\X[(\pmb{x},\A_\X)]:\X\rightarrow \pmb{x}$ denote the canonical discretization map that maps elements in $\X$ to its representative element in the tagged measurable partition $(\pmb{x},\A_\X)$. Let $\varpi_\Y=\varpi_\Y[(\pmb{y},\A_\Y)]:\Y\rightarrow \pmb{y}$ denote the canonical discretization map for the edge mark space $\Y$. In the sequel, we will use $\A=(\A_\X,\A_\Y)$ to denote both (finite) partitions and (finite) tagged partitions, and use $\X^{[\A]}$ and $\Y^{[\A]}$ to denote $\pmb{x}$ and $\pmb{y}$, respectively.

\begin{definition}[Canonical discretization maps on marked rooted graphs] 
\label{def:discmaps}
Given finite measurable tagged partitions $ (\pmb{x}, \A_\X), (\pmb{y},\A_\Y)$  and the canonical vertex  and edge mark space discretization maps $\varpi_\X=\varpi_\X[(\pmb{x},\A_\X)]$ and 
$\varpi_\Y=\varpi_\Y[(\pmb{y},\A_\Y)]$, respectively, we let  
\begin{equation*}
    \varpi_*=\varpi_*[\A]=\varpi_*[\A_\X,\A_\Y]:\T{1}\rightarrow \Tstarone[\X^{[\A]};\Y^{[\A]}]
\end{equation*}
denote the corresponding canonical discretization map at the level of marked rooted stars. Also, for any $\tau\in \T{1}$, we shall also denote $\varpi_*[\A](\tau)$ by $\tau[\A]$. 
\end{definition}

We now define  discretization operators  on measures induced by discretization maps. 

\begin{definition}[Discretization operators] 
\label{defn:discop}
Fix a finite tagged measurable partition $\A$ as above. 
\begin{enumerate}
    \item For any $\mu\in \P(\T{1})$, let
\begin{equation*}
    \mu[\A]\coloneqq \mu\circ (\varpi_*[\A])^{-1}\in \P(\Tstarone[\X^{[\A]};\Y^{[\A]}])
\end{equation*}
denote the pushforward of $\mu$ under the discretization map $\varpi_*[\A]$.
    \item For any $\vartheta\in \P(\X\times \Ttstarone)$, let $\vartheta[\A]$ denote the probability measure on $\X^{[\A]}\times \Ttstarone$ 
obtained from the push-forward of $\vartheta$ by the map $(x,k)\mapsto (\varpi_\X[\A](x),k)$.
    \item For any $\pi\in \P(\X\times \Y\times \X)$, let $\pi[\A]$ denote the probability measure on $\X^{[\A]}\times \Y^{[\A]}\times \X^{[\A]}$
obtained from the push-forward of $\pi$ by the map  $(x,y,x')\mapsto (\varpi_{\X}[\A](x),\varpi_{\Y}[\A](y),\varpi_{\X}[\A](x')).$
\end{enumerate}

\end{definition}

\begin{remark}
    The notation $\mu[\A]$ here is compatible with the notation $\mu[k]$ in Section \ref{subsec:def-of-discretization} since both of them are induced by partitions on the mark spaces.
\end{remark}

\subsection{Properties of continuity set partitions for the mark spaces}

We now state two main properties of continuity set partitions. First, we show that the discretization operator
induced by any continuity set partition (with respect to $\Mulim$) is indeed continuous (at $\Mulim$).
\begin{proposition}[Continuity of discretization operators induced by continuity set partitions]\label{prop:proj_converges}\,\\\noindent
    Fix $\Mulim\in \Pu{\T{1}}$ such that $\k_\mu\in (0,\infty)$, and $\A=(\A_\X,\A_\Y) \in \pi_C(\Mulim)$, given by \eqref{eqn:def-mark-partitions}. 
    If $\Mum\rightarrow \Mulim$ in $\P(\T{1})$ as $m\rightarrow \infty$, then $\Mum[\A]\rightarrow \Mulim[\A]$ in $\P(\Tstarone [\X^{[\A]};\Y^{[\A]}])$ as $m\rightarrow \infty$. 
\end{proposition}
\begin{proof}
  For any $f\in \CB(\Tstarone[\X^{[\A]};\Y^{[\A]}])$, define $F=F[f]:\T{1}\rightarrow \R$ by setting
    \begin{equation*}
        F[f](\tau)\coloneqq f(\tau[\A]),
    \end{equation*}
    where $\tau[\A]=\varpi_*[\A](\tau)$ is the $\A$-discretized version of $\tau$, as in Definition \ref{defn:discop}.  
    Then $F$ is a bounded measurable function. Denote the set of discontinuities of $F$ by
    \begin{equation}
        DC(F)\coloneqq \pr{\tau\in \T{1}: F \text{ is discontinuous at }\tau}.\nonumber
    \end{equation}
    Then observe that 
    \begin{equation}
        DC(F)\subset \pr{\tau\in \T{1}: \exists v\in \tau \text{ s.t. } X_v\in \partial \A_\X \text{ or } \exists v\in N_o(\tau)\text{ s.t. }(Y_{(v,o)},Y_{(o,v)})\in \partial \A_\Y }\nonumber,
    \end{equation}
    where $\partial \A_\X\coloneqq \bigcup_{A\in \A_\X}\partial A$ and $\partial \A_\Y\coloneqq \bigcup_{A\in \A_\Y}\partial A$. Therefore, by the admissibility of $\Mulim$ in Definition \ref{def:admissible}, and Definition \ref{def:SBMu} of $\edgecond_{\Mulim}$ as the edge mark distribution under  the size-biased law $\bar{\mu}$,  we see that 
    \begin{align}\label{eqn:meas_disconti_1}
        \Mulim\cpr{DC(F)}&\leq \bbE_{\Mulim}\sqpr{\indf_{\pr{\bfX_o\in \partial \A_\X}}+\sum_{v\in N_o(\TB)}\indf_{\pr{\bfX_v\in \partial \A_\X}}+\sum_{v\in N_o(\TB)}\indf_{\pr{\cpr{\bfY_{(v,o)},\bfY_{(o,v)}}\in \partial \A_\Y}}}\nonumber\\
        &=\Mulim_o\cpr{\bfX_o\in \partial \A_\X}+\k_\mu \SBMuM\cpr{\bfX_1\in \partial \A_\X}+\k_\mu \SBMuM\cpr{\cpr{\bfY_{(1,o)},\bfY_{(o,1)}}\in \partial \A_\Y}\nonumber\\
        &=\Mulim_o\cpr{\partial \A_\X}+\k_\mu \SBMu_o\cpr{ \partial \A_\X}+\k_\mu \edgecond_{\Mulim}\cpr{ \partial \A_\Y}.
    \end{align}
    Note that $\Mulim_o(\partial \A_\X)=0$ and $\edgecond_{\Mulim}(\partial \A_\Y) =0$ follow from the definition of $\pi_C(\Mulim)$ in \eqref{eqn:def-mark-partitions}. Moreover, $\SBMulim_o\ll\Mulim_o$ since $\SBMulim\ll\Mulim$. Hence, we have $\SBMu_o(\partial\A_\X) = 0$. Thus \eqref{eqn:meas_disconti_1} and the assumption that $\k_\mu\in (0,\infty)$ together imply $\Mulim(DC(F))=0.$
    Then, the continuous mapping theorem, we have 
    \begin{align*}
        \lim_{m\rightarrow \infty}\bbE_{\Mum[\A]}\sqpr{f}&=\lim_{m\rightarrow \infty}\bbE_{\Mum}\sqpr{F(\TB)}\nonumber\\
        &=\bbE_{\Mulim}\sqpr{F(\TB)}\nonumber\\
        &=\bbE_{\Mulim[\A]}\sqpr{f}.
    \end{align*}
    As a result, $\Mum[\A]\rightarrow \Mulim[\A]$ in $\P(\Tstarone[\X^{[\A]};\Y^{[\A]}])$ as $m\rightarrow \infty$.
\end{proof}

We now establish  a supremum representation for the 
\difffunctional $\commondiffJ$ over continuity set partitions on the mark spaces. Recall the definition of $\commondiffJ$ in Definition \ref{def:common-diffJ}.

\begin{proposition}[Representing $\commondiffJ$ as a supremum over continuity set partitions]\label{prop:rf=sup-conti-partition}
    Fix $\Mulim$ $\in$ $\Pu{\Tt{1}}$ with $\k_\mu\in (0,\infty)$. For every $\Muvar \in \P(\Tt{1})$ such that $\commondiffJ(\Muvar;\nu,\xi)<\infty$, we have 
    \begin{equation}\label{eqn:rf=sup-conti-partition}
        \commondiffJ(\Muvar;\nu,\xi)=\sup_{\A\in \pi_C^\dagger(\Mulim)}\commondiffJ(\Muvar[\A];\nu[\A],\xi[\A]).
    \end{equation}
\end{proposition}

\noindent 

The proof of Proposition \ref{prop:rf=sup-conti-partition} is somewhat involved, and thus relegated to  Section \ref{sec:pf-of-sup-representation-of-commondiffJ}.  
It relies on two main additional ingredients. 
 The first, 
 which is established in Section \ref{sec:relative-entropy=sup-relative-entropy-continuous-mark-partition}, 
  is a  representation of the 
relative entropy of two measures as the suprema of the relative entropy of their  discrete pushforwards over continuity set partitions. 
The second,  which 
 is carried out in Section 
\ref{sec:sup-representation-for-each-term}, is a supremum representation for each of the three relative entropy terms in the expression for $\commondiffJ$. 
In Section \ref{sec:pf-of-sup-representation-of-commondiffJ}, 
the latter result is combined with 
 monotonicity of the discrete rate functions established in Proposition \ref{prop:monotone},  
 to show \eqref{eqn:rf=sup-conti-partition}. 

First, in the next section, we show how 
the properties of continuity set partitions established  in Proposition \ref{prop:proj_converges} and 
Proposition \ref{prop:rf=sup-conti-partition} 
above can be used to establish 
Theorem \ref{thm:lsc}.

\subsection{Proof of lsc of $\diffJ^\CM$ and $\diffJ^\SB$}\label{sec:lsc_proof_end}

\begin{lemma}\label{lemma:Mum-commondiff-finite}
    Let $\{\Mum;m\in \N\}\subseteq \P(\T{1})$ and $\mu\in \P(\T{1})$ with $\k_\mu\in (0,\infty)$ be such that
    \begin{enumerate}
        \item\label{itm:Mum-conv} $\Mum\rightarrow\mu$ as $m\rightarrow\infty$;
        \item\label{itm:Mum-commondiff-finite} $\sup_{m\in \N}\commondiffJ(\Mum;\nu,\xi)<\infty$;
        \item\label{itm:Mum-dlogd} $\sup_{m\in \N}\bbE_{\Mum}[\dego\log(\dego)]<\infty$.
    \end{enumerate}
    Then we have
    \begin{align}
        \commondiffJ(\mu;\nu,\xi)<\infty.\nonumber
    \end{align}
\end{lemma}

\begin{proof}
    First, assumptions \eqref{itm:Mum-conv}, \eqref{itm:Mum-dlogd} and Proposition \ref{prop:convergence-of-different-marginals}\eqref{itm:SB-convergence} together imply that $\k^{(m)}\coloneqq \k_{\Mum}\rightarrow \k_\mu$, $\SBMumM\rightarrow \SBMuM$. Together with the fact that $\{\Mum\}\subseteq \Pu{\Tt{1}}$, which follows from assumption \eqref{itm:Mum-commondiff-finite}, we obtain $\mu\in \Pu{\Tt{1}}$. Moreover, the convergence $\SBMumM\rightarrow \SBMuM$ also implies $\SBMumrt\rightarrow \SBMu_o$. Hence, using Lemma \ref{lemma:continuity-of-Mustar} and then invoking Proposition \ref{prop:convergence-of-different-marginals}\eqref{itm:SB-convergence} again on $\{\Mumstar\}$, we see that as $m\rightarrow\infty$,
    \begin{align}
        \Mumstar\rightarrow \Mustar\quad \text{and }\quad \SBMumstarM\rightarrow \SBMustarM.\label{eqn:Mum-Mumstar-conv}
    \end{align}
    Together with the joint lsc of relative entropy,  Proposition \ref{prop:SB-relative-estimate-commondiffJ} and assumption \eqref{itm:Mum-commondiff-finite}, we have 
    \begin{align}\label{eqn:Mum-SB-finite}
    \k_\mu H(\SBMuM\|\SBMustarM)\leq \liminf_{m\rightarrow \infty}\k^{(m)}H(\SBMumM\|\SBMumstarM)\leq 2\sup_{m\in \N}\commondiffJ(\Mum;\nu,\xi)<\infty.
    \end{align}
    Also, the fact that $\unmMum\rightarrow \unmarked\mu$, which implies that $\Mumind\coloneqq \rflaw[\unmMum;\nu,\xi]\rightarrow \Muind$ and $\Mumindrt\rightarrow\Muindrt$, and the limit $\Mumrtdeg\rightarrow \Murtdeg$, which is a consequence of  assumption \eqref{itm:Mum-conv},  the joint lsc of relative entropy,  Proposition \ref{prop:SB-relative-estimate-commondiffJ} and  assumption \eqref{itm:Mum-commondiff-finite} together imply that
\begin{equation}\label{eqn:Mum-Murtdeg-finite}
    H(\Murtdeg\|\Muindrtdeg)\leq \liminf_{m\rightarrow\infty} H(\Mumrtdeg\|\Mumindrtdeg)<\infty.
\end{equation}

Next, using assumption \eqref{itm:Mum-conv}, \eqref{eqn:Mum-Mumstar-conv} and the joint lsc of relative entropy in the first line, the definition \eqref{eqn:common-diffJ} of $\commondiffJ$ in the second line, and Proposition \ref{prop:SB-relative-estimate-commondiffJ} in the last line, it follows that
\begin{align*}
    H(\mu\|\Mustar)&\leq \liminf_{m\rightarrow \infty}H(\Mum\|\Mumstar)\nonumber\\
    &\leq \limsup_{m\rightarrow \infty}\commondiffJ(\Mum;\nu,\xi)+\limsup_{m\rightarrow \infty}\frac{\k^{(m)}}{2}H(\SBMumM\|\SBMumstarM)\nonumber\\
    &\leq  2\limsup_{m\rightarrow \infty}\commondiffJ(\Mum;\nu,\xi), 
\end{align*}
which is finite by  assumption \eqref{itm:Mum-commondiff-finite}.  Together with 
\eqref{eqn:Mum-SB-finite},  \eqref{eqn:Mum-Murtdeg-finite},  and the definition \eqref{eqn:common-diffJ} of $\commondiffJ$ with $\mu\in \Pu{\Tt{1}}$,
this 
implies $\commondiffJ(\mu;\nu,\xi)<\infty$.

\end{proof}

\begin{proof}[Proof of Theorem \ref{thm:lsc}]  
    Fix $\mu\in \P(\T{1})$ and let $\{\Mum\}$ be such that as $m \to \infty$, 
    \begin{equation}\label{eqn:lsc-Mum-to-Mu}
        \Mum\rightarrow \Mulim\quad \text{in }\P(\T{1}).
    \end{equation} 
To prove the lsc of $\diffJ$, we  need to show that 
\begin{equation}\label{eqn:lsc}
    \liminf_{m\rightarrow \infty}\diffJ(\Mum)\geq \diffJ(\Mulim).
\end{equation}

Without loss of generality we assume that $\liminf_{m\rightarrow \infty}\diffJ(\Mum)<\infty$. Moreover, by taking a subsequence and indexing the subsequence again by $m\in \N$, we may further assume that
\begin{equation}\label{eqn:lsc-reduction}
    \sup_{m\in \N}\diffJ(\Mum)<\infty.
\end{equation}

We start with the case when $\k_\mu=0$, which will not occur for $\CM$ under \eqref{eqn:lsc-reduction} since $\unmMum=\mdeg$ and thus $\unmarked\mu=\mdeg$ and $\k_\mu=\k_{\mdeg}>0$ by Proposition \ref{prop:convergence-of-different-marginals}\eqref{itm:alpha-closedness}. In this case, first invoking the definition in \eqref{eqn:common-diffJ} of $\commondiffJ$, 
    then \eqref{eqn:lsc-Mum-to-Mu}, which also implies $\unmMum\rightarrow \unmarked\mu$ and thus $\Mumind\coloneqq \rflaw[\unmMum;\nu,\xi]\rightarrow \Muind$ and the root mark marginals $\Mumindrt\rightarrow \Muindrt$, and   
    the joint lsc  of relative entropy, 
    we have  
    \begin{align*}
        \commondiffJ(\mu;\nu,\xi)=H(\mu_o\|\Muindrt)\leq \liminf_{m\rightarrow \infty}H(\Mum_o\|\Mumindrt). 
    \end{align*}
If $\k_{\Mum}=0,$ then by the definition \eqref{eqn:common-diffJ} of $\commondiffJ$, $H(\Mum_o\|\Mumindrt) =  \commondiffJ(\Mum;\nu,\xi)$. On the other hand, if 
$\k_{\Mum} > 0,$ then applying first the data processing inequality  and 
 then Proposition \ref{prop:SB-relative-estimate-commondiffJ}, we see  that 
    $H(\Mum_o\|\Mumindrt) \leq H(\Mum_{o,\unmarked{\tau}}\| \eta^{(m)}_{o,\unmarked{\tau}}) \leq  \commondiffJ(\Mum;\nu,\xi)$. 
Thus, in both cases, we have 
\[  \commondiffJ(\mu;\nu,\xi) \leq  \liminf_{m \rightarrow \infty} \commondiffJ(\Mum;\nu,\xi).\]
Hence, since $\lj_\beta$ is continuous, we conclude that
\begin{equation*}
    \liminf_{m\rightarrow\infty}\diffJ^{\SB}(\Mum)\geq \liminf_{m\rightarrow\infty}\lj_\beta(\beta_{\Mum})+\liminf_{m \rightarrow \infty} \commondiffJ(\Mum;\nu,\xi)\geq \diffJ^{\SB}(\mu).
\end{equation*}

From now on, we assume that $\k_\mu\in (0,\infty)$, which combined with \eqref{eqn:lsc-reduction} implies that
    \begin{equation}\label{eqn:lsc-Mum-commondiff-finite}
        \sup_{m\in \N}\commondiffJ(\Mum;\nu,\xi)<\infty.
    \end{equation}
Moreover, using \eqref{eqn:lsc-reduction}, the definition of $\diffJ^{\CM}$ and $\diffJ^{\SB}$ in \eqref{eqn:SB-diffJ}-\eqref{eqn:CM-diffJ}, the fact that $\dmax<\infty$ for $\CM$ and \eqref{eqn:dlogd-unif-estimate-SB} of Lemma \ref{lemma:unmarked-rf-representation-for-SB} for $\SB$, it follows that
    \begin{equation}\label{eqn:lsc-dlogd-finite}
        \sup_{m\in \N}\bbE_{\Mum}\sqpr{\dego\log(\dego)}<\infty.
    \end{equation}
Therefore, \eqref{eqn:lsc-Mum-to-Mu}, \eqref{eqn:lsc-Mum-commondiff-finite}, \eqref{eqn:lsc-dlogd-finite} and Lemma \ref{lemma:Mum-commondiff-finite} together imply that
\begin{equation}
    \commondiffJ(\mu;\nu,\xi)<\infty\quad \text{and}\quad \mu\in \Pu{\Tt{1}}.\label{eqn:lsc-commondiffJ-finite}
\end{equation}
We now consider each graph ensemble separately. \\

\noindent
    {\em Lsc of $\diffJ^{\CM}$:}
 Note that \eqref{eqn:lsc-reduction} and the definition of $\diffJ^{\CM}$ in  \eqref{eqn:CM-diffJ} 
 imply that $\unmarked{\Mum}=\mdeg$, $m\in \N,$ which, when combined with \eqref{eqn:lsc-Mum-to-Mu} and Proposition \ref{prop:convergence-of-different-marginals}\eqref{itm:alpha-closedness}, implies that $\unmarked\mu=\mdeg$.

Using 
the definition \eqref{eqn:CM-diffJ} of $\diffJ^\CM$ and $\unmMum=\mdeg$ in the first line, the fact that $\mu\in \Pu{\Tt{1}}$, $\k_\mu\in (0,\infty)$, \eqref{eqn:lsc-Mum-commondiff-finite} and Proposition \ref{prop:rf=sup-conti-partition} with $\theta=\Mum$ in the second line, the relation $\unmarked{\Mum[\A]} =\unmMum=\alpha$ and the definition of $\diffJ^{\CM,[\A]}$ from \eqref{eqn:def-CM-rf-k} in the fourth line, Proposition \ref{prop:proj_converges} and the lower semiconinuity of the rate function $\diffJ^{\CM,[\A]}$ on discrete mark spaces (stated in  Corollary \ref{cor:lsc-discrete-marks})
in the last line, we obtain 
    \begin{align*}
        \liminf_{m\rightarrow \infty}\diffJ^{\CM}(\Mum)&=\liminf_{m\rightarrow \infty}\commondiffJ(\Mum;\nu,\xi)\nonumber\\
        &=\liminf_{m\rightarrow \infty}\sup_{\A\in \pi_C^\dagger(\Mulim)}\commondiffJ(\Mum[\A];\nu[\A],\xi[\A])\nonumber\\
        &\geq \sup_{\A\in \pi_C^\dagger(\Mulim)}\liminf_{m\rightarrow \infty}\commondiffJ(\Mum[\A];\nu[\A],\xi[\A])\nonumber\\
        &=\sup_{\A\in \pi_C^\dagger(\Mulim)}\liminf_{m\rightarrow \infty}\diffJ^{\CM,[\A]}(\Mum[\A])\nonumber\\
        &\geq\sup_{\A\in \pi_C^\dagger(\Mulim)}\diffJ^{\CM,[\A]}(\mu[\A]). 
        \end{align*}
     Since $\unmarked{\mu[\A]}=\unmarked{\mu}=\mdeg$ and $\mu \in \Pu{\Tt{1}}$, using 
        the definition of $\diffJ^\CM$ from \eqref{eqn:CM-diffJ} and Proposition \ref{prop:rf=sup-conti-partition} with \eqref{eqn:lsc-commondiffJ-finite} to justify the middle equality, we obtain 
        \begin{align}  
\sup_{\A\in \pi_C^\dagger(\Mulim)} \diffJ^{\CM,[\A]}(\mu[\A])     &=\sup_{\A\in \pi_C^\dagger(\Mulim)}\commondiffJ(\mu[\A];\nu[\A],\xi[\A])\nonumber\\
        &=\commondiffJ(\mu;\nu,\xi)\nonumber\\
        &=\diffJ^{\CM}(\mu).\nonumber
    \end{align}
    When combined, the last two displays establish \eqref{eqn:lsc} for 
    $\diffJ = \diffJ^{\CM}.$ \\

\noindent 
{\em Lsc of $\diffJ^{\SB}$:} Note that \eqref{eqn:lsc-reduction} and the definition of $\diffJ^{\SB}$ in \eqref{eqn:SB-diffJ} imply that $\gamma_{\Mum}=\gamma$.  Now, using first the definition \eqref{eqn:SB-diffJ} of $\diffJ^{\SB}$ and the fact that $\gamma_{\Mum}=\gamma$, next the fact that $\mu\in \Pu{\Tt{1}}$, \eqref{eqn:lsc-Mum-commondiff-finite} and Proposition \ref{prop:rf=sup-conti-partition}, then the lower bound by changing the order of limit infimum and supremum, the identity $\unmarked{\Mum[\A]}=\unmarked{\Mum}$ and the definition of $\diffJ^{\SB,[\A]}$ from \eqref{eqn:def-SB-rf-k}, then recalling  that $\Mum[\A] \rightarrow \Mum$ (due to Proposition \ref{prop:proj_converges})  and  the discrete rate function $\diffJ^{\SB,[\A]}$ is lsc (by  Corollary \ref{cor:lsc-discrete-marks}),  subsequently once again appealing to the definition \eqref{eqn:SB-diffJ}  of $\diffJ^{\SB,[\A]}$ along with the relation $\unmarked{\mu[\A]}=\unmarked{\mu}$, and finally invoking  \eqref{eqn:lsc-commondiffJ-finite} and Proposition \ref{prop:rf=sup-conti-partition},  we obtain 
        \begin{align}
        &\liminf_{m\rightarrow \infty}\diffJ^{\SB}(\Mum)\nonumber\\
        &=\liminf_{m\rightarrow \infty}\pr{\lj_{\gamma,\beta}(\beta_{\Mum})+H(\unmarked{\Mum}\|\Poi(\gamma,\beta_{\Mum}))+\commondiffJ(\Mum;\nu,\xi)}\nonumber\\
        &=\liminf_{m\rightarrow \infty}\pr{\lj_{\gamma,\beta}(\beta_{\Mum})+H(\unmarked{\Mum}\|\Poi(\gamma,\beta_{\Mum}))+\sup_{\A\in \pi_C^\dagger(\Mulim)}\commondiffJ(\Mum[\A];\nu[\A],\xi[\A])}\nonumber\\
        &\geq \sup_{\A\in \pi_C^\dagger(\Mulim)}\liminf_{m\rightarrow \infty}\diffJ^{\SB,[\A]}(\Mum[\A])\nonumber\\
        &\geq\sup_{\A\in \pi_C^\dagger(\Mulim)}\diffJ^{\SB,[\A]}(\mu[\A])\nonumber\\
        &=\lj_{\gamma,\beta}(\beta_\mu)+H(\unmarked\mu\|\Poi(\gamma,\beta_\mu))+\sup_{\A\in \pi_C^\dagger(\Mulim)}\commondiffJ(\mu[\A];\nu[\A],\xi[\A])\nonumber\\
        &=\lj_{\gamma,\beta}(\beta_\mu)+H(\unmarked\mu\|\Poi(\gamma,\beta_\mu))+\commondiffJ(\mu;\nu,\xi)\nonumber.
    \end{align}
    Since by \eqref{eqn:SB-diffJ} the right-hand side is equal to 
     $\diffJ^{\SB}$, 
    this concludes the proof that $\diffJ^{\SB}$ is lsc. 
\end{proof}

\subsection{Relative entropy as a supremum over continuity set partitions}
\label{sec:relative-entropy=sup-relative-entropy-continuous-mark-partition}

The main result of this section is the following supremum representation for relative entropy. 

\begin{proposition}\label{prop:relative-entropy=sup-relative-entropy-continuous-mark-partition}
    Fix $\Mulim \in \Pu{\Tt{1}}$ with $\k_\mu\in (0,\infty)$ and let $\pi_C^\dagger(\Mulim)$ be given by \eqref{eqn:type-compatible-mark-partitions}. For any $\theta,\theta'\in \P(\T{1})$, we have
    \begin{equation}\label{eqn:relative-entropy=sup-relative-entropy-continuous-mark-partition}
        H(\theta\|\theta')=\sup_{\A\in \pi_C^\dagger(\Mulim)}H(\theta[\A]\|\theta'[\A])
    \end{equation}
\end{proposition}

    Proposition \ref{prop:relative-entropy=sup-relative-entropy-continuous-mark-partition} would  have followed immediately from Lemma \ref{lemma:gray} had the collection of sets in $\T{1}$ induced by mark partitions in $\pi_C^\dagger(\Mulim)$, namely
    \begin{equation*}
        \pr{\pr{\tau\in \T{1}:\tau[\A]=t}; \A\in \pi_C^\dagger(\Mulim),t\in \Tstarone[\X^{\A};\Y^{\A}]},
    \end{equation*}
    been a generating field of $\B(\T{1})$. However, the above collection of sets fails to form a field since the complement of any set $\{\tau[\A]=t\}$ is clearly not in the collection. Therefore, 
    additional arguments are required to justify Proposition \ref{prop:relative-entropy=sup-relative-entropy-continuous-mark-partition}.
    The proof of  Proposition \ref{prop:relative-entropy=sup-relative-entropy-continuous-mark-partition}
    is presented in Section  \ref{subs:pfsupremarelent}, 
    after 
    several preliminary results are established in Sections \ref{sec:quotient-map}-\ref{subs:relations}.

\subsubsection{Labeled versus unlabeled}
\label{sec:quotient-map}
Recall the definition of the set of marked labeled stars $\Tprod{1}$ and the quotient map $\quomap:\Tprod{1}\rightarrow \T{1}$ defined in Section \ref{sec:prelim-treeone}. Also, recall from Definition \ref{def:labeling} that for $\theta \in \P(\T{1}),$ $\lb{\theta} \in \P(\Tprod{1})$  denotes the corresponding labeled version, where the leaf labels are uniformly chosen, independent of everything else.

\begin{lemma}\label{lemma:rel_unlabeled=labeled}
    For any $\Muvar,\Muvar'\in \P(\T{1})$, we have
    \begin{equation}\label{eqn:rel_unlabeled=labeled}
        H(\Muvar\|\Muvar')=H(\lb{\Muvar}\|\lb{(\Muvar')}).
    \end{equation}
\end{lemma}
\begin{proof}
    Note that we can couple $\lb{\Muvar}$ and $\lb{(\Muvar')}$ using the same uniform random labeling. Therefore, the chain rule of relative entropy implies that $H(\Muvar\|\Muvar')\geq H(\lb{\Muvar}\|\lb{(\Muvar')})$.
\end{proof}

\subsubsection{Various partitions on the space of marked labeled trees}

We now define a certain generating field of $\B(\Tprod{1})$. 
We start by considering the following ``rectangles'' in $\B(\Tprod{1}):$ 
\begin{align}
    \mathcal{R}_C(\Mulim)\coloneqq \pr{B_o\times \prod_{i=1}^k \cpr{B_i\times D_i}:k\in \NZ, B_o, B_1,\ldots,B_k\in C_\X(\Mulim_o), D_1,\ldots,D_k\in C_\Y(\edgecond_{\Mulim})}.
    \label{eqn:rectangles}
\end{align}
Observe that a set in $\mathcal{R}_C(\mu)$ could be interpreted as the set of marked labeled trees with root mark taking value in the $\mu_o$-continuity set $B_o$, root degree $k$, and the vertex and edge mark of each leaf taking values in the corresponding continuity sets. 
We then define the collection of finite unions of rectangles in $\mathcal{R}_C(\mu)$, along with some complementary sets, by
\begin{align}\label{eqn:def_FC}
    \F_C(\Mulim)\coloneqq \pr{\bigcup_{\ell\in [L]}R^\ell:L\in \N,R^\ell\in \mathcal{R}_C(\Mulim),\forall \ell \in [L]}\cup \pr{\Gamma^M:M\in \NZ},
\end{align}
where 
\begin{equation}\label{eqn:gammaM}
    \Gamma^M\coloneqq \bigsqcup_{k\geq M}\cpr{\X\times \cpr{\X\times \Y}^k}.
\end{equation}

The following two lemmas
establish key  properties of ${\mathcal F}_C(\mu).$ 

\begin{lemma}\label{lemma:FC_is_field}
    $\F_C(\Mulim)\subseteq \B(\Tprod{1})$ is a field containing $\mathcal{R}_C(\Mulim).$
\end{lemma}

\begin{lemma}\label{lemma:FC_generates_borel}
    $\F_C(\Mulim)$ generates the Borel $\sigma$-field $\B(\Tprod{1})$, that is, $\sigma(\F_C(\Mulim))=\B(\Tprod{1}).$
\end{lemma}

The proofs of the above two lemmas are postponed to Appendix \ref{appendix:topology}.

\begin{definition}[Finite continuity set partitions on $\Tprod{1}$]\label{def:finite-conti-partition-of-marked-star}
    Let $\Pi_C(\Mulim)$ denote the collection of all finite partitions of $\Tprod{1}$ consisting of sets in $\F_C(\Mulim),$ that is,  
    \begin{equation*}
        \Pi_C(\Mulim)\coloneqq \pr{\calE\subseteq \F_C(\Mulim)\setminus \emptyset:\bigsqcup_{E\in \calE}E=\Tprod{1}\text{ and }|\calE|<\infty}.
    \end{equation*}
\end{definition}

\begin{remark}\label{remark:one_large_degree_partition}
    Note that $\Pi_C(\Mulim)$ is nonempty since $\{\Gamma^0\}\in \Pi_C(\Mulim)$. Also, for any finite partition $\calE\in \Pi_C(\Mulim)$, 
    the finitely many rectangles in $\calE\cap \F_C(\Mulim)$ must a have finite maximum root degree, denoted by $M^*<\infty$. Thus, 
    $\Gamma^{M^*+1}$ must lie in $\calE$. Furthermore, since $\Gamma^{M^*+1}\cap \Gamma^{M}\neq \emptyset$ for any $M\in \NZ$, there cannot exist any other $M\neq M^*+1$ such that $\Gamma^M\in \calE$.
    In conclusion, for every $\calE\in \Pi_C(\Mulim)$, there is exactly one $M$ such that $\Gamma^M\in \calE.$
\end{remark}
    
For every $\calE\in \Pi_C(\Mulim)$, given any sequence of representative elements $t^E\in E$, $E\in \calE$, there is an associated tagged partition $(\calE,\{t^E\}_{E\in \calE})$ of $\Tprod{1}$.
Then for every $\theta\in \P(\Tprod{1})$, define $\theta \langle \calE\rangle \in \P(\pr{t^E:E\in \calE})$ by
    \begin{equation}
        \theta \langle \calE\rangle(t^E)=\theta(E) ,\quad \forall E\in \calE.
    \end{equation}

\begin{remark}\label{remark:angle_vs_sqpr}
    Here, we use $\langle\cdot\rangle$ to indicate that the measure is induced by a general tagged partition of $\Tprod{1}$, with the resulting measure being a probability measure on $\{t^E:E\in \calE\}\subseteq\Tprod{1}$. When we use $[\cdot]$, it indicates that we are working on partitions of $\T{1}$ that are induced by partitions $\A=(\A_\X,\A_\Y)$ of the mark spaces. Moreover, the resulting measure should be a probability measure on $\Tstarone[\X^{[\A]};\Y^{[\A]}]\subseteq \T{1}.$
\end{remark}

\subsubsection{Relation between general partitions on trees and partitions on mark spaces}
\label{subs:relations}

For any $\mu\in \P(\T{1})$, we now establish a connection between
$(\mulb)\langle \calE\rangle\in \P(\Tprod{1})$ and $\mu[\A]\in \P(\Tstarone[\X^{[\A]};\Y^{[\A]}])$ is established using the definition below. We first lift the continuity set partitions of the mark spaces $\pi_C(\mu)$ (see Definition \ref{def:conti_partition_for_mark}) to partitions of marked stars.

\begin{definition}[Partitions of $\Tprod{1}$ induced by continuity set partitions on mark spaces]\label{def:partitions-induced-by-conti-mark-partitions}
    Let $\Pi_{MC}(\Mulim)$ be defined as follows:
    \begin{equation}\label{eqn:def-mark-partitions-on-tree}
        \Pi_{MC}(\Mulim)\coloneqq \pr{ \calE_{\A}: \A = (\A_\X, \A_\Y) \in \pi_C(\Mulim)},
    \end{equation}
    where
    \begin{equation}
        \calE_{\A}\coloneqq \pr{B_o\times \prod_{i=1}^k \cpr{B_i\times D_i}:k\in \NZ, B_o\in \A_\X,B_1,\ldots,B_k\in \A_\X,D_1,\ldots,D_k\in \A_\Y}.\nonumber
    \end{equation}
\end{definition}

Each $\calE_{\A}$ is indeed a (countable) partition of $\Tprod{1}$. Moreover, $\calE_\A\subseteq \calR_C(\mu)$ since $\A\in \pi_C(\Mulim)$. However, $\calE_{\A}$ is not a finite partition, thus $\calE_\A\notin \Pi_C(\Mulim)$. To overcome this issue, define for each $M\in \NZ$,
    \begin{equation}\label{eqn:truncated_mark_partitions_on_tree}
        \calE_\A^M\coloneqq \pr{B_o\times \prod_{i=1}^k\cpr{B_i\times D_i}:k\leq M}\cup \{\Gamma^{M+1}\}\in \Pi_C(\Mulim).
    \end{equation}
Moreover, note that 
    \begin{equation}\label{eqn:truncated_finer_partition}
        \calE_\A^{M'} \text{ is a finer partition of }\calE_\A^M \text{ whenever}  M'>M.
    \end{equation}

Recall the definition of tagged partitions and discretization maps $\varpi_\X$ and $\varpi_\Y$ in Section \ref{sec:continuity_set_partitions}.
\begin{lemma}\label{lemma:angle=sqpr}
    For each tagged partition
    $\A\in \pi_C(\Mulim)$, the representative elements for each $\calE_\A^M,$ $M \geq 1$, can be chosen such that for every $\theta\in \P(\T{1})$,
    \begin{equation}\label{eqn:angle=sqpr}
        (\lb{\theta})\langle \calE_\A^M\rangle \rightarrow \lb{(\theta[\A])}\text{ in }\P(\mathbb{T}_{*,1}[\X^{[\A]};\Y^{[\A]}])\text{ as }M\rightarrow \infty.
    \end{equation}
    Moreover, the representative elements for $\calE_\A$ can be chosen such that 
    \begin{equation}\label{eqn:mark_partition=partition}
        (\lb{\theta})\langle \calE_\A\rangle = \lb{(\theta[\A])}.
    \end{equation}
\end{lemma}
\begin{proof}
    For each $E=B_o\times \prod_{i=1}^k\cpr{B_i\times D_i}\in \calE_\A$, set its representative element to be 
    \begin{equation*}
        t^E\coloneqq\cpr{\varpi_\X(B_o),\cpr{\varpi_\X(B_i),\varpi_\Y(D_i)}_{i=1}^k}.
    \end{equation*}
    This immediately shows \eqref{eqn:mark_partition=partition}. For each $\Gamma^M$, pick an arbitrary element in $\mathbb{T}_{*,1}[\X^{[\A]};\Y^{[\A]}]$ with $k=M.$ By selecting the representative as above, we ensure that for every $\theta\in \P(\T{1})$, $(\lb{\theta})\langle \calE_\A^M\rangle \in \P(\mathbb{T}_{*,1}[\X^{[\A]};\Y^{[\A]}])$ for each $M\in \NZ$. Now, fix  $t\in \mathbb{T}_{*,1}[\X^{[\A]};\Y^{[\A]}]$ and observe that for $M$ strictly larger than the root degree
    $k$ of $t$, the set in $\calE_\A$ with representative element   $t$ is an element of  $\calE_\A^M$, and hence, for sufficiently large $M$,
    \begin{equation*}
        (\lb{\theta})\langle \calE_\A^M\rangle(t)=\lb{(\theta[\A])}(t). 
    \end{equation*}
    This implies that
\begin{equation}\label{eqn:pointwise_conv_for_conti_partition}
        \lim_{M\rightarrow \infty }(\lb{\theta})\langle \calE_\A^M\rangle(t)=\lb{(\theta[\A])}(t).
    \end{equation}
    Finally, note that since $\mathbb{T}_{*,1}[\X^{[\A]};\Y^{[\A]}]$ consists of countably many elements, \eqref{eqn:pointwise_conv_for_conti_partition} for each $t\in \mathbb{T}_{*,1}[\X^{[\A]};\Y^{[\A]}]$ implies \eqref{eqn:angle=sqpr}.
\end{proof}

\subsubsection{Proof of Proposition \ref{prop:relative-entropy=sup-relative-entropy-continuous-mark-partition}}
\label{subs:pfsupremarelent}

\begin{proof}
    By Lemma \ref{lemma:rel_unlabeled=labeled}, 
   Lemma \ref{lemma:gray} and 
   the property that $\F_C(\mu)$ is a generating field of $\B(\Tprod{1})$ (as shown in   
    Lemma \ref{lemma:FC_is_field} and Lemma \ref{lemma:FC_generates_borel}), it follows that 
    \begin{align}\label{eqn:relative-entropy=sup-relative-entropy-continuous-partition}
        H(\theta\|\theta')&=H(\lb{\theta}\|\lb{(\theta')})\nonumber\\
        &=\sup_{\calE\in \Pi_C(\Mulim)}H((\lb{\theta})\langle \calE\rangle\|(\lb{(\theta')})\langle \calE\rangle) \nonumber \\
        &\geq\sup_{\A\in \pi_C(\Mulim)}\sup_{M\in \NZ}H((\lb{\theta})\langle \calE_\A^M\rangle\|(\lb{(\theta')})\langle \calE_\A^M \rangle),\
    \end{align}
    where the last inequality holds because  $\Pi_C(\mu)\supseteq \{\calE^M_{\A}:\A\in \pi_C(\mu),M\in \NZ\}$, where $\calE^M_{\A}$ is given by  \eqref{eqn:truncated_mark_partitions_on_tree}. 
    Now, for any $\A\in \pi_C(\mu)$, using \eqref{eqn:truncated_finer_partition} 
    and the data processing inequality for relative entropy, which implies the monotonicity of the relative entropy sequence in the first line of the display below, the joint lsc of relative entropy with \eqref{eqn:angle=sqpr} from Lemma \ref{lemma:angle=sqpr} in the second line, and Lemma \ref{lemma:rel_unlabeled=labeled} in the last line, it follows that
    \begin{align}
        \sup_{M\in \NZ}H((\lb{\theta})\langle \calE_\A^M\rangle\|(\lb{(\theta')})\langle \calE_\A^M \rangle)
        &=\lim_{M\rightarrow \infty}H((\lb{\theta})\langle \calE_\A^M\rangle\|(\lb{(\theta')})\langle \calE_\A^M \rangle)\nonumber\\
        &\geq H(\lb{(\theta[\A])}\|\lb{(\theta'[\A])})\nonumber\\
        &=H(\theta[\A]\|\theta'[\A]).\nonumber
    \end{align}
    Substituting this back into \eqref{eqn:relative-entropy=sup-relative-entropy-continuous-partition} and using the fact that $\pi_C^\dagger(\mu)\subseteq \pi_C(\mu)$, we obtain
    \begin{align}
        H(\theta\|\theta')\geq \sup_{\A\in \pi_C(\Mulim)}H(\theta[\A]\|\theta'[\A])\geq  \sup_{\A\in \pi_C^\dagger(\Mulim)}H(\theta[\A]\|\theta'[\A]).\label{eqn:relative-entropy>sup-continuous-mark-partition}
    \end{align}

    We now show the other direction. TFix $\calE\in \Pi_C(\Mulim)$.  By Remark \ref{remark:one_large_degree_partition}, there exists exactly one $\Gamma^M\in \calE$ and rest of the sets in $\calE$ consist of disjoint unions of rectangles. Therefore, we can finitely partition each $E\in \calE\setminus \{\Gamma^M\}$ into smaller rectangles in $\mathcal{R}_C(\Mulim)$, obtaining a finite partition of $\Tprod{1}$, consisting of $\{R^\ell\}_{\ell\in [L]}\subset \mathcal{R}_C(\Mulim)$ and $\Gamma^M$. Now, we further refine $\{R^\ell\}_{\ell\in [L]}$ to get a partition in $\Pi_{MC}(\Mulim)$. This can be done by first taking the finite collection of sets $\{B_o^\ell,B_i^\ell:\ell\in [L],i\in [k^\ell]\}\subseteq \B(\X)$, then creating a refined partition $\A_\X$ of $\X$. Since we are only taking finite intersections, $\A_\X$ is a finite continuity set  partition with respect to $\Mulim$. Following the  same procedure, we can  obtain $\A_\Y$. This yields a finite partition $\A=(\A_\X,\A_\Y)\in \pi_C(\Mulim)$ such that $\calE_\A\in \Pi_{MC}(\Mulim)$ is a finer partition of 
    $\calE$. Together with the data processing inequality for relative entropy in the first line, \eqref{eqn:mark_partition=partition} of Lemma \ref{lemma:angle=sqpr} in the second line, Lemma \ref{lemma:rel_unlabeled=labeled} in the third line and Remark \ref{remark:type-compatible-partitions}, which gives a partition $\A'\in \pi_C^{\dagger}(\mu)$ finer than $\A$, and then the data processing inequality for the relative entropy in the fourth line
    , we have
    \begin{align}\label{eqn:reverse}
        H((\lb{\theta})\langle \calE\rangle \|(\lb{(\theta')})\langle \calE\rangle)&\leq H((\lb{\theta})\langle \calE_\A\rangle \|(\lb{(\theta')})\langle \calE_\A\rangle)\nonumber\\
        &=H(\lb{(\theta[\A]})\|\lb{(\theta'[\A])})\nonumber\\
        &=H(\theta[\A]\|\theta'[\A])\nonumber\\
        &\leq H(\theta[\A']\|\theta'[\A'])\nonumber\\
        &\leq \sup_{\A\in \pi_C^\dagger(\Mulim)}H(\theta[\A]\|\theta'[\A])
    \end{align}
    Together with  \eqref{eqn:relative-entropy>sup-continuous-mark-partition}, we arrive at 
     \eqref{eqn:relative-entropy=sup-relative-entropy-continuous-mark-partition}.
\end{proof}

\subsection{Supremum representation for each constituent term of $\commondiffJ$}\label{sec:sup-representation-for-each-term}

We now establish analogous supremum  representations for each of the terms in the 
definition of $\commondiffJ.$

\begin{lemma}[Supremum Representation for each term of $\commondiffJ$] \label{lemma:sup-representation-for-each-term}
    Fix $\Mulim \in \Pu{\Tt{1}}$ with $\k_\mu\in (0,\infty)$ and let $\pi_C^\dagger(\Mulim)$ be given by \eqref{eqn:type-compatible-mark-partitions}. For every $\Muvar \in \P(\Tt{1})$ such that $\commondiffJ(\Muvar;\nu,\xi)<\infty$, let $\Muvarind\coloneqq \rflaw[\unmarked{\Muvar};\nu,\xi]$ be given by Definition \ref{def:mu-reflaw}. Then we have    \begin{equation}\label{eqn:Murtdeg=sup-conti-mark-partition}
        H(\Muvarrtdeg\|\Muvarindrtdeg)=\sup_{\A\in \pi_C^\dagger(\Mulim)}H(\MuvarArtdeg\|\MuvarAindrtdeg),
    \end{equation}
    \begin{equation}\label{eqn:Mu-Mustar=sup-conti-mark-partition}
        H(\Muvar\|\Muvarstar)=\sup_{\A\in \pi_C^\dagger(\Mulim)}H(\Muvar[\A]\|\MuvarAstar),
    \end{equation}
    and
    \begin{equation}\label{eqn:SBMuM-SBMustarM=sup-conti-mark-partition}
        H(\SBMuvarM\|\SBMuvarstarM)=\sup_{\A\in \pi_C^\dagger(\Mulim)}H(\SBMuvarAM\|\SBMuvarAstarM).
    \end{equation}
\end{lemma}
   While this essentially follows from Proposition \ref{prop:relative-entropy=sup-relative-entropy-continuous-mark-partition}, to be able to apply 
   the latter we have to 
  first suitably embed $\Muvarrtdeg$ and $\SBMuvarM$ into $\P(\T{1})$. 
  This is carried out in Section \ref{subs:measpres}; the proof of Lemma \ref{lemma:sup-representation-for-each-term} is then given in Section  
\ref{subs:proofsuprepterms}.

\subsubsection{Measure-preserving embedding}
\label{subs:measpres}

We now define operators 
that embed various marginals of $\Muvar\in \P(\T{1})$, including $\SBMuvarM$ and $\Muvarrtdeg$, into $\P(\T{1})$.  First, define  
\[ \phi: \X\times \Y\times \X\rightarrow \T{1} 
\] 
to be the map that takes $(X_1,Y_{(1,o)},Y_{(o,1)},X_o)$ 
to the element $\tau=(X_o,(X_1,(Y_{(o,1)},Y_{(1,o)})))$,  
which has root degree $1$.  
For every $\vartheta\in \P(\X\times \Y\times \X)$, denote its pushforward by $\phi$ in the usual manner:
\begin{equation}
    \Phi(\vartheta)\coloneqq \vartheta\circ \phi^{-1}\in \P(\{\tau\in \T{1}:\deg_{\tau}(o)=1\})\subset \P(\T{1}).\label{eqn:embedding-edge-to-star}
\end{equation} 
Since $\phi$ is an injection, for any $\vartheta,\vartheta'\in \P(\X\times \Y\times \X)$, we have
\begin{equation}\label{eqn:SB-relative-entropy-unlabeled=labeled}
    H(\vartheta\|\vartheta')=H(\Phi(\vartheta)\|\Phi(\vartheta')).
\end{equation}

Next, fix $x_*^i\in \X^i$ and $y_*^{ij}\in \Y^{ij}$ for each $i,j\in [q]$. Define 
\[ \phi'  = \phi '[x_*, y_*]:\X\times \Ttstarone \to  \T{1} 
\] 
to be the map that takes $(X_o,\unmarked\tau)$ to the element $\tau$  that has typed star $\unmarked\tau$, root mark $X_o$,   and for  each $v \in N_o(\tilde{\tau})$,  
 the vertex mark $X_v=x_*^{\iota_v}$ and edge mark $(Y_{(o,v)},Y_{(v,o)})=y^{\iota_o\iota_v}_*$.  Note that $\phi'$ is an injection.
 As usual, for every $\vartheta \in \P(\X\times \Ttstarone)$, denote its pushforward by $\phi'$ by
\begin{equation}
    \Phi'(\vartheta)\coloneqq \vartheta\circ (\phi')^{-1}\in \P(\T{1}).\label{eqn:embedding-rtdeg-star}
\end{equation}
As a consequence of $\phi'$ being an injection, we have for any $\vartheta,\vartheta'\in \P(\X\times \Ttstarone)$,
\begin{equation}\label{eqn:Murtdeg-unlabeled=labeled}
    H(\vartheta\|\vartheta')=H(\Phi'(\vartheta)\|\Phi'(\vartheta')).
\end{equation}
\begin{remark}
\label{rem:Phidisc}
    Both $\Phi$ and $\Phi'$ commute with the discretization operator $\vartheta\mapsto \vartheta[\A]$ given by Definition \ref{defn:discop}. This is straightforward for $\Phi$ since $\phi(x,y,x')[\A]=\phi(\varpi_\X[\A](x),\varpi_\Y[\A](y),\varpi_\X[\A](x'))$. For $\Phi'$, strictly speaking, one has to let $x_*^{[\A]}\coloneqq(\varpi_{\X}[\A](x_*^{i}))_{i\in [q]}$ and $y_*^{[\A]}\coloneqq(\varpi_{\Y}[\A](y_*^{ij}))_{i,j\in [q]}$, define
    \begin{equation*}
        \phi'_\A=\phi'_\A[x_*^{[\A]},y_*^{[\A]}]: \X^{[\A]}\times \Ttstarone\rightarrow \Tstarone[\X^{[\A]};\Y^{[\A]}],
    \end{equation*}
    and denote its induced pushforward operator by $\Phi'_{\A}$. Then, for any $(X_o,\unmarked\tau)\in \X\times \Ttstarone$, we have $\phi'_{\A}((X_o,\unmarked\tau)[\A])=\phi'(X_o,\unmarked\tau)[\A]$, hence
    \begin{equation*}
        \Phi'(\vartheta)[\A]= \vartheta\circ (\phi')^{-1}\circ (\varpi_*[\A])^{-1}=\vartheta\circ (\varpi_*[\A])^{-1}\circ (\phi'_{\A})^{-1}=\vartheta[\A]\circ (\phi'_{\A})^{-1}=\Phi'_{\A}(\vartheta[\A]).
    \end{equation*}
    However, to ease the notations, we shall omit the dependency on $\A$, and simply denote the pushforward map by $\Phi'$.
\end{remark}

\subsubsection{Proof of the supremum representation of each  term of $\commondiffJ$ }
\label{subs:proofsuprepterms}

\begin{proof}[Proof of Lemma \ref{lemma:sup-representation-for-each-term}]
    We begin with $\Muvarrtdeg\in \P(\X\times \Ttstarone)$. Recall that $\Muvarind\coloneqq \rflaw[\unmarked\Muvar;\nu,\xi]$. 
    Using \eqref{eqn:Murtdeg-unlabeled=labeled} in the first and fourth lines, Proposition \ref{prop:relative-entropy=sup-relative-entropy-continuous-mark-partition} in the second line, the fact that $\Phi'$ commutes with the discretization operator in the third line  (see Remark \ref{rem:Phidisc})  and 
    property \eqref{itm:discrete-Murtdeg} of Lemma \ref{lemma:all-commute} applied to $\Muvar$ and $\Muvarind$ in the last line, it follows that 
    \begin{align}
        H(\Muvarrtdeg\|\Muvarindrtdeg)&=H(\Phi'(\Muvarrtdeg)\|\Phi'(\Muvarindrtdeg))\nonumber\\
        &=\sup_{\A\in \pi_C^\dagger(\Mulim)}H(\Phi'(\Muvarrtdeg)[\A]\|\Phi'(\Muvarindrtdeg)[\A])\nonumber\\
        &=\sup_{\A\in \pi_C^\dagger(\Mulim)}H(\Phi'(\Muvarrtdeg[\A])\|\Phi'(\Muvarindrtdeg[\A]))\nonumber\\
        &=\sup_{\A\in \pi_C^\dagger(\Mulim)}H(\Muvarrtdeg[\A]\|\Muvarindrtdeg[\A])\nonumber\\
        &=\sup_{\A\in \pi_C^\dagger(\Mulim)}H(\MuvarArtdeg\|\MuvarAindrtdeg)\nonumber,
    \end{align}
    which gives \eqref{eqn:Murtdeg=sup-conti-mark-partition}.

    Next, Proposition \ref{prop:relative-entropy=sup-relative-entropy-continuous-mark-partition}, the relation $\Muvarstar[\A]=\MuvarAstar$  established in Lemma \ref{lemma:all-commute}\eqref{itm:discrete-Mustar} and Remark \ref{remark:all-commute-also-for-continuity-set-partition} 
    imply that
    \begin{align}
        H(\Muvar\|\Muvarstar)&=\sup_{\A\in \pi_C^\dagger(\Mulim)}H(\Muvar[\A]\|\Muvarstar[\A])\nonumber\\
        &=\sup_{\A\in \pi_C^\dagger(\Mulim)}H(\Muvar[\A]\|\MuvarAstar)\nonumber,
    \end{align}
    which gives \eqref{eqn:Mu-Mustar=sup-conti-mark-partition}.

    Next, using \eqref{eqn:SB-relative-entropy-unlabeled=labeled} in the first and fourth lines,  Proposition \ref{prop:relative-entropy=sup-relative-entropy-continuous-mark-partition} in the second line, the fact that $\Phi$ commutes with the discretization operator in the third line (see Remark \ref{rem:Phidisc}),  and Lemma \ref{lemma:all-commute}\eqref{itm:discrete-SBMuM} with Remark \ref{remark:all-commute-also-for-continuity-set-partition}
    in the last line, it follows that
     \begin{align}
        H(\SBMuvarM\|\SBMuvarstarM)&=H(\Phi(\SBMuvarM)\|\Phi(\SBMuvarstarM))\nonumber\\
        &=\sup_{\A\in \pi_C^\dagger(\Mulim)}H(\Phi(\SBMuvarM)[\A]\|\Phi(\SBMuvarstarM)[\A])\nonumber\\
        &=\sup_{\A\in \pi_C^\dagger(\Mulim)}H(\Phi(\SBMuvarM[\A])\|\Phi(\SBMuvarstarM[\A]))\nonumber\\
        &=\sup_{\A\in \pi_C^\dagger(\Mulim)}H(\SBMuvarM[\A]\|\SBMuvarstarM[\A])\nonumber\\
        &=\sup_{\A\in \pi_C^\dagger(\Mulim)}H(\SBMuvarAM\|\SBMuvarAstarM)\nonumber,
    \end{align}
    which yields \eqref{eqn:SBMuM-SBMustarM=sup-conti-mark-partition}.

\end{proof}

\subsection{Proof of the supremum representation of $\commondiffJ$}\label{sec:pf-of-sup-representation-of-commondiffJ}
\begin{proof}[Proof of Proposition \ref{prop:rf=sup-conti-partition}]
 Fix $\mu \in 
    \Pu{\Tt{1}}$ with $\k_\mu \in (0,\infty)$ and $\theta \in \P(\Tt{1})$ 
 such that 
 $\commondiffJ(\Muvar;\nu,\xi) < \infty.$
    We first consider the case when $\k_{\Muvar}=0$. In this case, by \eqref{eqn:common-diffJ}  we see that  $\commondiffJ(\Muvar;\nu,\xi)=H(\Muvarrt\|\Muvarindrt)$  and also that for all $\A=(\A_{\X},\A_{\Y}) \in \pi_C^\dagger(\Mulim)$,
    \begin{equation*}
        \commondiffJ(\Muvar[\A];\nu[\A],\xi[\A])=H(\Muvar[\A]_o\|\Muvarind[\A]_o)=H(\Muvar_o[\A_{\X}]\|\Muvarindrt[\A_{\X}]),
    \end{equation*}
    with the second equality following from Definition \ref{defn:discop} of the discretization operator. 
   Note that since $\bigcup_{\A\in \pi_C(\Mulim)}\A_\X=C_\X(\Mulim)$ and $C_\X(\Mulim)$ is a generating field 
   of $\B(\X)$ by Lemma \ref{lemma:continuity-sets-gf}, Lemma \ref{lemma:gray} implies that
   \begin{equation*}
       H(\Muvar_o\|\Muvarindrt)=\sup_{\A\in \pi_C(\Mulim)}H(\Muvar_o[\A_{\X}]\|\Muvarindrt[\A_{\X}]).
   \end{equation*}
   Together with Remark \ref{remark:type-compatible-partitions} and data processing inequality for relative entropy, it follows that
    \begin{equation*}
       H(\Muvar_o\|\Muvarindrt)=\sup_{\A\in \pi_C(\Mulim)}H(\Muvar_o[\A_{\X}]\|\Muvarindrt[\A_{\X}])=\sup_{\A\in \pi_C^\dagger(\Mulim)}H(\Muvar_o[\A_{\X}]\|\Muvarindrt[\A_{\X}]),
   \end{equation*}
   which implies \eqref{eqn:rf=sup-conti-partition}.
   
    Next, suppose  $\k_{\Muvar}\in (0,\infty)$.
    We first show that \begin{align}
    \label{commondiffJ:ineq1}
   \commondiffJ(\Muvar;\nu,\xi)\leq \sup_{\A\in \pi_C^\dagger(\Mulim)}\commondiffJ(\Muvar[\A];\nu[\A],\xi[\A]).
    \end{align}
    Note that since 
    $\commondiffJ(\Muvar;\nu,\xi)$ is finite, we have $\Muvar\in \Pu{\Tt{1}}$, which then implies that $\Muvar[\A]\in \Pu{\Ttstarone[\X^{[\A]};\Y^{[\A]}]}$ for any $\A\in \pi_C^\dagger(\Mulim)$. Moreover,
\eqref{eqn:Murtdeg=sup-conti-mark-partition} and \eqref{eqn:Mu-Mustar=sup-conti-mark-partition} of Lemma \ref{lemma:sup-representation-for-each-term}  imply that for any $\varepsilon>0$, there exist $\A',\A''\in \pi_C^\dagger(\Mulim)$ such that
    \begin{equation}
        H(\Muvarrtdeg\|\Muvarindrtdeg)< H(\Muvar[\A']_{o,\unmarked\tau}\|\Muvarind[\A']_{o,\unmarked\tau})+\varepsilon, \label{eqn:pf-Muvarrtdeg-relative-to-A}
    \end{equation}
  where recall $\Muvarind\coloneqq \rflaw[\unmarked{\Muvar};\nu,\xi]$, and
    \begin{equation}
        H(\Muvar\|\Muvarstar)< 
 H(\Muvar[\A'']\|(\Muvar[\A''])^*)+\varepsilon     
        \label{eqn:pf-Muvar-relative-to-A}
    \end{equation} 

    Since $\A'$ and $\A''$ are finite partitions on the mark spaces, we can construct a finer finite partition $\hat{\A}\in\pi_C^\dagger(\Mulim)$ by taking intersections of $\A'_\X,\A''_\X$ and $\A'_\Y,\A''_\Y$. Therefore, applying the definition of  $\commondiffJ(\Muvar;\nu,\xi)$ when finite from \eqref{eqn:common-diffJ} in the first line, \eqref{eqn:pf-Muvarrtdeg-relative-to-A} and \eqref{eqn:pf-Muvar-relative-to-A} in the second line, 
    the data processing inequality for relative entropy in the third line, and \eqref{eqn:common-diffJ} again with Lemma \ref{lemma:all-commute} for $\SBMuvarM[\hat{\A}]$ and $\SBMuvarstarM[\hat{\A}]$ in the fourth line, it follows that 
    \begin{align*}
    \commondiffJ(\Muvar;\nu,\xi)&=H(\Muvarrtdeg\|\Muvarindrtdeg)+H(\Muvar\|\Muvarstar)-\frac{\k_{\Muvar}}{2}H(\SBMuvarM\|\SBMuvarstarM)\\
        &\leq  H(\Muvar[\A']_{o,\unmarked\tau}\|\Muvarind[\A']_{o,\unmarked\tau})+H(\Muvar[\A'']\|(\Muvar[\A''])^*)-\frac{\k_{\Muvar}}{2}H(\SBMuvarM\|\SBMuvarstarM)+2\varepsilon\\
        &\leq H(\Muvar[\hat{\A}]_{o,\unmarked\tau}\|\Muvarind[\hat{\A}]_{o,\unmarked\tau})+H(\Muvar[\hat{\A}]\|(\Muvar[\hat{\A}])^*)-\frac{\k_{\Muvar}}{2}H(\SBMuvarM[\hat{\A}]\|\SBMuvarstarM[\hat{\A}])+2\varepsilon\\    &\leq \commondiffJ(\Muvar[\hat{\A}];\nu[\hat{\A}],\xi[\hat{\A}])+2\varepsilon \\
       &\leq \sup_{\A\in \pi_C^\dagger(\Mulim)}\commondiffJ(\Muvar[\A];\nu[\A],\xi[\A])+2\varepsilon,
    \end{align*}
    where the penultimate  relation again uses \eqref{eqn:common-diffJ}. 
    Since $\varepsilon>0$ is arbitrary, this proves 
    \eqref{commondiffJ:ineq1}.

    Next, we show that \begin{align}
    \label{commondiffJ:ineq2}
     \commondiffJ(\Muvar;\nu,\xi)\geq \sup_{\A\in \pi_C^\dagger(\Mulim)}\commondiffJ(\Muvar[\A];\nu[\A],\xi[\A]).
    \end{align}
    Fix an arbitrary $\A\in \pi_C^\dagger(\Mulim)$. 
    For any $\varepsilon>0$, 
     by \eqref{eqn:SBMuM-SBMustarM=sup-conti-mark-partition} of Lemma \ref{lemma:sup-representation-for-each-term}, there exists $\A'\in \pi_C^\dagger(\Mulim)$ such that 
     \begin{equation*}
        H(\SBMuvarApM\|\SBMuvarApstarM)\geq H(\SBMuvarM\|\SBMuvarstarM)-\frac{2\varepsilon}{\k_\Muvar}. \label{eqn:pf-supform-SB-1}
    \end{equation*}
    Since $\A=(\A_{\X},\A_{\Y})$ and $\A'=(\A'_{\X},\A'_{\Y})$ are both finite partitions on the mark spaces, we can construct a finer partition $\hat{\A}=(\hat{\A}_\X,\hat{\A}_\Y)$ by setting 
    \begin{equation*}
        \hat{\A}_\X=\pr{A\cap A': A\in \A_\X, A'\in \A'_\X}\quad \text{and}\quad \hat{\A}_\Y=\pr{B\cap B': B\in \A_\Y, B'\in \A'_\Y}.
    \end{equation*}
    Clearly $\hat{\A}\in \pi_C^\dagger(\Mulim)$ since $\A,\A'\in \pi_C^\dagger(\Mulim)$. Then 
    Lemma \ref{lemma:all-commute} and Remark \ref{remark:all-commute-also-for-continuity-set-partition}, and the data processing inequality   
    imply that
    \begin{equation*}
   H((\overline{\Muvar[\hat{\A}]})^{1,o}\|(\overline{(\Muvar[\hat{\A}])^*})^{1,o}) 
   \geq H(\SBMuvarApM\|\SBMuvarApstarM), 
    \end{equation*}
    and \eqref{eqn:SBMuM-SBMustarM=sup-conti-mark-partition} of Lemma \ref{lemma:sup-representation-for-each-term} implies that 
    \[ H((\overline{\Muvar[\hat{\A}]})^{1,o}\|(\overline{(\Muvar[\hat{\A}])^*})^{1,o})\ \leq  H(\SBMuvarM\|\SBMuvarstarM)   
    < \infty. \]
  On the other hand, 
    \eqref{eqn:Murtdeg=sup-conti-mark-partition} and \eqref{eqn:Mu-Mustar=sup-conti-mark-partition} of Lemma \ref{lemma:sup-representation-for-each-term} imply that 
\[ 
H(\Muvarrtdeg\|\Muvarindrtdeg) \geq 
H(\Muvar[\hat{\A}]_{o,\unmarked\tau}\|\Muvarind[\hat{\A}]_{o,\unmarked\tau}) 
 \quad 
\mbox{ and } 
\quad 
H(\Muvar\|\Muvarstar) \geq 
H(\Muvar[\hat{\A}]\|(\Muvar[\hat{\A}])^*).
\]
  The last four displays, together with the 
  identity $\k_\theta = \k_{\theta[\A']}$, 
  the fact that $\theta[\hat{A}]$ lies in $\Pu{\Ttstarone[\X^{[\hat{\A}]};\Y^{[\hat{A}]}]}$ 
and the   definition \eqref{eqn:common-diffJ} of $\commondiffJ$ 
imply that  
\begin{equation} \commondiffJ(\Muvar[\hat{\A}];\nu[\hat{\A}],\xi[\hat{\A}])
      \leq  
 \commondiffJ(\Muvar;\nu,\xi) + \varepsilon.  \label{eqn:pf-of-sup-rep-eqn1}
 \end{equation}

Since the partitions are all type-compatible and $\hat{\A}$ is a finer partition than $\A$, the map
$\varpi_*[\A]\circ (\varpi_*[\hat{\A}])^{-1}:\Ttstarone[\X^{[\hat{\A}]};\Y^{[\hat{A}]}]\rightarrow \Ttstarone[\X^{[\A]};\Y^{[\A]}]$ is well defined and type-compatible. In particular, its pushforward operator $\P(\Ttstarone[\X^{[\hat{\A}]};\Y^{[\hat{A}]}])\rightarrow \P(\Ttstarone[\X^{[\A]};\Y^{[\A]}])$ maps $\Muvar[\hat{\A}]$ to $\Muvar[\A]$. Therefore the monotonicity of $\commondiffJ$ established in Proposition \ref{prop:monotone} (with $f_v=\varpi_{\X}[\A]\circ (\varpi_{\X}[\hat{\A}])^{-1}$ and $f_e=\varpi_{\Y}[\A]\circ (\varpi_{\Y}[\hat{\A}])^{-1}$ being the corresponding discretization maps),  along with \eqref{eqn:pf-of-sup-rep-eqn1} 
    imply that
    \begin{equation}
         \commondiffJ(\Muvar[\A];\nu[\A],\xi[\A])\leq \commondiffJ(\Muvar[\hat{\A}];\nu[\hat{\A}],\xi[\hat{\A}])\leq \commondiffJ(\Muvar;\nu,\xi)+\varepsilon.\nonumber
    \end{equation}
   The inequality \eqref{commondiffJ:ineq2} follows on first 
   taking the supremum of the left-hand side over  $\A\in \pi_C^\dagger(\Mulim),$ and then  sending $\varepsilon$ down to zero. Together with \eqref{commondiffJ:ineq1}, this completes the proof.    
\end{proof}

\section{The Special Case of Euclidean and Compact Polish Spaces}\label{sec:R_and_compact}

In this section, we provide a more direct proof of the lower bound $\dlimJ\geq \diffJ$ (without needing to establish the lsc of $\diffJ$ in Section \ref{sec:lsc} separately) when the mark spaces  are ``nice", in the sense that there exists  a sequence of partitions with shrinking radius, as in Section \ref{subsec:def-of-discretization}, so that the boundary of every set in the partition has measure zero. 

\subsection{Nice Polish  spaces}

We start with some positive results showing that such a modification is possible under certain conditions.

\begin{definition}[Nice Polish measurable spaces] \label{def:nu-nice}
    Given a Polish space $\calS$ and a probability measure $\nu\in \P(\calS)$. We say that the pair $(\calS,\nu)$ is nice if for any $\varepsilon>0$, there exists a compact set $K$ in $\calS$ such that $\nu(\calS\setminus K)<\varepsilon$ and $\nu(\partial K)=0$. 
\end{definition}

\begin{remark}[Examples of nice Polish spaces] 
\label{eg-nice}
For any compact Polish space $\calS$ and any probability measure $\nu\in \P(\calS)$, $(\calS,\nu)$ is trivially nice since $\calS$ is compact with $\partial \calS=\emptyset.$ On the other hand, for any probability measure $\nu\in \P(\R^d)$ and any $\varepsilon>0$, there exists $R>0$ such that $\nu(\R^d\setminus D(0,r))<\varepsilon$. To ensure that the boundary has zero measure, observe that the collection of closed balls centered at $0$ with radius greater than $R$, $\pr{D(0,r)}_{r>R}$, is an uncountable collection of compact sets with disjoint boundaries, that is, for $r>r'$, $\partial D(0,r)\cap \partial D(0,r')=\emptyset.$ Therefore, there exists $R'>R$ such that $\nu(\partial D(0,R'))=0$ and $\nu(\calS\setminus D(0,R'))<\varepsilon$. As a result, $(\R^d,\nu)$ is also nice.
\end{remark}

\begin{remark}[Preservation of niceness under products]
    Let $\{\cpr{\calS_\alpha,\nu_\alpha}\}_{\alpha\in A}$ be a countable collection of nice pairs, then the product space $\calS\coloneqq\prod_{\alpha\in A}\calS_\alpha$ equipped with the product topology and product measure $\nu\coloneqq\bigotimes_{\alpha\in A}\nu_\alpha$ is nice.
\end{remark}

\begin{remark}[Niceness of Typed Mark spaces] \label{remark:mark_space_nice}
    We say the vertex and edge mark space  and mark distribution pairs  $(\X,\nu)$ and $(\Y,\xi)$ are nice if each Polish space in the collection 
    \[ \pr{(\X^i,\nu^i),(\tilde\Y^{ij},\xi^{ij}):i,j\in [q]} 
    \]
    is nice.
\end{remark}

\subsection{Modified partitions with measure zero boundaries}

Here, we show that the regularity of a ``nice" space allows us one to pick a sequence of partitions with shrinking radius and measure zero boundaries.

\begin{lemma}\label{lemma:partition_for_nice_space}
    If $(\calS,\nu)$ is nice, then for any $\varepsilon>0$ and $\delta>0$, there exist a compact set $K$ in $\calS$ and disjoint sets $A_1,\ldots,A_\ell$ in $\calS$ such that the following properties hold: 
\begin{enumerate}
    \item $\bigsqcup_{r\in [\ell]}A_r=K$. In particular, $\pr{K^c,A_1,\ldots,A_\ell}$ forms a partition of $\calS$;
    \item for each $r\in [\ell]$, 
    $\mathsf{diam}(A_r)<\delta$;
    \item $\nu(\partial K)=0$ and $\nu(\partial A_r)=0$ for all $r\in [\ell].$
\end{enumerate}
\end{lemma}

Indeed, the construction can be carried out by using the following result:

\begin{lemma}[{\cite[Lemma 8.5]{Wal00}}]\label{lemma:nice_partition}
    Let $\calS$ be a compact metric space and let $\nu\in \P(\calS)$.  Then for any $\delta>0$, there is a finite partition $\pr{A_1,\ldots,A_\ell}$ of $\calS$ such that $\mathsf{diam}(A_r)<\delta$ and $\nu(\partial A_r)=0$ for each $r\in [\ell].$
\end{lemma}

\begin{proof}[Proof of Lemma \ref{lemma:partition_for_nice_space}]
    If $(\calS,\nu)$ is nice, then for any $\varepsilon>0$, there exists a compact set $K \in {\mathcal B}(\calS)$ such that $\nu(\calS\setminus K) <\varepsilon$ and $\nu(\partial K)=0$. Now, the space $K$ equipped with the subspace topology,  is a compact Polish space. Hence, for any $\delta>0$, Lemma \ref{lemma:nice_partition} implies that there is a partition $\pr{A_1,A_2,\ldots,A_\ell}$ of $K$ such that $\mathsf{diam}(A_r)<\delta$ for each $r\in [\ell]$ and the boundary of each $A_r$ in $K$, denoted by $\partial_{|K} A_r$, is of measure zero under the renormalized measure $\nu_{|K}=(\nu(K))^{-1}\nu$  $\in \P(K)$, and is also of measure zero under $\nu.$ 
    Since $\partial A \subset \partial_{|K}A \cup \partial K,$ 
this implies that  
\begin{align}
    \nu\cpr{\partial K \bigcup \bigcup_{r\in [\ell]}\partial A_r}&\leq \nu\cpr{\partial K}+\sum_{r\in [\ell]}\nu\cpr{\partial_{|K} A_r}\nonumber \quad 
    = 0. \nonumber
\end{align}
\end{proof}

\begin{lemma}\label{lemma:continuity-of-discretization-operator}
    Suppose that $(\X,\nu)$ and $(\Y,\xi)$ are nice.  Then there exist  sequences  of partitions  of $\X$ and $\Y$, as described in Section \ref{subsec:def-of-discretization}, that satisfies the following additional property: $\forall k\in \N$,
    \begin{align}\label{eqn:null_boundary}
    \nu^i\cpr{\bigcup_{0\leq r\leq \ell_k}\partial \A^k_r}=0,\quad \forall i\in [q]\quad \text{and}\quad 
    \xi^{ij}\cpr{\bigcup_{0\leq r,l\leq \ell'_k}\partial (\B^k_r\times \B^k_l)}=0,\quad \forall i,j\in [q].
    \end{align}
    Moreover, for each $k\in \N$ and $\mu\in \P(\Ttstarone[\X;\Y])$ such that $\mu_o^i\ll \nu^i$ and $\edgecond_\mu^{ij}\ll\xi^{ij}$ for all $i,j\in [q]$, the induced discretization operator $\theta\mapsto \theta[k]$ from $\P(\Ttstarone[\X;\Y])$ to $\P(\Ttstarone[\Xk;\Yk])$, defined as in \eqref{eqn:Muk}, is continuous at $\mu.$
\end{lemma}
\begin{proof}
    We first show that such partitions can be found. Fix  $k\in \N$. For the vertex mark space, note that by Remark \ref{remark:mark_space_nice}, $(\X^i,\nu^i)$ is nice for all $i\in [q]$. Therefore, applying Lemma \ref{lemma:partition_for_nice_space} for $(\X^i,\nu^i)$ and $(\varepsilon,\delta)=(\exp\pr{-k^2},\frac{1}{2k})$ for each $i\in [q]$, we obtain a desired partition for each $\X^i$ for $i\in[q]$ and $k\in \N$. By taking the disjoint union of the compact sets and collecting all sets in the partition for each $\X^{i}$, we obtain a desired partition for $\X$ satisfying \eqref{eqn:null_boundary}.

    The construction of the partitions for $\Y$ is a bit more complicated since each set in the partition has to be a product (except the complement of the compact set). Note that $\xi^{ij}\in \P(\Y^{ij})$, where $\Y^{ij}=\tilde\Y^{ij}\times \tilde \Y^{ji}$. Let $\xi^{ij}_0$ and $\xi^{ij}_1$ be the marginal distribution of $\xi$ on $\tilde\Y^{ij}$ and $\tilde\Y^{ji}$, respectively. We start with constructing the partition on each $\tilde \Y^{ij}$ by applying Lemma \ref{lemma:partition_for_nice_space} for $(\tilde\Y^{ij},\xi^{ij}_0)$ and $(\varepsilon,\delta)=(\exp\pr{-k^2},\frac{1}{4k})$, denote the resulting partition on $\tilde\Y^{ij}$ by $\pr{(\widetilde{\Ycpt{k}^{ij}})^c,\B^{ij,k}_1,\ldots,\B^{ij,k}_{\ell^{ij}_k}}$. Then $\pr{\cpr{\widetilde{\Ycpt{k}^{ij}}\times\widetilde{\Ycpt{k}^{ji}}}^c, \B^{ij,k}_r\times \B^{ji,k}_l; r\in [\ell^{ij}_k],l\in [\ell^{ji}_k]}$ is a partition on $\Y^{ij}$. Moreover, note that
    \begin{align*}
        \xi^{ij}\cpr{\partial \cpr{\widetilde{\Ycpt{k}^{ij}}\times\widetilde{\Ycpt{k}^{ji}}}}&\leq \xi^{ij}_0\cpr{\partial \widetilde{\Ycpt{k}^{ij}}} +\xi^{ij}_1\cpr{\partial \widetilde{\Ycpt{k}^{ji}}}\\
        &=\xi^{ij}_0\cpr{\partial \widetilde{\Ycpt{k}^{ij}}} +\xi^{ji}_0\cpr{\partial \widetilde{\Ycpt{k}^{ji}}}\\
        &=0,
    \end{align*}
    where we used $\xi^{ij}(y,y')=\xi^{ji}(y',y)$ in the second line. Similarly, we have 
    \begin{align*}
        \xi^{ij}\cpr{\partial \cpr{\B_r^{ij,k}\times \B_l^{ji,k}}}&\leq \xi^{ij}_0\cpr{\partial \B_r^{ij,k}} +\xi^{ij}_1\cpr{\partial \B_l^{ji,k}}\\
        &=\xi^{ij}_0\cpr{\partial \B_r^{ij,k}} +\xi^{ji}_0\cpr{\partial\B_l^{ji,k}}\\
        &=0.
    \end{align*}
    Therefore, we obtain a desired partition for $\Y^{ij}$ for each $i,j\in [q]$. By taking the disjoint union of the compact sets and collecting all sets in the partition for each $\Y^{ij}$, we obtain a desired partition for $\Y$. 
    Note that these partitions can again be modified to become nested by taking intersections as in Section \ref{subsec:def-of-discretization}, which yields nested partitions satisfying \eqref{eqn:null_boundary} since the countable union of measure zero sets also has measure zero.

    We now show that for the partition sequences constructed above, the induced discretization operator $\mu\mapsto \mu[k]$ is continuous at $\mu$ given the absolute continuity assumption $\mu_o^i\ll \nu^i$ and $\edgecond_\mu^{ij}\ll\xi^{ij}$ for all $i,j\in [q]$.
    Let $\Mum\rightarrow \mu$ in $\P(\T{1})$ as $m\rightarrow \infty$. For any $f\in \CB(\Tk{1})$, define $F=F(f):\T{1}\rightarrow \R$ by setting $F(\tau)=f(\tau[k])$. Then $F$ is a bounded measurable function. Denote the set of discontinuities of $F$ by
    \begin{equation}
        DC(F)\coloneqq \pr{\tau\in \T{1}: F \text{ is discontinuous at }\tau}.\nonumber
    \end{equation}
    Then
    \begin{equation}
        DC(F)\subset \pr{\tau\in \T{1}: \exists v\in \tau, x_v\in \bigcup_{0 \leq r\leq \ell_k}\partial \A^k_r \text{ or }\exists e\in E(\tau), y_e\in \bigcup_{0 \leq r,l\leq \ell'_k}\partial(\B^k_r\times \B^k_l)}\nonumber.
    \end{equation}
    Using the union bound, we have
    \begin{align}
        \mu&\cpr{\pr{\tau\in \T{1}: \exists v\in \tau, x_v\in \bigcup_{0 \leq r\leq \ell_k}\partial \A^k_r \text{ or }\exists e\in E(\tau), y_e\in \bigcup_{0 \leq r,l\leq \ell'_k}\partial(\B^k_r\times \B^k_l)}}\nonumber\\
        &\leq \mu_o\cpr{\bigcup_{0 \leq r\leq \ell_k}\partial \A^k_r}+\k \SBMu_o\cpr{\bigcup_{0 \leq r\leq \ell_k}\partial \A^k_r}+\k \edgecond_\mu\cpr{\bigcup_{0 \leq r,l\leq \ell'_k}\partial(\B^k_r\times \B^k_l)}.\nonumber
    \end{align}
    
    Together with \eqref{eqn:null_boundary} and the assumption that $\mu_o^i\ll \nu^i$ and $\edgecond_\mu^{ij}\ll\xi^{ij}$ for all $i,j\in [q]$, we conclude that
    \begin{equation}
        \mu(DC(F))=0.\nonumber
    \end{equation}
    Hence, it follows that 
    \begin{align}
        \lim_{m\rightarrow \infty}\int f d\Mum[k]=\lim_{m\rightarrow \infty}\int Fd\Mum=\int Fd\mu=\int fd\mu[k],\nonumber
    \end{align}
    which by Portmanteau's theorem implies that $\Mum[k]\rightarrow \mu[k]$. This proves the continuity of the induced discretization operator $\mu\mapsto \mu[k]$ at $\mu.$
\end{proof}

\subsection{A simpler proof of $\dlimJ\geq \diffJ$ for nice Polish spaces}\label{sec:proof_of_LDP_via_single_limit}

    Fix the partition according to Lemma \ref{lemma:continuity-of-discretization-operator}. We will omit the superscripts $\SB$ and $\CM$ when the argument holds for both models, and only specify the difference when required.
    
    Assume without loss of generality that $\dlimJ(\mu)<\infty$, then for any $\varepsilon>0$, there exists $\{\Mum;m\in \N\}$ such that $\Mum\in \Pu{\Ttkm{1}}$ for some $k(m)\rightarrow\infty$ such that
    \begin{equation}
        \Mum\rightarrow \mu\quad \text{and}\quad \sup_{m\in \N}\diffJ^{[k(m)]}(\Mum)\leq \dlimJ(\mu)+\varepsilon.\label{eqn:simple-pf-approx-seq}
    \end{equation}
    When $\k_\mu=0$, the exact same argument as in Case 2 in Section \ref{sec:proof_of_LDP_given_lsc} shows that $\dlimJ(\mu)\geq \diffJ(\mu)$. 
    
    Below, we consider the case when $\k_\mu\in (0,\infty)$.
    We can use the same arguments as in Section \ref{sec:proof_of_LDP_given_lsc} from the start to \eqref{eqn:pf-commondiff-limit-finite} to conclude that 
    \begin{equation}
        \sup_{m\in \N}\bbE_{\Mum}\sqpr{\dego\log(\dego)}<\infty,\label{eqn:simple-pf-dlogd}
    \end{equation}
    and 
    \begin{equation}
        \commondiffJ(\mu;\nu,\xi)<\infty,\label{eqn:simple-pf-commondiff}
    \end{equation} which, by Lemma \ref{lemma:abs-conti-rate-function}, then imply that $\mu\ll\Muind$, thus $\mu_o^i\ll\nu^i$ and $\edgecond_\mu^{ij}\ll \xi^{ij}$ for $i,j\in [q]$. Fix $k\in \N.$ Lemma \ref{lemma:continuity-of-discretization-operator} then implies
    \begin{equation}
        \Mum[k]\rightarrow \mu[k] \quad \text{in }\P(\Tstarone[\X_{k};\Y_{k}]) \quad \text{as }m\rightarrow\infty.\label{eqn:simpler-pf-discretized-conv}
    \end{equation} 
    Moreover, for $m$ large enough such that $k(m)\geq k$, Proposition \ref{prop:monotone} implies that
    \begin{equation}
        \commondiffJ(\Mum;\nu[k(m)],\xi[k(m)])\geq\commondiffJ(\Mum[k];\nu[k],\xi[k]),\nonumber
    \end{equation}
    which, by the expression of $\diffJ^{[k]}$ in \eqref{eqn:def-SB-rf-k}-\eqref{eqn:def-CM-rf-k}, the fact that $\Mum$ and $\Mum[k]$ are both admissible and have type-compatible marks and $\unmMum=\unmarked{(\Mum[k])}$, yields
    \begin{equation*}
        \diffJ^{[k(m)]}(\Mum)\geq \diffJ^{[k]}(\Mum[k])\quad \text{if }k(m)\geq k.
    \end{equation*}
    Therefore, by taking limit infimum of $m$ on both sides on the above display, then using \eqref{eqn:simpler-pf-discretized-conv} and the lsc of $\diffJ^{[k]}$ in Corollary \ref{cor:lsc-discrete-marks}, we obtain
    \begin{align}
        \liminf_{m\rightarrow \infty}\diffJ^{[k(m)]}(\Mum)\geq \liminf_{m\rightarrow\infty}\diffJ^{[k]}(\Mum[k])\geq \diffJ^{[k]}(\mu[k]).\label{eqn:simple-pf-projected-lower-bound}
    \end{align}
    Next, note that \eqref{eqn:simple-pf-commondiff} and \eqref{eqn:commondiffJ-finite-then-conv} of Lemma \ref{lemma:commondiffJ-upper-bound} imply that $\mu[k]\rightarrow \mu$, which, combined with \eqref{eqn:simple-pf-dlogd} and Fatou's lemma, yields $\bbE_{\mu}[\dego\log(\dego)]<\infty$. Hence, invoking Lemma \ref{lemma:commondiffJ-upper-bound} again, we obtain
    \begin{equation}
        \lim_{k\rightarrow \infty}\commondiffJ(\mu[k];\nu[k],\xi[k])=\commondiffJ(\mu;\nu,\xi).\label{eqn:simple-pf-commondiff-k-to-infinite}
    \end{equation}
    Since $k\in \N$ is arbitrary, by taking limit infimum as $k\rightarrow \infty$ on both sides of \eqref{eqn:simple-pf-projected-lower-bound}, then using the admissibility of $\mu$ and $\mu[k]$ and the expression of $\diffJ^{[k]}$ in \eqref{eqn:def-SB-rf-k}-\eqref{eqn:def-CM-rf-k} with the fact that all terms in $\diffJ(\mu)$ and $\diffJ^{[k]}(\mu[k])$ are identical except for $\commondiffJ(\mu;\nu,\xi)$ and $\commondiffJ(\mu[k];\nu[k],\xi[k])$, respectively, and invoking \eqref{eqn:simple-pf-commondiff-k-to-infinite}, we obtain
    \begin{equation*}
        \liminf_{m\rightarrow \infty}\diffJ^{[k(m)]}(\Mum)\geq \liminf_{k\rightarrow\infty}\diffJ^{[k]}(\mu[k])=\diffJ(\mu).
    \end{equation*}
\qed

\subsection{The space of continuous functions with Wiener measure is not nice}\label{sec:not_nice_Polish_space}

Graphs with vertex marks on  the space $\C[0,1]$ of continuous functions on $[0,1]$ endowed with the sup-norm topology,  equipped with Wiener measure $\mathcal W$, arise naturally when considering large deviations of interacting diffusions on such graphs.  
The next lemma shows that this mark space is not nice in the sense of Definition \ref{def:nu-nice}.

\begin{lemma}
    Let $\calS$ be an infinite-dimensional Polish topological vector space, and let $\nu$ be a probability measure on $\B(\calS)$. Then the space $(\calS,\nu)$ is not nice. In particular, $(\C[0,1],\mathcal W)$ is not nice.
\end{lemma}
\begin{proof}
    Since Polish spaces are Hausdorff,  Riesz's Theorem implies that $\calS$ is not locally compact, thus nowhere locally compact via the translation maps on $\calS$, $x \mapsto x + a,$  $a \in \calS$. This implies that any compact set $\mathcal K\in \B(\calS)$ has an empty interior. Therefore, for any compact set $\mathcal K\in \B(\calS)$ with $\nu(\partial \mathcal{K})=0$, we have  $\nu({\mathcal K}) =  \nu ({\mathcal K}^\circ) + \nu (\partial \mathcal K) = \nu (\emptyset) + \nu (\partial \mathcal K) = \nu(\partial \mathcal K)=0$ and hence, 
     $1 = \nu ({\mathcal S}) = \nu ({\mathcal S} \setminus {\mathcal K})$.  It follows immediately from Definition \ref{def:nu-nice} that $({\mathcal S}, \nu)$ is not nice.  The second assertion then follows since $\C[0,1]$ endowed with the sup-norm is an infinite-dimensional separable Banach space, and hence an infinite-dimensional Polish topological vector space.
\end{proof}

\appendix

\section{Proofs of the Properties of Auxiliary Measures and Functionals}\label{sec:proof-of-properties-of-auxiliary-measures-and-functionals}

\subsection{Showing the absolute continuity properties of $\Mustar$}\label{subsec:pf-of-Mustar-abs-properties}

\begin{proof}[Proof of Lemma \ref{lemma:Mustar-abs-properties}]
{\em Case 1.}  If $\k_\mu=0$, then $\Mustar=\mu_o=\Murtdeg$ and $\Muind=\Muind_o=\Muindrtdeg$, and  thus property \eqref{itm:Mustar-abs-Muind} holds. 
Moreover, since $\mu=\mu_o=\Mustar$,  property \eqref{itm:Mu-Mustar-derivative} also holds.

\noindent
{\em Case 2.} Suppose that $\k_\mu\in (0,\infty)$.
    Fix $i, j \in [q]$. We first show that \begin{equation}\label{eqn:pf-mustar-muind-abs-condmarg}
        \SBMu_o^{ij}\ll\SBMuindrt^{ij}=\nu^{j}.
    \end{equation}
    We can assume  without loss of generality that $\SBunmMuM(i,j)>0$, because otherwise absolute continuity holds trivially. Next, given any set $A^j\in \B(\X^j)$ such that $\nu^j(A^j)=0$, the assumption that $\Murtdeg\ll\Muindrtdeg$ and the fact that $\Muindrtdeg\cpr{X_o\in A^j}=\gamma_\mu^j \cdot \nu^j(A^j)=0$,  
    together imply that $\Murtdeg\cpr{X_o\in A^j}=0$. Hence, using the fact that $X_o\in A_j\subset \X^j$ implies $\iota_o=j$ in the first line, Lemma \ref{lemma:SBmarginal-to-integral} in the second line, and the fact that $\Murtdeg(X_o\in A^j)=0$ in the last line, it follows that
    \begin{align*}
        \SBMu_o^{ij}(A^j)&=\dfrac{\SBMuM\cpr{X_o\in A^j,\iota_1=i}}{\SBMuM\cpr{\iota_1=i,\iota_o=j}}\\
        &=\dfrac{1}{\k_\mu\SBunmMuM\cpr{i,j}}\bbE_{\mu}\sqpr{\sum_{v\in N_o(\TB)}\indf_{\pr{\bfX_o\in A^j,\bfiota_v=i}}}\\
        &\leq \dfrac{1}{\k_\mu\SBunmMuM\cpr{i,j}}\bbE_{\Murtdeg}\sqpr{\dego\indf_{\pr{\bfX_o\in A^j}}}\\
        &=0,
    \end{align*}
    which proves \eqref{eqn:pf-mustar-muind-abs-condmarg}.  Together with the definition of $\Mustar$ in \eqref{def:Mustar}, this implies property (1), and that  
    \begin{equation}
        \frac{d\Mustar}{d\Muind}(\tau)=\dfrac{d\Murtdeg}{d\Muindrtdeg}(X_o,\unmarked\tau)\prod_{v\in N_o(\tau)}\dfrac{d\SBMu_o^{\iota_o\iota_v}}{d\nu^{\iota_v}}(X_v),\quad \tau\in \T{1}.\label{eqn:Mustar-Muind-derivative}
    \end{equation}
    
In light of Lemma \ref{lemma:null-RN-derivative} and \eqref{eqn:Mustar-Muind-derivative}, showing property \eqref{itm:Mu-Mustar-derivative} is equivalent to showing that
\begin{equation}\label{eqn:null-derivative-Mu-Mustar}
\mu\cpr{\pr{\tau=(\tau,X,Y)\in \T{1}: \dfrac{d\Murtdeg}{d\Muindrtdeg}(X_o,\unmarked\tau)\prod_{v\in N_o(\tau)}\dfrac{d\SBMu_o^{\iota_o\iota_v}}{d\nu^{\iota_v}}(X_v)=0}}=0.
\end{equation}
We may split the event in the above display into two, depending on whether  $\deg_o(\tau)=0$ or $\deg_o(\tau)\geq 1$.  When 
$\deg_o(\tau)=0$,  
using  $\Murtdeg \ll \Muindrtdeg$, 
we have  
\begin{align}
\nonumber 
   & \mu\cpr{\pr{\tau: \deg_o(\tau)=0\text{ and } \dfrac{d\Murtdeg}{d\Muindrtdeg}(X_o,\unmarked\tau)=0}}  \\ 
     & \qquad \qquad = 
   \mathbb{E}_{\Muindrtdeg} \left[ \indf_{\left\{ \deg_o(\tau)=0,\frac{d\Murtdeg}{d\Muindrtdeg}(X_o,\unmarked\tau)=0\right\}}  
   \dfrac{d\Murtdeg}{d\Muindrtdeg}(X_o,\unmarked\tau) \right] = 0. 
        \label{eqn:null-derivative-zerodeg-Mu-Mustar}
\end{align}
On the other hand, 
in the  case $\deg_o(\tau)\geq 1$, using Definition \ref{def:SBMu}  of $\SBMu$ in the second line, the fact that $\frac{d\Murtdeg}{d\Muindrtdeg}(X_o,\unmarked\tau)=\frac{d\SBMu_{o,\unmarked\tau}}{d(\overline{\Muind})_{o,\unmarked\tau}}(X_o,\unmarked\tau)$ if $\deg_o(\tau)\geq 1$ in the third line, and chain rule of Radon-Nikodym derivative to $d\SBMu/d\SBMuind$ with the fact that at least one of the marginal densities under $\SBMu$ (of $(X_o,\unmarked\tau)$ and $\{X_v\}_{v\in N_o(\tau)}$) vanishes
in the event in the last line, it follows that
\begin{align}
     &\mu\cpr{\pr{\tau: \deg_o(\tau)\geq 1\text{ and } \dfrac{d\Murtdeg}{d\Muindrtdeg}(X_o,\unmarked\tau)\prod_{v\in N_o(\tau)}\dfrac{d\SBMu_o^{\iota_o\iota_v}}{d\nu^{\iota_v}}(X_v)=0}}\nonumber\\
     &\leq \k_\mu \cdot \SBMu\cpr{\pr{\tau: \deg_o(\tau)\geq 1\text{ and } \dfrac{d\Murtdeg}{d\Muindrtdeg}(X_o,\unmarked\tau)\prod_{v\in N_o(\tau)}\dfrac{d\SBMu_o^{\iota_o\iota_v}}{d\nu^{\iota_v}}(X_v)=0}}\nonumber\\
     & = \k_\mu \cdot \SBMu\cpr{\pr{\tau: \deg_o(\tau)\geq 1\text{ and }\frac{d\SBMu_{o,\unmarked\tau}}{d(\overline{\Muind})_{o,\unmarked\tau}}(X_o,\unmarked\tau)\prod_{v\in N_o(\tau)}\dfrac{d\SBMu_o^{\iota_o\iota_v}}{d\nu^{\iota_v}}(X_v)=0}}\nonumber\\
     &=0.\nonumber
\end{align}
Together with \eqref{eqn:null-derivative-zerodeg-Mu-Mustar}, this proves  \eqref{eqn:null-derivative-Mu-Mustar}.

Finally, we show \eqref{itm:Mu-Mustar-marginal-cond-marignal-derivatives}. The assumption that $\mu\ll\Muind$ and \eqref{itm:Mustar-abs-Muind} immediately imply the absolute continuity of $\SBMustarM\ll\SBMuindM$, which, when combined with Lemma \ref{lemma:Mustar-prop}\eqref{itm:Mustar-SBmarginal}, Lemma \ref{lemma:properties-of-eta}\eqref{itm:Muind-SB} and the fact that $\unmarked{\Mustar}=\unmarked\mu=\unmarked{\Muind}$, yields the desired formula in \eqref{itm:Mu-Mustar-marginal-cond-marignal-derivatives}. 
\end{proof}

\subsection{Showing the specific chain-rule of the sum functional}\label{subsec:pf-hatcheck-ref-vs-true}

\begin{proof}[Proof of Lemma \ref{lemma:hatcheck-ref-vs-true}]
    Note that $\gamma_\mu=\gamma$ implies that $\unmarked\mu\ll \Poi(\gamma,\beta_\mu)$, which then implies that $\Muind\ll \rflaw[\Poi(\gamma,\beta_\mu);\nu,\xi].$  Thus, using the assumption  $\mu\ll\Muind,$ we obtain
    \begin{align}
        \mu\ll \Muind\ll\rflaw[\Poi(\gamma,\beta_\mu);\nu,\xi].\label{eqn:mu-abs-reflaw-Poi}
    \end{align}
     Since the reference laws $\Muind=\rflaw[\unmarked\mu;\nu,\xi]$ and $\rflaw[\Poi(\gamma,\beta_\mu);\nu,\xi]$ are both defined by adding type-dependent i.i.d. marks according to mark distributions $(\nu,\xi)$ on the typed star with distributions $\unmarked\mu$ and $\Poi(\gamma,\beta_\mu)$, respectively, it follows that
    \begin{equation}
        \dfrac{d\Muind}{d\rflaw[\Poi(\gamma,\beta_\mu);\nu,\xi]}(\tau)=\dfrac{d\unmarked\mu}{d\Poi(\gamma,\beta_\mu)}(\unmarked\tau),\quad  \forall \tau\in \Tt{1}.\label{eqn:derivative-Muind-reflaw}
    \end{equation}
    
    Next, since $\gamma_\mu=\gamma$, applying Lemma \ref{lemma:properties-of-eta}\eqref{itm:Muind-SB} for both $\Muind$ and $\rflaw[\Poi(\gamma,\beta_\mu);\nu,\xi]$, we obtain 
    \begin{align*}
        \SBMuindM=\frac{1}{\k_{\mu}}\sum_{i,j\in [q]}\gamma^i\gamma^j\beta_\mu^{ij}\cdot \cpr{ \nu^i\otimes \xi^{ij}\otimes \nu^j}=\overline{\rflaw[\Poi(\gamma,\beta_\mu);\nu,\xi]}^{1,o}.
    \end{align*}
   Together with the definitions of $\MuP$ and $\MuCP$ in \eqref{eqn:MuP} and \eqref{eqn:MuCP}, it follows that
    \begin{equation}
\dfrac{d\MuP[\Muind]}{d\MuP[\rflaw[\Poi(\gamma,\beta_\mu);\nu,\xi]]}=\dfrac{d\Muind}{d\rflaw[\Poi(\gamma,\beta_\mu);\nu,\xi]} 
\label{eqn:MuP-MuCP-switch-derivative}\end{equation}
        and 
        \begin{equation} \dfrac{d\MuCP[\Muind]}{d\MuCP[\rflaw[\Poi(\gamma,\beta_\mu);\nu,\xi]]}=\dfrac{d\Muind}{d\rflaw[\Poi(\gamma,\beta_\mu);\nu,\xi]}.\label{eqn:MuP-MuCP-switch-derivative2}
    \end{equation} 
    Therefore, using  \eqref{eqn:MuP-MuCP-switch-derivative} and \eqref{eqn:derivative-Muind-reflaw} together for the second term in the third line, 
    we obtain 
    \begin{align*}
        H(\mu\|\MuP[\rflaw[\Poi(\gamma,\beta_\mu);\nu,\xi]])&=\bbE_{\mu}\sqpr{\log \cpr{ \dfrac{d\mu}{d\MuP[\rflaw[\Poi(\gamma,\beta_\mu);\nu,\xi]]}(\TB)}}\\
       &=
       \bbE_{\mu}\sqpr{\log \cpr{\dfrac{d\mu}{d\MuP[\Muind]}(\TB)}
      +\log \cpr{ \dfrac{d\MuP[\Muind]}{d\MuP[\rflaw[\Poi(\gamma,\beta_\mu);\nu,\xi]]}(\TB)} }\\
        &=H(\mu\|\MuP[\Muind])+\bbE_{\mu}\sqpr{\log \cpr{ \dfrac{d\unmarked\mu}{d\Poi(\gamma,\beta_\mu)}(\unmarked\TB)}}\\
        &=H(\mu\|\MuP[\Muind])+H(\unmarked\mu\|\Poi(\gamma,\beta_\mu)). 
    \end{align*}
    and in an exactly similar fashion, using  
\eqref{eqn:derivative-Muind-reflaw} and \eqref{eqn:MuP-MuCP-switch-derivative2},  we can show that
    \begin{align*}
        H(\mu\|\MuCP[\rflaw[\Poi(\gamma,\beta_\mu);\nu,\xi]])=H(\mu\|\MuCP[\Muind])+H(\unmarked\mu\|\Poi(\gamma,\beta_\mu)),
    \end{align*}
    thus proving the first assertion of the lemma. 
    The second assertion  \eqref{eqn:common-SB-poisson-decomp} is an immediate consequence of the first assertion and the definition of $\commonhatcheckJ(\mu; \rflaw[\Poi(\gamma,\beta_\mu);\nu,\xi])$ in  \eqref{eqn:common-hatcheckJ}.
\end{proof}

\subsection{Existence of the intermediate auxiliary measure}\label{subsec:pf-existence-of-optiMu}

We now prove Lemma  \ref{lemma:existence-of-optiMu}. We first introduce some notation.
Recall the definition of $\SBMuM$ from Definition \ref{def:SBMu}.

\begin{definition}\label{def:MuDot}
    Given $\mu\in \P(\Tt{1})$ such that $\k_\mu\in (0,\infty)$, let $(\bfX_1,(\bfY_{(1,o)},\bfY_{(o,1)}),\bfX_o)$ be a random variable with law $\SBMuM$.
    Let $\SBMuMDot\in \P(\X\times [q])$ denote the joint law of $\cpr{\bfX_o,\bfiota_1}$, where $\bfiota_1=\iota(\bfX_1)$ is the type of $\bfX_1$, 
\end{definition}

\begin{remark}\label{remark:MuDot}
    For $\mu\in \P(\Tt{1})$, by conditioning on the root type and integrating, we have
    \begin{equation}\label{eqn:SBMuMDot-decompose}
        \SBMuMDot(B_o,\iota_1)=\sum_{i\in [q]}\SBunmMuM(\iota_1,i)\SBMu_o^{\iota_1i}(B_o\cap\X^i), \quad B_0 \subset \X, \iota_1 \in [q].
    \end{equation}
\end{remark}

\begin{proof}[Proof of Lemma \ref{lemma:existence-of-optiMu}]
    Define $\optiMu\in \P(\T{1})$ by
    \begin{align}
        \dfrac{d\optiMu}{d\Mustar}(\tau)\coloneqq \prod_{v\in N_o(\tau)}\dfrac{d\SBMuM}{d\SBMustarM}(X_v,Y_{(v,o)},Y_{(o,v)},X_o),\quad \tau\in \T{1}.\label{eqn:def-of-optiMu-through-Mustar}
    \end{align}
    Then $\optiMu$ is indeed a probability measure on $\T{1}$ since by Lemma \ref{lemma:Mustar-prop},
    we have $\SBMustarMDot=\SBMuMDot$ and $\SBMustarMGivenDot(\cdot|X_o,\iota_1)=\SBMu_o^{\iota_o\iota_1}\otimes \xi^{\iota_1\iota_o},$ for $\SBMuMDot$-a.e. $(X_o,\iota_1)$, thus
    \begin{align}
        \dfrac{d\SBMuM}{d\SBMustarM}(X_1,Y_{(1,o)},Y_{(o,1)},X_o)&=\dfrac{d\SBMuMGivenDot}{d\SBMustarMGivenDot}(X_1,Y_{(1,o)},Y_{(o,1)}|X_o,\iota_1)\nonumber\\
        &=\dfrac{d\SBMuMGivenDot}{d\SBMu_o^{\iota_o\iota_1}\otimes \xi^{\iota_1\iota_o}}(X_1,Y_{(1,o)},Y_{(o,1)}|X_o,\iota_1).\label{eqn:pf-simplification-SBMu-SBMustar}
    \end{align}
    Together with the definition of $\mu^*$ in \eqref{eqn:Mustar}, we obtain
    \begin{align*}
        \bbE_{\Mustar}\sqpr{\dfrac{d\optiMu}{d\Mustar}(\TB)}&=\bbE_{\Mustar}\sqpr{\prod_{v\in N_o(\TB)}\dfrac{d\SBMuMGivenDot}{d\SBMu_o^{\bfiota_o\bfiota_v}\otimes \xi^{\bfiota_v\bfiota_o}}(\bfX_v,\bfY_{(v,o)},\bfY_{(o,v)}|\bfX_o,\bfiota_v)}\\
        &=\bbE_{\Mustar}\sqpr{\bbE_{\Mustar}\sqpr{\prod_{v\in N_o(\TB)}\dfrac{d\SBMuMGivenDot}{d\SBMu_o^{\bfiota_o\bfiota_v}\otimes \xi^{\bfiota_v\bfiota_o}}(\bfX_v,\bfY_{(v,o)},\bfY_{(o,v)}|\bfX_o,\bfiota_v)}\Bigg| \bfX_o,\unmarked{\TB}}\\
        &=\bbE_{\Mustarrtdeg}\sqpr{1|\bfX_o,\unmarked{\TB}}=1.
    \end{align*}
    
    Next, we show that $\mu\ll\optiMu$. In view of the assumption $\mu \ll \Mustar$ and \eqref{eqn:def-of-optiMu-through-Mustar}, by Lemma \ref{lemma:null-RN-derivative}, this is equivalent to showing 
\begin{equation}\label{eqn:null-derivative-Mu-optiMu}
    \mu\cpr{\pr{\tau=(\tau,X,Y)\in \T{1}: \prod_{v\in N_o(\tau)}\dfrac{d\SBMuM}{d\SBMustarM}(X_v,Y_{(v,o)},Y_{(o,v)},X_o)=0}}=0
\end{equation}
Note that in the above event, $\deg_o(\tau)\geq 1$, otherwise null products would be $1$ by convention. Therefore, using the upper bound $1\leq \deg_o(\tau)$ and the definition of $\SBMu$ in  \eqref{eqn:SBMu}, then the chain rule of Radon-Nikodym derivative $d\SBMu/d\SBMustar$
with the fact that the marginal density of $\SBMuM$ (with respect to $\SBMustarM$) vanishes for some $(X_v,Y_{(v,o)},Y_{(o,v)},X_o)$, it follows that
\begin{align*}
    &\mu\cpr{\pr{\tau: \prod_{v\in N_o(\tau)}\dfrac{d\SBMuM}{d\SBMustarM}(X_v,Y_{(v,o)},Y_{(o,v)},X_o)=0}}\\
    &\qquad \leq \k_\mu\cdot \SBMu\cpr{\pr{\tau: \prod_{v\in N_o(\tau)}\dfrac{d\SBMuM}{d\SBMustarM}(X_v,Y_{(v,o)},Y_{(o,v)},X_o)=0}}=0.
\end{align*}
This proves \eqref{eqn:null-derivative-Mu-optiMu}.
\end{proof}

\section{Proof of LDP via Approximation}\label{appendix:approx_LDP}

This section is devoted to the proof of Lemma 
\ref{lemma:exp-close-discrete-approx-DZ}. 
In the single-type setting, a finer refined estimate appears in 
\cite[Lemma 4.2]{BalOliPerRei26}, 
where $\delta = 1/k$ 
decreases to zero with the discretization (see \cite[equation (D1)]{BalOliPerRei26}),  but the nontrivial interchange of limits is left unjustified.  
Here, we keep $\delta>0$ fixed as $k\rightarrow\infty$, which suffices for our purposes and avoids this issue.

\begin{lemma}\label{lemma:SB-high-edge}
    Consider the $\SB[\gamma,\beta]$ random graph sequence  defined in Section \ref{subsec:sbm-unmarked}, 
    and let $E_n$ be the edge set of the $nth$ graph in the sequence. Then 
    \begin{equation}\label{eqn:SB-high-edge}
        \limsup_{a\rightarrow \infty} \limsup_{n\rightarrow \infty}\frac{1}{n}\log \bbP_{\SB[\gamma,\beta]}(|E_n|\geq an)=-\infty.
    \end{equation}
\end{lemma}
\begin{proof}
    Let $\beta_{\max}\coloneqq \max_{i,j\in [q]}\beta^{ij}<\infty$. Using the fact that the number of edges in $\SB[\gamma,\beta]$ can be stochastically dominated by the number of edges in $\ER[\beta_{\max}]$, along with 
    Chernoff's bound and the fact that the number of edges in the latter  is a sum of $n(n-1)/2$ i.i.d. Bernoulli random variables with mean $\beta_{\max}/n$, we obtain
    \begin{align*}
        \limsup_{a\rightarrow \infty}\limsup_{n\rightarrow \infty}\frac{1}{n}\log \Prob_{\SB[\gamma,\beta]}\cpr{|E_n|>an}&\leq \limsup_{a\rightarrow \infty}\limsup_{n\rightarrow \infty}\frac{1}{n}\log \Prob_{\ER[\beta_{\max}]}\cpr{|E_n|>an}\\
        &\leq\limsup_{a\rightarrow \infty}\limsup_{n\rightarrow \infty}\frac{1}{n}\log \sqpr{\cpr{1+\frac{\beta_{\max}}{n}(e-1)}^{\frac{n(n-1)}{2}}e^{-an}}\\
        &\leq\limsup_{a\rightarrow \infty}\limsup_{n\rightarrow \infty}\frac{1}{n}\log \sqpr{\exp\pr{\frac{1}{2}\beta_{\max}(e-1)n-an}}\\
        &=-\infty.
    \end{align*}
    
\end{proof}

\begin{proof}[Proof of Lemma \ref{lemma:exp-close-discrete-approx-DZ}]
    To ease  notation, we shall use $L_n$ to denote both $L_n^\CM$ and $L_n^\SB$, and point out the differences between these two models when required.

    Fix $k\in \N$. Recall the  discretization 
    and associated compact sets $\Xcpt{k}$ and $\Ycpt{k}$ introduced in Section \ref{subsec:def-of-discretization}.  Then for any $G_n = (G_n, (X^n, Y^n))\in \calG_n[\X;\Y]$, it follows that  
    \begin{align}
        d_{BL}(L_n(G_n),L_n(G_n[k]))&= \sup_{f\in BL(\T{1})}\left|\frac{1}{n}\sum_{v=1}^n\cpr{f(\cl_v(G_n))-f(\cl_v(G_n[k]))}\right| \nonumber\\
        &\leq\frac{1}{2k}+\frac{2}{n}\sum_{v=1}^n \indf_{\{\cl_v(G_n)\notin \Tstarone[\Xcpt{k};\Ycpt{k}]\}},\nonumber
    \end{align}
    where recall that $d_{BL}$ represents the bounded Lipschitz distance. 
    Every $v\in [n]$ with $X_v\notin\Xcpt{k}$ contributes $\deg(v)+1$ many ones to the sum, while every edge mark not in $\Ycpt{k}$ would contribute to  exactly $2$ summands.  
    Thus, counting multiplicity and using  the union bound, 
    for any $S\in \N$, we have
    \begin{align}
        \sum_{v=1}^n \indf_{\{\cl_v(G_n)\notin \calT_{*,1}[\Xcpt{k};\Ycpt{k}]\}}\leq \sum_{v =1}^n \indf_{\{\deg_{G_n}(v)\geq S\}}+S\sum_{v=1}^n  \indf_{\{X_v\notin \Xcpt{k}\}}+2\sum_{\{u,v\}\in E_n} \indf_{\{(Y_{(u,v)},Y_{(v,u)})\notin \Ycpt{k}\}}.\nonumber
    \end{align}
    The last two displays together with the union bound imply that, for any $k>1/\delta$,
\begin{align}\label{eqn:approx_LDP_eqn_1-DZ}
        \Prob\cpr{d_{BL}(L_n,L_n[k])>\delta} \quad \leq \quad &\Prob\cpr{\frac{1}{n}\sum_{v=1}^n\indf_{\{\deg_{G_n}(v)\geq S\}}\geq \frac{\delta}{12}}\nonumber\\
        &+\Prob\cpr{\frac{1}{n}\sum_{v=1}^n\indf_{\{X_v\notin \Xcpt{k}\}}\geq \frac{\delta}{12S}}\nonumber\\ &+\Prob\cpr{\frac{1}{n}\sum_{\{u,v\}\in E_n} \indf_{\{(Y_{(u,v)},Y_{(v,u)})\notin \Ycpt{k}\}}\geq \frac{\delta}{24}}.
    \end{align}

    Note that the first term on the right-hand side of \eqref{eqn:approx_LDP_eqn_1-DZ} depends only on $S$ and the degree of each vertex, and does not depend on $k$. For the $\CM$ model, since the max degree $\dmax<\infty$, the first term equals zero for $S>\dmax+1$. For the $\SB$ model, having $\frac{\delta n}{12}$ many vertices with degree larger than $S$ implies that there are at least $\frac{\delta n S}{24}$ many edges, and so 
    \begin{align}
        \Prob_{\SB[\gamma,\beta]}\cpr{\frac{1}{n}\sum_{v=1}^n \indf_{\{\deg_{G_n}(v)\geq S\}}\geq \frac{\delta}{12}}&\leq \bbP_{\SB[\gamma,\beta]}\cpr{|E_n|\geq \frac{\delta n S}{24}}\nonumber.
    \end{align} 
    Together with Lemma \ref{lemma:SB-high-edge}, 
    it follows that for both $\CM$ and $\SB$ models, 
    \begin{align}\label{eqn:pf-double-limit-degree}
        \limsup_{S\rightarrow\infty}\limsup_{n\rightarrow \infty}\frac{1}{n}\log \Prob\cpr{\frac{1}{n}\sum_{v=1}^n \indf_{\{\deg_{G_n}(v)\geq S\}}\geq \frac{\delta}{12}}=-\infty.
    \end{align}

    Next, note that the second term on the right-hand side of \eqref{eqn:approx_LDP_eqn_1-DZ} depends only on the vertex marks and their types, and the numbers of vertices of each type, which is fixed in both  the $\CM$ and  $\SB$ models. Thus an application of \eqref{eqn:nu_tight}, which implies that $\bbP(X_v\notin \Xcpt{k}|\iota_v=i)=\nu^i(\X^i\setminus \Xcpt{k})<\exp\{-k^2\}$ for every $i\in [q]$, together with the fact that $\{X_v\}$ are independent, we obtain
    \begin{align*}
        \Prob\cpr{\frac{1}{n}\sum_{v=1}^n \indf_{\{X_v\notin \Xcpt{k}\}} \geq  \frac{\delta}{12S}}&\leq \binom{n}{\lceil\frac{\delta n}{12S}\rceil} \cpr{\exp\{-k^2\}}^{\lceil\frac{\delta n}{12S}\rceil}\nonumber\\
        &\leq \cpr{\frac{en}{\lceil\frac{\delta n}{12S} \rceil}}^{\lceil\frac{\delta n}{12S}\rceil}\cpr{\exp\{-k^2\}}^{\lceil\frac{\delta n}{12S}\rceil},
    \end{align*}
    which implies
    \begin{align}
        \limsup_{n\rightarrow \infty} \frac{1}{n}\log\Prob\cpr{\frac{1}{n}\sum_{v=1}^n \indf_{\{X_v\notin \Xcpt{k}\}} \geq \frac{\delta}{12S}}
        \leq \frac{\delta}{12S}\log \cpr{\frac{12S}{\delta}\exp\{-k^2+1\}}.\nonumber
    \end{align}
    By taking  the limit suprema in $k$ on both sides of the previous display, we obtain
    \begin{equation}\label{eqn:approx_LDP_vertex_bound-DZ}
        \limsup_{k\rightarrow \infty}\limsup_{n\rightarrow \infty} \frac{1}{n}\log\Prob\cpr{\frac{1}{n}\sum_{v=1}^n \indf_{\{X_v\notin \Xcpt{k}\}} \geq \frac{\delta}{12S}}=-\infty.
    \end{equation}
    
    Next, note that the third term on the right-hand side of \eqref{eqn:approx_LDP_eqn_1-DZ} depends only on the numbers of edges of each type (which is fixed for $\CM$ and random for $\SB$) and the edge marks and their types. Therefore, an application of \eqref{eqn:xi_tight}, which implies that  for every $i,j\in [q]$ and $1\leq u<v\leq n,$
    $$\bbP((Y_{(u,v)},Y_{(v,u)})\notin \Ycpt{k}|\iota_v=i,\iota_u=j,\{u,v\}\in E_n)=\xi^{ij}(\Y^{ij}\setminus \Ycpt{k})<\exp\{-k^2\},$$ and a similar estimate as in the previous paragraph yields, for any $a>0$,
    \begin{align}
        &\Prob\cpr{\frac{1}{n}\sum_{\{u,v\}\in E_n} \indf_{\{(Y_{(u,v)},Y_{(v,u)}\notin \Ycpt{k}\}}\geq \frac{\delta}{24}}\nonumber\\
        &\leq \Prob\cpr{\frac{1}{n}\sum_{\{u,v\}\in E_n} \indf_{\{(Y_{(u,v)},Y_{(v,u)}\notin \Ycpt{k}\}}\geq \frac{\delta}{24},|E_n|\leq an}+\Prob\cpr{|E_n|>an}\nonumber\\
        &\leq \cpr{\frac{ean}{\lceil\frac{\delta n}{24}\rceil}}^{\lceil\frac{\delta n}{24}\rceil}\cpr{\exp\{-k^2\}}^{\lceil\frac{\delta n}{24}\rceil}+\Prob\cpr{|E_n|>an}.\nonumber
    \end{align}
    Hence, by taking $\frac{1}{n}\log$, then limit suprema, first with respect to $n$ first and then $k$, we obtain
    \begin{align*}
        \limsup_{k\rightarrow\infty}\limsup_{n\rightarrow\infty}\frac{1}{n}\log \Prob\cpr{\frac{1}{n}\sum_{\{u,v\}\in E_n} \indf_{\{(Y_{(u,v)},Y_{(v,u)}\notin \Ycpt{k}\}}\geq \frac{\delta}{24}}\leq \limsup_{n\rightarrow\infty}\frac{1}{n}\log \bbP(|E_n|>an).
    \end{align*}
    Note that $a>0$ is arbitrary. Thus, by taking $a\rightarrow \infty$ and using the fact that $|E_n|\leq \dmax n$ for $\CM$ and Lemma \ref{lemma:SB-high-edge} for $\SB$, it follows that
    \begin{align}
        \limsup_{k\rightarrow\infty}\limsup_{n\rightarrow\infty}\frac{1}{n}\log \Prob\cpr{\frac{1}{n}\sum_{\{u,v\}\in E_n} \indf_{\{(Y_{(u,v)},Y_{(v,u)}\notin \Ycpt{k}\}}\geq \frac{\delta}{24}}=-\infty.\label{eqn:approx_LDP_edge_bound-DZ}
    \end{align}

    We now prove \eqref{eqn:exp-close-discrete-approx} by sending the parameters in \eqref{eqn:approx_LDP_eqn_1-DZ} to their corresponding limits in a precise order. We first fix $S\in \N$, take $\frac{1}{n}\log$ on both sides of \eqref{eqn:approx_LDP_eqn_1-DZ}, then the limit supremum,   first as $n\rightarrow \infty$ first and then as $k\rightarrow \infty$, and use   \eqref{eqn:approx_LDP_vertex_bound-DZ} and \eqref{eqn:approx_LDP_edge_bound-DZ} to obtain
    \begin{align*}
        \limsup_{k\rightarrow \infty}\limsup_{n\rightarrow \infty} \frac{1}{n}\log \Prob\cpr{d_{BL}(L_n,L_n[k])>\delta}\leq \limsup_{n\rightarrow \infty}\frac{1}{n}\log \Prob\cpr{\frac{1}{n}\sum_{v=1}^n \indf_{\{\deg_{G_n}(v)\geq S\}}\geq \frac{\delta}{12}}.
    \end{align*}
    Next,  let  $S\rightarrow\infty$ on both sides of the previous display and use \eqref{eqn:approx_LDP_vertex_bound-DZ} to arrive at \eqref{eqn:exp-close-discrete-approx}.
\end{proof}

\section{Continuity Sets and Generating Fields}\label{appendix:topology}

\subsection{Showing $C_{\calS}(\theta)$ is a generating field of $\B(\calS)$}\label{subsec:continuity-sets-gf}

\begin{proof}[Proof of Lemma \ref{lemma:continuity-sets-gf}]
    
    We first show that $C_{\calS}(\theta)$ is a field. Indeed, $\calS \in C_{\calS}(\theta)$ since $\partial\calS=\emptyset$, which implies $\theta (\partial \calS) = 0$. Moreover, for any $E\in C_{\calS}(\theta)$, using the relation 
    $\partial (\calS \setminus E)=\partial E$, we obtain $\theta(\partial (\calS\setminus E))=\theta(\partial E)=0$, which implies $\calS\setminus E\in C_{\calS}(\theta).$ Furthermore, for $E_i \in C_{\calS}(\theta)$, $i \in [k]$, using the relation
    $\partial (A \cup B) \subset \partial A \cup \partial B,$ we see that $\theta(\partial \bigcup_{i=1}^k E_i)\leq \theta( \bigcup_{i=1}^k \partial E_i)\leq \sum_{i=1}^k \theta(\partial E_i)=0,$
    and hence $\bigcup_{i=1}^k E_i \in C_{\calS}(\theta)$. 
    
    Next, we show that $\sigma(C_{\calS}(\theta))=\B(\calS)$.
    Fix a complete metric $d$ that induces the topology of $\calS$ and let $B(x,r)$ denote the open ball centered at $x$ with radius $r$. By the definition of the Borel $\sigma$-field, it suffices to show that 
    \begin{equation}
        \forall x\in \calS,r>0,\quad \exists \{E_i\}_{i\in \N}\subseteq C_{\calS}(\theta) \text{ s.t. }\bigcup_{i\in \N}E_i=B(x,r).\label{eqn:generate-borel}
    \end{equation} 

    We first claim that for any $x\in \calS$ and $\delta>\delta'>0$, we have
    \begin{equation}
        \partial B(x,\delta)\cap \partial B(x,\delta')=\emptyset.\label{eqn:balls-are-disjoint}
    \end{equation}
    Suppose to the contrary that there exists $z\in \partial B(x,\delta)\cap \partial B(x,\delta')$.  Then for $\varepsilon=|\delta-\delta'|/3>0$, there exist $x_{in}\in B(x,\delta')$ and $x_{out}\in \calS\setminus B(x,\delta)$ such that $d(z,x_{in})<\varepsilon$ and $d(z,x_{out})<\varepsilon$. Therefore, it follows that 
    \begin{align*}
        d(x,x_{out})\leq d(x,x_{in})+d(x_{in},z)+d(z,x_{out})<\delta'+2\varepsilon<\delta,
    \end{align*}
    which then implies that $x_{out}\in B(x,\delta)$, contradicting  the fact that $x_{out}\in \calS\setminus B(x,\delta)$.

    Now consider the collection of open balls $\{B(x,\delta): 0<\delta\leq r\}$. Then \eqref{eqn:balls-are-disjoint} implies that $\{\partial B(x,\delta): 0<\delta\leq r\}$ is a collection of disjoint sets, which then implies that $\{\delta\in (0,r]: \theta(\partial B(x,\delta))>0\}$ is a countable set since $\theta\in \P(\calS)$. Therefore, there exists a strictly increasing sequence $\{r_i\}_{i\in \N}\subset \{\delta\in (0,r]: \theta(\partial B(x,\delta))=0\}$ such that $r_i\rightarrow r$. In particular, 
    \begin{equation*}
        \{B(x,r_i)\}_{i\in \N}\subseteq C_{\calS}(\theta) \quad \text{and}\quad B(x,r)=\bigcup_{i\in \N}B(x,r_i),
    \end{equation*}
    which proves \eqref{eqn:generate-borel} with $E_i=B(x,r_i)$.

\end{proof}

\subsection{Showing ${\mathcal F}_C(\mu)$ is a field} 
\begin{proof}[Proof of Lemma \ref{lemma:FC_is_field}]
    It is clear from \eqref{eqn:def_FC} that $\F_C(\Mulim)$ contains   $\mathcal{R}_C(\Mulim).$ We now show that $\F_C(\Mulim)$ is indeed a field.  Since 
    \begin{align}
        \Tprod{1}=\Gamma^0,\nonumber
    \end{align}
    and $\Gamma^0\in \F_C(\Mulim)$ by definition, 
    it follows that $\Tprod{1}\in \F_C(\Mulim)$. 
    
    Next, we show that $\F_C(\Mulim)$ is closed under finite intersections. Note that $\mathcal{R}_C(\Mulim)$ is closed under finite intersections, because  $C_\X(\Mulim_o)$ and $C_\Y(\edgecond_{\Mulim})$ are both fields. Moreover, for each $R\in \calR_C(\mu)$ and each $\Gamma^M$, $R\cap \Gamma^M$ is either $R$ or $\emptyset$, and both of them are in $\F_C(\Mulim)$. Furthermore, $\Gamma^M\cap \Gamma^{M'}=\Gamma^{M\vee M'}\in \F_C(\Mulim)$. Therefore, $\F_C(\Mulim)$ is closed under finite intersections. 
    
    Finally, we show that $\F_C(\Mulim)$ is closed under complements.
    First, for each $M\in \N$,
    \begin{align*}
        \Tprod{1}\setminus\Gamma^M&=\bigsqcup_{k\leq M-1}\X\times \cpr{\X\times \Y}^k\in \F_C(\Mulim).
    \end{align*}
    Indeed, for each $k\in \NZ$, $\X\times (\X\times \Y)^k\in \F_C(\Mulim)$ since $\partial \X=\partial \Y=\emptyset$, which implies that $\X\in C_\X(\Mulim_o)$ and $\Y\in C_\Y(\edgecond_{\mu})$, and hence $\X \times (\X \times \Y)^k \in \calR_{\C}(\mu)$. Next, suppose that $\bigcup_{\ell\in [L]}R^\ell\in \F_C(\Mulim)$. Note that $\Tprod{1}\setminus\cpr{\bigcup_{\ell\in [L]}R^\ell}=\bigcap_{\ell\in [L]}\cpr{\Tprod{1}\setminus R^\ell}$ and that $\F_C(\Mulim)$ is closed under finite intersections, it suffices to show that $\Tprod{1}\setminus R\in \F_C(\Mulim)$ for all $R\in \mathcal{R}_C(\Mulim).$ To this end, observe that \begin{align}\label{eqn:complement_rectangle}
        \Tprod{1}\setminus R&=\Tprod{1}\setminus\cpr{B_o\times \prod_{i=1}^k\cpr{B_i\times D_i}}\nonumber\\
        &=\bigsqcup_{\substack{\ell\in \NZ\\\ell\neq k}}\cpr{\X\times \cpr{\X\times \Y}^\ell}\sqcup \cpr{ \X\times \cpr{\X\times\Y}^k\setminus\cpr{B_o\times \prod_{i=1}^k\cpr{B_i\times D_i}}}\nonumber\\
        &=\Gamma^{k+1} \sqcup\bigsqcup_{\ell<k}\cpr{\X\times \cpr{\X\times \Y}^\ell}\sqcup \cpr{ \X\times \cpr{\X\times\Y}^k\setminus\cpr{B_o\times \prod_{i=1}^k\cpr{B_i\times D_i}}}.   
    \end{align}
    Also, note that $\Gamma^{k+1}\in \F_C(\Mulim)$ and that $\X\times \cpr{\X\times \Y}^\ell\in \calR_C(\mu)$ since $\X\in C_\X(\Mulim_o)$ and $\Y\in C_\Y(\edgecond_{\Mulim})$.
    Now, notice that the third term of the union  in \eqref{eqn:complement_rectangle} can be represented as
    \begin{align*}
        \X\times \cpr{\X\times\Y}^k\setminus\cpr{B_o\times \prod_{i=1}^k\cpr{B_i\times D_i}}=\cpr{\cpr{\X\setminus B_o}\times \cpr{\X\times \Y}^k} \cup \bigcup_{i=1}^k \cpr{\X\times R_i}, 
    \end{align*}
    where $\{R_i\}_{i\in [k]}\subset (\X\times \Y)^k$ are given by
    \begin{equation*}
        R_i=\cpr{(\X\times \Y)^{i-1}\times (\X\setminus B_i)\times \Y\times (\X\times \Y)^{k-i}}\cup \cpr{(\X\times \Y)^{i-1}\times\X\times (\Y\setminus D_i)\times (\X\times \Y)^{k-i}}.
    \end{equation*}
    Since both sets in the definition of $R_i$ are elements of $\calR_C(\mu),$ we have $R_i \in \calF_C(\mu).$ Consequently, the  third term in the union in \eqref{eqn:complement_rectangle} also lies in  $\calF_C(\mu).$
    As a result, $\Tprod{1}\setminus R$ can be expressed in terms of a finite disjoint union of elements in $\F_C(\Mulim)$.
\end{proof}

\subsection{
Showing ${\mathcal F}_C(\mu)$ generates $\B(\Tprod{1})$} 

We start with the following elementary result (e.g., see \cite[Proposition 7.67]{Dri03})

\begin{lemma}\label{lemma:generate_product}
Given a collection of Polish spaces $\{\calS_a\}_{a\in A}$ such that $A$ is either finite or countably infinite, suppose that $F_a\subseteq \B(\calS_a)$ generates $\B(\calS_a)$ and $\calS_a\in F_a$, for all $a\in A$. Then it follows that 
\begin{equation}
    F\coloneqq \pr{\prod_{a\in A}B_a^*: B_a^*\in F_a,\forall a\in A}
\end{equation}
generates the product $\sigma$-field $\bigotimes_{a\in A}\B(\calS_a)$, that is, $\sigma(F)=\bigotimes_{a\in A}\B(\calS_a)$.
\end{lemma}
\begin{proof}[Proof of Lemma \ref{lemma:FC_generates_borel}]
For each $k\in \NZ$, define 
    \begin{equation*}
        F(k)\coloneqq \pr{B_o^*\times \prod_{i=1}^{k}\cpr{B_i^*\times D_i^*}: B_o^*\in C_\X(\Mulim_o),B_i^*\in C_\X(\Mulim_o),D_i^*\in C_\Y(\edgecond_{\Mulim}),\forall i \in [k]}.
    \end{equation*}
Note that by Lemma \ref{lemma:continuity-sets-gf}, $\sigma(C_\X(\Mulim_o))=\B(\X)$ and $\sigma(C_\Y(\edgecond_{\Mulim}))=\B(\Y).$ Moreover, since $\partial\X=\partial\Y=\emptyset$, we trivially have $\X\in C_\X(\Mulim_o)$ and $\Y\in C_\Y(\edgecond_{\Mulim})$.
Then, Lemma \ref{lemma:generate_product} implies that, $\sigma(F(k))=\B\cpr{\X\times \cpr{\X\times\Y}^k}$. Note that $\Tprod{1}$ is the disjoint union of $\{\X\times (\X\times \Y)^k\}_{k\in \NZ}$, hence $\bigcup_{k\in \NZ}F(k)=\calR_\C(\mu)$ is a generating set of $\Tprod{1}$, that is, 
\begin{align}\label{eqn:Rc_generates_Tprod}
    \sigma(\calR_C(\mu))=\B(\Tprod{1}).
\end{align}
Finally, by the definition of $\F_C(\Mulim)$ in \eqref{eqn:def_FC}, $\sigma(\F_C(\Mulim))\supseteq \sigma(\calR_C(\mu))$ and $\sigma(\F_C(\Mulim))\subseteq \B(\Tprod{1})$. When combined with  \eqref{eqn:Rc_generates_Tprod}, this completes the proof.
\end{proof}

\section{Counterexamples}\label{sec:counterexamples}

\subsection{Counterexample for the lsc of $\mu\mapsto H(\mu\|\MuCP[\rflaw])$}
\label{sec:counterexample-lsc-h=1}

 The lack of lsc of $H(\mu\|\MuCP)$ is related to the fact that the Markov property is not closed under weak convergence on continuous spaces. 
 We now construct an explicit counterexample. 

\begin{proof}[Proof of Lemma \ref{lemma:not-lsc}]

Let $q=1$, $\X=[0,1]$,  $|\Y|=1$ (no edge marks), and let $\nu$ be the uniform measure on $[0,1]$. For each $n\in \N$, define $\pi_n\in \P(\X\times \X)$ through its density:
\begin{equation*}
    \dfrac{d\pi_n}{d\nu\otimes \nu}(x,z)=f_n(x,z)\coloneqq 1+\frac{1}{2}\sqpr{\sin(2\pi n x)\sin (2\pi z)+\sin(2\pi x)\sin(2\pi n z)},\quad \forall x,z\in [0,1]. 
\end{equation*}
Then  each $\pi_n$ lies in $\P(\X\times \X)$, 
is symmetric and both its  marginal distributions $\pi_n^o=\pi_n^1$ coincide with $ \nu,$ and 
hence, 
\begin{equation}
    \label{eqn:conddist}
\frac{d\pi_n^{1|o}}{d\nu}(z|x) = f_n (x,z). 
\end{equation}
Moreover, for any bounded continuous test function 
$F$ on $\X \times \X$, 
the Riemann-Lebesgue lemma implies
\begin{align*}
    \lim_{n\rightarrow\infty}\int_{[0,1]^2}F(x,z)\sin(2\pi n x)\sin(2\pi z)dxdz=\lim_{n\rightarrow\infty}\int_{[0,1]^2}F(x,z)\sin(2\pi x)\sin(2\pi n z)dxdz=0.
\end{align*}
which implies that 
\begin{equation}
    \pi_n\rightarrow \nu\otimes \nu\quad \text{as }n\rightarrow \infty.\label{eqn:counter-lsc-pi-conv}
\end{equation}

Now fix a deterministic  underlying graph by  choosing 
$\dlaw\in \P(\Tstarone)$ to be a point mass on a star with root degree $2$, and set $\rflaw=\rflaw[\dlaw;\nu]$. 
Consider the sequence $\mu_n\in \P(\Tstarone[\X])$ given by 
    \begin{equation*}
        \dfrac{d\mu_n}{d\rflaw}(\tau)\coloneqq \prod_{v\in N_o(\tau)}\dfrac{d\pi_n^{1|o}}{d\nu}(X_v|X_o)=\prod_{v\in N_o(\tau)}f_n(X_o,X_v), \quad n \in \N. 
    \end{equation*} 
Then, using the relation $\SBetaM{}=\nu\otimes \nu$ and \cite[Lemma 7.5(b)]{Gra11}, then the definition of $\mu_n$ in the above display and the fact that $\frac{d\SBMu_n}{d\SBeta{}}=\frac{d\mu_n}{d\rflaw}$, $\rflaw$-a.s., since $\rflaw(\dego\geq 1)=1$, we obtain
\begin{align*}
    \frac{d\SBMuM_n}{d\nu\otimes \nu}(x,z)&=\bbE_{\rflaw}\sqpr{\dfrac{d\SBMu_n}{d\SBeta{}}(\TB)\bigg| \bfX_1=x,\bfX_o=z}\\
    &=\bbE_{\rflaw}\sqpr{f_n(\bfX_1,\bfX_o)|\bfX_1=x,\bfX_o=z}\\
    &=f_n(x,z),
\end{align*}
which implies that $\SBMuM_n=\pi_n$. Since $\pi_n$ is symmetric,  $\mu_n$ is admissible.  Moreover, by \eqref{eqn:MuCP} it follows that $\MuCP_n=\mu_n$ and hence, $H(\mu_n\|\MuCP_n)=0$. In addition, we claim (and justify below) that  $\mu_n\rightarrow \mu$ in $\P(\Tstarone[\X])$, where $\mu$ has density 
\begin{equation}
    \dfrac{d\mu}{d\rflaw}(\tau)=1+\frac{1}{8}\prod_{v\in N_o(\tau)}\sin(2\pi X_v).\label{eqn:counter-lsc-limiting-density}
\end{equation}
To prove the claim, first apply the uniform labeling described in Remark \ref{remark:labelstar} to view $\TB$ as a marked labeled star with root degree 2, and subsequently denote $\TB$ by $(\bfX_o,\bfX_1,\bfX_2)$, where $\bfX_1$ and $\bfX_2$ are the (random) marks on the two leaves. Now, given any continuous bounded test function $F$ on $\X^3$, we have 
\begin{align*}
    \bbE_{\mu_n}\sqpr{F(\bfX_o,\bfX_1,\bfX_2)}=\int_{[0,1]^3}F(x,y,z)f_n(x,y)f_n(x,z)dxdydz,
\end{align*}
where $f_n(x,y)f_n(x,z)$ reduces to a multivariate polynomial in $$\pr{\sin(2\pi n x),\sin(2\pi n y),\sin(2\pi n z), \sin(2\pi x),\sin(2\pi y),\sin(2\pi z)}$$ of degree at most two in each variable. In light of the Riemann-Lebesgue lemma, any term with at least one of the exponents of the variables containing $n$, namely $\{\sin(2\pi n x),\sin(2\pi n y),\sin(2\pi n z)\}$, being odd would vanish in the limit. Therefore, the remaining terms in $f_n(x,y)f_n(x,z)$ that survive in the limit are
\begin{equation*}
    1+\frac{1}{4}\sin^2(2\pi n x)\sin(2\pi y)\sin (2\pi z).
\end{equation*} 
Thus, by invoking the Riemann-Lebesgue lemma once again, we obtain
\begin{align*}
    &\lim_{n\rightarrow\infty}\int_{[0,1]^3}F(x,y,z)\sqpr{1+ \frac{1}{4}\sin^2(2\pi n x)\sin(2\pi y)\sin (2\pi z)}dxdydz\\
    &=\lim_{n\rightarrow\infty}\int_{[0,1]^3}F(x,y,z)\sqpr{1+ \frac{1}{8}\cpr{1-\cos(4\pi n x)}\sin(2\pi y)\sin (2\pi z)}dxdydz\\
    &=\int_{[0,1]^3}F(x,y,z)\sqpr{1+ \frac{1}{8}\sin(2\pi y)\sin (2\pi z)}dxdydz.
\end{align*}
The above discussion then implies \eqref{eqn:counter-lsc-limiting-density}.

As a result, $\mu\neq \MuCP=\nu\otimes \nu$ and $ H(\mu\|\MuCP) > 0 = \liminf_n H(\mu_n \| \MuCP_n)$, thus proving that $\mu \mapsto H(\mu\|\MuCP)$ is not lsc.  
\end{proof}

\subsection{Example of blow-up for the alternative \diffform with infinite vertex marks}\label{sec:pf-of-blow-up-olddiff}

\begin{proof}[Proof of Lemma \ref{lemma:blow-up-olddiff}]
Let $q=1$, $\X = \N$ and $|\Y| = 1$ (so no edge marks). Let $\nu \in \P(\X)$ be defined by 
\begin{align*}
    \nu(x) = c_1\exp\{-x\}, \quad x \in \X,
\end{align*}
where $c_1 = \sum_{i=1}^\infty e^{-x}$ is the normalizing constant. 
Let $\varepsilon \in (0,1)$ and define $\Murtdeg \in \P(\X \times \N)$ by putting non-zero mass only on the root-degree diagonal:
\begin{align*}
    \Murtdeg(x,d) = \begin{dcases}
        \frac{c_2}{x^{2+\varepsilon} \log x} &  x, d \in \N, d = x, \\
        0 & \text{otherwise,}
    \end{dcases}
\end{align*}
where $c_2$ is the normalizing constant. Note that $\k\coloneqq \k_\mu = \Exp_{\Murtdeg}[\dego]  <\infty$ and
by \eqref{eqn:SBMu}, 
\begin{align}
\label{eqn:SBMuo}
    \SBMu_o(x)=\SBMu_{o,\unmarked\tau}(x,x) = \begin{dcases}
        \frac{c_3}{x^{1+\varepsilon} \log x} &\text{for } x \in \X, \\
        0 & \text{otherwise,}
    \end{dcases}
\end{align}
where $c_3$ is the normalizing constant.
Let 
$\TB$ be obtained by first sampling the joint root mark and root degree according to $\Murtdeg$, and then assigning independent leaf marks with law $\SBMu_o$, and set $\mu \in \P(\TX{1})$ to be the law of $\TB$. 
Then $\mu=\Mustar$, where $\Mustar$ is as in Definition \ref{def:Mustar}.

Now, consider the $\ER[n,\k/n;\nu]$ graph sequence and
let $\Muind=\rflaw[\unmarked\mu;\nu]$. We now claim (and justify below) that (i) $\diffJ^{\ER}(\mu)<\infty$ but (ii)  $H(\mu\|\Muind)=H(\SBMuM\|\SBMuindM)=\infty$, and (iii) $H(\mu\|\rflaw^{\ER})=H(\SBMuM\|\overline{\cpr{\rflaw^{\ER}}}^{1,o})=\infty$. 
We start with the proof of (i).  
Note that $\mu\in \Pu{\Tstarone[\X]}$ since $\SBMuM(x,x')=\SBMu_o(x)\SBMu_o(x')=\SBMuM(x',x)$.
Therefore, using the definition of $\diffJ^{\ER}$ from \eqref{eqn:SB-diffJ} along with the fact that  $\ell_\k(\k_\mu)=0$ because $\k_\mu=\k$ in the first line,  the definition \eqref{eqn:common-diffJ} of $\commondiffJ$ 
and  the relations $\mu=\Mustar$  and $\Muindrtdeg = \nu \otimes \tilde{\mu}$ 
in the second line, the fact that $\Murtdeg(x,d)$ has non-zero mass only when $x=d$ in the third line, the relation $\Murtdeg(x,x)=\unmarked\mu(x)$ in the fourth line, and again invoking the relation $\k_\mu=\k$ in the last line, it follows that 
\begin{align}\label{eqn:ER-rf-counterexample}
    \diffJ^{\ER}(\mu)&=H(\unmarked\mu\|\Poi(\k))+\commondiffJ(\mu;\nu)\nonumber\\
    &=H(\unmarked\mu\|\Poi(\k))+H(\Murtdeg\|\nu\otimes \unmarked\mu )\nonumber\\
    &=\sum_{x\in \N}\unmarked\mu(x)\log\cpr{\frac{\unmarked\mu(x)}{\dfrac{e^{-\k}\k^x}{x!}}}+\sum_{x\in \N}\Murtdeg(x,x)\log \cpr{\dfrac{\Murtdeg(x,x)}{\nu(x) \unmarked\mu(x)}}\nonumber\\
    &=\sum_{x\in \N}\Murtdeg(x,x)\sqpr{\log\Murtdeg(x,x)+\log(x!)+\k-x\log \k-\log\nu(x)}\nonumber\\
    &\leq \k -\k\log \k +\sum_{x\in \N}\Murtdeg(x,x)(x\log x)+\sum_{x \in \N} \Murtdeg(x,x) \log \cpr{\frac{\Murtdeg(x,x)}{\nu(x)}}.
\end{align}
Note that
\begin{align*}
\sum_{x \in \N}  \Murtdeg(x,x)\cpr{x \log x } = c_2\sum_{x \in \N}\frac{1}{x^{1+\varepsilon}}<\infty
\end{align*}
and
\begin{align*}
    \sum_{x \in \N} \Murtdeg(x,x) \log \cpr{\frac{\Murtdeg(x,x)}{\nu(x)}}
    & = \sum_{x \in \N} x \Murtdeg(x,x) -\log c_1+ \sum_{x \in \X} \Murtdeg(x,x) \log \Murtdeg(x,x) \\
    & = c_2 \sum_{x \in \N} \frac{1}{x^{1+\varepsilon}\log x} -\log c_1 - c_2 \sum_{x \in \N} \frac{(2+\varepsilon) \log x + \log \log x}{x^{2+\varepsilon}\log x}\\
    &<\infty,
\end{align*}
since each of the above terms is summable. Together with \eqref{eqn:ER-rf-counterexample}, we conclude that $\diffJ^{\ER}(\mu)<\infty$.

Next, we show that the relative entropies of $\mu$ and $\SBMuM$ with respect to $\Muind$ and $\SBMuindM$, as well as  $\rflaw^{\ER}$ and $\overline{\cpr{\rflaw^{\ER}}}^{1,o}$, respectively, are all infinite. First, since $\mu = \Mustar$, using \eqref{eqn:Mustar-Muind-derivative} in the first line, Lemma \ref{lemma:SBmarginal-to-integral} in the second line and the nonnegativity of relative entropy in the last line, we obtain
\begin{align}\label{eqn:H-mu-Muind}
    H(\mu\|\Muind)&=\sum_{\tau\in \Tstarone[\X]} \mu(\tau) \log \cpr{\dfrac{\Murtdeg(X_o,\unmarked\tau)}{\nu(X_o)\unmarked\mu(\unmarked\tau)} \prod_{v\in N_o(\tau)}\dfrac{\SBMu_o(X_v)}{\nu(X_v)}}\nonumber\\
    &=H(\Murtdeg\| \nu\otimes \unmarked\mu)+\bbE_{\SBMuM}\sqpr{\log\cpr{ \dfrac{\SBMu_o(\bfX_1)}{\nu(\bfX_1)}}}\nonumber\\
    &=H(\Murtdeg\| \nu\otimes \unmarked\mu)+H(\SBMu_o\|\nu)\nonumber\\
    &\geq H(\SBMu_o\|\nu).
\end{align}
Moreover, by \eqref{eqn:SBMuo} and the definition of $\nu$, it follows that 
\begin{align}\label{eqn:H-SBMuo-nu}
    H(\SBMu_o\| \nu)& = \sum_{x \in \N} \SBMu_o(x) \log \cpr{ \frac{\SBMu_o(x)}{\nu(x)}} \nonumber\\
    & = c_3 \sum_{x \in \N}\frac{x}{x^{1+\varepsilon} \log x} -\log c_1 - c_3\sum_{x \in \N} \frac{(1+\varepsilon) \log x + \log \log x}{x^{1+\varepsilon} \log x}+\log c_3\nonumber\\
    &=\infty,
\end{align}
since the first series above diverges and the last series converges. Together with \eqref{eqn:H-mu-Muind}, this implies  $H(\mu\|\Muind)=\infty.$ A direct computation then implies that
\begin{equation*}
    H(\mu\|\rflaw^{\ER})=H(\unmarked\mu\|\Poi(\k))+H(\mu\|\Muind)=\infty.
\end{equation*}
Finally,  note that $\SBMuM=\SBMu_o\otimes \SBMu_o$, $\SBMuindM=\nu\otimes \nu$, and $\overline{\cpr{\rflaw^{\ER}}}^{1,o}=\nu\otimes \nu$. Therefore, \eqref{eqn:H-SBMuo-nu}  implies that
\begin{align*}
    H(\SBMuM\|\SBMuindM)=H(\SBMuM\|\overline{\cpr{\rflaw^{\ER}}}^{1,o})=H(\SBMu_o\otimes \SBMu_o\|\nu\otimes \nu)=2H(\SBMu_o\|\nu)=\infty.
\end{align*}
\end{proof}

\section{Glossary of Important Notation}
\label{sec:glossary}

\begin{longtable}{ p{.20\linewidth}  p{.75\linewidth} } 

        Symbol & Meaning and location in the main text \\  
       &  \\
        $H(\mu \| \nu)$& relative entropy of $\mu$ with respect to $\nu,$ defined in \eqref{def:relent}    \\

    $\T{1} $& rooted unlabeled depth-1 trees with $\X$-valued vertex marks and $\Y$-valued edge marks, defined in Section \ref{sec:prelim-treeone}\\

    $\text{deg}_\tau(o)$& degree of the root of $\tau,$ defined in Section \ref{sec:prelim-treeone}\\

    $\Tprod{1}$ & set of marked labeled stars, defined in Section \ref{sec:prelim-treeone} \\

    $\P(\T{1})$ &  space of probability measures on $\T{1}$ equipped with the topology of weak convergence, defined in Section \ref{sec:prelim-treeone} \\
    $[q]$ & set of types $\{1,2,\ldots, q\},$ defined in Section \ref{sec:type-graph} \\
    $\calG^\dagger[\X;\Y]$ &  set of graphs with type-compatible vertex and edge marks, defined in Section \ref{sec:type-graph} \\
    
    $\Tt{1}$ & set of marked stars with type-compatible vertex and edge marks, specified in Section \ref{sec:type-graph} \\
    
    $\cl_v(G_n, (X^n, Y^n))$ &  marked first neighborhood of vertex $v$ in the marked graph $(G_n, (X^n, Y^n))$ viewed as an element of $\T{1},$ defined by \eqref{eqn:NEM}\\
    
    $\expdeg{\mu}$ &  average degree of the root under $\mu,$ defined in \eqref{eqn:kmu} \\
    
    $\SBMu$ & size-biased version of $\mu$, as in Definition \ref{def:SBMu} \\
    
    $\SBMuM$ & size-biased marginal of $\mu,$ as in  Definition \ref{def:SBMu} \\
    
$\eta = \eta[\alpha; \nu, \xi]$ & reference law with typed star distribution $\mdeg$ and type-dependent i.i.d. vertex and edge marks with law $(\nu,\xi)$, as  in Definition \ref{def:reflaw} (single-type) and Definition \ref{def:typed-reflaw} (multi-type). \\

$\unmarked\mu$ & underlying typed-star distribution under $\mu,$ as in Definition \ref{def:unmarked-stars}\\ 

$\MuP=\MuP[\rflaw]$ & auxiliary independent version of $\mu$, specified in \eqref{eqn:MuP} \\

$\MuCP=\MuCP[\rflaw]$ &  auxiliary conditionally independent version of $\mu$, specified  in \eqref{eqn:MuCP}\\

$\rflaw^{\ER}, \rflaw^\SB, \rflaw^\CM$ &  limiting marked star law for the $\ER$, $\SB$, and $\CM$ models, as in Definitions \ref{def:true_er}, \ref{def:SB-true-1-law}, and \ref{defn:truelaw-CM}, respectively \\

$\unmarked E_1(i,j)(\cdot)$ &  typed edge-count functional, defined in \eqref{eqn:unmarked_E1} \\

$\gamma_\mu$ and $\beta_\mu$ & type parameters associated with $\mu,$ as in Definition \ref{def:type-parameter-for-mu}\\

$\commonhatcheckJ(\cdot;\rflaw)$ &  sum functional with reference law $\rflaw$, defined in \eqref{eqn:common-hatcheckJ} \\

$\hatcheckJ^\SB,\hatcheckJ^\CM$ &  sum form rate function for $\SB$ and $\CM$ models, defined in \eqref{eqn:SB-hatcheckJ} and \eqref{eqn:CM-hatcheckJ}, respectively \\

$\Murtdeg$ & joint law of the root mark and the underlying typed star, as in Definition \ref{def:Mustar-aux-laws} \\

$\SBMu_o^{ij}$ & conditional law of the root mark given the types of a leaf and root $(\bfiota_1,\bfiota_o)=(i,j)$ under $\SBMuM$, as in Definition \ref{def:Mustar-aux-laws}  \\ 

$\Mustar = \Mustar[\xi]$ &  auxiliary probability measure associated with $\mu$, as in  Definition \ref{def:Mustar} \\

$\commondiffJ(\cdot;\nu,\xi)$ & difference functional with vertex and edge mark distribution $(\nu,\xi)$, defined in \eqref{eqn:common-diffJ} \\

$\diffJ^{\SB}, \diffJ^{\CM}$ & difference form rate function for $\SB$ and $\CM$ models, defined in \eqref{eqn:SB-diffJ} and \eqref{eqn:CM-diffJ}, respectively \\

$\dlimJ^{\SB}, \dlimJ^{\CM}$ & double-limit form rate function for $\SB$ and $\CM$ models, defined in \eqref{eqn:SB-dlimJ} and \eqref{eqn:CM-dlimJ}, respectively \\

$\discreteJ^{\SB,[k]}=\hatcheckJ^{\SB,[k]}$, \par$ \discreteJ^{\CM,[k]}=\hatcheckJ^{\CM,[k]}$ & sum form rate function for $\SB$ and $\CM$ models with discretized marks in $\Xk,\Yk$, defined in \eqref{eqn:def-SB-rf-k-sum} and \eqref{eqn:def-CM-rf-k-sum}, respectively \\

$\diffJ^{\SB,[k]}, \diffJ^{\CM,[k]}$ & difference form rate function for $\SB$ and $\CM$ models with discretized marks in $\Xk,\Yk$, defined in \eqref{eqn:def-SB-rf-k} and \eqref{eqn:def-CM-rf-k}, respectively \\

$\diffJ^{\mathsf{alt},\SB}, \diffJ^{\mathsf{alt},\CM}$ &  alternative candidate difference form for $\SB$ and $\CM$ models, defined in \eqref{eqn:SB-old-diffJ} and \eqref{eqn:CM-old-diffJ}, respectively\\ 

$\varpi^k_{\X}$, $\varpi^k_{\Y}$, $\varpi_k$ & canonical discretization maps for vertex marks, edge marks and marked graphs, respectively, defined in Section \ref{subsec:def-of-discretization}\\

$\varpi_{*,k}$ & canonical discretization map for marked rooted stars, defined in Section \ref{subsec:def-of-discretization}\\

$\mu[k]$ & pushforward of $\mu$ using the discretization map $\varpi_{*,k}$, defined in \eqref{eqn:Muk}\\

$\omega(\mu,k,\nu,\xi)$ & mass-spread version of $\mu\in \Pu{\Ttstarone[\Xk;\Yk]}$ with respect to mark distribution $(\nu,\xi)$, defined in Proposition \ref{prop:mass-spreading}\\

\caption{Glossary of important notation}
    \label{tab:glossary}
\end{longtable}

\noindent {\bf Declaration of AI use:} AI was used to generate the Latex code for Figure \ref{fig:outline} from a handwritten draft.

\bibliographystyle{plain}
\bibliography{manual}

\vspace{20pt}

\scriptsize{\textsc{I-Hsun Chen: Division of Applied Mathematics, Brown University, Providence RI 02912, USA\newline}}
email: \texttt{i-hsun\_chen@brown.edu} \\

\scriptsize{\textsc{Kavita Ramanan: Division of Applied Mathematics, Brown University, Providence RI 02912, USA\newline}}
email: \texttt{kavita\_ramanan@brown.edu} \\

\scriptsize{\textsc{Sarath Yasodharan: Department of Industrial Engineering and Operations Research, Indian Institute of Technology Bombay, Mumbai 400076, India\newline}}
email: \texttt{sarath\_yasodharan@iitb.ac.in}

\end{document}